\documentclass[reqno,12pt]{amsart}
\usepackage[margin=0.7in]{geometry}
\usepackage[utf8]{inputenc}
\usepackage[english]{babel}
\usepackage{amssymb,mathtools,mathrsfs,esint,cases}
\usepackage{amsrefs}
\usepackage{enumitem}
\usepackage{microtype}
\usepackage[colorlinks,linkcolor=blue,citecolor=blue]{hyperref}

\allowdisplaybreaks
\newtheorem{thm}{Theorem}[section]
\newtheorem{definition}[thm]{Definition}
\newtheorem{rmk}[thm]{Remark}
\newtheorem{lemma}[thm]{Lemma}
\newtheorem{prop}[thm]{Proposition}
\newtheorem{coro}[thm]{Corollary}
\newtheorem{exam}[thm]{Example}
\newtheorem{conj}[thm]{Conjecture}
\newtheorem{notation}[thm]{Notation}
\newtheorem{sublemma}[thm]{Sub-Lemma}
\numberwithin{equation}{section}

\usepackage{thmtools}

\DeclareMathOperator{\dist}{dist}
\DeclareMathOperator{\spt}{spt}
\newcommand{\bracket}[1]{\left\langle #1\right\rangle}
\newcommand{\Hau}{\mathcal{H}}
\newcommand{\R}{\mathbb{R}}
\newcommand{\G}{\mathbb{G}}
\newcommand{\h}{\mathbb{H}}
\newcommand{\de}{\mathrm d}
\newcommand{\pd}{\partial}

\title[Classification for parabolic Allen--Cahn equation]{Classification for entire solutions to the parabolic Allen--Cahn equation}

\author[K. Wang]{Kelei Wang$^\dag$}
\address{$^\dag$School of Mathematics and Statistics \\ Wuhan University\\
	Wuhan 430072, China}
\email{wangkelei@whu.edu.cn}

\author[L. Wang]{Lubo Wang$^\ast$}
\address{$^\ast$School of Mathematics and Statistics \\ Wuhan University\\
	Wuhan 430072, China}
\email{wanglubo@whu.edu.cn}

\begin{document}
	\begin{abstract}
		We study  entire solutions of the parabolic Allen--Cahn equation with finite entropy, and show that an entire solution is radially symmetric in the spatial direction if its blow down limit is the shrinking sphere (after a suitable translation). The proof  relies crucially on an excess-decay estimate (following the method developed by Florit–Simon [arXiv:2602.03136]) that yields a graphical description of the transition set at large negative times, a reverse Lyapunov--Schmidt reduction analysis that yields precise asymptotic expansions for both the interface and the solution, and in the last step,  a sliding argument, which shows that the solution coincides with the one constructed by Del Pino and  Gkikas [Ann. Inst. H. Poincar\'e C Anal. Non Lin\'eaire, 2018]. 
        
		During the  proof, we also establish the following results for general entire solutions with finite entropy:
		\begin{itemize}
			\item  after normalization by the one-dimensional surface tension, every parabolic blow-down sequence admits a subsequence converging to a backward self-similar integral Brakke flow;
			\item there exist two gaps for the first two possible entropy values of entire solutions;
			\item every blow-down limit is the multiplicity-one shrinking sphere if  one blow-down limit is of this type, or a suitable entropy-window condition
holds in low dimensions, or suitable entropy-window and finite-energy
conditions hold in arbitrary dimensions.
		\end{itemize}
	\end{abstract}
	
	\keywords{Parabolic Allen--Cahn equation, entire solution, entropy, Brakke flow, asymptotic expansion, radial symmetry}
	\subjclass[2020]{35K58, 53E10, 35B06, 35B40}
	
	\maketitle
	
	\tableofcontents
	
	\section{Introduction}

	In this article, we study the classification of bounded entire solutions
	to the parabolic Allen--Cahn equation
	\begin{equation}\label{eqn:parabolic Allen-Cahn}
		\partial_t u = \Delta u - W^\prime(u).
	\end{equation}
Here $W$ is a general double-well potential function. More precisely, we add the following hypotheses on $W$:
	\begin{description}
		\item [(H1)] the function $W:\R\to [0,\infty)$ is $C^4$, $W(\pm 1)=0$ and $W>0$ in $(-1,1)$;
		\item [(H2)] there exist $\gamma,\kappa>0$ such that $W^{\prime}(x)<0$ when $x\in (\gamma,1)$, $W^{\prime}(x)>0$ when $x\in (-1,-\gamma)$ and $W^{\prime\prime}(x)\geq \kappa$ for all $|x|>\gamma$;
		\item [(H3)] there is only one critical point of $W$ in $(-1,1)$, which we assume to be $0$;
		\item[(H4)] $W^{\prime\prime}(\pm 1)=1$.
	\end{description}
An entire solution is a solution defined for all $(x,t)\in\R^n\times\R$. We always assume that $|u|\leq1$. (This can be guaranteed if $W$ satisfies a suitable growth condition outside $[-1,1]$.)

	After the parabolic scaling
	$u_{\varepsilon}(x,t):=u(\varepsilon^{-1}x,\varepsilon^{-2}t)$, we obtain
	the singularly perturbed parabolic Allen--Cahn equation
	\begin{equation}\label{eqn:singularly perturbed version}
		\pd_t u_{\varepsilon}=\Delta u_{\varepsilon}-\frac{W^{\prime}(u_{\varepsilon})}{\varepsilon^2}.
	\end{equation}
	This equation is the $L^2$-gradient flow, up to the conventional time
	normalization, of the diffuse-interface energy
	\begin{equation*}
		\mathcal F_\varepsilon(u_{\varepsilon})
		=\int_{\R^n}\left(\frac{\varepsilon}{2}|\nabla u_{\varepsilon}|^2
		+\frac{W(u_{\varepsilon})}{\varepsilon}\right)\de x.
	\end{equation*}
	Throughout the paper, $u$ denotes a solution of \eqref{eqn:parabolic Allen-Cahn}, whereas $u_{\varepsilon}$ denotes a solution of \eqref{eqn:singularly perturbed version}.
	
	The Allen--Cahn equation, introduced by Allen and Cahn in
	\cite{allen1979microscopic} to describe phase boundaries moving under surface
	tension, is a fundamental  model for phase
	transitions. Its elliptic form is closely related to minimal hypersurface
	theory through the singular perturbation limit; see, for example,
	\cites{ModicaGamma1,ModicaGamma2,Kohn-Sternberg1,Hutchinson-Tonegawa}. Similarly, the parabolic problem \eqref{eqn:singularly perturbed version} converges to mean curvature flows (MCF) in suitable sense, see for example \cites{Chenxinfu,deM-Schatzman,evans-soner-souganidis, Ilmanen}. In particular, Ilmanen proved that, if a sequence of solutions $u_\varepsilon$ to \eqref{eqn:singularly perturbed version} has uniformly bounded energy, i.e.
	\[\sup_\varepsilon \sup_t \mathcal{F}_\varepsilon(u_\varepsilon(t))<\infty,\]
then one can associate with $u_\varepsilon$ a family of time-dependent
varifolds $\{V_\varepsilon^t\}_t$ that, after passing to a subsequence,
converges to a Brakke flow. A Brakke flow is a weak formulation of mean
curvature flow in the framework of geometric measure theory. Its precise
definition is given in Definition \ref{defi:Brakke flow}.
	
As in many other elliptic and parabolic PDE problems, the classification of entire solutions to the Allen--Cahn equation is also of great interest. For example, the celebrated De Giorgi conjecture is about the classification of entire solutions to the elliptic Allen--Cahn equation. It
	predicts one-dimensional symmetry for monotone entire solutions of the
	elliptic Allen--Cahn equation as follows.
	\begin{conj}[De Giorgi conjecture \cite{De-Giorgi}]\label{De Giorgi conjecture}
		Let $u\in C^2(\R^n)$ solve the elliptic Allen--Cahn equation 
		\begin{equation*}
			\Delta u=W^{\prime}(u)
		\end{equation*}
		and satisfy
		$\partial_{x_n}u>0$.  If $n\leq8$, then all level sets of $u$ are
		hyperplanes; equivalently,
		$u(x)=\G(x\cdot\nu-a)$ for some $a\in\R$ and $\nu\in\mathbb S^{n-1}$.
	\end{conj}
	De Giorgi conjecture is proved in dimensions two and three by  Ghoussoub
	and Gui \cite{Guiindim2} and Ambrosio and Cabr\'e \cite{Xavierdim3},
	respectively. Savin \cite{Savin} proved it for $4\leq n\leq8$ under an additional limiting assumption at spatial infinity{\footnote{A recent work \cite{wangstableR3} shows that stable solution in $\R^3$ is one-dimensional and thus completely proves the De Giorgi conjecture in $\R^4$.}}; Wang later gave a different
	proof \cite{WangKeli-JEMS} by the tilt-excess decay estimate. On the other hand, Del Pino, Kowalczyk, and Wei
	\cite{Weinlarge8} constructed counterexamples in dimensions $n\geq9$.
	
There are also many works on the classification of other classes of entire solutions to the elliptic Allen--Cahn equation, 
including stable solutions in the plane
\cites{Guiindim2,Xavierdim3,Dancer}; stable solutions in $\R^3$ and
$\R^4$ satisfying the natural energy-growth condition
\cites{Alberti-Ambrosion-Cabre,SerraSimon2025}; finite-ended solutions in
the plane
\cites{delPino-Wei2010,del2013TAMS,Kowalczyk-Liu-Pacard-1,Kowalczyk-Liu-Pacard-2,Kowalczyk-Liu-Pacard-3};
two-ended solutions in $\R^3$ \cite{2endsin3dim}; solutions of finite
Morse index in the plane \cite{Wangkelei-CPAM}; and solutions of finite
Morse index in higher dimensions under either an additional symmetry
assumption \cite{WangkeleiTAMS2020} or the natural energy-growth
condition \cites{floritsimon2026,Wangkelei2026}.

By contrast, the classification theory for entire solutions of the
parabolic Allen--Cahn equation is far less developed. Available results
include characterizations of certain traveling-wave solutions
(see, e.g., \cites{travelingwavegui1,travelingwaveberestyckihamel}), of
constant solutions (see \cite{constantsolution}), and of solutions that
are monotone in time (see, e.g., \cite{Gui-Zhang}). Another relevant
result is the gap theorem established in \cite{Nguyen-Wang1}, which
characterizes static one-dimensional solutions.

In this paper, we will use another quantity, entropy, to characterize the constant solutions and the static, one dimensional solutions in Theorem \ref{thm:classification of the shrinker}. More importantly, our main
results concern the classification of radially symmetric solutions, which can be viewed as the simplest solution 
beyond the constant solutions and one-dimensional, static solutions. These results are summarized below.
Their precise statements and corresponding asymptotic expansions are
given in Theorems \ref{thm:radial classification} and
\ref{thm:radially classification when W even}.
	\begin{thm}\label{thm: main result}
		Suppose $n\geq 2$ and $u$ is an entire solution of \eqref{eqn:parabolic Allen-Cahn}.  
		If one blow-down limit of $u$ is the multiplicity-one shrinking sphere
		$\sqrt{-2t(n-1)}\,\mathbb S^{n-1}$, then
		after a spatial translation, $u$ is radially symmetric.
	\end{thm}
	One approach to this classification problem is blow-down analysis. Roughly speaking, by defining the blow-down sequence
\begin{equation*}
	u_{\varepsilon}(x)=u(\varepsilon^{-1}x),\quad \text{or}\quad
	u_{\varepsilon}(x,t)=u(\varepsilon^{-1}x,\varepsilon^{-2}t)
	\quad\text{as }\varepsilon\to0,
\end{equation*}
one seeks to identify the limit of $u_\varepsilon$ using classification
results for minimal surfaces or mean curvature flows, and then to transfer
geometric information, such as symmetry, back to $u$.

As we will explain below, beyond the constant solutions and the static, one-dimensional solutions, the radially symmetric solution is the simplest one among all entire solutions to the parabolic Allen--Cahn equation. In view of the above mentioned blow-down analysis approach and various classification results for ancient solutions to MCF (see for instance \cite{C-I-M-W,ZhuJonathan,Brendle2019,Brendle-ChoiGeom.Topol,ChoiActa,Choi2022Inven,bamlerlai,Zhujingze,Cohi-Haslhoder-HershkovitsR4,DuwenkuiHaslhofer24,Choi-Daskalopoulos-Du,Bernstein-Wang,Bernstein2,Abresch-Langer} and the references therein), we may expect more classification results for more complex entire solutions to the parabolic Allen-Cahn equation. These classification results may be also useful in the study of various interface dynamic problems for the singularly perturbed equation \eqref{eqn:singularly perturbed version}.
	
	\section{Setting and main results}
	
	\subsection{Geometric measure theory notations}
	Throughout this paper, we will use some notations in Geometric Measure Theory (GMT), especially those related to Brakke flows.

	A $k$-varifold   is written as $V$, and   its weight measure is denoted   by $\|V\|$. 	Given an open set $\Omega\subset\R^n$,  we denote the class of all varifolds, rectifiable varifolds or integral varifolds on $\Omega$, by $\mathbf V_k(\Omega)$,  $\mathbf{RV}_k(\Omega)$ or $\mathbf{IV}_k(\Omega)$, respectively. We refer to
\cite{Leon-Simon1983} for background on varifolds. The regular and
singular sets of a varifold $V$ are defined, respectively, by
	\begin{equation*}
    \begin{aligned}
        &\text{Reg}(V):=\{x\in \spt \|V\|:\spt \|V\|\  \text{is a }k\text{-dimensional } C^1\ \text{submanifold near }x\},
    \end{aligned}
	\end{equation*}
	and
    \begin{equation*}
        \text{Sing}(V)=\spt \|V\|\setminus \text{Reg}(V).
    \end{equation*}
	   The first variation of $V$ is denoted by
$\delta V$, and its total variation measure by
$\| \delta V\|$. If 
		$\|\delta V\|$ is absolutely continuous with respect to $\|V\|$, then we can represent
		\begin{equation*}
			\delta V(X)=-\int \overline{H}_{V}\cdot X\de \|V\|.
		\end{equation*}
		We call $\overline{H}_V$ the generalized mean curvature vector of $V$. 	If $\delta V=0$,  $V$ is called stationary.

Given a varifold $V$  with bounded generalized mean curvature, the monotonicity
		formula implies that
 the varifold density function
		\begin{equation*}
			\Theta(x;V)
			:=\lim_{r\downarrow0}\frac{\|V\|(B_r(x))}{\omega_k r^k}
		\end{equation*}
		exists for every $x$. Moreover, we can define the tangent cones of $V$ by blowing up. 
	We denote by $\mathcal T(x;V)$ the set of tangent cones of $V$ at $x$. These tangents cones are also stationary varifolds.
		For any  stationary cone $\mathcal C$, its spine is given by
		\begin{equation}\label{eqn:definition of the spine}
			S(\mathcal C):=\{y:\Theta(y;\mathcal C)=\Theta(0;\mathcal C)\}.
		\end{equation}
		It is a linear subspace of $\R^n$. For $k\in\mathbb{N}$, define the Almgren stratification 
		\begin{equation*}
			\mathcal S^k(V):=\{y\in\spt  V:\forall \mathcal C\in \mathcal T(y;V),\dim S(\mathcal C)\leq k\}.
		\end{equation*}
We refer to \cite{Brain97} for the details.

	We also recall the definition of a Brakke flow; see \cites{Brakke1978,Tonegawabook} for details.
	\begin{definition}[Brakke flow]\label{defi:Brakke flow}
		Let $\mathcal I$ be an interval in $\R$, $\{V^t\}_{t\in \mathcal I}$ be a family of $(n-1)$-varifolds and $\phi\in C_0^{\infty}(\R^n,\R^+)$. We say $\mathscr B(V^t,\phi)=-\infty$ if one of the following cases holds:
		\begin{itemize}
			\item $\|V^t\| \llcorner \{\phi>0\}$ is not an $(n-1)$-rectifiable measure;
			\item $\|\delta V^t\|\llcorner \{ \phi>0\}\not\ll \|V^t\|\llcorner \{\phi>0\}$;
			\item $\int_{\R^n} \phi |\overline{H}_{V^t}|^2\de \|V^t\|=\infty$.
		\end{itemize}
		Otherwise we define
		\begin{equation}\label{eqn:definition of B(V,phi)}
			\mathscr B(V^t,\phi)=\int_{\R^n}\left[-\phi|\overline{H}_{V^t}|^2+\nabla \phi^{\bot}\cdot \overline{H}_{V^t}\right]\de \|V^t\|.
		\end{equation}
        Here we use $\nabla \phi^{\bot}$ to denote
        \begin{equation*}
            \nabla \phi^{\bot}:=\big[\nabla \phi\cdot \nu(x)\big]\nu(x),
        \end{equation*}
        where $\nu(x)$ is the generalized unit normal vector of $V^{t}$ at $x$.

	We say $\mathcal M:=\{V^t\}$ is a Brakke flow if for any $\phi\in C_0^{\infty}(\R^n\times \mathcal I,\R^+)$,
		\begin{equation*}
			\overline{D}_t \bigg(\int_{\R^n} \phi(x,t)\de \|V^t\|\bigg)\leq \mathscr B(V^t,\phi(\cdot,t))+\int_{\R^n} \pd_t \phi(x,t)\de \|V^t\|,
		\end{equation*}
		where $\overline{D}_t$ is the upper derivative. If the varifold   $V^t$ belongs to
		$\mathbf{IV}_{n-1}(\mathbb R^n)$ for a.e. $t$, then we say $\mathcal M$
		is an integral Brakke flow.
	\end{definition}
	There is a special class of mean curvature flows, self-shrinkers. They are just backward self-similar mean curvature flows, and they play an important role in singularity analysis for MCF. The definition in the smooth setting can be found, for example, in \cite{Colding-Minicozzicompactness}*{Section 1}.  For Brakke flows, they are defined in a similar way (see for instance \cites{Tonegawabook,Colding-Minicozzi-MCF}).
	\begin{definition}[Self-shrinkers]\label{defi:self shrinkers}
		We say an integral Brakke flow $\mathcal M=\{V^t\}$ is backward self-similar if it is defined for all $t<0$, and  satisfies
		\begin{equation*}
			\|V^t\|(A)=|t|^{\frac{n-1}{2}}\|V^{-1}\|(|t|^{-\frac{1}{2}}A), \quad \forall t<0, ~~ A\subset\R^n ~ \text{Borel}.
		\end{equation*}
		We call $V^{-1}$ the associated self-shrinker. 
	\end{definition}
	Here $V^{-1}$ is stationary in $\R^n$ with respect to the metric $e^{-\frac{|x|^2}{2(n-1)}}\de x$. As a consequence, it satisfies
	\begin{align*}
		\overline{H}_{V^{-1}}(x)=-\frac{x^{\bot}}{2}
	\end{align*}
	in the weak sense.
	
	\subsection{One dimensional solution}
	Under our hypotheses on $W$,  there exists a  unique  solution of the one-dimensional problem
	\begin{equation}\label{eqn:one-dimensional solution}
		\G^{\prime\prime}(t)=W^{\prime}(\G),\quad \mathbb G(0)=0,\quad \lim_{t\to\pm\infty}\G(t)=\pm1.
	\end{equation}
	This is   the one dimensional profile $\G$  in Conjecture \ref{De Giorgi conjecture}. It also plays an important role in our analysis in this paper. 
	
	There are several quantities associated to the one dimensional profile $\G$, which will appear repeatedly in our analysis. These include
	\begin{equation}\label{eqn:definition of sigma1}
		\left\{
		\begin{aligned}
			\sigma_0 &:=\int_{-\infty}^{\infty}\G^{\prime}(t)^2\de t=\int_{-\infty}^{\infty}\left[\frac{1}{2}\G^{\prime}(t)^2+W(\G(t))\right]\de t,\\
			\sigma_1&:=\int^{\infty}_{-\infty} t \mathbb G^{\prime}(t)^2\de t,\\
			\sigma_2&:=\int_{-\infty}^{\infty}t^2 \G^{\prime}(t)^2 \de t.
		\end{aligned}\right.
	\end{equation}
	In addition, there are constants $A>0$ and $T_0>0$ such that, for $t\geq T_0$,
	\begin{equation}\label{eqn:rate of g}
		\begin{aligned}
			&\G(t)=1-Ae^{-t}+\mathcal O(e^{-2t}),\\
			&\G^{\prime}(t)=Ae^{-t}+\mathcal O(e^{-2t}),\\
			&\G^{\prime\prime}(t)=- A e^{-t}+\mathcal O(e^{-2t}).
		\end{aligned}
	\end{equation}
	Analogous expansions, with a possibly different leading coefficient, hold as $t\to-\infty$.
	
	\subsection{Entropy}
	Our classification of solutions to \eqref{eqn:parabolic Allen-Cahn} will rely on the notion of an entropy functional. This was first introduced by Colding and Minicozzi in \cite{Colding-Minicozzi-MCF} to study MCF; see also the survey paper of Wang \cite{Wanglurivew} for later development.  The entropy functional for solutions to the parabolic Allen--Cahn equation was defined in Sun \cite{SunAo}.

	For any $X=(x,t)$ and $s<t$, the $(n-1)$-dimensional backward heat kernel with respect to $X$ is  
	\begin{equation*}
		\Phi_{x,t}(y,s)=\frac{1}{[4\pi(t-s)]^{\frac{n-1}{2}}}\exp\bigg(-\frac{|x-y|^2}{4(t-s)}\bigg).
	\end{equation*}
	If $\Sigma^{n-1}$ is a smooth hypersurface in $\R^n$, the $F$-functional of $\Sigma$ is defined by
	\begin{equation*}
		F(\Sigma)=\int_{\Sigma}\Phi_{0,1}(y,0)\de \Hau^{n-1}(y)=\int_{\Sigma}(4\pi)^{-\frac{n-1}{2}}e^{-\frac{|y|^2}{4}}\de\Hau^{n-1}(y).
	\end{equation*}
	The entropy of $\Sigma$ is then defined by
	\begin{equation*}
		E(\Sigma):=\sup_{(\xi,\rho)\in \R^n\times \R^+}F(\xi+\rho\Sigma).
	\end{equation*}
	Since the entropy of $\Sigma$ is the supremum of the Gaussian surface area over all translations and scalings of $\Sigma$, it is invariant under scaling and translation. In addition, it was shown in \cite[Appendix A]{Stone} that
	\begin{equation}\label{eqn:entropy of shrinking sphere in each dimension}
		2>E(\mathbb S^1)>\frac{3}{2}>E(\mathbb S^2)\geq \cdots E(\mathbb S^n)>\cdots \to \sqrt{2},
	\end{equation}
	and
	\begin{equation}\label{eqn:invariance of shrinking sphere}
		E(\mathbb S^{k-1})=F\bigg(\sqrt{2(k-1)}\mathbb S^{k-1}\bigg).
	\end{equation}
	
	The entropy can be generalized to Radon measures as well. Let $\mu$ be a Radon measure in $\R^n$. The entropy of $\mu$ is defined by
	\begin{equation*}
		E(\mu)=\sup_{x\in \R^n,t>0}\int_{\R^n}\Phi_{x,t}(y,0)\de \mu(y).
	\end{equation*}

	For a Brakke flow $\mathcal M=\{\mu^t\}_{t\in \mathcal I}$, the entropy of $\mathcal M$ is defined by
	\begin{equation*}
		E(\mathcal M):=\sup_{t\in \mathcal I}E(\mu^t).
	\end{equation*}
	Analogously, following \cite{SunAo}, we define the   normalized entropy of a solution to \eqref{eqn:parabolic Allen-Cahn} and \eqref{eqn:singularly perturbed version}, respectively, by
	\begin{equation*}
		E(u):=\sigma_0^{-1}\sup_{t\in \R}E(\mu_u^t),\quad E(u_{\varepsilon})=\sigma_0^{-1}\sup_{t\in \R}E(\mu_{u_{\varepsilon}}^t),
	\end{equation*}
	where
	\begin{equation*}
		\de \mu_u^t:=\bigg[\frac{1}{2}|\nabla u(x,t)|^2+W(u(x,t))\bigg]\de x,\quad \de \mu_{u_{\varepsilon}}^t:=\bigg[\frac{\varepsilon}{2}|\nabla u_{\varepsilon}(x,t)|^2+\frac{W(u_{\varepsilon}(x,t))}{\varepsilon}\bigg]\de x
	\end{equation*}
	are the energy density measures.
	
	By Proposition \ref{prop:monotonicity formula} below, we will see that
	\begin{equation}\label{eqn:definition of the entropy}
		E(u)=\sigma_0^{-1}\lim_{t\to-\infty}E(\mu_u^t).
	\end{equation}
	\begin{exam}\label{eqn:entropy is energy}
		If $u(x,t)=u(x_n)$ is an entire static $1D$ solution to \eqref{eqn:parabolic Allen-Cahn}, we have
		\begin{equation*}
			E(u)=\sigma_0^{-1}\int_{-\infty}^{\infty}\bigg(\frac{1}{2}u^{\prime}(x_n)^2+W(u(x_n))\bigg)\de x_n.
		\end{equation*}
		This can be proved by a direct calculation using the definition, or  by \eqref{eqn:another definition of entropy} below and Fatou Lemma. In particular, when $u(x,t)=G(x_n)$, then \eqref{eqn:definition of sigma1} shows that $E(u)=1$.
	\end{exam}
	We now briefly recall some classification results for mean curvature flow. In \cite{C-I-M-W},
	Colding, Ilmanen, Minicozzi and White proved that the shrinking sphere has the
	lowest entropy among smooth closed shrinkers, with a gap to the next lowest entropy.
	They also proposed the following conjecture about the general case (cf. \cite{C-I-M-W}*{Conjecture 0.10}).
	\begin{conj}[Colding-Ilmanen-Minicozzi-White]\label{conj:entropy gap including non-compact shrinkers}
		Suppose $n\leq 7$. There exists an $\varepsilon_n$ such that if $\mathcal M$ is a non-flat self-shrinker with $E(\mathcal M)<E(\mathbb{S}^{n-1})+\varepsilon_n$, $\mathcal M$ is the shrinking sphere. 
	\end{conj}
	Bernstein and Wang \cite{Bernstein-Wang} proved this conjecture for
	compact  shrinkers (which could be singular) when $2\leq n\leq 6$. Zhu subsequently extended Bernstein and Wang's result to all dimensions in \cite{ZhuJonathan}. If this conjecture is true,  then the assumption on blow-down limits in Theorem \ref{thm: main result} can be replaced by the entropy condition $1<E(u)<E(\mathbb{S}^{n-1})+\varepsilon_n$.

	\subsection{Main results}
	In this subsection we state the main results of this paper.

We need some notations in the following discussion. 	Henceforth, we denote $\sqrt{-2t(n-1)}$ by $R(t)$ and the shrinking sphere $\partial B_{R(t)}$ by $\mathcal S_{n-1}^t$.  Its spacetime track is $\mathcal S
	:=\{(y,s)\in\R^n\times(-\infty,0):y\in\mathcal S_{n-1}^s\}$. In addition, if $A\leq CB$ for a universal constant $C$, then we denote it by $A\lesssim B$ or $A=\mathcal O(B)$. If the constant $C$ depends on a quantity $D$, we write it as $C(D)$ or use the notation $\lesssim_D$.
	
	First, we characterize the blow-down limits of entire solutions to \eqref{eqn:parabolic Allen-Cahn}.
	\begin{definition}[Blow-down sequence]
		Given a sequence $\{\varepsilon_i\}\to 0$, we define the blow-down sequence to be
		\begin{equation*}
			u_{\varepsilon_i}(x,t):=u(\varepsilon_i^{-1}x,\varepsilon_i^{-2}t),
		\end{equation*}
		which is a solution to \eqref{eqn:singularly perturbed version} with scale $\varepsilon_i$.
	\end{definition}

	\begin{thm}[Blow-down limits]\label{thm:blow-down analysis}
		If $u$ is an entire solution to \eqref{eqn:parabolic Allen-Cahn} satisfying $E(u)<\infty$, then every sequence $\{\varepsilon_i\}\to0$ has a subsequence converging in the weak sense (as in Ilmanen \cite{Ilmanen}) to  an integral (after normalization) backward self-similar Brakke flow $\mathcal M=\{V^t\}$ with $E(\mathcal M)=E(u)$.
	\end{thm}
	The limiting Brakke flow in this theorem is \emph{the blow-down limit of $u$}. Because it is obtained by a compactness argument, the blow down limit may depend on the choices of subsequences $\{\varepsilon_i\}\to0$.
	
	In  the one-dimensional case, we can say more about the blow-down limit. We also refer the reader to  \cites{Pego,Tonegawa1dim,delpino1dim} for  related results about the one-dimensional parabolic Allen--Cahn equation.
	\begin{thm}[$1$D Characterization]\label{thm:particular case in 1D}
		Suppose $n=1$, $u$ is a non-constant  solution to \eqref{eqn:parabolic Allen-Cahn} satisfying $\sup_t \mu_u^t(\R^1)<\infty$.
		\begin{enumerate}
			\item 
			We have the energy identity
			\begin{equation}\label{eqn:energy identity in R1}
				\mu_u^{t_1}(\R^1)=\mu_u^{t_2}(\R^1)+\int_{t_1}^{t_2}\int_{\R^1}|\pd_t u|^2\de x\de t,
			\end{equation}
			which implies the  limits
			\begin{equation}\label{eqn:limiting energy in R1}
				\mathscr E_-(u):=\sigma_0^{-1}\lim_{t\to-\infty}\mu_u^{t}(\R^1),\quad \mathscr E_+(u):=\sigma_0^{-1}\lim_{t\to\infty}\mu_u^{t}(\R^1)
			\end{equation}
			exist.
			\item There exist $k_1\leq k_2\in \mathbb N$ such that 
			\begin{equation*}
				\mathscr E_+(u)=k_1,\quad \mathscr E_-(u)=k_2.
			\end{equation*}
			\item The blow-down limit of $u$ is
			\begin{equation*}
				\begin{dcases}
					k_1\delta_0\quad&\text{when }t>0,\\
					\sigma_0^{-1}\mu_u^0(\R^n)\delta_0\quad&\text{when }t=0,\\
					k_2\delta_0\quad&\text{when }t<0.
				\end{dcases}
			\end{equation*}
			\item If $\mathscr E_-(u)=1$, then $u$ is static and agrees with $\G$ up to a Euclidean motion.
		\end{enumerate}
	\end{thm}
	
	Coming back to the general dimensions, the characterization in Theorem \ref{thm:blow-down analysis} yields a classification of low-entropy entire solutions.
	\begin{thm}[Entropy gaps]\label{thm:classification of the shrinker}
		Let $n\geq 2$ and $u$ be an entire solution to \eqref{eqn:parabolic Allen-Cahn}.
		\begin{enumerate}
			\item If $E(u)<1$, then either $u\equiv 1$ or $u\equiv -1$, and $E(u)=0$.
			\item There exists a constant $\eta_n$ such that if $E(u)\in [1,1+\eta_n)$, then
			$u(x)=\mathbb G(a+x\cdot \nu)$ for some $a\in \R$ and $\nu\in \mathbb S^{n-1}$. In particular, $E(u)=1$.
		\end{enumerate}
	\end{thm}
The first statement in this theorem follows from the blow-down analysis, in particular, the integrality of the limiting Brakke flow (by  a theorem of Tonegawa \cite{Tonegawa2003}). The second statement  
is almost a direct consequence of the Brakke regularity theorem for the singularly perturbed equation \eqref{eqn:singularly perturbed version}, which is establsihed by Nguyen-Wang \cite{Nguyen-Wang1}. Using the entropy viewpoint, this theorem  implies that the first two possible entropy values for entire solutions to the parabolic Allen-Cahn equation are $0$ and $1$, corresponding respectively to constant solutions and one-dimensional, static solutions.

	A natural next step is to study the ``next-lowest'' entropy case.
	The following theorem classifies the limiting Brakke flow in this regime.
	\begin{thm}[Uniqueness of blow-down limit]\label{thm:uniqueness result}
	Let $u$ be an entire solution to \eqref{eqn:parabolic Allen-Cahn}. Suppose that one of the following conditions holds.
		\begin{enumerate}
			\item $n=2$ and $1<E(u)<2$;
			\item $n=3$ and $1<E(u)<E(\mathbb S^1)$;
			\item $n\geq 4$, \(E(\mathbb S^{n-1})\leq E(u)<E(\mathbb S^{n-1})+\gamma_n\), where $\gamma_n$ is a dimensional constant,  and $\mu_u^0(\R^n)<\infty$;
			\item $n\geq 2$ and there exists $\varepsilon_i\to 0$ such that 
            \begin{equation*}
                \sigma_0^{-1}\mu_{u_{\varepsilon_i}}^{-1}\rightharpoonup \big\|\mathcal S_{n-1}^{-1}\big\|.
            \end{equation*}
		\end{enumerate}
		Then every normalized blow-down sequence has the same limit,
		\(\{\|\mathcal S_{n-1}^t\|\}_{t<0}\).
	\end{thm}
	\begin{rmk}\label{rmk:low-dimensional-entropy-windows}
	\begin{enumerate}
	\item		Conditions $(1)$ and $(2)$ implicitly rely on classification results for low-entropy self-shrinkers. More precisely, when $n=2$, Abresch and Langer \cite{Abresch-Langer} show that any  backward self-similar MCF $\mathcal M$ with $E(\mathcal M)<2$ is either a static line or the shrinking circle. When $n=3$, Bernstein and Wang \cite{Bernstein2} prove that any backward self-similar MCF $\mathcal M$ with $E(\mathcal M)<E(\mathbb S^1)$ is either a static plane or the shrinking sphere. We will elaborate on this in Subsection \ref{subsec:uniqueness for the blow-down}.

\item  The assumption $\mu_u^0(\mathbb R^n)<\infty$ in condition $(3)$ is used only to show that the limiting shrinker is compact. Moreover, since $E(\mathbb S^3)<\frac{3}{2}$, Lemma \ref{lemma:Smoothness of the shrinker} implies that the limiting shrinker is smooth when $n=4$ and $E(u)\leq E(\mathbb S^3)$. Consequently, for $n=4$, if Conjecture \ref{conj:entropy gap including non-compact shrinkers} is true, then condition $(3)$ can be weakened to the single entropy assumption $1<E(u)<E(\mathbb S^3)+\gamma_4$. 
\item Note that, under condition (4), we do not assume a priori that
$E(u)<\infty$.
	\end{enumerate}	
\end{rmk}

	The remaining main results in this paper are related to Theorem \ref{thm: main result}, which are about entire solutions whose blow-down limit is the shrinking sphere. 
	
	To prove this symmetry result, we need  a very precise 
	asymptotic expansion of  the solution at infinity.  To state these asymptotics results, let us first introduce some further notations. As in \cite[Section 4.1]{Wangkelei2019Adv}, define a smooth space--time cutoff of the one-dimensional profile $\G$ by
	\begin{equation}\label{eqn:first appearance of the truncation function}
		\overline{\G}(x,t)=\zeta\bigg(\frac{x}{4\log |t|}\bigg)\G(x)+\bigg[1-\zeta\bigg(\frac{x}{4\log|t|}\bigg)\bigg]\text{sign}(x)
	\end{equation}
	where $\zeta\in C_0^{\infty}(-2,2)$ and $\zeta\equiv 1$ in $[-1,1]$. In addition, let
	\begin{equation}\label{eqn:some specific constants}
		A_0:=-\frac{1}{2\sqrt{2(n-1)}}
		\left(\frac{\sigma_2}{\sigma_0}-\frac{\sigma_1^2}{\sigma_0^2}\right).
	\end{equation}
	Let $\mathbb I$ be the solution of
	\begin{equation}\label{eqn:solution of I in Sec 2}
		\mathbb I^{\prime\prime}(z)=W^{\prime\prime}(\mathbb G(z))\mathbb I(z)+\big(z-\frac{\sigma_1}{\sigma_0}\big)\mathbb G^{\prime}(z),\quad \int \mathbb I(z)\mathbb G^{\prime}(z)=0.
	\end{equation}
	The existence and uniqueness of such a solution will be shown in Subsection \ref{subsec:Refined expansion of tilde phi}. Then, we can state our classification result for entire solutions to \eqref{eqn:parabolic Allen-Cahn}.
	\begin{thm}[Radial classification]\label{thm:radial classification}
		Suppose $n\geq 2$ and $u$ is an entire solution to \eqref{eqn:parabolic Allen-Cahn} whose  normalized blow-down limit is \(\{\|\mathcal S_{n-1}^t\|\}_{t<0}\). Fix \(\theta\in(0,1)\). Then, up to a spatial translation, \(u\) is radially symmetric, and $u(x,t)\to 1$ or $-1$ uniformly as $|x|\to\infty$ for any fixed $t$. Assume without loss of generality it is the first case, then the following estimates hold:
		\begin{enumerate}
			\item  there exists a large $T_0$ such that when $t\leq -T_0$, $\{u(x,t)=0\}$ is a sphere of radius $f(t)+R(t)$;
			\item there exists a constant $C$, depending on $u$ such that $f(t)$ admits the asymptotic expansion
			\begin{equation*}
				f(t)=-\frac{\sigma_1}{\sigma_0}-A_0 |t|^{-\frac{1}{2}}\log|t|+C|t|^{-\frac{1}{2}}+\mathcal O(|t|^{-1});
			\end{equation*}
			
			\item   there exists a function $h(t)$ such that the solution $u$ admits the following asymptotic expansion
			\begin{equation*}
				u(|x|,t)=\bar\G(|x|-R(t)-h(t),t)+\mathbb L(|x|,t)+\mathcal O(|t|^{-\frac{3}{2}}),
			\end{equation*}
			where
			\begin{equation*}
				\mathbb L(|x|,t)=(n-1)\zeta\bigg(\frac{|x|-R(t)- h(t)}{4\log|t|}\bigg)\mathbb I(|x|-R(t)- h(t))R(t)^{-2}
			\end{equation*}
			and
			\begin{equation*}
				|f-h|\lesssim |t|^{-1}.
			\end{equation*}
		\end{enumerate}
	\end{thm}

	We next consider the case in which $W$ is even. This symmetry yields sharper estimates. Before stating them, we introduce the following notation. Let $\mathbb K$ be the solution to
	\begin{equation}\label{eqn:solution of K in sec2}
		-\mathbb K^{\prime\prime}(z)+W^{\prime\prime}(\mathbb G(z))\mathbb K(z)=\bigg(z^2-\frac{\sigma_2}{\sigma_0}\bigg)\mathbb G^{\prime}(z),\quad \int_{-\infty}^{+\infty} \mathbb K(z)\mathbb G^{\prime}(z)\de z=0.
	\end{equation}
	The existence and uniqueness of such a solution will be shown in Subsection \ref{subsec:second order expansion of phi}. Then we have the following refined estimates.
	\begin{thm}[Refinement for even potentials]\label{thm:radially classification when W even}
		Under the same hypothesis in Theorem \ref{thm:radial classification},  assume further that $W$ is even. Then for every \(\theta\in(0,1)\) and \(\alpha\in(0,\frac14)\), \(f(t)\) admits the expansion
		\begin{equation*}
			f(t)=-A_0 |t|^{-\frac{1}{2}}\log|t|+C|t|^{-\frac{1}{2}}+\mathcal O(|t|^{-\frac{3}{2}+\alpha}),
		\end{equation*}
		where $A_0$ is given by \eqref{eqn:some specific constants} and $C$ is a constant depending on $u$. In addition, there exists a function $h(t)$ such that the solution $u$ admits the following asymptotic expansion
		\begin{equation*}
			u(|x|,t)=\bar \G(|x|-R(t)-h(t),t)+\mathbb L(|x|,t)+\mathbb P(|x|,t)+\mathcal O(|t|^{-2+\alpha}),
		\end{equation*}
		where
		\begin{equation*}
			\mathbb P(|x|,t)=(n-1)\zeta\bigg(\frac{|x|-R(t)-\ h(t)}{4\log|t|}\bigg)\mathbb K(|x|-R(t)- h(t))R(t)^{-3}
		\end{equation*}
		and
		\begin{equation*}
			| f(t)-h(t)|\lesssim |t|^{-\frac{3}{2}}.
		\end{equation*}
	\end{thm}
    \begin{rmk}
     The decay rates of the derivatives of the corresponding error terms
    are given in \eqref{eqn:estimate on the error time of f I},
    \eqref{eqn:estimate on the error time of f II},
    \eqref{eqn:hat phi is of t 1.5}, and
    \eqref{eqn:C2 estimate of Phi}.
    \end{rmk}
    
	\subsection{Main difficulties and idea of the proof}

    The proof proceeds from the identification of the blow-down limit to
quantitative control of the interface, and then to precise asymptotic
expansions that allow us to establish radial symmetry by a sliding
argument. Each step requires information that is not provided by the
preceding convergence or estimates alone.

We begin with the blow-down analysis. A monotonicity formula
and diffuse-interface compactness of Ilmanen and Tonegawa show that every parabolic blow-down
sequence admits a subsequence converging to a backward self-similar
Brakke flow whose $\sigma_0^{-1}$-normalization is integral. Moreover,
the entropy is preserved in this limit. The first difficulty is that
this compactness statement does not provide all the geometric
information needed to classify the limit: neither smoothness nor
compactness of the associated shrinker is available a priori. Unlike
the elliptic case for stable or finite-index solutions, where the classification of
stable minimal cones \cite{JSimons} plays a central role, here we must
first exploit the additional structure inherited from the Allen--Cahn
equation. When $n\in\{2,3\}$ and $E(u)<2$, the multiplicity-one limit
separates only two phases, which rules out triple junctions and yields
smoothness of the limiting shrinker; see
Lemma~\ref{lemma:smoothness of the limiting shrinker}. In the
higher-dimensional case of Theorem~\ref{thm:uniqueness result}, the
finite-energy assumption on one time slice is used to establish
compactness of the limiting shrinker; see
Subsubsection~\ref{subsubsec:Rigidity result under an additional energy assumption}.
These geometric properties allow us to apply the relevant entropy
gaps and classification results for self-shrinkers, identify the
low-entropy limits, and establish uniqueness of the spherical
blow-down under the hypotheses stated in Theorem \ref{thm:uniqueness result}.

Once uniqueness of the spherical blow-down has been established, we
seek quantitative control of the interface. Nguyen-Wang's multiplicity-one
regularity (\cites{Nguyen-Wang1,Nguyen-Wang2}) gives a representation of the nodal set $\{u=0\}$ as a normal graph
of a function $f$ over the shrinking sphere $\mathcal S$ for all
sufficiently negative times; see
Proposition~\ref{prop:graphical proposition}. However, the initial
bounds of the first two order derivatives are only
\begin{equation}\label{eqn:qualitative convergence to 0}
    \sup_{y\in\mathcal S_t^{n-1}}
    \left(
        |t|^{-\frac{1}{2}}|f(y,t)|
        +
        |\nabla_{\mathcal S_t^{n-1}}f(y,t)|
    \right)
    \longrightarrow 0
    \qquad \text{as } t\to-\infty.
\end{equation}
These bounds do not provide the quantitative decay required for the
reverse Lyapunov--Schmidt reduction. To obtain improved estimates, inspired
by the method of Florit-Simon \cite{floritsimon2026}, we develop an excess decay estimate in the parabolic setting. This  uses the fact
that the normalized graph satisfies the linearized Jacobi equation
up to a higher-order error term, where the error estimate follows from the second order estimates for multiplicity one interfaces established in Nguyen-Wang \cite{Nguyen-Wang2}. By adjusting the spatial and
temporal translations of the reference spheres, we remove the
corresponding modes and obtain an improvement-of-excess estimate
that can be iterated over dyadic scales; see
Lemma~\ref{lemma:main iteration}. This yields, for every
$\alpha\in(0,\frac12)$,
\begin{equation}\label{eqn:quantitative convergence to 0}
    |f(y,t)|=\mathcal O(|t|^\alpha),
    \qquad
    |\nabla_{\mathcal S_t^{n-1}}f(y,t)|
    =\mathcal O(|t|^{-\frac{1}{2}+\alpha}),
\end{equation}
uniformly for $y\in\mathcal S_{n-1}^t$ as $t\to-\infty$, with
constants depending on $\alpha$; see
Proposition~\ref{prop:Excess decay}.

Compared to \eqref{eqn:qualitative convergence to 0}, we have a quantitative convergence rate for $\nabla_{\mathcal S_t^{n-1}}f(y,t)$ in \eqref{eqn:quantitative convergence to 0}.
This estimate allows us to return from the geometric interface to
the phase field and carry out the reverse Lyapunov--Schmidt reduction.
In Fermi coordinates, we decompose the solution as
\begin{equation*}
    u=\bar G(z-h(y,t),t)+\phi,
\end{equation*}
where the shift $h$ is chosen by an orthogonality condition associated
with $\G'$ and $\phi$ is the error function. The first application of the reverse
reduction, however, gives only
\begin{equation*}
    \|\phi\|_{C^{2+\theta,1+\theta/2}(\{s\le t\})}
    =\mathcal O(|t|^{-1+2\alpha})
\end{equation*}
for each fixed $\theta\in(0,1)$. To improve this estimate, we use the
effective interface equation to obtain a further improvement of
excess decay, which gives $f=\mathcal O(1)$. Repeating the reduction with this
stronger geometric control then improves the error bound to
$\mathcal O(|t|^{-1})$; see
Subsubsection~\ref{subsec:improved estimate of order to phi}.

The improved error estimate in turn sharpens the effective interface
equation and leads to another refinement of the excess decay.
Corollary~\ref{coro:refined h estimate after translation}, together
with $|h-f|\lesssim |t|^{-1}$, then shows that, after a suitable
spatial translation, the deviation of $f$ from its leading constant
term is of order $\mathcal O(|t|^{-\frac{1}{2}}\log|t|)$. Thus there is no
undetermined contribution of intermediate order between $\mathcal O(1)$
and $\mathcal O(|t|^{-\frac{1}{2}}\log|t|)$. This brings the interface estimate to
the scale of the logarithmic term in
Theorems~\ref{thm:radial classification}
and~\ref{thm:radially classification when W even}, and prepares the
way for the more precise expansions needed in the sliding argument.

To initiate that argument, we must resolve a further difficulty:
a fixed nonzero time translation changes the interface position at
order $|t|^{-1/2}$. We therefore need to show that the terms of order larger than $|t|^{-1/2}$ have universal coefficients and carry the expansion
through the $|t|^{-1/2}$ term, leaving a remainder that is at least 
$o(|t|^{-1})$. For this purpose, in
a parabolic analogue of the elliptic analysis in
\cite{WangkeleiJMPA}, we construct explicit correctors that cancel
the leading curvature terms in the equation for the remainder.
The function $\mathbb I$ in
\eqref{eqn:solution of I in Sec 2} generates a correction of order
$|t|^{-1}$ to $\phi$; subtracting this correction improves the
remaining error to $\mathcal O(|t|^{-3/2})$. Together with the projected
equation for $h$, this refinement determines the universal coefficients of the first two orders in the asymptotic
expansions stated in Theorem \ref{thm:radial classification}. When $W$ is even, the odd moment
$\sigma_1$ vanishes, and further parity cancellations allow one
more order of expansion. In this case, the corrector $\mathbb K$
in \eqref{eqn:solution of K in sec2} extracts the next correction,
of order $|t|^{-3/2}$, leaving a remainder of order
$\mathcal O(|t|^{-2+\alpha})$.

With these expansions in hand, we obtain the uniform ordering at
sufficiently negative times needed to start the time-sliding
argument. Comparing $u$ with suitable time translates of the
radially symmetric solution constructed in \cite{delPino}, we
establish radial symmetry and complete the proofs of
Theorems~\ref{thm:radial classification}
and~\ref{thm:radially classification when W even}.

The paper is organized according to these steps.
Section~\ref{sec:preliminaries} develops the analytic preliminaries.
Section~\ref{sec:blow-down analysis} proves the blow-down theorem,
while Section~\ref{sec:Classification for the limiting Brakke flow}
classifies the relevant Brakke flows and proves uniqueness of the
spherical blow-down. Section~\ref{sec:Improvement of excess}
establishes the excess-decay estimate.
Sections~\ref{sec:non-optimal estimate}
and~\ref{sec:asymptotic expansion} carry out the reverse reduction
and derive the refined asymptotic expansions.
Section~\ref{sec:proof-main-result} proves the radial classification
via the sliding argument.
Appendix~\ref{sec:Mean curvature equations of  small normal graphs}
derives the normal-graph evolution equation used in the excess
analysis, and Appendix~\ref{appendix:Some technical results}
collects the proofs of several technical results.

	\subsection{Notation}\label{subsec:notation} 
	
	The following notation will be used throughout the article.
	\begin{itemize}
		\item We use uppercase letters $X=(x,t),Y=(y,s),\ldots$ to denote points
		in space-time, and lowercase letters $x,y,\xi,\ldots$ to denote points
		in space. The parabolic distance is defined by
		\begin{equation*}
			\dist_{\mathcal P}(X,Y)=\max \{|x-y|,|t-s|^{1/2}\}.
		\end{equation*}
		\item We use $B_r^k(x)$ to denote the ball in $k$-dimensional Euclidean space. If $k=n$, then we omit the superscript $k$. If the center is the origin, it will not be written down explicitly.
		\item
		The parabolic cylinder and backward parabolic cylinder are defined by
		\begin{equation*}
			Q_r(X):=B_r(x)\times (t-r^2,t+r^2),\quad Q_r^-(X)=B_r(x)\times (t-r^2,t].
		\end{equation*}
		If the center is the origin, it will be omitted.
		\item  For given vectors $a,b\in \R^n$, we define the matrix
		\begin{equation*}
			a\otimes b:=ab^{T}.
		\end{equation*}
		\item For given $u$ or $u_{\varepsilon}$, recall that the measure associated with $u$ and $u_{\varepsilon}$, respectively, is defined by
		\begin{equation*}
			\de \mu_u^t=\bigg(\frac{1}{2}|\nabla u(x,t)|^2+W(u(x,t))\bigg)\de x,\quad \de \mu_{u_\varepsilon}^t=\bigg(\frac{\varepsilon}{2}|\nabla u_{\varepsilon}(x,t)|^2+\frac{1}{\varepsilon}W(u_{\varepsilon}(x,t))\bigg)\de x.
		\end{equation*}
		The discrepancy measures are given by
		\begin{equation*}
			\de \xi_u^t=\bigg(\frac{1}{2}|\nabla u(x,t)|^2-W(u(x,t))\bigg)\de x,\quad 	\de \xi_{u_\varepsilon}^t=\bigg(\frac{\varepsilon}{2}|\nabla u_{\varepsilon}(x,t)|^2-\frac{1}{\varepsilon}W(u_{\varepsilon}(x,t))\bigg)\de x.
		\end{equation*}
		\item For given $u_{\varepsilon}$, the $(n-1)$-varifold associated with $\mu^t_{\varepsilon}$ is defined by
		\begin{equation*}
			V_{\varepsilon}^t=\mu_{u_\varepsilon}^t\times \delta_{(\operatorname{Id}-\nu_{\varepsilon}\otimes \nu_{\varepsilon})},
		\end{equation*}
		where
		\begin{equation*}
			\nu_{\varepsilon}(X):=\begin{dcases}
				\nabla u_{\varepsilon}(x,t)/|\nabla u_{\varepsilon}(x,t)|,\ &\text{if }|\nabla u_{\varepsilon}(x,t)|>0,\\
				\text{any unit vector},\ &\text{otherwise}.
			\end{dcases}
		\end{equation*}
		\item The Allen--Cahn curvature is defined by
		\begin{equation*}
			|\mathcal A(u_{\varepsilon})|^2=\begin{dcases}
				\frac{|\nabla^2 u_{\varepsilon}|^2-|\nabla |\nabla u_{\varepsilon}||^2}{|\nabla u_{\varepsilon}|^2},&\quad\text{if }|\nabla u_{\varepsilon}|>0,\\
				0,&\quad\text{otherwise}.
			\end{dcases}
		\end{equation*}
		\item For a Radon measure $\mu$, we use $\spt \mu$ to denote its support.
		\item We use $\Hau^k$ to denote the $k$-dimensional Hausdorff measure and $\omega_k$ to denote the volume of the unit ball $B_1^k$.
		\item For any given set $A\subset \R^n$, we use $\mathcal B_s(A)$ to denote the $s$-neighborhood of $A$,
		\begin{equation*}
			\mathcal B_s(A):=\left\{x:\dist(x,A)<s\right\}.
		\end{equation*}
		\item Let $\lambda>0$. For any given set $A\subset \R^n$, we use $\lambda A$ to denote the set
		\begin{equation*}
			\{x:\lambda^{-1}x\in A\}.
		\end{equation*}
		\item Let $\lambda>0$. We define the parabolic scaling by
		\begin{equation*}
			\mathcal D_{\lambda}(X)=(\lambda x,\lambda^2 t).
		\end{equation*}
		For a family of hypersurfaces $\{\Sigma^t\}_t$, we define its parabolic
		rescaling by
		\begin{equation*}
			\mathcal D_\lambda(\{\Sigma^t\}_t)
			:=
			\{(x,t):\lambda^{-1}x\in \Sigma^{\lambda^{-2}t}\}.
		\end{equation*}
		Equivalently, the time-$t$ slice of the rescaled flow is
		\begin{equation*}
			\big(\mathcal D_\lambda \Sigma\big)^t
			=
			\lambda \Sigma^{\lambda^{-2}t}.
		\end{equation*}
		\item For $x\in\R^n$ and $r>0$, define the rescaling map
		$\eta_{x,r}\colon\R^n\to\R^n$ by $\eta_{x,r}(y)=r^{-1}(y-x)$. We use ${\eta_{x,r}}_\#\mu$ to denote the normalized push-forward of
		$\mu$ under $\eta_{x,r}$, defined by
		\begin{equation*}
			{\eta_{x,r}}_\#\mu(A)
			:=r^{1-n}\mu(x+rA).
		\end{equation*}
		\item For \(t<0\), we set
		\begin{equation*}
			\mathcal I(t)
			:=\{(y,s):s\in[4t,t/4],\ y\in\mathcal S_{n-1}^s\}.
		\end{equation*}
		\item We use $\Sigma_{u,b}^t$ and $\Sigma_{u_{\varepsilon},b}^t$ to denote the level sets $\{x:u(x,t)=b\}$ and $\{x:u_{\varepsilon}(x,t)=b\}$, respectively. In particular we will use $\Sigma_{u}^t$ and $\Sigma_{u_{\varepsilon}}^t$ to denote the nodal set $\{x:u(x,t)=0\}$ and $\{x:u_{\varepsilon}(x,t)=0\}$, respectively. When there is no ambiguity, we omit the subscript $u$ or $u_{\varepsilon}$.
		\item For a hypersurface $\Sigma^{n-1}\subset\mathbb R^n$, we use
		$H_\Sigma$ and $|A_\Sigma|$ to denote its mean curvature and the norm of
		its second fundamental form respectively.
		\item For any $\theta\in (0,1)$ and $\beta\in (0,2)$, we will adopt
		\begin{equation*}
			[f]_{C^{\theta}},\quad \langle f\rangle_{C^{\frac{\beta}{2}}},\quad [f]_{C^{\theta,\frac{\theta}{2}}},\quad \|f\|_{C^{k_1+\theta,k_2+\frac{\theta}{2}}}
		\end{equation*}
		to denote the H\"older seminorm in space, H\"older seminorm in time, H\"older seminorm in spacetime, and $C^{k_1+\theta,k_2+\frac{\theta}{2}}$ norm, respectively. We will also use the notation
		\begin{equation*}
			f=\mathcal O_{k_1+\theta,k_2+\frac{\theta}{2}}(\mathcal R)
		\end{equation*}
		to mean that
		\begin{equation*}
			\|f\|_{C^{\theta,\frac{\theta}{2}}}
			\lesssim
			\|\mathcal R\|_{C^{k_1+\theta,k_2+\frac{\theta}{2}}},
		\end{equation*}
		where the domains of the two norms are understood from the estimate in which
		the notation occurs. In particular, we use the notation
\begin{equation*}
    \|\cdot\|_{
        C^{k_1+\theta,\,k_2+\frac{\theta}{2}}(\{s\leq t\})
    }
\end{equation*}
for the $C^{k_1+\theta,\,k_2+\frac{\theta}{2}}$-norm over the full
ancient spacetime domain up to time $t$, namely, either
$\R^n\times\{s\leq t\}$ or $\mathcal S\cap\{s\leq t\}$, as appropriate.
		\item A modulus of continuity is a nondecreasing function
		\(\omega:[0,\infty)\to[0,\infty)\) satisfying \(\omega(r)\to0\) as
		\(r\downarrow0\).
	\end{itemize}

	\section{Preliminaries}\label{sec:preliminaries}
	In this section, we collect preliminary results which will be used later. We state them only for an entire solution $u$ to \eqref{eqn:parabolic Allen-Cahn}. Similar conclusions for $u_{\varepsilon}$ can be obtained by scaling directly.
	\begin{lemma}[Brakke-type identity]\label{lemma:Brakke inequality}
		For any $\varphi\in C^{\infty}_0(\R^n\times (-\infty,+\infty))$, we have
		\begin{equation}\label{eqn:Brakke type identity}
			\frac{\de }{\de t}\int \varphi \de \mu_u^t=-\int(\pd_t u)^2 \varphi\de x-\int  \pd_t u\nabla u\cdot \nabla \varphi\de x+\int \pd_t \varphi \de \mu_u^t.
		\end{equation}
	\end{lemma}
	This follows by multiplying \eqref{eqn:parabolic Allen-Cahn} by \(\varphi\partial_tu\) and integrating by parts.
	
	\begin{lemma}\label{lemma:a priori regularity}
		There is a constant $C$ such that
		\begin{equation*}
			\sum_{i+2j\leq 5}
			\|\pd_x^i\pd_t^j u\|_
			{L^{\infty}(\R^n\times\R)}
			\leq C.
		\end{equation*}
	\end{lemma}
	\begin{proof}
		The result follows from the standard parabolic estimates; see \cite{Lieberman}*{Proposition 4.25, Theorem 6.28}. 
	\end{proof}

	The strong maximum principle and uniqueness for the Cauchy problem yield the following lemma.
	\begin{lemma}\label{lemma:maximum principle}
		Either $u\equiv\pm1$ or  $|u|<1$ in $\R^n\times\R$.
	\end{lemma}
	Similar to the elliptic case considered in \cite{Modica-CPAM} and the singular pertrubation setting considerd in \cite{Ilmanen}, we have the Modica inequality. 
	\begin{lemma}\label{lemma:modica inequality}
		$|\nabla u|^2\leq 2W(u)$ in $\R^n\times\R$.
	\end{lemma}
	\begin{proof}
		Define 
		\begin{equation*}
			P(u)=\frac{1}{2}|\nabla u|^2-W(u).
		\end{equation*}
 Lemma \ref{lemma:a priori regularity} implies that $P$ is bounded. Suppose, contrary to the assertion, that 
		\[\sup_{\R^n\times\R} P=:a>0.\]
	We will show that this leads to a contradiction.	The proof is  divided  into three steps.
		
		\textbf{Step 1: We can assume $P$ achieves the maximum at $0$.}
		
		If the maximum of $P$ is achieved at $X_0$, then by letting $u_0(X)=u(X+X_0)$, we see $P(u_0)$ achieves the maximum at $0$. Otherwise there exist $X_i\in \R^n\times\R$ and $\varepsilon_i \to 0$ such that
		\begin{equation}\label{eqn:converge to the sup of P}
			P(u)(X_i)\geq a-\varepsilon_i.
		\end{equation}
		Let $u_i(X)=u(X_i+X)$. By Lemma \ref{lemma:a priori regularity}, up to a subsequence, we may assume $u_i$ converges to some $u_{\infty}$, which is also a solution to \eqref{eqn:parabolic Allen-Cahn}. Moreover, by \eqref{eqn:converge to the sup of P}, we have
		\begin{equation*}
			\sup_{\R^n\times \R} P(u_i)\leq P(u_i)(0)+\varepsilon_i.
		\end{equation*}
		By passing to the limit, we see $P(u_{\infty})$ achieves its maximum at $0$.
		
		\textbf{Step 2: Applying the strong maximum principle.}
		
		The computations in this step are the parabolic analogue of \cite[Theorem 2.2]{Caffarelli-Garofalo-Seg}, see also \cite{Ilmanen}*{Section 4}.
		
		By a direct calculation, we first infer
		\begin{equation}\label{eqn:first order estimate}
			\pd_t P=-W^{\prime}(u)\pd_t u+\sum_j D_j uD_j(\pd_t u),\quad D_iP=-W^{\prime}(u)D_iu+\sum_{j}D_j uD_{ij}u
		\end{equation}
		and
		\begin{equation}\label{eqn:2.3}
			\Delta P=-W^{\prime\prime}(u)|\nabla u|^2-W^{\prime}(u)\Delta u+|\nabla^2 u|^2+\sum_j D_j uD_j (\Delta u).
		\end{equation}
		Differentiating \eqref{eqn:parabolic Allen-Cahn} with respect to $x_j$ also yields
		\begin{equation*}
			D_j (\Delta u)=\pd_t (D_ ju)+W^{\prime\prime}(u)D_ ju.
		\end{equation*}
		Substituting this into \eqref{eqn:2.3} gives
		\begin{equation}\label{eqn:Laplacian term of the P functional}
			\begin{aligned}
				\Delta P&= \sum_{i,j}(D_{ij}u)^2+\sum_j D_juD_j(\pd_t u)-W^{\prime}(u)\Delta u\\&=\sum_{i,j}(D_{ij}u)^2+\sum_j D_juD_j(\pd_t u)-W^{\prime}(u)[\pd_t u+W^{\prime}(u)].
			\end{aligned}
		\end{equation}
		Combining \eqref{eqn:first order estimate} and \eqref{eqn:Laplacian term of the P functional}, we obtain
		\begin{equation}\label{eqn:the heat operator of the P functional}
			\Delta P-\pd_t P=\sum_{i,j}(D_{ij}u)^2-W^{\prime}(u)^2.
		\end{equation}
		Moreover, \eqref{eqn:first order estimate} and the Cauchy--Schwarz inequality show that
		\begin{equation*}
			|\nabla u|\bigg(\sum_j (D_{ij}u)^2\bigg)^{1/2}\geq \sum_{j}D_j uD_{ij}u=W^{\prime}(u)D_i u+D_ iP.
		\end{equation*}
		Combining this with \eqref{eqn:the heat operator of the P functional} yields
		\begin{equation}\label{eqn:basic formula}
			|\nabla u|^2(\Delta P-\pd_t P)\geq |\nabla P|^2+2W^{\prime}(u)\nabla u\cdot\nabla P\geq 2W^{\prime}(u)\nabla u\cdot\nabla P.
		\end{equation}
		Since $P(u)(0)=a>0$,  $|\nabla u(0)|^2\geq 2a$. By Lemma \ref{lemma:a priori regularity}, there exists a constant $\delta>0$ (depending only on $n$ and $a$), such that $|\nabla u|>\sqrt{a}$ in $Q_{\delta}$. The strong maximum principle and \eqref{eqn:basic formula} thus imply $P(u)\equiv a$ in $Q_{\delta}^-$. By continuation, we conclude that $P\equiv a$ in $\R^n\times (-\infty,0]$.
		
		\textbf{Step 3: Obtaining the contradiction.}
		
		Since $P$ achieves its maximum in the whole $\R^n\times(-\infty,0]$, we see $\nabla P\equiv 0$ in this domain. Then \eqref{eqn:first order estimate} shows
		\begin{equation*}
			\begin{aligned}
				W^{\prime}(u(X))=\frac{1}{|\nabla u(X)|^2}\sum_{i,j}D_i u(X)D_{ij}u(X)D_j u(X).
			\end{aligned}
		\end{equation*}
		Combining this with \eqref{eqn:the heat operator of the P functional}, we obtain
		\begin{equation*}
			\begin{aligned}
				0\geq \Delta P-\pd_t P&=|\nabla^2 u|^2+W^{\prime}(u)^2-2W^{\prime}(u)^2\\&=|\nabla ^2 u|^2+W^{\prime}(u)^2-2\frac{W^{\prime}(u)}{|\nabla u|^2}\sum_{i,j}D_iu D_{ij}uD_j u\\&=|\nabla^2 u|^2-\big|\nu\cdot (\nabla ^2 u\cdot\nu)\big|^2+\big|W^{\prime}(u)-\nu\cdot( \nabla ^2 u\cdot\nu)\big|^2.
			\end{aligned}
		\end{equation*}
		This estimate implies that
		\begin{equation*}
			|\nabla^2 u|^2-\big|\nu\cdot (\nabla ^2 u\cdot\nu)\big|^2=0 \quad \text{in} ~ \R^n\times(-\infty,0].
		\end{equation*}
		Note that
		\begin{equation*}
			\nabla\bigg(\frac{\nabla u}{|\nabla u|}\bigg)=\frac{1}{|\nabla u|}[\nabla ^2 u-\nu \cdot(\nabla^2 u\cdot \nu)].
		\end{equation*}
		Combining the last two identities yields that $\frac{\nabla u}{|\nabla u|}$ is a constant vector in $\R^n\times  \{t\}$ for any $t\in (-\infty,0]$. Without loss of generality, we may assume the constant vector is $e_n$ at $t=0$. We thus obtain
		\begin{equation}\label{eqn:first and second derivative of u in Omega}
			|\nabla u|=D_n u>\sqrt{2a},\quad \sum_{i,j\neq n}|D_{ij}u|=0.
		\end{equation}
		This contradicts the boundedness of $u$ and completes the proof.
	\end{proof}
	
	\begin{rmk}\label{rmk:independent of time}
		We can further show the following claim: if $u(x,t)\not\equiv \pm 1$, $E(u)<\infty$, and there exists a unit vector $e(t)$ and a function $U$ such that $u(x,t)=U(x\cdot e(t),t)$, then $e(t)$ is a constant vector. The proof is as follows.
		
		First, note that if $u(\cdot,t)\equiv c$ for some $t$, then the finite-entropy assumption implies that $c\in\{-1,1\}$. Therefore, by Lemma \ref{lemma:maximum principle}, $u(\cdot,t)$ is nonconstant for every $t$. Next, fix $t_0$ and choose $x_0$ such that $|\nabla u(x_0,t_0)|>0$. By continuity and Lemma \ref{lemma:a priori regularity}, we can choose some $\delta>0$ and define
		\begin{equation*}
			e(t)=\frac{\nabla u(x_0,t)}{|\nabla u(x_0,t)|}
		\end{equation*}
		in $(t_0-\delta,t_0+\delta)$. Because $|\nabla u(X_0)|>0$, $e(t)$ is $C^1$ near $t_0$. Now suppose $e^{\prime}(t_0)\neq 0$. By setting
		\begin{equation*}
			x_0\cdot e(t_0)=s_0,\quad  x_R=s_0e(t_0)+R e^{\prime}(t_0),
		\end{equation*}
		and noting that $e(t_0)\bot e^{\prime}(t_0)$, we see
		\begin{equation*}
			\pd_t u(x_R,t_0)=\pd_t U(s_0,t_0)+R \pd_s U(s_0,t_0)|e^{\prime}(t_0)|^2.
		\end{equation*}
		By letting $R\to\infty$, we obtain a contradiction to Lemma \ref{lemma:a priori regularity}.
	\end{rmk}
	Now, let us define the monotonicity formula for $u$ and Brakke flow $\mathcal M$.
	\begin{definition}
		For any $s>0$, we define
		\begin{equation*}
			\Theta(s;X,u):=\int\Phi_{x,t}(y,t-s)\de \mu_u^{t-s}=(4\pi s)^{-\frac{n-1}{2}}\int  e^{-\frac{|x-y|^2}{4s}}\de \mu_u^{t-s}.
		\end{equation*}
		Let $\mathcal M=\{V^t\}$ be a Brakke flow. For any $s>0$, we define
		\begin{equation*}
			\Theta(s;X,\mathcal M)=\int \Phi_{x,t}(y,t-s)\de V^{t-s}=(4\pi s)^{-\frac{n-1}{2}}\int e^{-\frac{|x-y|^2}{4s}}\de V^{t-s}.
		\end{equation*}
	\end{definition}
	Huisken \cite{Huisken1990} showed that if $\mathcal M$ is a smooth MCF, then $\Theta(s;X,\mathcal M)$ is increasing in $s$. The analogous Huisken-type monotonicity formulas for Brakke flow and parabolic Allen--Cahn equation are as follows.
	\begin{prop}\label{prop:monotonicity formula}
		For any solution $u$ of \eqref{eqn:parabolic Allen-Cahn} or an integral Brakke flow $\mathcal M=\{V^t\}$, and any point $X=(x,t)$,
		\begin{equation*}
			\Theta(s_1;X,u)\leq\Theta(s_2;X,u),\quad \Theta(s_1;X,\mathcal M)\leq \Theta(s_2;X,\mathcal M)
		\end{equation*}
		for all $0<s_1\leq s_2$.
	\end{prop}
	\begin{proof}
		Since Lemma \ref{lemma:modica inequality} implies $\de \xi_u^t$ is a non-positive measure, the first inequality follows from the argument in \cite[4.1]{Ilmanen}. The second inequality follows from \cite[Theorem 3.4]{Tonegawabook}.
	\end{proof}
	By \cite[Lemma 4.2]{SunAo} and \cite[Lemma 3.4]{Ilmanen}, we have the following lemma.
	\begin{lemma}\label{lemma:upper and lower bound}
		Suppose $\mu$ is a Radon measure and $E(\mu)$ is bounded.
		\begin{enumerate}
			\item There exists a constant $C$ (depending only on the dimension $n$) such that for any $x\in\R^n$,
			\begin{equation}\label{eqn:lower and upper bound}
				C^{-1}\sup_{x\in \R^n,R>0}\frac{ \mu(B_R(x))}{R^{n-1}}\leq E(\mu)\leq C\sup_{x\in \R^n,R>0}\frac{ \mu(B_R(x))}{R^{n-1}}.
			\end{equation}
			\item For any $R>0$ and $s<t$, we have
			\begin{equation}\label{eqn:universal exp decay}
				\int_{\R^n\setminus B_R(x)}\Phi_{x,t}(y,s)\de \mu
				\leq C E(\mu)\exp\bigg(-\frac{3R^2}{16(t-s)}\bigg).
			\end{equation}
			\item For every $\varepsilon>0$, there is a constant $\delta$, depending on the dimension, $E(\mu)$, and $\varepsilon$, such that the following statements hold.
			
			\begin{itemize}
				\item For any $t$, if $|x_1-x_2|\leq \delta \sqrt{t}$, then
				\begin{equation}\label{eqn:error of Gaussian in space distance}
					\bigg|\int_{\R^n}(\Phi_{x_1,t}(y,0)-\Phi_{x_2,t}(y,0))\de \mu\bigg|\leq\varepsilon.
				\end{equation}
				\item For any $x$ and $t_1<t_2$, if $\sqrt{\frac{t_2}{t_1}}\leq 1+\delta$, then
				\begin{equation}\label{eqn:error of Gaussian in time distance}
					\bigg|\int_{\R^n}(\Phi_{x,t_1}(y,0)-\Phi_{x,t_2}(y,0))\de \mu\bigg|\leq\varepsilon.
				\end{equation}
			\end{itemize}
		\end{enumerate}
	\end{lemma}
	We emphasize that \eqref{eqn:lower and upper bound} establishes the equivalence between the finite entropy condition and the natural energy growth condition. This is the main reason that we need the finite entropy condition in this paper.
	
	Finally, we need the following exponential decay estimate. We give a proof in the spirit of \cite[Lemma 5.7]{Dancer-Wang-Zhang}.
	\begin{lemma}\label{lemma:exp decay}
		There exist constants $c,C>0$ and $R_0>0$, depending only on
		$n$, $\kappa$, and $W$, with the following property.  If
		$u\geq\gamma$ in $Q_R^-$ and $R\geq R_0$, then
		\begin{equation*}
			(1-u)+|\nabla u|
			\leq C e^{-c\sqrt{\kappa}R}
			\quad\text{in }Q_{R/4}^-.
		\end{equation*}
	\end{lemma}
	\begin{proof}
		Let $v=1-u$.  Since $W'(1)=0$, Hypothesis \textbf{(H2)} and the
		intermediate-value theorem give
		\begin{equation*}
			(\pd_t-\Delta)v=W'(u)\leq-\kappa v
			\quad\text{in }Q_R^-.
		\end{equation*}
		Then by a direct calculation, we see
		\begin{equation}\label{eqn:solution of v2}
			(\pd_t-\Delta)v^2
			=2v(\pd_t-\Delta)v-2|\nabla v|^2
			\leq-2\kappa v^2
			\quad\text{in }Q_R^-.
		\end{equation}
	
	For any $0<r_1<r_2\leq R$, choose a standard parabolic cutoff
		$\eta$ between $Q_{r_1}^-$ and $Q_{r_2}^-$, with $\chi_{Q_{r_1}^-}\leq \eta\leq \chi_{Q_{r_2^-}}$ and $|\partial_t\eta|+|\Delta\eta|\leq C(r_2-r_1)^{-2}$.
		Testing \eqref{eqn:solution of v2} with $\eta$ and integrating by parts imply
		\begin{equation*}
			\int_{Q_{r_1}^-}v^2
			\leq
			C\kappa^{-1}(r_2-r_1)^{-2}
			\int_{Q_{r_2}^-}v^2.
		\end{equation*}
	
		Divide $[R/2,R]$ into $N$ equal pieces, where
		$N=\lfloor c_0\sqrt{\kappa}R\rfloor$ and $c_0>0$ is a sufficiently
		small dimensional constant.  After increasing $R_0$ so that $N\geq1$,
		the preceding estimate iterates to
		\begin{equation*}
			\int_{Q_{R/2}^-}v^2
			\leq
			\left(\frac{CN^2}{\kappa R^2}\right)^N
			\int_{Q_R^-}v^2
			\leq
			C R^{n+2}e^{-c\sqrt{\kappa}R},
		\end{equation*}
		where we also used $0\leq v\leq2$.  The local mean-value estimate for
		the subcaloric function $v^2$ (see \cite[Theorem 6.17]{Lieberman}) yields the asserted bound for $1-u$
		in $Q_{R/4}^-$.
		
		For $w=D_i u$, differentiation of the equation gives
		$(\pd_t-\Delta)w=-W''(u)w$. Therefore
		\begin{equation*}
			(\pd_t-\Delta)w^2
			=-2W''(u)w^2-2|\nabla w|^2
			\leq-2\kappa w^2
			\quad\text{in }Q_R^-.
		\end{equation*}
		Lemma \ref{lemma:a priori regularity} bounds $w$ globally.  Repeating
		the preceding iteration for $v^2$ proves the estimate for $w^2$, hence the gradient estimate.
	\end{proof}
	
	\section{Blow-down analysis}\label{sec:blow-down analysis}
	
	Recall that given a sequence $\{\varepsilon_i\}\to 0$, we define the blow-down sequence to be
	\begin{equation*}
		u_i(x,t):=u(\varepsilon_i^{-1}x,\varepsilon_i^{-2}t),
	\end{equation*}
	which is a solution to \eqref{eqn:singularly perturbed version} with scale $\varepsilon_i$. 
	
	A direct calculation shows
	\begin{equation}\label{eqn:solution and measure of the blowing down sequence}
		\mu_i^t(A):=\mu_{u_i}^t(A)=\varepsilon_i^{n-1}\mu_u^{\varepsilon_i^{-2}t}(\varepsilon_i^{-1}A),\quad E(u_i)=E(u).
	\end{equation}
	A scaling of \eqref{eqn:lower and upper bound} shows that for any $t\in\R$ and $x\in\R^n$,
	\begin{equation*}
		\mu_i^t(B_R(x))\leq C E(u) R^{n-1}.
	\end{equation*}
	Hence the main result of \cite{Ilmanen} applies to $u_i$ and yields the following convergence theorem.
	\begin{thm}\label{thm:Ilmanen theorem}
		Suppose $E(u)<\infty$. There exist a subsequence of $\{\varepsilon_i\}$ (not relabeled) and a family of Radon measures $\{\mu^t_{\infty}\}_{t\in(-\infty,+\infty)}$ such that the following statements hold.
		\begin{enumerate}
			\item For all \(t\), \(\mu_i^t\rightharpoonup \sigma_0\mu_{\infty}^t\).
			\item For a.e. $t$, $\mu_{\infty}^t\in\mathbf{RV}_{n-1}(\R^n)$.
			\item $\{\mu_{\infty}^t\}_t$ is a Brakke flow.
			\item $\mu_i:=\mu^t_i\otimes \de  t\rightharpoonup \sigma_0\mu_{\infty}:=\sigma_0\mu_{\infty}^t\otimes \de t$, $\spt \mu_{\infty}=\overline{\cup_t \spt \mu_{\infty}^t\times \{t\}}$.
			\item For any $0<b<1$, the transition regions $\{|u_i|\leq b\}$ converge to $\spt\mu_\infty$ locally in the parabolic Hausdorff distance sense.
			\item For any domain $\Omega\Subset (\R^n\times \R)\setminus \spt \mu_{\infty}$, $u_i$ converges uniformly to $1$ or $-1$.
			\item There exists $u_{\infty}\in \operatorname{BV}_{\text{loc}}(\R^n\times (-\infty,+\infty),\{1,-1\})$ such that $u_{\infty}(\cdot,t)\in \text{BV}_{\text{loc}}(\R^n,\{-1,1\})$ and $u_{\varepsilon_i}(\cdot,t)$ converges to $u_{\infty}(\cdot,t)$ a.e. for each $t$.
		\end{enumerate}
	\end{thm}
	
	We also use the following result from \cite{Tonegawa2003}.
	\begin{thm}\label{thm:Tonegawa2003}
		For a.e. $t$, $\mu_{\infty}^t= N(x,t)\mathcal H^{n-1}\llcorner \Gamma_t$, where $N(x,t)\in \mathbb N^+$ and $\Gamma_t$ is an $(n-1)$-rectifiable set. As a consequence, $\{\mu_{\infty}^t\}$ is an integral Brakke flow.
	\end{thm}
	Combining Theorem \ref{thm:Tonegawa2003} and \cite[Section 5]{Brakke1978}, we obtain the perpendicularity of mean curvature for $\mu_\infty^t$. Hence we can write \eqref{eqn:definition of B(V,phi)} as
	\begin{equation}\label{eqn:re-write the Brakke right side}
		\mathscr B(\mu_{\infty}^t,\phi)=\int_{\R^n}\big[-\phi|\overline{H}_{\mu_{\infty}^t}|^2+\nabla \phi\cdot \overline{H}_{{\mu_{\infty}}^t}\big]\de \mu_{\infty}^t.
	\end{equation}
	From now on, we denote the limiting   normalized Brakke flow by $\mathcal M_u=\{V^t\}:=\{ \mu_{\infty}^t\}$. (It depends on the choice of $\{\varepsilon_i\}$.) When no ambiguity can arise, we write it simply as $\mathcal M$. 
	
	By \eqref{eqn:definition of the entropy}, \eqref{eqn:error of Gaussian in space distance} and \eqref{eqn:error of Gaussian in time distance}, when the entropy is bounded, we have
	\begin{equation}\label{eqn:another definition of entropy}
		E(u)=\sigma_0^{-1}\lim_{r\to\infty}\Theta(r;X,u);\quad E(u_i)=\sigma_0^{-1}\lim_{r\to\infty}\Theta(r;X,u_i);\quad E(\mathcal M)=\lim_{r\to \infty}\Theta(r;X,\mathcal M),
	\end{equation}
	which are all independent of the choice of $X$ and the sequence $\varepsilon_i$.
	
	For any $X=(x,t)$, we define the varifold density and the Gaussian density of $\mathcal M$ by
	\begin{equation*}
		\begin{aligned}
			\Theta_{\operatorname{V}}(X;\mathcal M)=\Theta(x;V^t)=\lim_{r\to 0}\frac{1}{\omega_{n-1}r^{n-1}}V^t(B_r(x)),\quad
			\Theta_{\operatorname{G}}(X;\mathcal M)=\lim_{r\to 0}\Theta(r;X,\mathcal M)
		\end{aligned}
	\end{equation*}
	whenever these limits exist. The relations between them are given in the following lemma.
	\begin{lemma}\label{lemma:Varifold density less than entropy}
		For any integral Brakke flow $\mathcal M=\{\mu^t\}$ with $E(\mathcal M)<\infty$, if $\Theta_{\operatorname{V}}(X;\mathcal M)$ exists, then
		\begin{equation*}
			\Theta_{\operatorname{V}}(X;\mathcal M)\leq \Theta_{\operatorname{G}}(X;\mathcal M)\leq E(\mathcal M).
		\end{equation*} 
	\end{lemma}
	\begin{proof}
		We begin by proving the first inequality in the chain. Fix $\rho>0$, for any $r>0$, set $X_r=(x,r+t)$. By Proposition \ref{prop:monotonicity formula}, we have
		\begin{equation}\label{eqn:first inequality in Lemma 4.7}
			\Theta(\rho+r;X_r,\mathcal M)\geq \Theta(r;X_r,\mathcal M).
		\end{equation}
	A change of variables gives
		\begin{equation*}
			\Theta(r;X_r,\mathcal M)=(4\pi r)^{-\frac{n-1}{2}}\int_{\R^n} e^{-\frac{|x-y|^2}{4r}}\de \mu^t=\int_{\R^n}\Phi_{0,1}(y,0)\de {\eta_{x,\sqrt{r}}}_{\#}\mu^t.
		\end{equation*}
        Note that for any Radon measure $\mu$ growing sub-exponentially, integration by parts implies
	\begin{equation}\label{eqn:F mu is the average of density}
		\int_{\R^n} \Phi_{0,1}(y,0)\de \mu=\frac{\omega_{n-1}}{2^n \pi^{\frac{n-1}{2}}}\int_0^{\infty} r^{n}e^{-\frac{r^2}{4}}\frac{\mu(B_r)}{\omega_{n-1} r^{n-1}}\de r.
	\end{equation}
		The previous two identities give
		\begin{equation}\label{eqn:identity in Lemma 4.7}
			\Theta(r;X_r,\mathcal M)=\frac{\omega_{n-1}}{2^n \pi^{\frac{n-1}{2}}}\int_0^{\infty}\lambda^n e^{-\frac{\lambda^2}{4}}\frac{\mu^t(B_{\lambda\sqrt{r}}(x))}{\omega_{n-1}(\lambda\sqrt{r})^{n-1}}\de \lambda.
		\end{equation}
		Accordingly, since 
		\begin{equation*}
			\frac{\omega_{n-1}}{2^n \pi^{\frac{n-1}{2}}} \int_0^{\infty}\lambda^n e^{-\frac{\lambda^2}{4}}\de \lambda=1
		\end{equation*}
		and $\Theta_{\operatorname{V}}(X;\mathcal M)$ exists, Fatou Lemma, together with \eqref{eqn:first inequality in Lemma 4.7} and \eqref{eqn:identity in Lemma 4.7}, implies
		\begin{equation*}
			\begin{aligned}
				\Theta_{\operatorname{V}}(X;\mathcal M)&=\frac{\omega_{n-1}}{2^n \pi^{\frac{n-1}{2}}}\int_0^{\infty}\lambda^n e^{-\frac{\lambda^2}{4}}\bigg[\lim_{r\to 0}\frac{\mu^t(B_{\lambda\sqrt{r}}(x))}{\omega_{n-1}(\lambda\sqrt{r})^{n-1}}\bigg]\de \lambda\\&\leq \liminf_{r\to 0}\frac{\omega_{n-1}}{2^n \pi^{\frac{n-1}{2}}}\int_0^{\infty}\lambda^n e^{-\frac{\lambda^2}{4}}\frac{\mu^t(B_{\lambda\sqrt{r}}(x))}{\omega_{n-1}(\lambda\sqrt{r})^{n-1}}\de \lambda\leq \liminf_{r\to 0}\Theta(\rho+r;X_r,\mathcal M).
			\end{aligned}
		\end{equation*}
Since Lemma \ref{lemma:upper and lower bound} implies 
		\begin{equation*}
			\lim_{r\to 0}\Theta(\rho+r;X_r,\mathcal M)=\Theta(\rho;X,\mathcal M),
		\end{equation*}
		the first inequality follows by letting $\rho\to 0$.

		The second inequality follows by \eqref{eqn:another definition of entropy}.  
	\end{proof}
	
	Following White \cite[Section 8]{Brain97}, we now introduce the notion of a backward cone-like function.
	\begin{definition}[Backward cone-like function]
		An upper semicontinuous function $g:\R^n\times\R\to\R^+$ is said to be backward cone-like if the following holds.
		\begin{enumerate}
			\item $g(X)\leq g(0)$ for all $X\in \R^n\times \R$;
			\item If \(g(X)=g(0)\), then for every \(Y=(y,s)\) with \(s\leq 0\) and every \(\lambda>0\), \(g(X+Y)=g(X+\mathcal D_{\lambda}Y)\).
		\end{enumerate}

The set  $\{X: g(X)=g(0)\}$  is called \emph{the spine} of $g$.
	\end{definition}
By \cite[Theorem 8.1]{Brain97}, the spine is either $V\times \{0\}$ or $ V\times(-\infty,a]$,  where $V$ is a linear subspace of $\R^n$ and $0\leq a\leq +\infty$.

	Now we prove Theorem \ref{thm:blow-down analysis}, which is a consequence of the following proposition.
	\begin{prop}\label{prop:backward conelike function}
		Let $\{u_i\}$ be a blow-down sequence of $u$, and let $\mathcal M=\{V^t\}$ be the corresponding limiting normalized Brakke flow. Then $\mathcal M$ is an integral Brakke flow, and we have the following assertions.
		\begin{enumerate}
			\item $\mathcal M=\{V^t\}$ is backward self-similar, $\overline{H_{V^t}}=\frac{x^{\bot}}{2t}$, $V^{-1}$ is stationary with respect to a metric conformal to the Euclidean metric;
			\item $E(\mathcal M)=E(V^t)=E(u)$ for any $t<0$;
			\item $\Theta_{\operatorname*{G}}(X;\mathcal M)$ is a backward cone-like function.
		\end{enumerate}
	\end{prop}
	\begin{proof}
		The integrality of $\mathcal M$ follows from Theorem \ref{thm:Tonegawa2003}.  Set $	a:=E(u)$. By \eqref{eqn:another definition of entropy},  we have
		\begin{equation*}
			a=\lim_{s\to \infty}\sigma_0^{-1}\Theta(s;0,u).
		\end{equation*}
For any $\delta$ and $s$, Proposition \ref{prop:monotonicity formula} implies that there exists a sufficiently large $i_0$ such that when $i\geq i_0$,
		\begin{equation*}
			\sigma_0^{-1}\Theta(s;0,u_i)=\sigma_0^{-1}\Theta(\varepsilon_i^{-2}s;0,u)\geq a-\delta.
		\end{equation*}
		Combining this with \eqref{eqn:universal exp decay}, we conclude that when $R_0=R_0(s,\delta)$ is large enough,
		\begin{equation*}
			\sigma_0^{-1}\int_{B_{R_0}}\Phi_{0,s}(y,0)\de \mu_i^{-s}(y)\geq a-2\delta.
		\end{equation*}
		Next, choose $\phi(y)\in C_0^{\infty}(\R^n,\R^+)$ with $\chi_{B_{R_0}}\leq \phi\leq \chi_{B_{2R_0}}$ and let $\varphi(y)=\Phi_{0,s}(y,0)\phi(y)$. The first conclusion of Theorem \ref{thm:Ilmanen theorem} and the last estimate yield
		\begin{equation*}
			\begin{aligned}
				\int_{\R^n}\Phi_{0,s}(y,0)\de V^{-s}&\geq\int_{\R^n} \varphi(y)\de V^{-s}=\sigma_0^{-1}\lim_{i\to\infty}\int_{\R^n}\varphi(y)\de \mu_{i}^{-s}\\&\geq \sigma_0^{-1}\liminf_{i\to\infty}\int_{B_{R_0}}\Phi_{0,s}(x,0)\de \mu_i^{-s}\geq a-2\delta.
			\end{aligned}
		\end{equation*}
		By the arbitrariness of $\delta$, we obtain
		\begin{equation*}
			\int_{\R^n} \Phi_{0,s}(y,0)\de V^{-s}\geq a.
		\end{equation*}
		On the other hand, the basic property of weak convergence of measures (see for instance \cite[Theorem 1.40]{EG1}) implies
		\begin{equation*}
			\int_{\R^n}\Phi_{0,s}(y,0)\de V^{-s}\leq a.
		\end{equation*}
		Combining the last two inequalities, we conclude
		\begin{equation}\label{eqn:invariance at base point 0}
			\int_{\R^n}\Phi_{0,s}(y,0)\de V^{-s}=a \quad  \text{for any }s>0.
		\end{equation}
		This fact, together with \eqref{eqn:another definition of entropy} and the second equality in \eqref{eqn:solution and measure of the blowing down sequence}, gives
		\begin{equation}\label{eqn:quality of the entropy}
			\Theta_{\operatorname{G}}(0;\mathcal M)=E(\mathcal M)=E(u_i)=E(u)=a.
		\end{equation}
		Then, by \eqref{eqn:re-write the Brakke right side}, \eqref{eqn:invariance at base point 0}, and repeating the argument in \cite[Theorem 3.8]{Tonegawabook}, we infer that $\mathcal M$ is backward self-similar. 
		
		The remaining assertions in the first item follow from the statement in Definition \ref{defi:self shrinkers}.  By \eqref{eqn:quality of the entropy}, we get the second item. The third item follows from the argument in \cite[Section 7]{Brain97}.
	\end{proof}
	By the first item of Proposition \ref{prop:backward conelike function} and the monotonicity formula for varifolds (see \cite[Section 17]{Leon-Simon1983}), we conclude that $\Theta_{\text{V}}(X;\mathcal M)$ exists when $t<0$.
	Furthermore, when the approximate tangent space exists, the following lemma shows that the varifold density coincides with the Gaussian density. The proof relies mainly on the backward self-similarity of $\mathcal M$, which is the only hypothesis not  present in Lemma \ref{lemma:Varifold density less than entropy}. Note, however, that this equality need not hold at $t=0$, as illustrated by shrinking spheres and cylinders.
	\begin{lemma}\label{lemma:equivalence of the two density}
		For any $X=(x,t)$,  if   $t<0$ and $T_x V^t$ exists, then $\Theta_{\operatorname{V}}(X;\mathcal M)=\Theta_{\operatorname{G}}(X;\mathcal M)$.
	\end{lemma}
	\begin{proof}
		By \eqref{eqn:universal exp decay} and Proposition \ref{prop:backward conelike function}, the existence of $T_x V^t$ gives
		\begin{equation*}
			\Theta_{\operatorname{V}}(X;\mathcal M)=\lim_{\delta\to 0}\int_{\R^n} \Phi_{x,t+\delta}(y,t)\de V^t=\lim_{\delta\to 0}\int_{\R^n} \Phi_{\frac{x}{\sqrt{-t}},\frac{\delta}{-t}}(y,0)\de V^{-1}.
		\end{equation*}
	By the definition of $\Theta_{\operatorname{G}}(X;\mathcal M)$, we see
		\begin{equation*}
			\Theta_{\operatorname{G}}(X;\mathcal M)=\lim_{\delta\to 0}\int_{\R^n} \Phi_{\frac{x}{\sqrt{-t+\delta}},\frac{\delta}{-t+\delta}}(y,0)\de V^{-1}.
		\end{equation*}
		The Taylor expansion   implies
		\begin{equation*}
			\bigg|\frac{x}{\sqrt{-t+\delta}}-\frac{x}{\sqrt{-t}}\bigg|\lesssim \frac{\delta}{|t|^{\frac{3}{2}}}|x|
		\end{equation*}
		when $\delta$ small. Then by the triangle inequality and the last three calculations, we deduce that
		\begin{equation*}
			\begin{aligned}
				&	|\Theta_{\operatorname*{G}}(X,\mathcal M)-\Theta_{\operatorname*{V}}(X,\mathcal M)|\\
				\leq &\lim_{\delta\to 0}\bigg(\bigg|\int_{\R^n} (\Phi_{\frac{x}{\sqrt{-t}},\frac{\delta}{-t}}(y,0)-\Phi_{\frac{x}{\sqrt{-t+\delta}},\frac{\delta}{-t}}(y,0))\de V^{-1}\bigg|\\
				+&\bigg|\int_{\R^n} (\Phi_{\frac{x}{\sqrt{-t+\delta}},\frac{\delta}{-t}}(y,0)-\Phi_{\frac{x}{\sqrt{-t+\delta}},\frac{\delta}{-t+\delta}}(y,0))\de V^{-1}\bigg|\bigg).
			\end{aligned}
		\end{equation*}
		Combining this inequality with \eqref{eqn:error of Gaussian in space distance} and \eqref{eqn:error of Gaussian in time distance}, we finish the proof.
	\end{proof}
	Proposition \ref{prop:backward conelike function}, combined with the
finite-entropy assumption, also yields a simple Liouville theorem for
nonnegative entire solutions of
\eqref{eqn:parabolic Allen-Cahn}. In comparison with
\cite[Proposition 1.8]{constantsolution}, the present result replaces the
assumption that $u$ has positive lower bound on $\R^n\times\R$ with the
finite-entropy assumption. Consequently, every nontrivial entire
solution of finite entropy has a nonempty transition layer at every
sufficiently negative time.
	\begin{coro}\label{coro:existence of the transition layer}
		Suppose $E(u)<\infty$ and $u$ is not a constant. Then there exists a sufficiently large $T_0$ such that when $t\leq -T_0$, $\{u(\cdot,t)=0\}\neq \emptyset$.
	\end{coro}
	\begin{proof}
		Suppose the corollary were false. Then there would exist a sequence
		$\{t_i\}_i\to-\infty$ such that $\{x:u(x,t_i)=0\}=\emptyset$. We treat only the
		case $u(\cdot,t_i)>0$ in $\R^n$; the negative case is analogous.
		
		By Hypothesis $\textbf{(H3)}$ and the comparison principle, we see $u>0$ in $\R^n\times \R$. We divide the remainder of the proof into two cases.
		
		\textbf{Case 1: $\inf_{\R^n\times \R}u=0$}
		
		Suppose $u(x_j,t_j)\to 0$. Let $u_j(x,t)=u(x+x_j,t+t_j)$. By Lemma \ref{lemma:a priori regularity} and passing to a subsequence if necessary, the limiting function $u_{\infty}$ is a nonnegative solution to \eqref{eqn:parabolic Allen-Cahn} satisfying $u_{\infty}(0,0)=0$. Accordingly, the strong maximum principle yields $u_{\infty}\equiv 0$. On the other hand,
		\begin{equation*}
			E(u_{\infty})\leq \liminf_{j\to\infty}E(u_j)=E(u)<\infty.
		\end{equation*}
		This is impossible because \(u_\infty\equiv0\) has infinite entropy, by the fact that
		\(W(0)>0\).
		
		\textbf{Case 2: $\inf_{\R^n\times\R}u=a>0$}
		
		Set $b=a/2$. Theorem \ref{thm:Ilmanen theorem} implies that any blow-down limit $\mathcal M$ satisfies $E(\mathcal M)=0$. Then by Proposition \ref{prop:backward conelike function}, we get $E(u)=0$. This is again a contradiction.
	\end{proof}
	We conclude this section with three corollaries of the previous results. 
	\begin{coro}\label{coro:spacetime suppro when backward similar}
		For any blow-down limit, we have
		\begin{equation*}
			\spt \mu_{\infty}\cap \{t<0\}=\bigcup_{t<0}(\spt V^t)\times \{t\}.
		\end{equation*}
	\end{coro}
	\begin{proof}
		First, note that conclusion $(4)$ of Theorem \ref{thm:Ilmanen theorem} implies
		\begin{equation*}
			\spt \mu_{\infty}\cap \{t<0\}=\bigg(\overline{\bigcup_{t}\spt V^t\times \{t\}}\bigg)\cap \{t<0\}.
		\end{equation*}
		For any $X=(x,t)\in \spt \mu_{\infty}\cap  \{t<0\}$, the preceding equality
		provides \(X_i=(x_i,t+\delta_i)\to X\) with
		\(x_i\in\spt V^{t+\delta_i}\). By Proposition \ref{prop:backward conelike function}, 
		\begin{equation*}
			y_i:=\sqrt{\frac{-t}{-(t+\delta_i)}}\,x_i\in\spt V^t .
		\end{equation*}
		Hence the result follows from the closedness of $\spt V^t$.
	\end{proof}
	\begin{coro}\label{coro:equal for the support}
		Suppose $E(u)<2$. For any $t<0$, $\spt V^{t}=\spt \|D\chi_{\{x:u_{\infty}(x,t)=1\}}\|$, where $u_{\infty}$ is given in Theorem \ref{thm:Ilmanen theorem}.
	\end{coro}
	\begin{proof}
		Since $\mathcal M$ is backward self-similar, it is sufficient to show the result for $t=-1$.
		
		The inclusion
		\begin{equation*}
			\spt  \|D u_{\infty}(x,-1)\|\subset \spt V^{-1}
		\end{equation*}
		follows from conclusion $(6)$ of Theorem \ref{thm:Ilmanen theorem} and Corollary \ref{coro:spacetime suppro when backward similar}.
		
		To prove the opposite inclusion, suppose to the contrary that there exists a $y\in \spt V^{-1}\setminus \spt \|D\chi_{\{x:u_{\infty}(x,-1)=1\}}\|$. By the first conclusion in Proposition \ref{prop:backward conelike function}, Allard's regularity theorem is applicable to $V^{-1}$, which implies that $\operatorname{Reg}(V^{-1})$ is dense in $\spt V^{-1}$. Hence there exist $x$ and $\delta>0$ with $x\in \operatorname{Reg}(V^{-1})$ and $\dist(x,\spt \|D\chi_{\{x:u_{\infty}(x,-1)=1\}}\|)\geq \delta$. Since $\operatorname{Reg}(V^{-1})$ is also relatively open, we can choose some $\rho<\delta$ such that $B_{\rho}(x)\cap \spt V^{-1}$ is a smooth hypersurface. Recall that $\mathcal M$ is backward self-similar. By \cite{Tonegawa2003} and an argument identical to the proof of \cite[Theorem 1]{Hutchinson-Tonegawa}, we find $\Theta(x;V^{-1})\geq 2$ for any $z\in B_{\rho}(x)\cap \spt V^{-1}$. This contradicts Lemma \ref{lemma:Varifold density less than entropy}, and the inclusion $\spt V^{-1}\subset\spt \|D\chi_{\{x:u_{\infty}(x,-1)=1\}}\|$ follows.
	\end{proof}
	\begin{coro}\label{coro:Hausdorff convergence}
		Suppose $E(u)<2$. For every $|b|<1$ and $t<0$, the sets
		$\{x:u_i(x,t)=b\}$ converge to $\spt V^t$ locally in the Hausdorff distance sense.
	\end{coro}
	\begin{proof}
		Take an arbitrary compact set $K\subset\R^n$.  Conclusion~(5) of
		Theorem \ref{thm:Ilmanen theorem} and Corollary
		\ref{coro:spacetime suppro when backward similar} give
		\begin{equation}\label{eqn:inclusion result for one side}
			\sup_{x\in\{u_i(\cdot,t)=b\}\cap K}
			\dist(x,\spt V^t)\longrightarrow0.
		\end{equation}

		To prove the reverse inclusion, suppose that it fails. Then there exists $\delta>0$ such that, after passing to a subsequence if necessary, we can find points $x_i\in\spt V^t\cap K$ satisfying $B_\delta(x_i)\cap\{u_i(\cdot,t)=b\}=\emptyset$ for each $i$. We may then assume $x_i\to x\in\spt V^t$. For all large $i$, the continuous function
		$u_i(\cdot,t)-b$ has one sign on $B_{\delta/2}(x)$.  Passing to a further
		subsequence and then to the a.e. limit from conclusion~(7) of
		Theorem \ref{thm:Ilmanen theorem}, we find that $u_\infty(\cdot,t)$ is
		a.e. equal to one of the constants $\pm1$ on $B_{\delta/2}(x)$.  This
		contradicts Corollary \ref{coro:equal for the support}.  Together with
		\eqref{eqn:inclusion result for one side}, this proves the local Hausdorff
		convergence.
	\end{proof}

	\section{Classification for the limiting Brakke flow}\label{sec:Classification for the limiting Brakke flow}
	In this section, under several different low-entropy assumptions on the entire solution $u$, we classify the   Brakke flow in its blow-down limits.
	
	\subsection{Classification for \texorpdfstring{$E(u)<1$}{E(u) < sigma0}}
	We begin with the lowest case.
	\begin{prop}\label{prop:Case when Eu<sigma0}
		If $E(u)<1$, then $u$ is the constant solution $\pm 1$. As a consequence, $E(u)=0$.
	\end{prop}
	\begin{proof}
		Let $\mathcal M$ be a normalized blow-down limit. Proposition \ref{prop:backward conelike function} gives
		\begin{equation*}
			E(\mathcal M)=E(u)<1.
		\end{equation*}
	However, Lemma \ref{lemma:Varifold density less than entropy} and the third item of Proposition \ref{prop:backward conelike function} imply that every nonzero integral Brakke flow has Gaussian density, and hence entropy, at least one. It follows that $\mathcal M=0$. As a consequence, $E(u)=0$, and $u\equiv1$ or $u\equiv-1$.
	\end{proof}
	
	This result says that either $E(u)=0$ or $E(u)\geq1 $. Recall that $1$ is the entropy value of one dimensional, static solutions. In the next subsection we will see there also exists a gap beyond $1$.

	\subsection{Classification for entropy close to $1$}\label{subsec:entropy one}

	We first record the following entropy-gap lemma for Brakke flows.
	\begin{lemma}\label{lemma:Brakke gap theorem}
	For any $n\geq 2$,	there exists an $\eta_n>0$ such that for any non-trivial $(n-1)$-dimensional integral backward self-similar Brakke flow $\mathcal M$, if $E(\mathcal M)<1+\eta_n$, then $\mathcal M$ is a multiplicity-one static plane in $\{t<0\}$.
	\end{lemma}
	\begin{proof}
		Suppose the assertion of this lemma is false. Then there exists a sequence of non-flat $(n-1)$-dimensional integral backward self-similar Brakke flows $\mathcal M_i = \{V_i^t\}_i$ such that $E(\mathcal M_i) < 1 + i^{-1}$. By the compactness theorem for Brakke flows (see for instance \cite[Lemma 7.1]{Ilmanenbook} or \cite[Section 3.3]{Tonegawabook}), we can pass to a subsequence such that $\mathcal M_i$ converges to a limiting Brakke flow $\mathcal M_{\infty}$. The assumptions on $\mathcal{M}_i$ ensure that $\mathcal M_{\infty}$ is also integral, backward self-similar, and satisfies $E(\mathcal M_{\infty}) \leq 1$. Combining these with Lemma \ref{lemma:Varifold density less than entropy}, we obtain that for any $X\in \spt \mathcal M_{\infty}$, $\Theta_{\operatorname{G}}(X;\mathcal M_{\infty})=1$. By \cite[Theorem 8.1]{Brain97}, it follows that $\mathcal M_{\infty}$ is a multiplicity-one static plane  in $\{t < 0\}$.
		
		Furthermore, taking into account Lemma \ref{lemma:Varifold density less than entropy} and the density gap from Allard's Regularity Theorem (see \cite[Chapter 5]{Leon-Simon1983} or \cite[Section 8]{Allard1972}), we deduce that $V_{i}^{-1}$ converges locally smoothly to $V_{\infty}^{-1}$ for sufficiently large $i$. Since each $\mathcal M_i$ is backward self-similar, we obtain that the flows $\mathcal M_i$ are smooth for all $t < 0$.
		
		Finally, since these $\mathcal M_i$ are smooth, backward self-similar but not flat, their curvature must blow up near the origin as $t \nearrow 0$. However, since $\Theta_{\operatorname{G}}(0;\mathcal M_{\infty}) = E(\mathcal M_{\infty}) = 1$, White's local regularity theorem \cite{BrainWhite05} asserts that for sufficiently large $i$, the flows $\mathcal M_i$ must converge smoothly to $\mathcal M_{\infty}$ in a backward parabolic neighborhood of the origin. This contradicts the curvature blow-up of $\mathcal M_i$ at the origin, thereby completing the proof.
	\end{proof}
	We are now ready to prove Theorem \ref{thm:classification of the shrinker} and Theorem \ref{thm:particular case in 1D}.
	\begin{proof}[Proof of Theorem \ref{thm:classification of the shrinker}]
		The first conclusion follows directly from Proposition \ref{prop:Case when Eu<sigma0}.
		
		We now prove the second assertion. Let $\{u_i\}$ be a blow-down sequence and $\mathcal M$ be the normalized blow-down limit. By Theorem \ref{thm:Ilmanen theorem}, Proposition \ref{prop:backward conelike function} and Lemma \ref{lemma:Brakke gap theorem}, we may assume without loss of generality that $E(u)=1$ and 
		\begin{equation}\label{eqn:limiting Brakke flow is plane}
			\sigma_0^{-1} \mu_i^t\otimes dt \rightharpoonup \mu_{\infty}^t\otimes \de t
			= \|\R^{n-1}\times\{0\}\|\otimes \de t
			\quad\text{on }\R^n\times(-\infty,0).
		\end{equation}
	We claim that
		\begin{equation}\label{eqn:measure when t>0}
			\mu_{\infty}\llcorner \{t\geq 0\}
			\leq \|\R^{n-1}\times\{0\}\|\otimes \de 
			t.
		\end{equation}
		\begin{proof}[Proof of the claim]
			Suppose for some $t_0\geq 0$, $\spt V^{t_0}\neq \emptyset$. Take $x\in \spt V^{t_0}$. By the clearing out lemma (see \cite{Tonegawabook}*{Proposition 3.6} for instance) and Theorem \ref{thm:Tonegawa2003}, we can choose $(x_i,t_0-\delta_i)$ such that 
			\begin{equation*}
				V^{t_0-\delta_i}\in \textbf{IV}_{n-1},\quad \Theta(x_i;V^{t_0-\delta_i})\geq 1,\quad x_i\to x,\quad \delta_i\downarrow 0.
			\end{equation*}
			Then by Lemma \ref{lemma:Varifold density less than entropy} and the upper semi-continuity of $\Theta_{\operatorname{G}}(X;\mathcal M)$, we get $\Theta_{\operatorname{G}}((x,t_0);\mathcal M)\geq 1$. This estimate then implies $\Theta_{\operatorname{G}}((x,t_0),\mathcal M)=E(u)=\Theta_{\operatorname{G}}((0,0),\mathcal M)=1$. As a consequence, Proposition \ref{prop:backward conelike function} and \cite[Theorem 8.1]{Brain97} yield that 
			\begin{equation*}
				\big\{x:\Theta_{\operatorname{G}}((x,t_0),\mathcal M)=1\big\}=\R^{n-1}\times \{0\}.
			\end{equation*}
		The arbitrariness of $x\in \spt V^{t_0}$ implies $\spt V^{t_0}\subset \R^{n-1}\times \{0\}$.  
			
		When $\spt V^{t_0}=\emptyset$, the clearing out lemma shows that $\spt V^t=\emptyset$ for all $t\geq t_0$. Combining these arguments with item $(4)$ of Theorem \ref{thm:Ilmanen theorem} and Theorem \ref{thm:Tonegawa2003} completes the proof of the claim.
		\end{proof}
		We now return to the proof of second assertion of Theorem \ref{thm:classification of the shrinker}. Lemma \ref{lemma:maximum principle} implies $|u_i(0)|=|u(0)|=:\alpha_0<1$. For any $\delta$ with $1-\delta>\alpha_0$, let $\varepsilon_{\delta}$, $\tau_{\delta}$, $R_{\delta}$, and $K_{\delta}$ be the constants provided by \cite[Theorem 1.1]{Nguyen-Wang1} corresponding to this $\delta$. Then \eqref{eqn:limiting Brakke flow is plane} and \eqref{eqn:measure when t>0} imply that for sufficiently large $i$,
		\begin{equation*}
			\frac{1}{R_{\delta}^{n+1}}\int_{Q_{R_{\delta}}}\bigg(\frac{\varepsilon_i}{2}|\nabla u_i|^2+\frac{W(u_i)}{\varepsilon_i}\bigg)\leq 2(1+\tau_{\delta})\sigma_0\omega_{n-1}.
		\end{equation*}
		The previous argument verifies the hypotheses of
		\cite[Theorem 1.1]{Nguyen-Wang1}. Consequently, for each
		$\varepsilon_i\leq\varepsilon_\delta$ there is
		$\mathcal L_i\in G(n,n-1)$ such that, for every
		$s\in[-1+\delta,1-\delta]$, the set $\{u_i=s\}\cap Q_1$ is the graph of a
		function $f_{i,s}$ over $(\mathcal L_i\cap B_1)\times(-1,1)$ and
		\[
		\|f_{i,s}\|_{C^{2+\theta,1+\theta/2}}\leq K_\delta.
		\]
		In the original variables this graph is represented, on an expanding
		cylinder, by
		\[
		F_{i,s}(y,t):=\varepsilon_i^{-1}
		f_{i,s}(\varepsilon_i y,\varepsilon_i^2t).
		\]
		After passing to a subsequence, $\mathcal L_i$ converges to $\mathcal L_{\infty}$ in $G(n,n-1)$,
		and the uniform graph estimate gives
		\begin{equation*}
			\|\nabla ^2F_{i,s}\|_{L^\infty}
			+\|\partial_tF_{i,s}\|_{L^\infty}
			\leq C K_\delta\varepsilon_i\longrightarrow0.
		\end{equation*}
		Thus when $s\in [-1+\delta,1-\delta]$, each level set is a time-independent affine hyperplane. Level sets corresponding to different values of $s$ are disjoint, so these hyperplanes are parallel. Letting $\delta\downarrow0$ shows that all level sets of $u$ are parallel, static hyperplanes, and hence $u$ is a static one-dimensional solution. Such a solution is either constant, a translate of $\G$, or periodic. The entropy bound, Example \ref{eqn:entropy is energy} and Proposition \ref{prop:backward conelike function} exclude constants and periodic
		profiles. Therefore $u(x)=\G(x_n)$ up to a Euclidean motion.
	\end{proof}
	
	\begin{proof}[Proof of Theorem \ref{thm:particular case in 1D}]
		We divide the proof into four steps.

		{\bf Step 1: Obtaining the energy identity.}

		For any $R$, choose $\eta_R\in C_c^2(\R,[0,1])$ satisfying
		\begin{equation*}
			\eta_R=\begin{dcases}
				1\quad&\text{when }|x|\leq R,\\
				0\quad&\text{when }|x|\geq 2R.
			\end{dcases}
		\end{equation*}
		Apply \eqref{eqn:Brakke type identity} with the test function $\eta_R^2$ and integrate from $t_1$ to $t_2$. By the Cauchy--Schwarz inequality, we get
		\begin{equation*}
			\int_{\R^1}\eta_R^2 \de \mu_u^{t_2}\leq \mu_u^{t_1}(\R^1)-\frac{1}{2}\int_{t_1}^{t_2}\int_{\R^1} (\pd_tu)^2\eta_R^2+\frac{4(t_2-t_1)}{R^2} \sup_t\mu_u^t(\R^1).
		\end{equation*}
		Letting $R\to\infty$, by the arbitrariness of $t_1,t_2$, we obtain
		\begin{equation}\label{eqn:uniformly estimate for pdt}
			\|\pd_t u\|_{L^2(\R^1\times \R)}^2\leq 2\sup_t \mu_u^t(\R^1).
		\end{equation}
		Using \eqref{eqn:Brakke type identity} again, we infer
		\begin{equation*}
			\int_{\R^1} \eta_R\de \mu_u^{t_2}=\int_{\R^1} \eta_R \de \mu_u^{t_1}-\int_{t_1}^{t_2}\int_{\R^1}(\pd_t u)^2 \eta_R \de x\de s-\underbrace{\int_{t_1}^{t_2}\int_{\R^1} \pd_t u\,\nabla u\cdot\nabla\eta_R\de x\de s}_{\mathcal R}.
		\end{equation*}
	Cauchy--Schwarz inequality and \eqref{eqn:uniformly estimate for pdt} imply
		\begin{equation*}
			|\mathcal R|\lesssim \frac{1}{R}\|\nabla u\|_{L^2(\R^1\times [t_1,t_2])}\|\pd_tu\|_{L^2(\R^1\times [t_1,t_2])}\lesssim \frac{1}{R}.
		\end{equation*}
		Passing to the limit as $R\to\infty$, we obtain the energy identity \eqref{eqn:energy identity in R1}, from which \eqref{eqn:limiting energy in R1} follows.

		{\bf Step 2: Blow-down analysis in $1D$ case.}
		
		Let $\{\varepsilon_i\}_i\to 0$ be an arbitrary infinitesimal sequence and let $u_i=u_{\varepsilon_i}$. For any $\varphi\in C_0^{\infty}(\R^n)$, by scaling and applying \eqref{eqn:Brakke type identity}, we have
		\begin{equation*}
			\underbrace{ \int_{\R^1}\varphi \de \mu_{u_{i}}^0}_{L_{i}}-\int_{\R^1} \varphi \de \mu_{u_{i}}^t=-\underbrace{\int_t^0\int_{\R^1}\varepsilon_i |\pd_t u_i|^2\varphi\de x\de t}_{R_{1,i}}-\underbrace{\int_t^0\int_{\R^1}\varepsilon_i \nabla u_i\nabla \varphi \pd_t u_i}_{R_{2,i}}\de x\de t.
		\end{equation*}
		for any $t<0$. We then evaluate the three terms $L_i$, $R_{1,i}$ and $R_{2,i}$  separately.

		First, by the dominated convergence theorem, we have
		\begin{equation}\label{eqn:limit of Li}
			\lim_{i\to \infty} L_i=\lim_{i\to\infty}\int_{\R^1} \varphi(\varepsilon_i x)\de \mu_{u}^0=\varphi(0)\mu_u^0(\R^1).
		\end{equation}
		and
		\begin{equation}\label{eqn:limit of R1i}
			\lim_{i\to\infty}R_{1,i}=\lim_{i\to\infty}\int_{\varepsilon_i^{-2}t}^0\int_{\R^1}\varphi(\varepsilon_i x)|\pd_t u|^2\de x\de t=\varphi(0)\big[\sigma_0\mathscr E_-(u)-\mu_u^0(\R^1)\big].
		\end{equation}
		Next, fix $|t|>\delta>0$ and divide
		\begin{equation*}
			R_{2,i}=\underbrace{\int_{-\delta}^0\int_{\R^1}\varepsilon_i \nabla u_i\nabla \varphi \pd_t u_i\de x\de t}_{\mathcal R_{i,1}}+\underbrace{\int_{t}^{-\delta}\int_{\R^1}\varepsilon_i \nabla u_i\nabla \varphi \pd_t u_i\de x\de t}_{\mathcal R_{i,2}}.
		\end{equation*}
		Cauchy-Schwarz inequality then implies
		\begin{equation*}
			\|\nabla \varphi\|^{-2}_{L^{\infty}(\R^n)}|\mathcal R_{i,1}|^2\leq \sigma_0 \delta \mathscr E_-(u)\int_{-\delta}^0\int_{\R^1}\varepsilon_i |\pd_t u_i|^2\de x\de t.
		\end{equation*}
		Moreover, 
		\begin{equation*}
			\|\nabla \varphi\|^{-2}_{L^{\infty}(\R^n)}  |\mathcal R_{i,2}|^2\leq \sigma_0 |t|\mathscr E_-(u)\int_{t}^{-\delta}\int_{\R^1}\varepsilon_i |\pd_t u_i|^2\de x\de t=\sigma_0 |t| \mathscr E_-(u)\int^{-\varepsilon_i^{-2}\delta}_{\varepsilon_i^{-2}t}\int_{\R^1}|\pd_t u|^2\de x\de t.
		\end{equation*}
		Accordingly, by first letting $i\to\infty$ and then letting $\delta\to 0$, we deduce that $|R_{2,i}|\to 0$. This estimate, together with \eqref{eqn:limit of Li} and \eqref{eqn:limit of R1i}, yields that 
		\begin{equation*}
			\lim_{i\to\infty}\int \varphi \de \mu_{u_i}^t=\varphi(0)\sigma_0\mathscr E_-(u).
		\end{equation*}
		By the same argument, we can also show that 
		\begin{equation*}
			\lim_{i\to\infty}\int \varphi \de \mu_{u_i}^t=\varphi(0)\sigma_0\mathscr E_+(u).
		\end{equation*}

		{\bf Step 3: Quantization of the limiting energies.}

		Since
		\begin{equation*}
			\int_{-2}^{-1}\int_{\R^1}\varepsilon_i|\pd_t u_i|^2\de x\de t=\int_{-2\varepsilon_i^{-2}}^{-\varepsilon_i^{-2}}\int_{\R^1}|\pd_t u|^2\to 0,
		\end{equation*}
		we can choose $s_i\in [-2,-1]$ such that 
		\begin{equation}\label{eqn:si are good slice}
			\int_{\R^1}\varepsilon_i |\pd_t u_i(x,s_i)|^2\to 0.
		\end{equation}
		Define $v_i(x):=u_i(x,s_i)$ and $f_i:=\varepsilon_i v_i^{\prime\prime}-\varepsilon_i^{-1}W^{\prime}(v_i)$. We then have
		\begin{equation}\label{eqn:equation of the P function}
			\frac{\varepsilon_i}{2}(v_i^{\prime})^2-\frac{W(v_i)}{\varepsilon_i}=:g_i,\quad g_i^{\prime}=f_i v_i^{\prime}.
		\end{equation}
		Note that 
		\begin{equation*}
			\sup_i \|g_i\|_{L^1(\R^n)}\leq    \sup_i \mu_{u_i}^{s_i}(\R^1)\leq \sigma_0 \mathscr E_-(u);
		\end{equation*}
		using \eqref{eqn:si are good slice} also implies
		\begin{equation*}
			\|g_i^{\prime}\|_{L^1(\R^1)}^2\leq \|\varepsilon_i (v_i^{\prime})^2\|_{L^1(\R^1)}\|\varepsilon_i^{-1}(f_i)^2\|_{L^1(\R^1)}\to 0.
		\end{equation*}
		We thus see 
		\begin{equation}\label{eqn:ustimate on L1 norm of gi}
			\|g_i\|_{L^{\infty}(\R^1)}\leq  \|g_i^{\prime}\|_{L^1(\R^1)}\to 0.
		\end{equation}
		As a result, for any fixed $\delta$, \eqref{eqn:equation of the P function} and the last estimate implies that there exists $i_0$ such that 
		\begin{equation}\label{eqn:vi is strictly monotone}
			|v_i^{\prime}|>0\ \text{whenever}\ |v_i|\leq 1-\delta\ \text{when }i\geq i_0
		\end{equation}

		Define 
		\begin{equation*}
			\Gamma_i:=\{x:v_i(x)=0\}=\{x_{i,j}\}_{j=1}^{\mathcal J_i},
		\end{equation*}
		and let $\mathcal I_{i,j}$ be the connected component of $\{|v_i|\leq 1-\delta\}$ containing $x_{i,j}$. By \eqref{eqn:vi is strictly monotone}, for any fixed $i\geq i_0$, $\mathcal I_{i,j}$ are pairwise disjoint. Furthermore, by using Cauchy-Schwarz inequality and Co-Area formula to obtain lower bound, and also using \eqref{eqn:ustimate on L1 norm of gi} to obtain upper bound, we conclude there exists $C=C(\delta)$ such that  
		\begin{equation}\label{eqn:estimate on each transition part}
			\begin{aligned}
				C \big(\varepsilon_i\|g_i\|_{L^{\infty}(\R^1)}\big)^2 &+\int_{-1+\delta}^{1-\delta}\sqrt{2W(s)}\de s\geq \int_{\mathcal I_{i,j}}\bigg(\frac{\varepsilon_i}{2}(v_i^{\prime})^2+\frac{W(v_i)}{\varepsilon_i}\bigg)\de x\\
				&\geq   \int_{\mathcal I_{i,j}}\sqrt{2W(v_i)}|v_i^{\prime}|\de x =\int_{-1+\delta}^{1-\delta}\sqrt{2W(s)}\de s.
			\end{aligned}
		\end{equation}
		Consequently, by first letting $i\to\infty$ and then letting $\delta\to 0$, we obtain
		\begin{equation}\label{eqn:sup number of nodal points}
			\limsup_{i\to\infty}\#(\Gamma_i)\leq \mathscr E_-(u).
		\end{equation}

		On the other hand, choose a subsequence such that 
		\begin{equation*}
			\lim_{j\to\infty}\#(\Gamma_{i_j})=\liminf\#(\Gamma_i).
		\end{equation*}
		For any sufficiently small $\delta$ with $1-\delta\geq \gamma$, let
		\begin{equation*}
			\R^1\setminus \{|v_{i_j}|\leq 1-\delta\}=\bigcup_\ell\Omega_{i_j,\ell}.
		\end{equation*}
		By Hypothesis ($\textbf{H2}$), standard energy estimate and \eqref{eqn:sup number of nodal points}, we obtain
		\begin{equation*}
			\limsup_{j\to\infty}\int _{ \R^1\setminus \{|v_{i_j}|\leq 1-\delta\}}\bigg(\frac{\varepsilon_{i_j}}{2}(v_{i_j}^{\prime})^2+\frac{W(v_{i_j})}{\varepsilon_{i_j}}\bigg)\de x\leq c(\delta)
		\end{equation*}
		where $c(\delta)\to 0$ as $\delta\to 0$. Combining this estimate with \eqref{eqn:estimate on each transition part} yields
		\begin{equation*}
			\liminf_{i\to\infty}\#(\Gamma_i)\geq \mathscr E_-(u).
		\end{equation*}
	By this inequality and \eqref{eqn:sup number of nodal points}, we conclude
		\begin{equation}
			\lim_{i\to\infty}\#(\Gamma_i)=\mathscr E_-(u).
		\end{equation}
		By a similar argument, we also deduce that $\mathscr E_+(u)\in \mathbb N$.

		{\bf Step 4: Result for multiplicity one case.}

		Suppose that $\mathscr E_-(u)=1$. Arguing almost exactly as in Step~3,
we find $s<0$ such that $\sigma_0^{-1}\mu_u^s(\R^1)\geq 1$. Accordingly, \eqref{eqn:energy identity in R1} yields that $\pd_t u\equiv 0$ when $t\leq s$. Then, by the uniqueness of the Cauchy problem, we conclude that $u$ is static. Since $\mu_u(\R^1)<\infty$, we obtain that $u=\G$ up to a Euclidean motion. This finishes the proof.
	\end{proof}
	
	\subsection{Partial regularity of the shrinker when \texorpdfstring{$E(u)<\frac{3}{2}$}{E(u) < 3 sigma0/2}}
	
	We first establish several consequences of Federer's dimension-reduction argument.
	\begin{lemma}\label{lemma:Smoothness of the shrinker}
		Suppose $E(u)<\frac{3}{2}$. Then for any normalized limiting Brakke flow $\mathcal M=\{V^t\}$,
		\begin{enumerate}
			\item 
			the singular set $\operatorname{Sing}(V^{-1})$ has Hausdorff dimension at most $n-5$;
			\item
			both $\spt V^{-1}$ and $\operatorname{Reg}(V^{-1})$ are connected.
		\end{enumerate}
	\end{lemma}
	\begin{proof}
		We will analyze the possible singularities in $ V^{-1}$ by studying its tangent cones. Fix an $x\in \text{Sing}  V^{-1}$ and take a tangent cone $\mathcal C\in \mathcal T(x; V^{-1})$. By \cite[Section 42]{Leon-Simon1983}, Proposition \ref{prop:backward conelike function} and Lemma \ref{lemma:Varifold density less than entropy}, $\mathcal C\in \mathbf{IV}_{n-1}(\R^n)$ is stationary. Moreover, the density function at the origin satisfies
		\begin{equation}\label{eqn:upper bound of the density of the limiting Varifold}
			\Theta(0;\mathcal C)=\Theta(x; V^{-1})  < \frac{3}{2}.
		\end{equation}
		We now divide the discussion into four cases depending on the dimension of $S(\mathcal C)$. Recall
from \eqref{eqn:definition of the spine} that $S(\mathcal C)$ denotes the
spine of $\mathcal C$.

		\textbf{Case 1: $\dim(S(\mathcal C))=n-1$.}
		
		In this case, $\mathcal C=\Theta(0;\mathcal C)\|\mathcal L\|$, where $\mathcal L\in G(n,n-1)$. As $\mathcal C$ is integral, \eqref{eqn:upper bound of the density of the limiting Varifold} forces $\Theta(0;\mathcal C)=\Theta(x;V^{-1})=1$. Then Allard's Regularity Theorem implies $x\in \text{Reg}( V^{-1})$. Hence this is impossible.
		
		\textbf{Case 2: $\dim(S(\mathcal C))=n-2$.}
		
		In this case, $\mathcal C$ has the form
		\begin{equation*}
			\mathcal C=\R^{n-2}\times \mathcal C_0,
		\end{equation*}
		where $\mathcal C_0$ is a $1$-dimensional integral stationary cone. Then the result in \cite[Section 5]{Allard-Almgren} shows that $\Theta(0;\mathcal C_0)=\Theta(0;\mathcal C)$ is a half-integer belonging to $\{1,3/2,2,\cdots\}$. In view of \eqref{eqn:upper bound of the density of the limiting Varifold}, we must have $\Theta(x;V^{-1}) = 1$. Applying Allard's Regularity Theorem again, we deduce that $x\in \operatorname{Reg}(V^{-1})$. The constancy theorem (see for instance \cite[Section 41]{Leon-Simon1983}) then implies that $\mathcal C$ is a multiplicity one plane, yielding $\dim(S(\mathcal C))=n-1$. Thus, this case is impossible.
		
		\textbf{Case 3: $\dim(S(\mathcal C))=n-3$.}
		
		As in Case $2$, $\mathcal C$ has the form
		\begin{equation*}
			\mathcal C=\R^{n-3}\times \mathcal C_0,
		\end{equation*}
		where $\mathcal C_0$ is a $2$-dimensional stationary cone in $\R^3$. The link of $\mathcal C_0$, defined by
		\begin{equation*}
			L_{\mathcal C_0}:=\mathcal C_0\cap \mathbb S^{2},
		\end{equation*}
		is a $1$-dimensional stationary varifold in $\mathbb S^2$. Again by \cite{Allard-Almgren} and \eqref{eqn:upper bound of the density of the limiting Varifold}, $L_{\mathcal C_0}$ must be a great circle. As a consequence, $\mathcal C$ is a multiplicity one plane, which then implies this case is impossible as well.
		
		\textbf{Case 4: $\dim(S(\mathcal C))=n-4$.}
		
		Similarly, $\mathcal C$ has the form
		\begin{equation*}
			\mathcal C=\R^{n-4}\times \mathcal C_0,
		\end{equation*}
		where $\mathcal C_0$ is a $3$-dimensional stationary cone in $\R^4$. We now take an arbitrary point $y\in \spt \mathcal C_0 \setminus \{0\}$ and a tangent cone $\mathcal V\in \mathcal T(y;\mathcal C_0)$. Since $\mathcal C_0$ is a cone and $y$ is not the origin, $\mathcal V$ splits off a line. Thus we see $\mathcal V = \R \times \mathcal V_0$, where $\mathcal V_0$ is a $2$-dimensional stationary cone in $\R^3$. Repeating the argument in Case 3, we deduce that $\mathcal V_0$ is a multiplicity one plane, and therefore $y\in \operatorname{Reg}(\mathcal C_0)$. By the arbitrariness of $y$, we conclude $L_{\mathcal C_0}$ is a smooth minimal surface in $\mathbb S^3$. We proceed to show that $L_{\mathcal C_0}$ is an equatorial sphere. If not, \cite[Theorem B]{Marques-Neves} and \eqref{eqn:upper bound of the density of the limiting Varifold} show that
		\begin{equation*}
			\frac{3}{2} > \Theta(0;\mathcal C) = \frac{\Hau^2(L_{\mathcal C_0})}{4\pi} \ge \frac{2\pi^2}{4\pi} = \frac{\pi}{2},
		\end{equation*}
		which is a contradiction. Thus, $L_{\mathcal C_0}$ must be an equatorial sphere, meaning $\mathcal C$ is a multiplicity one plane. Consequently, this case is impossible either.
		
		Combining the preceding arguments with  \cite[Theorem 4]{Brain97}, we obtain the first conclusion. The second conclusion follows from \cite[Corollary 3.12]{Choi2022Inven}.
	\end{proof}

	\subsection{Uniqueness of the blow-down limit}\label{subsec:uniqueness for the blow-down}
	We will prove Theorem \ref{thm:uniqueness result} in this subsection. For the reader's convenience, we restate the result as follows.
	\begin{prop}\label{prop:rigidity result}
		Let $u$ be an entire solution to \eqref{eqn:parabolic Allen-Cahn}, and assume that one of the following conditions holds:
		\begin{enumerate}
			\item $n=2$ and $1<E(u)<2$;
			\item $n=3$ and $1<E(u)<E(\mathbb S^1)$;
			\item $n\geq 4$, \(E(\mathbb S^{n-1})\leq E(u)<E(\mathbb S^{n-1})+\gamma_n\), where $\gamma_n$ is a dimensional constant,  and $\mu_u^0(\R^n)<\infty$;
			\item $n\geq 2$ and there exists $\varepsilon_i\to 0$ such that 
            \begin{equation*}
                \sigma_0^{-1}\mu_{u_{\varepsilon_i}}^{-1}\rightharpoonup \big\|\mathcal S_{n-1}^{-1}\big\|.
            \end{equation*}
		\end{enumerate}
		Then every normalized blow-down has the same limit,
		\(\{\|\mathcal S_{n-1}^t\|\}_{t<0}\).
	\end{prop}
	We treat the four alternatives separately.

	\subsubsection{Rigidity result under the first and the second condition}
	
	The main obstacle in treating the first two cases is that the limiting shrinker may  a priori have singularities when $E(u)>\frac{3}{2}$. For example, when $n=2$, \eqref{eqn:entropy of shrinking sphere in each dimension} gives $3/2<E(\mathbb S^1)<2$. Thus, Lemma \ref{lemma:Smoothness of the shrinker} does not cover the full entropy range allowed by conditions $(1)$ and $(2)$. Nevertheless, by using the fact that the sign-changing number of a scalar function along a closed loop is even, we can rule out triple junctions. This, in turn, implies that the limiting shrinker is smooth in low dimensions. The precise statement and proof are given below.
 
	\begin{lemma}\label{lemma:smoothness of the limiting shrinker}
		Suppose that $n\in\{2,3\}$ and $E(u)<2$. Then the limiting shrinker is smooth.
	\end{lemma}
	\begin{proof}
		We first consider the case $n=2$. Let $V^{-1}$ be any normalized limiting shrinker and $x\in \spt V^{-1}$. For any $\mathcal C\in \mathcal T(x;V^{-1})$, the entropy bound, together with the result in \cite{Allard-Almgren}, implies that either $\mathcal C$ is a line or $\mathcal C$ is a cone consisting of three multiplicity-one half-lines whose pairwise angles are $120^{\circ}$. Suppose that the latter alternative occurs. Then by Allard regularity theorem or the argument in \cite{simontriplejunction}, there exists a sufficiently small $\delta$ such that 
		$\operatorname{spt}V^{-1}\cap\bigl(B_{2\delta}(x)\setminus\overline{B_\delta(x)}\bigr)$ consists of exactly three pairwise disjoint regular curves, each joining $\partial B_\delta(x)$ to $\partial B_{2\delta}(x)$. As a consequence, $\spt V^{-1}$ divides $B_{2\delta}(x)\setminus \overline{B_\delta(x)}$ into three connected components. Since the number of the connected components is odd, together with conclusion $(7)$ of Theorem \ref{thm:Ilmanen theorem} and Corollary \ref{coro:equal for the support}, we can find a closed loop in $B_{2\delta}(x)\setminus \overline{B_\delta(x)}$ such that a suitable rescaling of $u$ changes sign three times along this loop. This is a contradiction. Therefore, $\mathcal C$ must be a line, and then Allard regularity theorem implies the result.

		We then turn to show the result where $n=3$. Let $V^{-1}$ be any normalized limiting shrinker and $x\in \spt V^{-1}$. For any $\mathcal C\in \mathcal T(x;V^{-1})$, arguing as in Lemma \ref{lemma:Smoothness of the shrinker}, we distinguish the following three possibilities.

		{\bf Possibility 1: $\dim(S(\mathcal C))=2$.}

		By the same argument as in the first case of the proof of Lemma \ref{lemma:Smoothness of the shrinker}, $x$ is a regular point.

		{\bf Possibility 2: $\dim(S(\mathcal C))=1$.}

		By the same argument as in the second case of the proof of Lemma \ref{lemma:Smoothness of the shrinker}, $\mathcal C$ is a cone consisting of three multiplicity-one half-planes whose pairwise angles are $120^{\circ}$. Then, by the same argument as in the  $n=2$ case,  we see this is impossible.

		{\bf Possibility 3: $\dim(S(\mathcal C))=0$.}
		
		Let $y\in \spt \mathcal C \setminus \{0\}$ and $\Gamma\in \mathcal T(y;\mathcal C)$. Since $\mathcal C$ is a cone, $\Gamma$ splits off a line. Suppose $y\in \text{Sing}(\mathcal C)$. Then $\Gamma$ is a cone consisting of three multiplicity-one half-planes whose pairwise angles are $120^{\circ}$. Since there exist $r_j\to 0$ and $\rho_i\to 0$ satisfying
		\begin{equation*}
			{\eta_{x,r_j}}_{\#}V^{-1}\rightharpoonup \mathcal C,\quad {\eta_{y,\rho_i}}_{\#}\mathcal C\rightharpoonup \Gamma,
		\end{equation*}
		we can choose a subsequence $\rho_j$ and $r_{i(j)}$ such that 
		\begin{equation*}
			{\eta_{x+r_{i(j)}y,\rho_j r_{i(j)}}}_{\#}V^{-1}\rightharpoonup \Gamma.
		\end{equation*}
		Then, by the same argument used in the  $n=2$ case, the assumption that $y\in \text{Sing}(\mathcal C)$ is impossible. Thus $\spt \mathcal C \setminus \{0\}$ is smooth and  $\spt \mathcal C$ is a plane. Then the constancy theorem shows $\dim(S(\mathcal C))=2$ and it is not true that $\dim(S(\mathcal C))=0$. Accordingly, $V^{-1}$ is smooth. This completes the proof.
	\end{proof}
	By this lemma and the results provided in Remark \ref{rmk:low-dimensional-entropy-windows}, the conclusion in Proposition  \ref{prop:rigidity result} follows when the first two conditions hold.
	
	\subsubsection{Rigidity result under the third condition}\label{subsubsec:Rigidity result under an additional energy assumption}
The assumption $\mu_u^0(\R^n)<\infty$ says that $u(x,0)$ has finite energy on $\R^n$. In the following lemma, we show this implies that $u(x,t)$ has finite energy for any $t$,  the global energy  identity holds, and we can also get the convergence behavior of $u$ as $t\to\pm\infty$.
	\begin{lemma}\label{lemma:energy identity and the limit}
		If $0<\mu_u^0(\R^n)<\infty$ and $n\geq 2$, then the following properties hold.
		\begin{enumerate}
			\item For any $t$, $\mu_u^t(\R^n)<\infty$.
			\item For any $t_1<t_2$, we have the energy identity
			\begin{equation}\label{eqn:energy identity}
				\mu_{u}^{t_2}(\R^n)-\mu_u^{t_1}(\R^n)=-\int_{t_1}^{t_2}\int_{\R^n}(\pd_t u)^2\de x\de t.
			\end{equation}
			\item The limiting energies satisfy
			\begin{equation}\label{eqn:energy limits at infinity}
				\lim_{t\to-\infty}\mu_u^t(\R^n)=\infty,\quad \lim_{t\to\infty}\mu_u^t(\R^n)=0.
			\end{equation}
			\item Either $\lim_{t\to \infty} u(x,t)= 1$ uniformly in $\R^n$ or $\lim_{t\to \infty} u(x,t)=- 1$ uniformly in $\R^n$.
		\end{enumerate}
	\end{lemma}
	\begin{proof}
		First, the assumption $\mu_u^0(\R^n)<\infty$ and Lemma \ref{lemma:a priori regularity} imply
		\begin{equation*}
			\lim_{|x|\to\infty}W(u(x,0))= 0.
		\end{equation*}
		This fact shows that
		\begin{equation*}
			\lim_{|x|\to\infty}u(x,0)=1\quad\text{or}\quad \lim_{|x|\to\infty}u(x,0)=-1.
		\end{equation*}
		We only treat the first case, as the second case can be treated similarly. Thus for any $\delta$, there exists a sufficiently large $R$ such that when $|x|\geq R$,
		\begin{equation}\label{eqn:u(x,0) close to 1}
			u(x,0)>1-\delta.
		\end{equation}
		In particular, when $1-\delta>\gamma$, the last estimate and Hypothesis ($\textbf{H2}$) imply
		\begin{equation}\label{eqn:(u-1)^2 is smaller than W}
			W(u(x,0))=W(1+(u(x,0)-1))\geq \frac{\kappa}{2} [u(x,0)-1]^2.
		\end{equation}
		
		We  divide the remaining proof into five steps.
		
		\textbf{Step 1: Finite energy on each time slice.}
		
		To show this conclusion, we divide the argument into two cases.
		
		\textit{Case 1: }$t<0$.
		
		Set $\phi=1-u$. For any $T_0>0$ and $t\in[-T_0,0)$, let $r=\frac{\sqrt{-t}}{4}$. The Harnack inequality for linear parabolic equations (see for instance \cite[Theorem 6.27]{Lieberman}) implies that there exists a constant $C(T_0)$ such that 
		\begin{equation*}
			\sup_{B_r(x)\times [t-\frac{r^2}{16},t]}\phi\leq C(T_0)\inf_{B_{2r}(x)\times [-\frac{r^2}{4},0]}\phi.
		\end{equation*}
		As a result,
		\begin{equation*}
			u(x,t)\geq 1-C(T_0)[1-u(x,0)]:=g(x,0).
		\end{equation*}
		By \eqref{eqn:u(x,0) close to 1}, we can choose $R(T_0)\geq R_0$ large enough so that when $|x|\geq R(T_0)$,
		\begin{equation*}
			u(x,t)\geq \gamma,\quad g(x,0)\geq \gamma.
		\end{equation*}
		This estimate, together with Hypothesis ($\textbf{H2}$) and \eqref{eqn:(u-1)^2 is smaller than W}, implies there exists some constant $\widetilde C(T_0)$ such that
		\begin{equation*}
			W(u(x,t))\leq W(g(x,0))\leq \widetilde C(T_0)W(u(x,0)).
		\end{equation*}
		Combining this with Lemma \ref{lemma:modica inequality} and Lemma \ref{lemma:upper and lower bound} shows
		\begin{equation}\label{eqn:energy when t<0}
			\begin{aligned}
				\mu_u^t(\R^n)&=\mu_u^t(\R^n\setminus B_{R(T_0)})+\mu_u^t(B_{R(T_0)})\leq \widetilde C(T_0)\mu_u^0(\R^n\setminus B_{R(T_0)})+C(R(T_0))<\infty.
			\end{aligned}
		\end{equation}
		
		\textit{Case 2: $t>0$.}
		
		Let $\varphi=u-1$, which solves
		\begin{equation}\label{eqn:equation to varphi in semi-group}
			\pd_t \varphi-\Delta \varphi=-W^{\prime}(u)=-W^{\prime}(1+\varphi)=:f(\varphi).
		\end{equation}
		Hypothesis ($\textbf{H1}$) implies $f(0)=0$ and there exists $C_1$ such that when $|z|\leq 4$,
		\begin{equation}\label{eqn:universal bound of f}
			|f(z)|+|f^{\prime}(z)|\leq C_1.
		\end{equation}
By \eqref{eqn:(u-1)^2 is smaller than W} and $\mu_u^0(\R^n)<\infty$, we see $\varphi(x,0)\in L^2(\R^n)$.  	Then by a standard semigroup argument, we conclude that for every $T>0$, there is a constant $C(T)$ such that
		\begin{equation*}
			\|\varphi(t)\|_{L^2(\R^n)}\leq C(T)\quad\text{when }t\in [0,T].
		\end{equation*}
		Combining this with Lemma \ref{lemma:modica inequality} gives a constant $\widetilde C(T)$ such that
		\begin{equation}\label{eqn:uniformly L2 estimate}
			\mu_u^t(\R^n)\lesssim  \|\varphi(t)\|_{L^2(\R^n)}^2\leq \widetilde C(T)\ \text{when }t\in [0,T].
		\end{equation}
		
		\textbf{Step 2: Obtaining the energy identity.}
		
		By the same cutoff argument used in Step $1$ of the proof of Theorem \ref{thm:particular case in 1D}, we get \eqref{eqn:energy identity}. The monotonicity of the global energy $\mu_u^t(\R^n)$ also  implies the existence of the general limits
		\begin{equation*}
			A_1:=\lim_{t\to\infty}\mu_u^t(\R^n),\quad A_2:=\lim_{t\to-\infty}\mu_u^t(\R^n).
		\end{equation*}
		
		\textbf{Step 3: Large initial data implies $A_1=0$}
		
		In this step, we show that if $|u(x,0)|\geq \gamma$, then $A_1=0$.
		
		We treat only the case $u>\gamma$; the other case is analogous. Set $v=1-u$. The comparison principle implies $v\in [0,1-\gamma]$ in $\{t>0\}$.  Hypothesis ($\textbf{H2}$) implies
		\begin{equation*}
			\pd_t v\leq \Delta v-\kappa v\quad\text{in }\{t>0\}.
		\end{equation*}
	Then by a standard semigroup argument, we see
		\begin{equation*}
			\|v(\cdot,t)\|_{L^2(\R^n)}\leq e^{-\kappa t}\|v(\cdot,0)\|_{L^2(\R^n)}.
		\end{equation*}
	Combining	this estimate with
		\begin{equation*}
			W(u)\lesssim (1-u)^2
		\end{equation*}
		and Lemma \ref{lemma:modica inequality} shows the result.
		
		\textbf{Step 4: Energy in the limiting case.}
		
		Assume
		\begin{equation*}
			A_2	<\infty.
		\end{equation*}
		Then for any sequence $\{\varepsilon_i\}\to 0$, \eqref{eqn:solution and measure of the blowing down sequence} shows
		\begin{equation*}
			\mu_{u_{\varepsilon_i}}^{-1}(\R^n)=\varepsilon_i^{n-1}\mu_u^{-\varepsilon_i^{-2}}(\R^n)\to 0.
		\end{equation*}
		Consequently, Proposition \ref{prop:backward conelike function} forces $E(u)=0$, a contradiction.
		
		Now we proceed to consider the limit as $t\to\infty$. Suppose $A_1>0$. The argument in Step $3$ shows that there exist $t_i\to\infty$ and $x_i$ such that
		\begin{equation}\label{eqn:argument by contradiction to show A1=0}
			|u(x_i,t_i)|\leq \gamma.
		\end{equation}
		In addition, \eqref{eqn:energy identity} implies we may assume
		\begin{equation*}
			A_1\leq \mu_u^{t_i}(\R^n)\leq A_1+\frac{1}{i}.
		\end{equation*}
		Let $u_i(x,t)=u(x+x_i,t+t_i)$. By Lemma \ref{lemma:a priori regularity}, we may assume $u_i\to u_{\infty}$, which is a solution to \eqref{eqn:parabolic Allen-Cahn} and satisfies
		\begin{equation*}
			A_1\leq \mu_{u_i}^0(\R^n)=\mu_u^{t_i}(\R^n)\leq A_1+\frac{1}{i}.
		\end{equation*}
		Combining this estimate with \eqref{eqn:energy identity} shows for any $T>0$ fixed,
		\begin{equation*}
		\lim_{i\to+\infty}	\int_{-T}^{\infty}\int_{\R^n}|\pd_t u_i|^2=0.
		\end{equation*}
	Passing to the limit, we obtain $\|\pd_t u_{\infty}\|_{L^2(\R^n\times (-\infty,\infty))}=0$, hence $\pd_t u_{\infty}\equiv 0$. Then $\widetilde u(x):=u_{\infty}(x,0)$ is a solution to the elliptic Allen--Cahn equation. In addition, lower semi-continuity of weak convergence of measures also implies
		\begin{equation*}
a:=  \mu_{u_{\infty}}^0(\R^n)\leq \lim_{i\to\infty}\mu_{u_i}^0(\R^n)=A_1.
		\end{equation*}
	Recall the monotonicity formula for the elliptic Allen--Cahn equations  (see \cite{Modicabook}) says that
		\begin{equation*}
			R^{1-n}\int_{B_R}\bigg[\frac{1}{2}|\nabla \widetilde u|^2+W(\widetilde u)\bigg]\de x \quad  \text{is increasing in }R.
		\end{equation*}
	Combining the previous two relations and letting $R\to\infty$, we obtain $a=0$. On the other hand, by \eqref{eqn:argument by contradiction to show A1=0}, there exists some $\delta$ such that
		\begin{equation*}
			\mu_{u_i}^0(\overline{B_1})\geq \delta.
		\end{equation*}
		By passing to the limit, the upper semicontinuity of weak convergence of measures on compact sets gives a contradiction. Note that since $A_1=a=0$, it follows that 
		\begin{equation}\label{eqn:limiting solution is constant}
			\text{either } u_{\infty}\equiv 1\  \text{or }u_{\infty}\equiv -1.
		\end{equation}
		
		\textbf{Step 5: Uniform convergence in $\R^n$.}
		
		Suppose, contrary to the assertion, that there exist $\varepsilon_0$, a sequence $t_i\to\infty$ and points $x_i\in\R^n$ such that $|u(x_i,t_i)|\leq 1-\varepsilon_0$. Let $u_i(x,t)=u(x+x_i,t+t_i)$. Arguing as in Step $4$, we obtain a contradiction to the result that $A_1=0$.
	\end{proof}
	\begin{rmk}\label{rmk:u is positive when t is positive}
		By conclusion $(4)$ of Lemma \ref{lemma:energy identity and the limit}
		, after a time translation, we may assume either $u>\frac{1}{2}$ in $\{t\geq 0\}$ or $u<-\frac{1}{2}$ in $\{t\geq 0\}$.
	\end{rmk}
 
		To prove Proposition \ref{prop:rigidity result} under condition $(3)$, we first show that every limiting shrinker has compact support. This is because a noncompact limit would yield sufficiently large balls occupied by opposite phases in the blow-down sequence; Ilmanen’s estimate would then ensure that both phases persist until time $t=0$, contradicting Remark \ref{rmk:u is positive when t is positive}. Once compactness is established, the entropy gap for compact shrinkers forces every blow-down limit to be the shrinking sphere.
	\begin{proof}
		The proof will be divided into two steps.
		
		\textbf{Step 1: Compactness of the support of the limiting shrinker.}
		
		Suppose the conclusion is false. Then there exists a blow-down sequence $\{u_i\}$ such that the support of the limiting shrinker $\spt V^{-1}$ is non-compact. Combining this fact with $E(u)< E(\mathbb S^{n-2})$, the third case of \cite[Proposition 4.8]{Choi2022Inven} applies. More precisely, for any $\rho\geq 2(n-1)$, there exist $R\geq 2\rho$, $s\in[2\rho, R]$, and points $y, z_1, z_2\in \R^n$ such that
		\begin{equation}\label{eqn:result of the third cases}
			B_s(y)\setminus \spt V^{-1}=\Omega_1\bigcup\Omega_2,\quad B_{\rho}(z_i)\subset \Omega_i,\quad i=1,2
		\end{equation}
		where $\Omega_1$ and $\Omega_2$ are distinct connected components. We claim that, up to swapping the indices,
		\begin{equation}\label{eqn:limiting BV function}
			u_{\infty}=1\ \text{a.e. in }\Omega_1,\quad \text{and} \quad u_{\infty}=-1\ \text{a.e. in }\Omega_2.
		\end{equation}
		To prove \eqref{eqn:limiting BV function}, we first note that $u_{\infty}$ is constant in each $\Omega_i$. Indeed, since each $\Omega_i$ is connected and $\mathcal M$ is backward self-similar, this follows directly from conclusions $(5)$ and $(6)$ of Theorem \ref{thm:Ilmanen theorem} and Corollary \ref{coro:spacetime suppro when backward similar}. Next, we show that the values of $u_{\infty}$ in $\Omega_1$ and $\Omega_2$ must be different. Assume on the contrary that $u_{\infty}=1$ a.e. in both $\Omega_1$ and $\Omega_2$ (the case where $u_{\infty}=-1$ a.e. in both is entirely analogous). Then $B_s(y)\cap \spt \|D\chi_{\{u_{\infty}=1\}}\|\cap \spt V^{-1}=\emptyset$, contradicting Corollary \ref{coro:equal for the support}. This proves \eqref{eqn:limiting BV function}.
		
		Consequently, conclusion $(5)$ of Theorem \ref{thm:Ilmanen theorem}, \eqref{eqn:result of the third cases} and \eqref{eqn:limiting BV function} yield, for all sufficiently large $i$,
		\begin{equation*}
			B_{\frac{\rho}{2}}(z_1)\subset \bigg\{x:u_i(x,-1)>\frac{1}{2}\bigg\},\quad B_{\frac{\rho}{2}}(z_2)\subset \bigg\{x:u_i(x,-1)<-\frac{1}{2}\bigg\}.
		\end{equation*}
		Let $\tau_1$ be the constant given in \cite[Lemma 6.4]{Ilmanen} and choose $\rho$ such that $\rho^2 \tau_1>4$, we then apply \cite[Lemma 6.4]{Ilmanen} to deduce that $B_{\rho/4}(z_1)\subset \{x: u_i(x,0)>\frac{1}{2}\}$ and $B_{\rho/4}(z_2)\subset \{x: u_i(x,0)<-\frac{1}{2}\}$. This contradicts Remark \ref{rmk:u is positive when t is positive} and the proof of Step $1$ is complete.

		\textbf{Step 2: Uniqueness of the blow-down limit.}
		
		Let $\gamma_n>0$ be the constant given in \cite[Corollary 3.9]{ZhuJonathan}. Combining the assumption $E(u) < E(\mathbb S^{n-1})+\gamma_n$, the compactness of $\spt V^{-1}$ established in Step 1, Lemma \ref{lemma:Smoothness of the shrinker} and \cite[Corollary 3.9]{ZhuJonathan}, we obtain the uniqueness of the blow-down limit.
	\end{proof}
	
	\subsubsection{Rigidity under the spherical blow-down hypothesis}
	We first need a lemma,which calculates the entropy from the information on blow-down limits.
	\begin{lemma}\label{lemma:weak convergence implies the entropy}
		Suppose there exists $\{\varepsilon_i\}\to 0$ such that $\sigma_0^{-1}\mu_{\varepsilon_i}^{-1}\rightharpoonup \|\mathcal S_{n-1}^{-1}\|$. Then $E(u)=E(\mathbb  S^{n-1})$.
	\end{lemma}
The proof is given in Appendix
\ref{appendix: proof of weak convergence implies the entropy}. Combining
this lemma with Proposition \ref{prop:backward conelike function}, we
deduce that every blow-down limit has the same entropy as the shrinking
sphere. Consequently, the cases $n=2$ and $n=3$ follow directly from the
first two assertions of Proposition \ref{prop:rigidity result}, and it
remains only to consider the case $n\geq4$.

For \(s<0\), set
	\begin{equation*}
		\varepsilon(s)=(-s)^{-1/2},\qquad
		\widehat\mu_s^\tau
		:=\sigma_0^{-1}\mu_{u_{\varepsilon(s)}}^\tau .
	\end{equation*}
	Thus every subsequential limit of
	\(\{\widehat\mu_s^\tau\}_\tau\) is an integral Brakke flow.
	
	Let \(\{f_i\}_{i=1}^\infty\) be a countable dense subset of the unit ball
	of \(C_c(\R^n)\).  On Radon measures with finite Gaussian mass, define
	\begin{equation*}
		\dist_{\operatorname V}(\mu,\nu)
		:=\sum_{i=1}^\infty2^{-i}
		\left|
		\int_{\R^n}\Phi_{0,1}(y,0)f_i(y)\,\de\mu
		-\int_{\R^n}\Phi_{0,1}(y,0)f_i(y)\,\de\nu
		\right|.
	\end{equation*}
	On sets with a uniform entropy bound, we have
	\begin{equation}\label{eqn:equivalence of the distance and weak convergence}
		\mu_i\rightharpoonup \mu\Longleftrightarrow \dist_{\operatorname{V}}(\mu_i,\mu)\to 0.
	\end{equation}
	
	\begin{lemma}\label{lemma:closeness of limiting shrinker in bounded interval}
		Assume \(E(u)=E(\mathbb S^{n-1})\).  For every \(\delta>0\), there is
		\(T>0\) such that, for every \(t\leq-T\), one can find an integral
		self-shrinker \(\Sigma_t\) with \(E(\|\Sigma_t\|)=E(\mathbb S^{n-1})\) and
		\begin{equation}\label{eq:normalized-closeness-to-shrinker}
			\sup_{s\in[t-1,t]}
			\dist_{\operatorname V}
			\bigl(\widehat\mu_s^{-1},\|\Sigma_t\|\bigr)
			\leq\delta .
		\end{equation}
	\end{lemma}
	\begin{proof}
		Suppose, to the contrary, that there exist a constant $\delta_0 > 0$ and a sequence $\{t_i\} \to -\infty$ such that for any integral shrinker $\Sigma$ with $E(\|\Sigma\|) = E(\mathbb S^{n-1})$, one has
		\begin{equation}\label{eqn:lower bound of Radon measure distance in contradiction result}
			\sup_{s\in [t_i-1,t_i]}\dist_{\operatorname{V}}(\widehat\mu_{s}^{-1}, \|\Sigma\|) > \delta_0.
		\end{equation}
		By Proposition \ref{prop:backward conelike function}, after passing to a subsequence if necessary, we may assume that for any $\tau$, $\widehat\mu_{t_i}^{\tau} \rightharpoonup V_1^{\tau}$, where $\mathcal M_1=\{V_1^{\tau}\}$ is integral, backward self-similar and $E(\|V_1^{-1}\|)=E(\mathbb S^{n-1})$. On the other hand, condition \eqref{eqn:lower bound of Radon measure distance in contradiction result} implies that for each $i$, there exists $s_i \in [t_i-1, t_i]$ such that 
		\begin{equation}\label{eqn:some si away from Sigma0}
			\dist_{\operatorname{V}} (\widehat\mu_{s_i}^{-1}, V_{1}^{-1}) \geq \delta_0.
		\end{equation}
		By extracting another subsequence, we may further assume that $\widehat\mu_{s_i}^{\tau} \rightharpoonup V_2^{\tau}$, where $\mathcal M_2=\{V_2^{\tau}\}$ satisfies the same properties as $\mathcal M_1$. We proceed to show that $V_1^{-1} = V_2^{-1}$, which will contradict \eqref{eqn:some si away from Sigma0} and complete the proof.
		
		First note that both $V_1^{-1}$ and $V_2^{-1}$ are of multiplicity one. Then by Lemma \ref{lemma:Smoothness of the shrinker} and the unique continuation principle for stationary varifolds (see for instance \cite{Neshanmaximumprinciple}*{Theorem 1.2}), it suffices to show that $\spt V_2^{-1} \subseteq \spt V_1^{-1}$. On the contrary, suppose that there exists a point $x \in \spt V_2^{-1} \setminus \spt V_{1}^{-1}$. Since $\mathcal M_1$ is backward self-similar, there exists $\rho$ such that  
		\begin{equation}\label{eqn:no mass in space-time}
			\spt  \mathcal M_1\cap Q_{\rho}((x,-1))=\emptyset.
		\end{equation}
	Let
		\begin{equation*}
			\lambda_i = \bigg(\frac{s_i}{t_i}\bigg)^{\frac{1}{2}}.
		\end{equation*}
		Since $s_i \in [t_i-1, t_i]$ and $t_i \to -\infty$, it is clear that $\lambda_i \to 1$. Now for any $r \in (0, \rho)$ and any $\tau$ sufficiently close to $-1$, the convergence of measures yields
		\begin{equation*}
			\begin{aligned}
				V_2^{\tau}(B_{r}(x)) \leq  & \liminf_{i\to\infty} \widehat\mu_{s_i}^{\tau}(B_{r}(x)) \\
				=&\liminf_{i\to\infty} (-s_i)^{-\frac{n-1}{2}} \sigma_0^{-1}\mu_u^{-s_i\tau} \bigg((-s_i)^{\frac{1}{2}} B_{r}(x)\bigg) \\
				=&\liminf_{i\to\infty} \lambda_i^{-(n-1)} (-t_i)^{-\frac{n-1}{2}}\sigma_0^{-1} \mu_u^{-t_i(\lambda_i^2  \tau)} \bigg((-t_i)^{\frac{1}{2}} (\lambda_i B_{r}(x))\bigg) \\
				=&\liminf_{i\to\infty} \lambda_i^{-(n-1)} \widehat\mu_{t_i}^{\lambda_i^2\tau} \big(\lambda_i B_{r}(x)\big).
			\end{aligned}
		\end{equation*}
		Integrating this inequality over $\tau$ in a small neighborhood of $-1$, we find that the left-hand side remains positive since $x \in \spt V_2^{-1}$ and $\mathcal M_2$ is backward self-similar. On the other hand, the right-hand side converges to the mass of $\mathcal M_1$ within a subset of $Q_\rho(x, -1)$, which is be zero by \eqref{eqn:no mass in space-time}. This yields the desired contradiction.
	\end{proof}
	We also need the result given in \cite{RigidityColding}*{Corollary 2.12} (see also \cite{2015uniqueness}*{Lemma 2.5}), which says $\mathcal S_{n-1}^{-1}$ is isolated in the space of shrinkers.
	\begin{lemma}\label{lemma:distance gap}
		There exists $\kappa_n>0$ such that if $\Sigma$ is an integral shrinker satisfying $E(\|\Sigma\|)\leq E(\mathbb S^{n-1})$ and $\dist_{V}(\|\Sigma\|,\|\mathcal S_{n-1}^{-1}\|)<\kappa_n$, then $\Sigma=\mathcal S_{n-1}^{-1}$.
	\end{lemma}
	With these two lemmas in hand, we now complete the proof of Proposition \ref{prop:rigidity result} by treating the fourth and final case.
	\begin{proof}[Proof of Proposition \ref{prop:rigidity result} under alternative $(4)$]
		Let $\kappa_n$ be the constant given in Lemma \ref{lemma:distance gap} and set $\delta_n=\kappa_n/4$. Choose $T>0$ according to Lemma \ref{lemma:closeness of limiting shrinker in bounded interval} for this $\delta$. Since one blow-down limit is the shrinking sphere, \eqref{eqn:equivalence of the distance and weak convergence} implies that there exists $t\leq -T$ such that 
		\begin{equation*}
			\dist_{\operatorname{V}}(\widehat \mu_{t}^{-1},\|\mathcal S_{n-1}^{-1}\|)<\delta.
		\end{equation*}
		In addition, by Lemma \ref{lemma:closeness of limiting shrinker in bounded interval}, there exists an integral shrinker $\Sigma$ satisfying $E(\|\Sigma\|)=E(\mathbb S^{n-1})$ and
		\begin{equation}\label{eqn:distance in t-1 t}
			\sup_{s\in [t-1,t]}\dist_{V}(\widehat \mu_s^{-1},\|\Sigma\|)<\delta.
		\end{equation}
		Combining these two estimates and applying the triangle inequality, we obtain
		\begin{equation*}
			\dist_{V}(\|\Sigma\|,\|\mathcal S_{n-1}^{-1}\|)<2\delta<\kappa.
		\end{equation*}
		Therefore, Lemma \ref{lemma:distance gap} shows that 
		\begin{equation}\label{eqn:Sigma is the shrinking sphere}
			\Sigma=\mathcal S_{n-1}^{-1}.
		\end{equation}
		To complete the proof, we iterate this argument backward in time. Let $s=t-\frac{1}{2}$. By Lemma \ref{lemma:closeness of limiting shrinker in bounded interval}, \eqref{eqn:distance in t-1 t} and the triangle inequality, there exists a shrinker $\widetilde \Sigma$ satisfying $E(\|\widetilde \Sigma\|)=E(\mathbb S^{n-1})$,
		\begin{equation*}
			\sup_{\tau\in [s-1,s]} \dist_{\operatorname{V}}(\widehat\mu_{\tau}^{-1},\|\widetilde \Sigma\|)<\delta,\quad \text{and} \quad \dist_{\operatorname{V}}(\|\widetilde \Sigma\|,\|\Sigma\|)<2\delta<\kappa.
		\end{equation*}
		Accordingly, Lemma \ref{lemma:distance gap} and \eqref{eqn:Sigma is the shrinking sphere} yield that $\widetilde \Sigma=\mathcal S_{n-1}^{-1}$. By repeating this argument backward in time, we deduce that $\widehat\mu_{\tau}^{-1}$ remains $\delta$-close to $\mathcal S_{n-1}^{-1}$ for all $\tau \leq t$. Consequently, any blow-down limit must be the shrinking sphere.
	\end{proof}
	We conclude this section with the following corollary, which says the transition region is close to $\mathcal S_{n-1}^t$ on each time slice.
	\begin{coro}\label{coro:O 1 nbd of sub-level set}
		Suppose one of the conditions in Proposition \ref{prop:rigidity result} holds. Then for any $b\in (0,1)$, there exist a constant $T$ and a modulus of continuity $\omega$ such that for any $t\leq -T$,
		\begin{equation*}
			\{|u(\cdot,t)|\leq b\}\subset \mathcal B_{\omega(|t|^{-1})\sqrt{-t}}(\mathcal S_{n-1}^t).
		\end{equation*}
	\end{coro}
	\begin{proof}
		We first prove the following claim.
		
		\textbf{Claim.}  For any $b\in (0,1)$, there exist constants $T$ and $K$ such that for any $t\leq -T$,
		\begin{equation*}
			\{x:|u(x,t)|\leq b\}\subset B_{K\sqrt{-t}}.
		\end{equation*}
		\begin{proof}[Proof of the Claim]
			Assume the claim were false. Then there exist $b_0\in (0,1)$, sequences $\{t_i\}_i\to-\infty$, $\{K_i\}_i\to\infty$,
			and $\{X_i\}_i=\{(x_i,t_i)\}_i$ such that
			\begin{equation*}
				|u(X_i)|\leq b_0,\quad |x_i|\geq K_i (-t_i)^{\frac{1}{2}}.
			\end{equation*}
			Set $\varepsilon_i=|x_i|^{-1}$ and define the blow-down sequence $u_i(x,t)=u(\varepsilon_i^{-1}x,\varepsilon_i^{-2}t)$. Then, we see
			\begin{equation*}
				Y_i:=\bigg(\frac{x_i}{|x_i|},\frac{t_i}{|x_i|^2}\bigg)\in \{|u_i|\leq b_0\}.
			\end{equation*}
			Passing to a subsequence if necessary, we infer $Y_i\to Y_{\infty}\in \mathbb S^{n-1}\times \{s=0\}$. In addition, clearing out lemma (see \cite{Tonegawabook}*{Proposition 3.6}) yields $\|V^t\|=0$ when $t>0$. This fact, together with conclusion $(4)$ of Theorem \ref{thm:Ilmanen theorem} implies $Y_{\infty}\notin \spt \mu_{\infty}$, which contradicts conclusion $(5)$ of Theorem \ref{thm:Ilmanen theorem}.
		\end{proof}
		We now prove Corollary \ref{coro:O 1 nbd of sub-level set}. Suppose, to the contrary, that there exist $\delta_0>0$, a sequence $t_i\to-\infty$, and points $X_i=(x_i,t_i)$ such that
		\begin{equation*}
			|u(X_i)|\leq b,\qquad
			\dist(x_i,\mathcal S_{n-1}^{t_i})\geq\delta_0\sqrt{-t_i}.
		\end{equation*}
		Set $\varepsilon_i=(-t_i)^{-\frac{1}{2}}$ and define the blow-down sequence $u_i(x,t)=u(\varepsilon_i^{-1}x,\varepsilon_i^{-2}t)$. The claim shows that
		\begin{equation*}
			Y_i:=\bigg(\frac{x_i}{\sqrt{-t_i}},-1\bigg)\in B_K\times\{-1\}.
		\end{equation*}
		Then, by Theorem \ref{thm:uniqueness result} and conclusion $(5)$ of Theorem \ref{thm:Ilmanen theorem}, we obtain a contradiction.
	\end{proof}

	\section{Excess decay and rough asymptotics}\label{sec:Improvement of excess}
	
	The remainder of this article is devoted to proving Theorems \ref{thm:radial classification} and \ref{thm:radially classification when W even}. Recall that, under the assumptions of either theorem, $u$ is an entire solution such that its unique blow-down limit is a multiplicity one shrinking sphere.

	The main goal of this section is to give some rough estimates on the asymptotic behavior of $\{u=0\}$. This will form the starting point for the reverse Lyapunov-Schmidt reduction analysis in the next section. 
	\begin{prop}\label{prop:Excess decay}
		For any $\theta\in (0,1)$ and $\alpha\in (0,\frac{1}{2})$, there exist constants $T$, $K$, and a modulus of continuity $\omega$, such that when $t\leq -T$, $\{x:u(\cdot,t)=0\}$ is the graph of a function $f$ over $\mathcal S_{n-1}^t$, with
		\begin{equation}\label{eqn:estimate of f by excess decay result}
			\begin{dcases}
				|f(y,t)|\leq K|t|^{\alpha},\\ |\nabla_{\mathcal S_{n-1}^t}f(y,t)|\leq K|t|^{-\frac{1}{2}+\alpha},\\\langle\nabla_{\mathcal S_{n-1}^t}f\rangle_{C^{\frac{1}{2}}(\mathcal I(t))}\leq K |t|^{-\frac{1}{2}},
				\\ \|\pd_t f\|_{C^{\theta,\frac{\theta}{2}}(\mathcal I(t))}+\|\nabla^2_{\mathcal S_{n-1}^t}f\|_{C^{\theta,\frac{\theta}{2}}(\mathcal I(t))}\leq \omega(|t|^{-1})|t|^{-\frac{1}{2}}.
			\end{dcases}
		\end{equation}
		
	\end{prop}
	
	\subsection{ Some notations used in the remainder of the paper} 
	\begin{notation}
		Given $\tau_0\in \R$ and $\xi_0\in \R^n$,   define
		\begin{equation*}
			\mathcal M_{\tau_0,\xi_0}^t:=\pd B_{\sqrt{-2(n-1)(t+\tau_0)}}(\xi_0).
		\end{equation*}
		This is a translation of the shrinking sphere $\mathcal S_{n-1}^t$ in space-time.
	\end{notation}
	\begin{notation}\label{defi:definition of the best approximation}
		For any compact $\{\Sigma^t\}\subset \R^n\times (-\infty,0)$ evolving in time and $s<0$, we denote
		\begin{equation*}
			\mathbb E(\Sigma^t,s)=\min_{\tau\in \R\cap \{\tau+s\leq -\frac{1}{2}\},\xi\in \R^n}\mathbb E_{\tau,\xi}(\Sigma^t,s),
		\end{equation*}
		where
		\begin{equation*}
			\mathbb E_{\tau,\xi}(\Sigma^t,s)=\max_{t\in [4s,s]}\dist_{\Hau}(\Sigma^t,\mathcal M_{\tau,\xi}^t).
		\end{equation*}
	\end{notation}
    \begin{notation}\label{defi:definition of the excess of h}
		For any $h\in C(\mathcal S)$ and $s<0$, set
		\begin{equation*}
			\mathbb E(h,s):=\inf_{a\in \R,b\in \R^n}\mathbb E_{a,b}(h,s),
		\end{equation*}
		where
		\begin{equation*}
			\mathbb E_{a,b}(h,s)=\sup_{(y,t)\in \mathcal{S}\cap[4s,s]}\bigg|h(y,t)-a|t|^{-1/2}-b\cdot \frac{y}{|y|}\bigg|.
		\end{equation*}
	\end{notation}
	\begin{notation}\label{notation:Jacobi operator}
		For any  $\varphi\in C^2(\mathcal S)$, we denote the Jacobi operator on $\mathcal{S}$ by
		\begin{equation*}
			\mathcal J(\varphi):=\pd_t \varphi-\Delta_{\mathcal S_{n-1}^t}\varphi-\frac{n-1}{R(t)^2}\varphi.
		\end{equation*}
	\end{notation}
	
	We then establish some key preparatory lemmas in the following subsection.
	\subsection{Some preliminary results}
	
	We first give two lemmas. The first states that a small distance to the sphere and a local single-sheet condition imply that the hypersurface is graphical. The second lemma shows that if $\Sigma^t$ is the graph of a function $f$ over $\mathcal S_{n-1}^t$ with $\|f\|_{C^{2,1}}$ small, then after a small perturbation of $\mathcal S_{n-1}^t$ in space-time, $\Sigma^t$ is still the graph of a function $g$ with a small $C^{2,1}$ norm.
	\begin{lemma}\label{lemma:small distance + bounded curvature implies graphical}
		Let $\{\Sigma^t\}_{t\in [-8,-1]}$ be a family of embedded and closed hypersurfaces in $\R^n$. For any $K$ and $\theta$, there exists a sufficiently small $\varepsilon_0$ such that the following holds.
		
		Suppose $0<\varepsilon\leq\varepsilon_0$ and $\Sigma^t$ satisfies
		\begin{itemize}
			\item \textit{local graphical property:} When $t\in [-6,-2]$, for any $X=(x,t)\in \Sigma^t\times \{t\}$, there exists a plane $\mathcal L_X$ and a function $f_X$ over $\mathcal L_X$ such that $Q_1(X)\cap \{(y,s):y\in \Sigma^s\}$ is the graph of the function $f_X$ over $\mathcal L_X\times [t-1,t+1]$, with $\|f_X\|_{C^{2+\theta,1+\frac{\theta}{2}}}\leq K$;
			\item \textit{closeness to the shrinking sphere:}
			\begin{equation}\label{eqn:close to shrinking sphere}
				\Sigma^t\subset \mathcal B_{\varepsilon}(\mathcal S_{n-1}^t).
			\end{equation}
		\end{itemize}
		Then for $t\in [-6,-2]$, $\{(x,t):x\in \Sigma^t\}$ is the normal graph of a function $f$ over $\mathcal S_{n-1}^t$. Moreover, $f$ satisfies
		\begin{equation*}
			\|f\|_{C^{2+\theta,1+\frac{\theta}{2}}(\mathcal{S}\cap[-6,-2])}\lesssim_K \mathcal O(1).
		\end{equation*}
	\end{lemma}
	\begin{proof}
	Let
		\begin{equation*}
			\Pi_t:\Sigma^t\to\mathcal S_{n-1}^t,\quad \Pi_t(x)=R(t)\frac{x}{|x|}.
		\end{equation*}
	Because the local graphical assumption gives a uniform curvature bound
	\begin{equation}\label{eqn:uniformly curvature in graphical lemma}
		|A_{\Sigma^t}|\lesssim K,
	\end{equation}		
by \cite[Lemma 2.4]{Colding-Minicozzibook} and \eqref{eqn:close to shrinking sphere}, after decreasing $\varepsilon_0$ if necessary, we infer
		\begin{equation*}
			\bigg|\pi _{T_x\Sigma^t}\frac{x}{|x|}\bigg|
			\lesssim  \sqrt{\varepsilon}.
		\end{equation*}
		This estimate shows that $\Pi_t$ is a local diffeomorphism. In particular, we infer that $\Pi_t(\Sigma^t)$ is open. Since $\Sigma^t$ is closed, $\Pi_t(\Sigma^t)$ is also closed. These imply $\Pi_t(\Sigma^t)=\mathcal S_{n-1}^t$, because $\mathcal{S}_{n-1}^t$ is connected. Furthermore, by the local graphical property and \eqref{eqn:close to shrinking sphere}, we see $\Pi_t$ is injective. Therefore, $\Sigma^t$ is the graph of a function over $\mathcal S_{n-1}^t$. The \(C^{2+\theta,1+\theta/2}\) regularity follows from the local graphical property and the inverse function theorem.
	\end{proof}
	\begin{lemma}\label{lemma:graphically-lemma}
		There exist constants $\eta_0<\frac{1}{100}$ and $C=C(n)$ with the following property.
		
		Let $0<T_1<T_2$. Assume that, for every $t\in[-T_2,-T_1]$, $\Sigma^t$ is the normal graph of a function $f$ over $\mathcal S_{n-1}^t$. Assume moreover that
		\begin{equation}\label{eqn:C 2 estimate for f in Lemma 6.5}
			|t|^{-1}|f|+|t|^{-\frac{1}{2}}|\nabla_{\mathcal S_{n-1}^t}f|+|\nabla^2_{\mathcal S_{n-1}^t}f|+|\partial_t f|\leq\eta|t|^{-\frac12},
		\end{equation}
		where \(\eta\le \eta_0\). Let $\tau_0\in\mathbb R$ and $\xi_0\in\mathbb R^n$ satisfy
		\begin{equation}\label{eqn:smallness of the translation coefficients in Lemma 6.5}
			|\tau_0|\leq \eta T_1, \quad |\xi_0|\leq \eta T_1^{1/2}.
		\end{equation}
		Define
		\begin{equation*}
			\widetilde R(t)=\sqrt{-2(n-1)(t+\tau_0)},\quad \mathcal M^t=\xi_0+\partial B_{\widetilde R(t)} .
		\end{equation*}

		Then for every $t\in[-T_2,-T_1]$, $\Sigma^t$ is a normal graph over
		$\mathcal M^t$. More precisely, there exists a function $g$ defined on
		$\mathcal S_{n-1}^t$ such that
		\begin{equation*}
			\Sigma^t=\bigg\{\xi_0+\left(\widetilde R(t)+g(y,t)\right)\frac{y}{|y|}:y\in\mathcal S_{n-1}^t\bigg\}.
		\end{equation*}
	Here $g$ satisfies
		\begin{equation*}
			|t|^{-1}|g|+|t|^{-\frac12}|\nabla_{\mathcal S_{n-1}^t}g|+|\nabla^2_{\mathcal S_{n-1}^t}g|+|\partial_t g|\leq C\eta|t|^{-\frac12}.
		\end{equation*}
	\end{lemma}
	\begin{proof}
		For any $\theta\in \mathbb S^{n-1}$, let
		\begin{equation*}
			\widetilde \theta=\frac{ \xi_0+\widetilde R(t)\theta}{| \xi_0+\widetilde R(t)\theta|}.
		\end{equation*}
By the Taylor expansion, we see
		\begin{equation}\label{eqn:error in time when translation}
			\big[R(t)-\widetilde R(t)\big]\widetilde \theta=\bigg[\frac{\sqrt{2(n-1)}}{2} \tau_0 |t|^{-\frac{1}{2}}+\mathcal O( \tau_0^2 |t|^{-\frac{3}{2}})\bigg]\widetilde \theta,
		\end{equation}
		and
		\begin{equation*}
			\begin{aligned}
				\widetilde R(t)\widetilde \theta-\xi_0-\widetilde R(t)\theta=-(\xi_0\cdot\theta)\theta+\mathcal O(\widetilde R(t)^{-1}|\xi_0|^2)=-(\xi_0\cdot\widetilde\theta)\widetilde\theta+\mathcal O(\widetilde R(t)^{-1}|\xi_0|^2).
			\end{aligned}
		\end{equation*}
		Consequently, \eqref{eqn:smallness of the translation coefficients in Lemma 6.5} and the last two estimates yield a universal constant $C_1$ such that
		\begin{equation*}
			\dist_{\Hau}(\mathcal S_{n-1}^{t},\mathcal M^{t})\leq C_1\eta \sqrt{T_1}.
		\end{equation*}
		Combining this estimate with \eqref{eqn:C 2 estimate for f in Lemma 6.5}, we infer
		\begin{equation*}
			\dist_{\Hau}( \Sigma^{t},\mathcal M^{t})\leq (C_1+1)\eta\sqrt{-t}\leq (C_1+1)\eta_0\sqrt{-t}
		\end{equation*}
		for $t\in [-T_2,-T_1]$. In addition, \eqref{eqn:C 2 estimate for f in Lemma 6.5} implies that there exists a universal constant $C_0$ such that
		\begin{equation*}
			|A_{\Sigma^t}|\leq C_0 |t|^{-\frac{1}{2}}.
		\end{equation*}
		By these two estimates, an argument similar to the proof of Lemma \ref{lemma:small distance + bounded curvature implies graphical}, after decreasing $\eta_0$ if necessary, shows that $\Sigma^t$ is a normal graph over $\mathcal M^t$ and
		\begin{equation*}
			| g(y,t)|\leq C\eta |t|^{\frac{1}{2}}.
		\end{equation*}
		
		We proceed to estimate the spatial derivatives of $g$. For \(y=R(t)\omega\), set
		\begin{equation*}
			F(\omega,t)=f(R(t)\omega,t), \quad \omega\in\mathbb S^{n-1},
		\end{equation*}
		and
		\begin{equation*}
			X(\omega,t)=(R(t)+F(\omega,t))\omega,\quad \Psi_t(\omega)=\frac{X(\omega,t)-\xi_0}{|X(\omega,t)-\xi_0|},\quad \rho(\omega,t)=|X(\omega,t)-\xi_0|.
		\end{equation*}
		Using \eqref{eqn:C 2 estimate for f in Lemma 6.5} and \eqref{eqn:smallness of the translation coefficients in Lemma 6.5}, after dividing by the scale \(R(t)\), we obtain
		\begin{equation}\label{eqn:C2 estimate in Psi}
			\|\Psi_t-\operatorname{Id}_{\mathbb S^{n-1}}\|_{C^{2}(\mathbb S^{n-1})}+\left\|\frac{\rho(\cdot,t)}{R(t)}-1\right\|_{C^2(\mathbb S^{n-1})}
			\lesssim \eta,
		\end{equation}
		and
		\begin{equation}\label{eqn:inverse estimate}
			\|\Psi_t^{-1}-\operatorname{Id}_{\mathbb S^{n-1}}\|_{C^{2}(\mathbb S^{n-1})}\lesssim \eta.
		\end{equation}
	Because
		\begin{equation*}
			g(R(t)\nu,t)=\rho(\Psi_t^{-1}(\nu)) -\widetilde R(t),
		\end{equation*}
 the estimates for $|\nabla_{\mathcal S_{n-1}^t}g|$ and $|\nabla_{\mathcal S_{n-1}^t}^2g|$ follow from \eqref{eqn:C 2 estimate for f in Lemma 6.5}, \eqref{eqn:smallness of the translation coefficients in Lemma 6.5}, \eqref{eqn:C2 estimate in Psi} and \eqref{eqn:inverse estimate}.
		
Finally, let us estimate $\partial_tg$. At fixed $\omega$, since
		\begin{equation*}
			\partial_tX=[R^\prime(t)+\partial_tF]\omega,
		\end{equation*}
		it follows that
		\begin{equation*}
			\partial_t\rho=[R^\prime(t)+\partial_tF]\Psi_t\cdot\omega,
		\end{equation*}
		and
		\begin{equation*}
			\partial_t\Psi_t=\frac{R^\prime(t)+\partial_tF}{\rho}(\operatorname{Id}-\Psi_t\otimes\Psi_t)\omega.
		\end{equation*}
		By \eqref{eqn:C 2 estimate for f in Lemma 6.5}, \eqref{eqn:C2 estimate in Psi} and the previous identity, we see
		\begin{equation*}
			|\partial_t\Psi_t|\leq C\eta R(t)^{-2},\quad |\partial_t\Psi^{-1}_t|\leq C\eta R(t)^{-2}.
		\end{equation*}
		Moreover, a direct calculation implies
		\begin{equation*}
			|\nabla_{\mathbb S^{n-1}}\rho|\leq C\eta R(t).
		\end{equation*}
	By the Taylor expansion, we also infer
		\begin{equation*}
			|R^\prime(t)-\widetilde R^\prime(t)|\leq C\frac{|\tau_0|}{|t|^{3/2}} \lesssim
			\eta|t|^{-1/2}.
		\end{equation*}
		Combining these estimates yields
		\begin{equation*}
			|\partial_t g|\leq C\eta|t|^{-1/2}. \qedhere
		\end{equation*}
	\end{proof}
	
	By the first order Taylor expansion, we can show that $g$ is approximated by
	\begin{equation*}
		f(y,t)+\frac{\sqrt{2(n-1)}}{2}\tau_0|t|^{-\frac{1}{2}}-\xi_0\cdot \frac{y}{|y|}.
	\end{equation*}
The precise estimate is given in the following lemma.
	\begin{lemma}\label{lem:g-f-comparison}
		Under the assumptions of Lemma \ref{lemma:graphically-lemma}, there exists a
		universal constant \(C\) such that
		\begin{equation*}
			\bigg|
			g(\widetilde y,t)-f( y,t)-\frac{\sqrt{2(n-1)}}{2}\tau_0|t|^{-1/2}+\xi_0\cdot\frac{y}{|y|}\bigg|\leq C\left(|\tau_0|^2|t|^{-3/2}+|\xi_0|^2|t|^{-1/2}\right),
		\end{equation*}
		where 
		\begin{equation*}
			\tilde y=R(t)\frac{[R(t)+f(y,t)]\frac{y}{|y|}-\xi_0}{\big|[R(t)+f(y,t)]\frac{y}{|y|}-\xi_0\big|}.
		\end{equation*}
	\end{lemma}
	\begin{proof}
		Set
		\[
		R_2(t)=\sqrt{-2(n-1)(t+\tau_0)},\qquad F(y,t)=R(t)+f(y,t).
		\]
		By the relation between the two graphical parametrizations, we see
		\[
		F(y,t)\frac{y}{|y|}
		=
		\xi_0+\big[R_2(t)+g(\widetilde y,t)\big]\frac{\widetilde y}{|\widetilde y|} .
		\]
		Taking the Euclidean norm on both sides gives
		\begin{equation*}
			g(\widetilde y,t)=f( y,t)+[R(t)-R_2(t)]+\big(|F(y,t)\theta-\xi_0|-F(y,t)\big).
		\end{equation*}
	
		First, by \eqref{eqn:error in time when translation}, we infer
		\begin{equation*}
			R(t)-R_2(t)=\sqrt{2(n-1)}\bigg(\sqrt{-t}-\sqrt{-(t+\tau_0)}\bigg)=\frac{\sqrt{2(n-1)}}{2}\tau_0|t|^{-1/2}+\mathcal O\big(|\tau_0|^2|t|^{-3/2}\big).
		\end{equation*}
	Second, by the Taylor expansion, we deduce
		\begin{equation*}
			|F(y,t)\theta-\xi_0|-F(y,t)=\frac{|F\theta-\xi_0|^2-F^2}{|F\theta-\xi_0|+F}=-\xi_0\cdot \frac{y}{|y|}+\mathcal O(|\xi_0|^2F^{-1}).
		\end{equation*}
	Concerning  the last term in the previous equality,	 we use $F(y,t)=R(t)+f(y,t)\sim |t|^{\frac{1}{2}}$ to estimate it. 
	
	Combining the preceding estimates gives the result.
	\end{proof}

	We now give a $C^{2+\theta,1+\frac{\theta}{2}}$ estimate on the interface, by using the main result from \cite{Nguyen-Wang2}. For the elliptic version of such results, the reader may refer to \cite{Wangkelei-CPAM} or \cite{Wangkelei2019Adv}.
	\begin{prop}\label{prop:graphical proposition}
		For any $b_0\in(0,1)$ and $\theta\in(0,1)$, there exists a sufficiently large $T_0$ such that for all $t\leq-T_0$ and $|b|\leq b_0$, we have the following:
		\begin{enumerate}
			\item $\{u=b\}$ is the graph of a $C^{2+\theta,1+\frac{\theta}{2}}$ function $f(y,t;b)$ over $\{(y,t)\in \mathcal S:t\leq -T_0\}$. When $b=0$, we denote $f(y,t) = f(y,t;0)$ for simplicity;
			\item there exists a modulus of continuity $\omega$ such that
			\begin{equation}\label{eqn:a-priori estimate of the function f on sphere}
				\begin{dcases}
					|t|^{-1} |f|+|t|^{-\frac{1}{2}}|\nabla_{\mathcal S_{n-1}^t}f|+\|\nabla^2_{\mathcal S_{n-1}^t}f\|_{C^{\theta,\theta/2}(\mathcal I(t))}+\|\pd_t f\|_{C^{\theta,\frac{\theta}{2}}(\mathcal I(t))} \leq \omega(|t|^{-1})|t|^{-\frac{1}{2}},\\
					\langle\nabla_{\mathcal S_{n-1}^t }f\rangle_{C^{\frac{1}{2}}(\mathcal I(t))} \leq \omega(|t|^{-1})|t|^{-\frac{1}{2}};
				\end{dcases}
			\end{equation}
			\item there exists a constant $C$ such that
			\begin{equation}\label{eqn:estimate of the A-C curvature}
				|\mathcal A_{\{x:u(x,t)=b\}}|\leq C |t|^{-\frac{1}{2}};
			\end{equation}
			\item  $\{u=0\}$ is almost a surface evolving by mean curvature. More precisely, there exists a constant $C$ such that
			\begin{equation}\label{eqn:estimate of error in MCF}
				|\dot{X}-H_{\{x:u(x,t)=0\}}|\leq C |t|^{-1},
			\end{equation}
		\end{enumerate}
		where $\dot{X}$ is the normal velocity of $\{u=0\}$.
	\end{prop}
	\begin{proof}
		We divide the proof into two steps.
		
		\textbf{Step 1: Multiplicity-one Brakke regularity.}

		Our goal is to apply \cite[Theorem 1.1]{Nguyen-Wang1} in this step.

	 Theorem \ref{thm:uniqueness result} implies that the unique normalized limiting Brakke flow is
		\begin{equation}\label{eqn:unique Brakke flow}
			\mathcal M=\{V^t\}=\{ \| \mathcal S_{n-1}^t\|\}.
		\end{equation}
	Choose the constants $R_0$, $\varepsilon_0$, and $\tau_0$ according to \cite[Theorem 1.1]{Nguyen-Wang1} with respect to $b_0$. Select a $T_0$ with $T_0\gg \max\{ R_0,T_{b_0}\}$ to be determined later, where $T_{b_0}$ is given in Corollary \ref{coro:O 1 nbd of sub-level set}. Set $\widetilde R_0=(1+8^{-1}\tau_0)^{\frac{1}{n-1}}R_0$. For any $t\in [-T_0-1,-T_0+1]$, $x_0\in \mathcal S_{n-1}^t$, and $\tau\in [t-\widetilde R_0^2,t+\widetilde R_0^2]$, take the parameterization $\tau = t+s \widetilde R_0^2$ for $s \in [-1, 1]$. Then we denote by $\Delta_{\tau,x_0}$ the spherical cap $\mathcal S_{n-1}^\tau\cap B_{\widetilde R_0}(x_0)$. A direct geometric calculation yields that
		\begin{equation*}
			\Delta_{\tau,x_0}=\left\{y\in \mathcal S_{n-1}^{\tau} : \left\langle \frac{y}{|y|},\frac{x_0}{|x_0|}\right\rangle\geq \frac{4(n-1)|t|+\widetilde R_0^2(-2(n-1)s-1)}{4(n-1)|t|\sqrt{1+\frac{s\widetilde R_0^2}{t}}}:=1-\delta\right\}.
		\end{equation*}
		By the Taylor expansion, we infer
		\begin{equation*}
			\delta=\frac{\widetilde R_0^2}{4(n-1)|t|}+\mathcal O\big(\widetilde R_0^4 |t|^{-2}\big).
		\end{equation*}
		Furthermore, it is straightforward to compute
		\begin{equation*}
			\Hau^{n-1}(\Delta_{\tau,x_0})=(n-1)\omega_{n-1}R(\tau)^{n-1}\int_{1-\delta}^1(1-\rho^2)^{\frac{n-3}{2}}\de \rho.
		\end{equation*}
		Combining these three calculations and choosing a sufficiently large $T_0$, we deduce that
		\begin{equation*}
			\Hau^{n-1}(\Delta_{\tau,x_0})\leq \omega_{n-1}\bigg(1+\frac{\tau_0}{6}\bigg) R_0^{n-1}.
		\end{equation*}
	By this estimate and \eqref{eqn:unique Brakke flow}, we obtain
		\begin{equation}\label{eqn:energy estimate in limiting case}
			\mathcal M\big(\overline{Q_{\widetilde R_0}(x_0,t)}\big)\leq 2 \omega_{n-1}\bigg(1+\frac{\tau_0}{2}\bigg)R_0^{n+1}.
		\end{equation}

	Choose a specific sequence $\{\varepsilon_i\}\to 0$ satisfying
		\begin{equation*}
			1-\frac{1}{T_0+1} \geq \frac{\varepsilon_{i+1}^2}{\varepsilon_i^2}\geq \frac{T_0-1}{T_0+1}=1-\frac{2}{T_0+1},
		\end{equation*}
		which implies
		\begin{equation*}
			\varepsilon_{i+1}^{-2}(-T_0+1)\geq \varepsilon_i^{-2}(-T_0-1).
		\end{equation*}
		Let $u_i(x,t)=u(\varepsilon_i^{-1}x,\varepsilon_i^{-2}t)$. By Theorem \ref{thm:Ilmanen theorem}, Corollary \ref{coro:O 1 nbd of sub-level set} and \eqref{eqn:energy estimate in limiting case}, we deduce that there exists an  $i_0$ such that for any $i \geq i_0$, $|b|\leq b_0$, and $(x,t)\in \{x:u_i(x,t)=b\}$ with $t\in [-T_0-1,-T_0+1]$, we have
		\begin{equation}\label{eqn:Brakke regularity}
			\mu_{u_i}(Q_{R_0}(x,t))\leq 2\omega_{n-1}\sigma_0(1+\tau_0)R_0^{n+1}.
		\end{equation}
		This allows us to apply \cite[Theorem 1.1]{Nguyen-Wang1}. As a result, there exists a universal constant $K$ such that for any $t\in [-T_0-1,-T_0+1]$, $|b|\leq b_0$, and $i\geq i_0$, $\{X:u_i(X)=b\}$ is a $C^{2+\theta,1+\frac{\theta}{2}}$ closed embedded hypersurface in spacetime satisfying the uniform Allen--Cahn curvature bound $|\mathcal A_{\{u_i=b\}}|\leq K$. By Theorem \ref{thm:Ilmanen theorem} and Lemma \ref{lemma:small distance + bounded curvature implies graphical}, we obtain the first conclusion.
		
		\textbf{Step 2: Proof of Conclusions (2)-(4).}
		
		By applying the main result in \cite{Nguyen-Wang2}, the first estimate in \eqref{eqn:a-priori estimate of the function f on sphere} follows directly from the $C^{2+\theta,1+\frac{\theta}{2}}$ convergence and rescaling. To obtain the second estimate, fix $t_1$ and define the rescaled function
		\begin{equation}\label{eqn:scaling to unit sphere}
			\widetilde f(y,s)=|t_1|^{-\frac{1}{2}}f(R(|t_1|s)y,|t_1|s).
		\end{equation}
		Fix $s_1,s_2\in [-4,-\frac{1}{4}]$, and let
		\begin{equation*}
			\lambda(y)=\tilde f(y,s_1)-\tilde f(y,s_2).
		\end{equation*}
		By the Gagliardo--Nirenberg interpolation inequality, we obtain
		\begin{equation*}
			|\nabla \lambda(y)|\lesssim \omega(|t_1|^{-1})|s_1-s_2|^{\frac{1}{2}}.
		\end{equation*}
	We also have
		\begin{equation*}
			\big||s_1|^{-\frac{1}{2}}-|s_2|^{-\frac{1}{2}}\big|\lesssim |s_1-s_2|^{\frac{1}{2}}.
		\end{equation*}
		Rescaling back to the original variables,  with the help of the last two estimates, we obtain the second estimate in \eqref{eqn:a-priori estimate of the function f on sphere}. The Allen--Cahn curvature estimate \eqref{eqn:estimate of the A-C curvature} follows by scaling as well, and \eqref{eqn:estimate of error in MCF} follows from the arguments presented in \cite[Section 6]{Nguyen-Wang2}.
	\end{proof}
	We will also need the following corollary. It asserts that
	$\{|u|\leq b\}$ is contained in an $\mathcal{O}(1)$-neighborhood of the
	nodal set $\{u=0\}$, that $u$ is close to the one-dimensional profile
	$\G$ near the nodal set, and that $u$ has a fixed sign on each side of
	the nodal set. The statement and proof are essentially identical to those in \cite[Lemma 2.1]{Wangkelei2019Adv} or \cite{Nguyen-Wang2}*{Theorem 8.1}, so we only sketch them here.
	
	\begin{coro}\label{coro:uniformly bounded Hausdorff distance}
		We have the following three conclusions.
		\begin{enumerate}
			\item For any $b\in (0,1)$, there exist constants $N$ and $T_0$ such that when $t\leq -T_0$,
			\begin{equation*}
				\{x:|u(x,t)|\leq b\}\subset \mathcal B_N(\{x:u(x,t)=0\}).
			\end{equation*}
			\item For any sequence $X_i\in \{u=0\}$ with $t_i\to-\infty$, after passing to a subsequence if necessary, $u_i(x,t):=u(x+x_i,t+t_i)$ converges in $C_{\mathrm{loc}}^{3,2}(\R^n\times\R)$ to the one-dimensional solution $\G$ oriented along the limiting normal direction.
			\item There exists $T_1$ such that when $t\leq -T_1$, $|\nabla u|\geq \frac{G^{\prime}(0)}{2}$ on $\{u=0\}$.
		\end{enumerate}
	\end{coro}
	\begin{proof}
		We prove only the first conclusion; the second and the third are similar. (The reader may also refer to \cite[Lemma 4.3, Theorem 8.1]{Nguyen-Wang2} for the second and the third assertions.)
		
		Suppose the conclusion is false. Then there exist points
		$X_i=(x_i,t_i)$ and a number $b_0\in(0,1)$ such that
		\begin{equation}\label{eqn:assumptions in argument of contradiction}
			t_i\to-\infty,\qquad
			\dist(x_i,\{x:u(x,t_i)=0\})\to\infty,\qquad
			|u(X_i)|\leq b_0.
		\end{equation}
		Set $u_i(X)=u(X+X_i)$. By Lemma \ref{lemma:a priori regularity}, after
		passing to a subsequence, $u_i$ converges locally to an entire solution
		$u_\infty$. Lower semicontinuity and translation invariance give
		\begin{equation}\label{eqn:finite entropy of the limiting function}
			E(u_\infty)\leq\liminf_{i\to\infty}E(u_i)=E(u)<2.
		\end{equation}
	By the last two conditions in
		\eqref{eqn:assumptions in argument of contradiction}, we may assume without loss of generality that
		\begin{equation}\label{eqn:contradiction result}
			u_\infty(x,0)\geq0\quad\text{for every }x,\qquad
			u_\infty(0,0)\leq b_0<1,
		\end{equation}
        as the other cases can be treated similarly. The third conclusion of Proposition \ref{prop:graphical proposition} and
		Remark \ref{rmk:independent of time} imply that
		$u_\infty(x,t)=U(x\cdot\nu,t)$, and
		$E(u_\infty)=\mathscr E(U)$.  Theorem
		\ref{thm:particular case in 1D}, \eqref{eqn:finite entropy of the limiting function},
		and the second inequality in \eqref{eqn:contradiction result} therefore
		force $u_\infty$ to be a heteroclinic profile.  Such a profile changes sign,
		contradicting the first inequality in \eqref{eqn:contradiction result}.
	\end{proof}
	\begin{rmk}\label{rmk:sign of u}
		It follows from the third conclusion and the connectedness of $\mathcal S$
		that one of the following two alternatives holds for all $t\leq -T_1$:
		either
		\begin{equation*}
			\begin{aligned}
				\{x\in\R^n:u(x,t)>0\}
				&=
				\left\{
				\rho\theta:
				\theta\in\mathbb S^{n-1},\
				\rho>R(t)+f(R(t)\theta,t)
				\right\},\\
				\{x\in\R^n:u(x,t)<0\}
				&=
				\left\{
				\rho\theta:
				\theta\in\mathbb S^{n-1},\
				0\leq\rho<R(t)+f(R(t)\theta,t)
				\right\},
			\end{aligned}
		\end{equation*}
		or
		\begin{equation*}
			\begin{aligned}
				\{x\in\R^n:u(x,t)>0\}
				&=
				\left\{
				\rho\theta:
				\theta\in\mathbb S^{n-1},\
				0\leq\rho<R(t)+f(R(t)\theta,t)
				\right\},\\
				\{x\in\R^n:u(x,t)<0\}
				&=
				\left\{
				\rho\theta:
				\theta\in\mathbb S^{n-1},\
				\rho>R(t)+f(R(t)\theta,t)
				\right\}.
			\end{aligned}
		\end{equation*}
		In the remainder of the paper, we consider only the first alternative,
		since the second is analogous.
	\end{rmk}
	For later use, we give the following quantitative Liouville-type result for ancient solutions to a heat-type equation on $\mathbb{S}^{n-1}$.
	\begin{lemma}\label{lemma:Liouville type Lemma}
		For any $\lambda>0$, there exist a sufficiently large $T_0$ and a sufficiently small $\delta_0$ such that the following holds.
		
		Let $T\geq T_0$ and $\delta<\delta_0$. Suppose that in $\mathbb{S}^{n-1}\times[-T,0]$, we have
		\begin{equation}\label{eqn:assumption of the nonlinear term}
			\big|\pd_t f-\Delta_{\mathbb S^{n-1}}f-(n-1)f\big|\leq \delta,
		\end{equation}
		and
		\begin{equation}\label{eqn:assumption of the second order term}
			|f(y,t)|\leq e^{-nt}.
		\end{equation}
		Then there exists a function of the form $L = c_0 e^{(n-1)t} + c_1\cdot y$ such that
		\begin{equation}\label{eqn:improvement of flatness}
			\sup_{\mathbb S^{n-1}\times [-4,0]}|f-L|\leq \lambda.
		\end{equation}
	\end{lemma}
	\begin{proof}
		Suppose instead that there exists $\lambda_0$ such that we can choose sequences $\{T_i\}\to\infty$, $\{\delta_i\}\to 0$ and functions $f_i$ satisfying \eqref{eqn:assumption of the nonlinear term} and \eqref{eqn:assumption of the second order term} with $\delta=\delta_i$, $T=T_i$. But for any $L$ of the form above, we have
		\begin{equation}\label{eqn:contradiction in proving Liouville type Lemma}
			\sup_{\mathbb S^{n-1}\times [-4,0]}|f_i-L|\geq \lambda_0.
		\end{equation}
	
		By \eqref{eqn:assumption of the nonlinear term} and \eqref{eqn:assumption of the second order term}, standard parabolic regularity theory implies that, after passing to a subsequence if necessary, $f_i$ converges locally uniformly to a limiting function $f_{\infty}$ satisfying
		\begin{equation}\label{eqn:limiting function of finfty}
			\pd_t f_{\infty}=\Delta_{\mathbb S^{n-1}}f_{\infty}+(n-1)f_{\infty}\ \text{and }|f_{\infty}|\leq e^{-nt}\ \text{in }\mathbb S^{n-1}\times (-\infty,0].
		\end{equation}
	Expand $f_{\infty}$ in the form
		\begin{equation}\label{eqn:expansion of the limiting function f}
			f_{\infty}(y,t)=\sum_{k=0}^{\infty}\sum_{m=1}^{d(k)}c_{k,m}(t)\phi_{k,m}(y),
		\end{equation}
		where $\phi_{k,m}$ are eigenfunctions of the Laplace-Beltrami operator on $\mathbb S^{n-1}$, satisfying
		\begin{equation*}
			-\Delta_{\mathbb S^{n-1}}\phi_{k,m}=k(n-2+k)\phi_{k,m},\quad \langle\phi_{k_1,m_1},\phi_{k_2,m_2}\rangle_{L^2(\mathbb{S}^{n-1})}=\delta_{k_1,k_2}^{m_1,m_2}.
		\end{equation*}
		Substituting \eqref{eqn:expansion of the limiting function f} into \eqref{eqn:limiting function of finfty} yields
		\begin{equation*}
			c_{k,m}^{\prime}(t)=\big[(n-1)-k(n-2+k)\big]c_{k,m}(t)=:M_kc_{k,m}(t)
		\end{equation*}
		where
		\begin{equation*}
			M_0=(n-1)>0,\quad M_1=0,\quad M_k\leq -n-1\ \text{for }k\geq 2,\quad M_k\to-\infty.
		\end{equation*}
		Hence we infer
		\begin{equation*}
			c_{k,m}(t)=c_{k,m}(0)e^{M_kt}.
		\end{equation*}
		Since $M_k\leq -n-1$ when $k\geq 2$, it follows that $e^{M_kt}$ grows faster than $e^{-nt}$ as $t\to-\infty$. Thus the bound on $|f_{\infty}|$ given in \eqref{eqn:limiting function of finfty} forces $c_{k,m}=0$ for all $k\geq 2$. Because $\phi_0$ (there is only one such eigenfunction for $k=0$) is a constant function, and $\phi_{1,m}$ are just the restriction of linear functions to $\mathbb{S}^{n-1}$, we conclude that
		\begin{equation*}
			f_{\infty}(y,t)=c_0(0)e^{(n-1)t}+c_1(0)\cdot y.
		\end{equation*}
		The local uniform convergence of $f_i$ to $f_{\infty}$ yields a contradiction to \eqref{eqn:contradiction in proving Liouville type Lemma}, and the proof is complete.
	\end{proof}
	\begin{coro}\label{coro:Liouville result}
		For every $\lambda>0$, there exist a sufficiently large $T^{\prime}$ and a sufficiently small $\delta_0$ such that the following statement holds.
		
		Let $T\geq T^{\prime}$ and $\delta<\delta_0$. Suppose that in $\mathbb{S}^{n-1}\times[-T,-1]$, we have
		\begin{equation}
			\big|-2t(n-1)\pd_t f-\Delta_{\mathbb S^{n-1}}f-(n-1)f\big|\leq \delta
		\end{equation}
		and
		\begin{equation}
			|f(y,t)|\leq |t|^{\frac{n}{2(n-1)}}.
		\end{equation}
		Then there exists a function $\mathcal L=a_0|t|^{-\frac{1}{2}}+b_0\cdot y$ such that
		\begin{equation*}
			|f-\mathcal L|\leq \lambda\ \text{in }\mathbb S^{n-1}\times [-e^{8(n-1)},-1].
		\end{equation*}
	\end{coro}
	\begin{proof}
		For any $\lambda$, choose $T_0$ and $\delta_0$ according to Lemma \ref{lemma:Liouville type Lemma}. Let
		\begin{equation*}
			T^{\prime}=e^{2(n-1)T_0},
		\end{equation*}
		and define
		\begin{equation*}
			t=-e^{-2(n-1)s},\quad h(y,s)=f\big(y,-e^{-2(n-1)s}\big).
		\end{equation*}
		A direct calculation shows that $h$ satisfies the assumptions in Lemma \ref{lemma:Liouville type Lemma}. Consequently, we obtain the result by applying Lemma \ref{lemma:Liouville type Lemma} to $h$ and then returning to $f$.
	\end{proof}

We conclude this subsection with the following abstract excess-decay estimate, which will be used in Sections \ref{sec:non-optimal estimate} and \ref{sec:asymptotic expansion}.
	\begin{lemma}\label{lemma:excess decay by blow-down}
	Let $\alpha>0$, $T_0\geq 1$ and $0\leq \kappa<\frac{n}{2(n-1)}$. There exists a constant $C>0$ such that the following holds. For any
	$M_1,M_2>0$, if $\psi\in C^{2,1}(\mathcal S\cap \{t\leq -T_0\})$ satisfies
	\begin{equation}\label{eqn:original estimate on psi and precise estimate on Jacobian operator}
		|\psi|\leq M_1 |t|^{\kappa},\quad |\mathcal J(\psi)|\leq M_2 |t|^{-1-\alpha}\ \text{when }t\leq -T_0,
	\end{equation}
	then 
	\begin{equation*}
		\mathbb E(\psi,t)\leq C M_2|t|^{-\alpha}\ \text{when }t\leq -T_0.
	\end{equation*}
  Recall that $\mathbb E(\psi,t)$ and $\mathcal J(\psi)$ are defined in
Notation \ref{defi:definition of the excess of h} and Notation
\ref{notation:Jacobi operator}, respectively.
\end{lemma}
The proof will be given in Appendix \ref{subsec:proof of the excess decay by blow-down}.

	\subsection{Improvement of the excess decay by iteration}

		Now we give the key excess decay estimate via an iteration argument, which improves the normalized excess bound from $\varepsilon$ to $2^{\alpha-\frac{1}{2}}\varepsilon$ for any $\alpha<\frac{1}{2}$ by adjusting the reference spheres. This is inspired by the arguments in  \cite[Section 3]{floritsimon2026} for the elliptic case. The proof  can be summarized as follows. We first obtain a uniform bound for the graph function and then use rescaling, normalization, and the quantitative Liouville result in Corollary \ref{coro:Liouville result} to approximate it by the modes corresponding to spatial and temporal translations. Absorbing these modes into new translation parameters yields the improved excess bound at all subsequent dyadic scales, while a suitable choice of $C_1$ preserves the parameter bounds. 
 
	\begin{lemma}\label{lemma:main iteration}
		For any $\alpha\in(0,\frac12)$, set $\delta=2^{\alpha-\frac12}$. There are constants $k_0$, $\varepsilon_0$, and $C_1$, depending only on $n$ and $\alpha$, with $k_0$ sufficiently large and $\varepsilon_0$ sufficiently small, such that the following statement holds.
		
		Assume we are given:
		\begin{itemize}
			\item an initial time $-2^{k_1}$ with $k_1\geq k_0$;
			\item an ``excess-decay scale'' $\varepsilon$ satisfying
			\begin{equation}\label{eqn:best approximation}
				2^{(\alpha-\frac{1}{2}) k_1}\leq \varepsilon\leq \varepsilon_0.
			\end{equation}
			\item  translation parameters $(\xi_k,\tau_k)$ for all $k\geq k_1$ satisfying
			\begin{itemize}
				\item preservation of a graph:
				\begin{equation}\label{eqn:Sigma is a new graph}
					\{u=0\}\ \text{is the graph of a function }g_k\ \text{over }\mathcal M^t_{\tau_k,\xi_k}\ \text{when }t\leq -2^{k};
				\end{equation}
				\item excess decay:
				\begin{equation}\label{eqn:excess decay}
					|g_k(\cdot,t)|\leq\mathbb E_{\tau_k,\xi_k}(\{u=0\},-2^k)< \varepsilon \sqrt{2^k},\quad \text{for} \ \ t\in [-2^{k+2},-2^k];
				\end{equation}
				\item bound on the perturbations:
				\begin{equation}\label{eqn:bound of the translation coefficient}
					|\xi_k|\leq C_1\varepsilon \sqrt{2^k},\quad |\tau_k|\leq C_1\varepsilon 2^k.
				\end{equation}
			\end{itemize}
		\end{itemize}
		Then set $k_1^\prime:=k_1+1$ and $\varepsilon^\prime:=\delta\varepsilon$. These choices satisfy $2^{(\alpha-\frac12)k_1^\prime}\leq\varepsilon^\prime<\varepsilon_0$. Moreover, there exist new translation parameters $(\bar\xi_k,\bar\tau_k)$ for all $k\geq k_1^\prime$ such that:
		\begin{itemize}
			\item preservation of a graph:
			\begin{equation}\label{eqn:Sigma is a new graph 2 in the set sense}
				\{u=0\}\ \text{is a graph of a function }\bar g_k\ \text{over }\mathcal M^t_{\bar \tau_k,\bar \xi_k}\ \text{when }t\leq -2^{k};
			\end{equation}
			\item improvement of the excess decay:
			\begin{equation}\label{eqn:excess decay 2 in the set sense}
				|\bar g_k(\cdot,t)|\leq \mathbb E_{\bar \tau_k,\bar \xi_k}(\{u=0\},-2^k)< \varepsilon^\prime \sqrt{2^k},\quad\text{for} \ \  t\in [-2^{k+2},-2^k];
			\end{equation}
			\item bound on the perturbations:
			\begin{equation}\label{eqn:bound of the translation coefficient 2 in the set sense}
				|\bar \xi_k|\leq C_1\varepsilon^\prime \sqrt{2^k},\quad |\bar \tau_k|\leq C_1\varepsilon^\prime 2^k.
			\end{equation}
		\end{itemize}
	\end{lemma}
	
	\begin{proof}
		For simplicity, throughout the proof we use $\Sigma_u^t$ and
		$\Sigma_{u_\varepsilon}^t$ to denote the nodal sets
		$\{x:u(x,t)=0\}$ and $\{x:u_\varepsilon(x,t)=0\}$, respectively.
		
		\textbf{Step 1: Global estimate of $g_{k_1}$.}
		
		We begin by choosing $\varepsilon_0$ sufficiently small such that
		\begin{equation}\label{eqn:first choice of varepsilon 1}
			\varepsilon_0C_1^2 \leq \frac{\eta_0}{8},
		\end{equation}
		where $\eta_0$ is the constant given in Lemma \ref{lemma:graphically-lemma}. In addition, we write
		\begin{equation*}
			\mathcal M_{k}^t = \mathcal M_{\tau_k,\xi_k}^t
		\end{equation*}
		for simplicity. Then for any $t \in [-2^{k+2}, -2^{k+1}]$, \eqref{eqn:excess decay} and the triangle inequality imply that
		\begin{equation*}
			\dist_{\Hau}(\mathcal M_{k+1}^t, \mathcal M_k^t) \leq \mathbb E_{\tau_{k+1},\xi_{k+1}}(\Sigma_u^t,-2^{k+1}) + \mathbb E_{\tau_k,\xi_k}(\Sigma_u^t,-2^k) \leq 2\varepsilon \sqrt{2^{k+1}}.
		\end{equation*}
		Furthermore, using \eqref{eqn:first choice of varepsilon 1} and the last estimate, we see for any $t\leq -2^{k+1}$,
		\begin{equation*}
			\dist_{\Hau}(\mathcal M_{k+1}^t, \mathcal M_k^t) \lesssim \varepsilon \sqrt{2^{k+1}}.
		\end{equation*}
		Summing this up and applying the triangle inequality again, we deduce from \eqref{eqn:Sigma is a new graph} that there exists a constant $C_2 = C_2(n)$ such that
		\begin{equation}\label{eqn:sup bound of gk}
			|g_{k_1}(y,t)| \leq C_2 \varepsilon |t|^{1/2} \quad \text{for all } t \leq -2^{k_1}.
		\end{equation}
		Increase $k_0$ and decrease $\varepsilon_0$ if necessary so that 
		\begin{equation}\label{eqn:first choice of varepsilon}
			\varepsilon_0 C_1  \leq \frac{\eta_0}{16}, \quad  \varepsilon_0 C_2  \leq \frac{\eta_0}{16},\quad  \omega(2^{-k_0})\leq \frac{\eta_0}{16}
		\end{equation}
		Using \eqref{eqn:a-priori estimate of the function f on sphere}, Lemma \ref{lemma:graphically-lemma} and \eqref{eqn:bound of the translation coefficient}, we conclude that there exists a universal constant $C_3$ such that
		\begin{equation}\label{eqn:second order derivative estimate of gk}
			|t|^{-\frac{1}{2}}|\nabla_{\mathcal  S_{n-1}^t}g_{k_1}(y,t)| + |\nabla^2_{\mathcal S_{n-1}^t}g_{k_1}(y,t)| + |\pd_t g_{k_1}(y,t)| \leq C_3 \big[\omega(2^{-k_0})+C_1\varepsilon_0\big]|t|^{-1/2}.
		\end{equation}
		
		\textbf{Step 2: Translation and Rescaling.}
		
		Let $\lambda = 2^{-\frac{k_1}{2}}$ be the scaling factor. Set
		\begin{equation*}
			\begin{dcases}
				\widetilde{\Sigma}^t = \lambda (\Sigma_{u}^{\lambda^{-2}t}- \xi_{k_1}), \\
				\widetilde{\mathcal{M}}^t = \partial B_{\widetilde{R}(t)} \quad \text{with} \quad \widetilde{R}(t) = \sqrt{-2(n-1)(t+\lambda^2 \tau_{k_1})}, \\
				\widetilde{g}(y,t) = \lambda g_{k_1}\bigg(\lambda^{-1}\frac{R(t)}{\tilde R(t)}y, \lambda^{-2}t\bigg).
			\end{dcases}
		\end{equation*}
		Then we see $\widetilde{\Sigma}^t$ is the graph of the function $\widetilde{g}$ over $\widetilde{\mathcal{M}}^t$. By the estimate \eqref{eqn:estimate of error in MCF} and rescaling, we also deduce that
		\begin{equation}\label{eqn:bound of the mean curvature term after rescaling}
			\|\dot{X} - H_{\widetilde{\Sigma}^s}\|_{C^{0}(\{s\leq t\})} \leq C_0 2^{-\frac{k_1}{2}}|t|^{-1}.
		\end{equation}
		In addition, by \eqref{eqn:sup bound of gk} and \eqref{eqn:second order derivative estimate of gk}, we infer
		\begin{equation}\label{eqn:bound of the new function after rescaling}
			\begin{cases}
				|\widetilde{g}(y,t)| \leq C_2 \varepsilon |t|^{\frac{1}{2}}, \\[1ex]
				|t|^{-\frac{1}{2}}|\nabla_{\widetilde{\mathcal{M}}^t}\widetilde{g}(y,t)| + |\nabla^2_{\widetilde{\mathcal{M}}^t}\widetilde{g}(y,t)| + |\partial_t \widetilde{g}(y,t)| \leq C_3 \big[\omega(2^{-k_0})+C_1\varepsilon_0\big]|t|^{-\frac{1}{2}}.
			\end{cases}
		\end{equation}
		\textbf{Step 3: Linearization.}
		
		Increase $k_0$ and decrease $\varepsilon_0$ if necessary so that
		\begin{equation*}
			(C_1C_3+C_2+C_3)[\omega(2^{-k_0})+\varepsilon_0]\leq \frac{1}{100}.
		\end{equation*}
	In view of \eqref{eqn:bound of the mean curvature term after rescaling} and \eqref{eqn:bound of the new function after rescaling}, Lemma \ref{lemma:calculation of the MCF equation} implies that $\widetilde g$ is a solution to
		\begin{equation}\label{eqn:origin version equation of tilde g}
			\pd_t \widetilde g-\Delta_{\widetilde {\mathcal M}^t}\widetilde g-|A_{\widetilde{\mathcal M}^t}|^2\widetilde g=\mathcal L_1   \quad \text{in}~ \{t\leq -1\},
		\end{equation}
		where the error term $\mathcal L_1$ satisfies
		\begin{equation}\label{eqn:estimate on L1}
			|\mathcal L_1 | \lesssim  | H_{\widetilde \Sigma^t} - \dot{X} | +\bigg|\frac{|\widetilde g|^2}{\widetilde  R^3(t)} +\frac{|\nabla_{\widetilde{\mathcal M}^t}\widetilde g|^2}{\widetilde R(t)}+\frac{|\widetilde g||\Delta_{\widetilde {\mathcal M}^t}\widetilde g|}{\widetilde R(t)}+|\pd_t \widetilde g||\nabla_{\widetilde{\mathcal M}^t}\widetilde g|^2\bigg|.
		\end{equation}
	
		Then we define
		\begin{equation*}
			\hat g(y,t)=\widetilde g(\widetilde R(t)y,t).
		\end{equation*}
		Note that \eqref{eqn:bound of the translation coefficient} yields
		\begin{equation*}
			\left | \bigg(\frac{R(t)}{\widetilde R(t)}\bigg)^2-1\right|\lesssim_{C_1} \varepsilon |t|^{-1}.
		\end{equation*}
		Moreover, by the Gagliardo--Nirenberg interpolation inequality,
		we see that, for any $t$,
		\begin{equation*}
			\|\nabla_{\mathbb S^{n-1}}\hat g(\cdot,t)\|_{C^0(\mathbb{S}^{n-1})}^2 \lesssim \|\hat g(\cdot,t)\|_{C^0(\mathbb{S}^{n-1})}^2+\|\hat g(\cdot,t)\|_{C^0(\mathbb{S}^{n-1})}\|\nabla^2_{\mathbb S^{n-1}}\hat g(\cdot,t)\|_{C^0(\mathbb{S}^{n-1})}.
		\end{equation*}
		Combining these two estimates with \eqref{eqn:bound of the new function after rescaling} -- \eqref{eqn:estimate on L1}, we deduce that $\hat g$ satisfies
		\begin{equation}\label{eqn:function of tilde g}
			-2t(n-1)\pd_t \hat g-\Delta_{\mathbb S^{n-1}}\hat g-(n-1)\hat g=\mathcal L_2,
		\end{equation}
		and there exists a constant $C_5(n,C_1)$ such that for any $t<-1$,
		\begin{equation*}
			\begin{aligned}
				\|\mathcal L_2(t)\|_{C^0(\mathbb{S}^{n-1})}&\leq C_5\bigg[\varepsilon |t|^{-1}\big(\|\hat g(\cdot,t)\|_{C^0(\mathbb{S}^{n-1})}+\|\nabla^2_{\mathbb S^{n-1}}\hat g(\cdot,t)\|_{C^0(\mathbb{S}^{n-1})}\big)+|t|\|\dot{X}-H_{\widetilde \Sigma^t}\|_{C^0(\mathbb{S}^{n-1})}\\
				&\qquad +|t|^{-1/2}\big(\|\hat g(\cdot,t)\|_{C^0(\mathbb{S}^{n-1})}^2+\|\hat g(\cdot,t)\|_{C^0(\mathbb{S}^{n-1})}\|\nabla^2_{\mathbb S^{n-1}}\hat g(\cdot,t)\|_{C^0(\mathbb{S}^{n-1})}\big)\bigg].
			\end{aligned}
		\end{equation*}
		Substituting \eqref{eqn:bound of the mean curvature term after rescaling} and \eqref{eqn:bound of the new function after rescaling} into the last inequality, we can find a constant $C_6=C_6(n,C_1)$ such that for any $t<-1$,
		\begin{equation*}
			\|\mathcal L_2(t)\|_{C^0(\mathbb{S}^{n-1})}\leq C_6\bigg(2^{-\frac{k_1}{2}}+|t|^{\frac{1}{2}}\varepsilon^2+|t|^{\frac{1}{2}}\varepsilon\omega(2^{-k_0})+|t|^{\frac{1}{2}}\varepsilon \varepsilon_0\bigg).
		\end{equation*}

		Finally, define $h=(C_2\varepsilon)^{-1}\hat g$. Applying \eqref{eqn:best approximation} and \eqref{eqn:function of tilde g}, together with the estimate above, we obtain
		\begin{equation*}
			-2t(n-1)\pd_t h-\Delta_{\mathbb S^{n-1}} h-(n-1) h=\mathcal L_3,\quad  \|h(\cdot,t)\|_{C^0}\leq |t|^{\frac{1}{2}},
		\end{equation*}
		where the nonlinear term satisfies
		\begin{equation}\label{eqn:smallness of nonlinear term}
			\|\mathcal L_3\|_{C^0(\mathbb{S}^{n-1})}\leq \frac{C_6}{C_2}\bigg[2^{-\alpha k_0}+|t|^{\frac{1}{2}}\varepsilon_0+|t|^{\frac{1}{2}}\omega(2^{-k_0})\bigg].
		\end{equation}
		
		\textbf{Step 4: Applying Corollary  \ref{coro:Liouville result}.}
		
		We first choose $\lambda_0 > 0$ sufficiently small so that $C_2\lambda_0 \leq \frac{\delta}{4}$. Then we choose $T_0$ and $\delta_0$ according to Corollary \ref{coro:Liouville result} for this $\lambda_0$. Finally, we decrease $\varepsilon_0$ and increase $k_0$ if necessary to ensure that
		\begin{equation*}
			\frac{C_6}{C_2}2^{-\alpha k_0}< \frac{\delta_0}{4},\quad \frac{C_6}{C_2}\varepsilon_0 T_0^{\frac{1}{2}}<\frac{\delta_0}{4},\quad \frac{C_6}{C_2}T_0^{\frac{1}{2}}\omega(2^{-k_0})<\frac{\delta_0}{4}.
		\end{equation*}
		Substituting these bounds into \eqref{eqn:smallness of nonlinear term}, we deduce that when $t \in [-T_0, -1]$,
		\begin{equation*}
			|\mathcal L_3|\leq \delta_0.
		\end{equation*}
		Consequently, all the hypotheses in Corollary \ref{coro:Liouville result} are satisfied for the function $h$. Thus there exist a constant $\widetilde a_{k_1+1}$ and a vector $\widetilde b_{k_1+1}$ such that
		\begin{equation}\label{eqn:refined estimate for tilde h}
			| h(y,t)-\widetilde a_{k_1+1}|t|^{-\frac{1}{2}}-\widetilde b_{k_1+1}\cdot y|\leq \lambda_0 \quad \text{in }\mathbb S^{n-1}\times [-e^{8(n-1)},-1].
		\end{equation}
		
		\textbf{Step 5: Establishing \eqref{eqn:Sigma is a new graph 2 in the set sense}--\eqref{eqn:bound of the translation coefficient 2 in the set sense}.}
		
		Scaling back to $g_{k_1}$, \eqref{eqn:refined estimate for tilde h} implies there exist $\hat a_{k_1+1}$ and $\hat b_{k_1+1}$ such that
		\begin{equation}\label{eqn:return to the refined estimate of g}
			\bigg|g_{k_1}(y,t)-\hat a_{k_1+1}|t|^{-1/2}-\hat b_{k_1+1}\cdot \frac{y}{|y|}\bigg|\leq \frac{\delta \varepsilon }{4}\sqrt{2^{k_1}}\quad \text{on }\{(y,t)\in \mathcal S: t\in  [-e^{8(n-1)}2^{k_1},-2^{k_1}]\}.
		\end{equation}
		We then estimate $\hat a_{k_1+1}$ and $\hat b_{k_1+1}$ as follows.

		First, by choosing $y_0\in \mathbb S^{n-1}$ orthogonal to $\hat b_{k_1+1}$ and combining \eqref{eqn:sup bound of gk} with \eqref{eqn:return to the refined estimate of g}, we obtain
		\begin{equation}\label{eqn:bound of bar a(k+1)}
			|\hat a_{k_1+1}|\leq \varepsilon \bigg(C_2+\frac{\delta}{4}\bigg)2^{k_1}.
		\end{equation}
		Next, choosing $y_1\in \mathbb S^{n-1}$ parallel to $\hat b_{k_1+1}$, we deduce from \eqref{eqn:sup bound of gk}, \eqref{eqn:return to the refined estimate of g} and \eqref{eqn:bound of bar a(k+1)} that
		\begin{equation}\label{eqn:bound of bar b(k+1)}
			|\hat b_{k_1+1}|\leq 2\varepsilon \bigg(C_2+\frac{\delta}{4}\bigg)\sqrt{2^{k_1}}.
		\end{equation}

		We now introduce
		\begin{equation}\label{eqn:new translation coefficient}
			\hat \tau_{k_1+1}=\tau_{k_1}-\frac{2}{\sqrt{2(n-1)}}\hat a_{k_1+1},\quad \hat \xi_{k_1+1}=\hat b_{k_1+1},\quad \widehat {\mathcal M}_{k_1+1}^t=\mathcal M_{\hat \tau_{k_1+1},\hat \xi_{k_1+1}}^t.
		\end{equation}
		By decreasing $\varepsilon_0$ if necessary to ensure
		\begin{equation*}
			2\sqrt{n-1}\varepsilon_0 (\delta+C_2)\leq \frac{\eta_0}{8},
		\end{equation*}
		and utilizing \eqref{eqn:bound of the translation coefficient}, \eqref{eqn:first choice of varepsilon}, \eqref{eqn:bound of bar a(k+1)} and \eqref{eqn:bound of bar b(k+1)}, we find
		\begin{equation*}
			|\hat \tau_{k_1+1}|\leq \frac{\eta_0}{4}2^{k_1},\quad |\hat \xi_{k_1+1}|\leq \frac{\eta_0}{4}\sqrt{2^{k_1}}.
		\end{equation*}
		Consequently, Lemma \ref{lemma:graphically-lemma} implies that for $t\leq -2^{k_1}$, $\Sigma_{u}^t-\{\xi_{k_1}\}$ can be represented as the graph of a function $\bar g_{k_1+1}$ over $\widehat {\mathcal M}_{k_1+1}^t$. Moreover, applying Lemma \ref{lem:g-f-comparison} together with \eqref{eqn:bound of the translation coefficient} and
		\eqref{eqn:return to the refined estimate of g}--\eqref{eqn:bound of bar b(k+1)}, there exists a universal constant $C_7$ such that
		\begin{equation*}
			\begin{aligned}
				|\bar g_{k_1+1}|&\leq \frac{\varepsilon\delta}{4}\sqrt{2^{k_1}}+\mathcal O\bigg(|\hat \tau_{k_1+1}|^2 |t|^{-3/2}+|\hat b_{k_1+1}|^2 |t|^{-1/2}+|\tau_{k_1}|^2|t|^{-3/2}\bigg)\\
				&\leq \frac{\varepsilon\delta}{4}\sqrt{2^{k_1}}+\varepsilon \sqrt{2^{k_1}}\bigg[C_7\bigg(C_2+\frac{\delta}{4}\bigg)^2\varepsilon+C_7 C_1^2\varepsilon\bigg].
			\end{aligned}
		\end{equation*}
		We decrease $\varepsilon_0$ further so that
		\begin{equation*}
			C_7\bigg[(C_2+1)^2+C_1^2\bigg]\varepsilon_0\leq \frac{\delta}{4}.
		\end{equation*}
		We thus conclude
		\begin{equation*}
			|\bar g_{k_1+1}|\leq \frac{\varepsilon\delta}{2}\sqrt{2^{k_1}}\quad \text{on }\{(y,t)\in \mathcal S: t\in  [-e^{8(n-1)}2^{k_1},-2^{k_1}]\}.
		\end{equation*}
		Finally, let
		\begin{equation*}
			\overline{\mathcal M}_{k_1+1}^t=\xi_{k_1}+\widehat {\mathcal M}_{k_1+1}^t.
		\end{equation*}
		The previous argument shows that for $t\leq -2^{k_1}$, $\Sigma_{u}^t$ is the graph of $\bar g_{k_1+1}$ over $\overline{\mathcal M}_{k_1+1}^t$, satisfying
		\begin{equation*}
			|\bar g_{k_1+1}|\leq \frac{\varepsilon\delta}{2}\sqrt{2^{k_1}}\quad \text{on }\{(y,t)\in \mathcal S: t\in  [-e^{8(n-1)}2^{k_1},-2^{k_1}]\}.
		\end{equation*}
		This establishes \eqref{eqn:excess decay 2 in the set sense}.

		To obtain the remaining conclusions, we set
		\begin{equation*}
			\bar \xi_{k_1+1}=\xi_{k_1}+\hat \xi_{k_1+1},\quad \bar \tau_{k_1+1}=\hat \tau_{k_1+1}.
		\end{equation*}
		Then \eqref{eqn:bound of the translation coefficient} and \eqref{eqn:bound of bar b(k+1)} yield
		\begin{equation*}
			\begin{aligned}
				|\bar \xi_{k_1+1}|&\leq |\hat\xi_{k_1+1}|+|\xi_{k_1}|\\
				&\leq 2\varepsilon \bigg(C_2+\frac{\delta}{4}\bigg)\sqrt{2^{k_1}} + C_1\varepsilon \sqrt{2^{k_1}}\\
				&=\bigg[2^{-\alpha}C_1+2^{1-\alpha}\bigg(C_2+\frac{\delta}{4}\bigg)\bigg]\varepsilon^\prime\sqrt{2^{k_1+1}}.
			\end{aligned}
		\end{equation*}
		Similarly, utilizing the definition of $\hat \tau_{k_1+1}$ from \eqref{eqn:new translation coefficient} along with \eqref{eqn:bound of the translation coefficient} and \eqref{eqn:bound of bar a(k+1)}, we obtain
		\begin{equation*}
			\begin{aligned}
				|\bar \tau_{k_1+1}|&\leq \varepsilon\frac{2}{\sqrt{2(n-1)}}\bigg(C_2+\frac{\delta}{4}\bigg)2^{k_1}+\varepsilon C_12^{k_1}\\
				&=\bigg[2^{-\alpha-\frac{1}{2}}{C_1}+\frac{2^{-\alpha+\frac{1}{2}}}{\sqrt{2(n-1)}}\bigg(C_2+\frac{\delta}{4}\bigg)\bigg]\varepsilon^\prime 2^{k_1+1}.
			\end{aligned}
		\end{equation*}
		We now specify the constant $C_1$ as
		\begin{equation*}
			C_1=\max\left\{\frac{2^{1-\alpha}}{1-2^{-\alpha}}\bigg(C_2+\frac{\delta}{4}\bigg),\frac{2^{-\alpha+\frac{1}{2}}}{\sqrt{2(n-1)}(1-2^{-\alpha-\frac{1}{2}})}\bigg(C_2+\frac{\delta}{4}\bigg)\right\}.
		\end{equation*}
		Since $C_2$ is independent of $C_1$, this choice is well-defined. Therefore, we conclude that
		\begin{equation*}
			|\bar \xi_{k_1+1}|\leq C_1\varepsilon^\prime\sqrt{2^{k_1+1}},\quad |\bar \tau_{k_1+1}|\leq C_1\varepsilon^\prime2^{k_1+1}.
		\end{equation*}
		This establishes both \eqref{eqn:Sigma is a new graph 2 in the set sense} and \eqref{eqn:bound of the translation coefficient 2 in the set sense}.
		
		\textbf{Step 6: Iterating the argument.}
		
		Take any $k_1^{\prime}\geq k_1+1$. The assumptions give
		\begin{itemize}
			\item $k_1^{\prime}>k_1\geq k_0$;
			\item $2^{(\alpha-\frac{1}{2})k_1^{\prime}}<2^{(\alpha-\frac{1}{2})k_1}\leq \varepsilon\leq \varepsilon_0$;
			\item when $k\geq k_1^{\prime}$, there exist $\xi_k$ and $\tau_k$ satisfying
			$\mathbb{E}_{\tau_k,\xi_k}(\Sigma_{u}^t,-2^k)\leq \varepsilon \sqrt{2^k}$,
			with the bounds $|\xi_k|\leq C_1 \varepsilon \sqrt{2^k}$ and $|\tau_k|\leq C_1 \varepsilon 2^k$.
		\end{itemize}
		Thus we can repeat the argument from Step $1$ to Step $5$, just with $k_1^{\prime}$ in place of $k_1$. Accordingly, there exist $\bar \xi_{k_1^{\prime}+1}$ and $\bar \tau_{k_1^{\prime}+1}$ such that \eqref{eqn:Sigma is a new graph 2 in the set sense}--\eqref{eqn:bound of the translation coefficient 2 in the set sense} hold. Since $k_1^{\prime}$ is arbitrary, we finish the proof.
	\end{proof}
	We can now prove Proposition \ref{prop:Excess decay}.
	\begin{proof}[Proof of Proposition \ref{prop:Excess decay}]
    Let us prove these three conclusions respectively.

    {\bf Proof of conclusion (1).}

	The first conclusion follows directly from Proposition \ref{prop:graphical proposition}.

    {\bf Proof of conclusion (2).}
    
For any $\alpha\in (0,\frac{1}{2})$, choose $\varepsilon_0$ and $k_0$ according to Lemma \ref{lemma:main iteration} for this $\alpha$. By enlarging $k_0$ if necessary, we see from \eqref{eqn:a-priori estimate of the function f on sphere} that
		\begin{equation*}
			\omega(2^{-k_0}) \leq \frac{\varepsilon_0}{2}, \quad 2^{(\alpha-\frac{1}{2})k_0} \leq \frac{\varepsilon_0}{2}.
		\end{equation*}
		In addition, since $f$ is a function over $\mathcal S_{n-1}^t$, we can choose the initial parameters to be $\xi_k=\tau_k=0$. These facts show that the hypotheses in Lemma \ref{lemma:main iteration} are satisfied. Thus we can iterate the result of Lemma \ref{lemma:main iteration} to deduce that for any integer $\ell \geq 0$, there exist parameters $\tau_{k_0+\ell}$ and $\xi_{k_0+\ell}$ such that
		\begin{equation*}
			\mathbb{E}_{\tau_{k_0+\ell}, \xi_{k_0+\ell}}(\Sigma_u^t, -2^{k_0+\ell}) \leq \delta^\ell \varepsilon_0 \sqrt{2^{k_0+\ell}}.
		\end{equation*}
		Consequently, summing these estimates across all scales via the triangle inequality yields a constant $C(n, \alpha)$ such that for all $t \leq -2^{k_0}$,
		\begin{equation*}
			|f| \leq C|t|^{\alpha}.
		\end{equation*}

{\bf Proof of conclusion (3).}

Applying the Gagliardo--Nirenberg interpolation inequality again, we deduce
\begin{equation*}
    \begin{aligned}
        \frac{1}{R(t)} \|\nabla_{\mathcal {S}_{n-1}^t} f(\cdot,t)\|_{C^0}^2 +
			  \|\partial_t f(\cdot,t)\|_{C^0} \|\nabla_{\mathcal{S}_{n-1}^t} f(\cdot,t)\|_{C^0}^2 \lesssim \frac{\|f(\cdot,t)\|_{C^0}}{R(t)^3}+\frac{\|f(\cdot,t)\|_{C^0}\|\nabla^2 f(\cdot,t)\|_{C^0}}{R(t)}.
    \end{aligned}
\end{equation*}
Substituting this estimate and
\eqref{eqn:estimate of error in MCF} into
\eqref{eqn:Holder norm of the L in MCF}, we obtain an estimate of the
form
\begin{equation}\label{eqn:trun 1 order to 0 and 2 order}
			|\pd_t f-\Delta_{\mathcal S_{n-1}^t} f-|A_{\mathcal S_{n-1}^t}|^2 f|\lesssim |t|^{-1}+\frac{\|f(\cdot,t)\|_{C^0}}{R(t)^3}+\frac{\|f(\cdot,t)\|_{C^0}\|\nabla^2 f(\cdot,t)\|_{C^0}}{R(t)}.
		\end{equation}
       Using \eqref{eqn:a-priori estimate of the function f on sphere}, we then
obtain the following nonoptimal bound for the error term
		\begin{equation*}
			|\pd_t f-\Delta_{\mathcal S_{n-1}^t} f-|A_{\mathcal S_{n-1}^t}|^2 f|\lesssim |t|^{\alpha-1}.
		\end{equation*}
		Therefore, standard parabolic estimates yield the gradient bound
		\begin{equation*}
			|\nabla_{\mathcal{S}_{n-1}^t} f| = \mathcal{O}(|t|^{\alpha-\frac{1}{2}}).
		\end{equation*}
		The remaining estimates follow directly from Proposition \ref{prop:graphical proposition}. 
	\end{proof}
	
	\section{Reverse reduction and some non-optimal estimates}\label{sec:non-optimal estimate}

	The aim of this section is to improve the rough asymptotics estimates initiated in the previous section, by applying the reverse Lyapunov-Schmidt reduction method.  
	
	The application of the reverse reduction method is similar to those in \cite[Section 4, Section 6]{Wangkelei2019Adv}. Roughly speaking, we will decompose $u$ as
	\begin{equation*}
		u=\bar \G(z-h)+\phi.
	\end{equation*}
	Here $\bar \G$ is the truncation of the one-dimensional solution $\G$, $z$ is the signed distance to $\mathcal S_{n-1}^t$, $h$ is a small perturbation, and $\phi$ is the error function. The perturbation $h$ (also called the modulation parameter) is introduced so that $\phi$ is orthogonal to the kernel space at $\bar\G(z-h)$. This orthogonal condition is crucial for the reverse Lyapunov--Schmidt reduction, because it ensures that the error equation satisfied by $\phi$ almost decouples into two equations, one in the subspace orthogonal to the kernel and the other in the kernel. Then we get  $C^{2+\theta,1+\frac{\theta}{2}}$ estimates for $h$ and $\phi$ simultaneously. These estimates are not optimal due to non-optimal estimates on $\nabla h$, and we will improve them further in the next section.
	
	\subsection{Fermi coordinates}
	We first recall the definition of Fermi coordinates. The reader may refer to \cite[Section 3]{Wangkelei2019Adv} for the details and general case.
	
	In this paper, we use only Fermi coordinates with respect to $\mathcal S_{n-1}^t$. Because this is just a sphere, for any $x\neq0$, we can represent $X=(x,t)$ uniquely as
	\begin{equation*}
		X=\bigg(y+z \frac{y}{|y|},t\bigg),
	\end{equation*}
	where $z=|x|-R(t)$ is the signed distance to $\mathcal S_{n-1}^t$ and $y=R(t)|x|^{-1}x:=\pi_{\mathcal S_{n-1}^t}(x)$ is the nearest-point projection of $x$ onto $\mathcal S_{n-1}^t$. Then  we denote
	\begin{equation*}
		X=(x,t)=(y,z,t),
	\end{equation*}
	which gives the Fermi coordinates with respect to $\mathcal S_{n-1}^t$.
	
	We also denote the hypersurface parallel to $\mathcal S_{n-1}^t$ at distance $z$ by
	$\Gamma_{z}^t$, which is just $\pd B_{R(t)+z}$. We adopt the following notation:
	\begin{itemize}
		\item the $k$-th order covariant derivative along $\Gamma_{z}^t$ is denoted by $\nabla^k_{z,t}$;
		\item the mean curvature of $\Gamma_z^t$ is denoted by
		\begin{equation*}
			\ H(y,z,t)        =\frac{n-1}{R(t)+z};
		\end{equation*}
		\item the second fundamental
		form of \(\Gamma_z^t\) is denoted by \(A(y,z,t)\).
	\end{itemize}
	The following geometric expansions are clear by the explicit form of $\mathcal S_{n-1}^t$:
	\begin{equation}\label{eqn:basic calculation 1}
		\left\{	\begin{aligned}
			&\pd_t z- H(y,0,t)=0,\\
			& H(y,z,t)- H(y,0,t)=-\frac{n-1}{R(t)^2}z+\frac{n-1}{R(t)^3}z^2-\frac{n-1}{R(t)^4}z^3+\mathcal O(|z|^4|t|^{-\frac{5}{2}}).
		\end{aligned}\right.
	\end{equation}
	For any $\varphi\in C^k(\mathcal S_{n-1}^t)$, a direct calculation using the spherical structure shows that
	\begin{equation}\label{eqn:basic calculation 2}
		\begin{dcases}
			\nabla_{z,t}^k\varphi=\nabla_{0,t}^k\varphi+\nabla_{z,t}^k\varphi\bigg[1-\bigg(1+\frac{z}{R(t)}\bigg)^k\bigg],\\
			|\nabla_{z,t}\varphi|^2-|\nabla_{0,t}\varphi|^2=-\frac{2z}{R(t)}|\nabla_{0,t}\varphi|^2+\mathcal O(z^2|t|^{-1})|\nabla_{0,t}\varphi|^2,\\
			\Delta_{z,t}\varphi-\Delta_{0,t}\varphi=-\frac{2z}{R(t)}\Delta_{0,t}\varphi+\mathcal O(z^2|t|^{-1})\Delta_{0,t}\varphi.
		\end{dcases}
	\end{equation}

	\subsection{Orthogonal decomposition along the shrinking sphere}
	The main purpose of this subsection is to define an orthogonal decomposition, which is the content of Lemma \ref{lemma:best approximation in polar coordinates}.
	
	\subsubsection{One-dimensional cut-off solution}
	
	First, recall that the cutoff of the one dimensional profile defined in \eqref{eqn:first appearance of the truncation function} is
	\begin{equation}\label{eqn:definition of the truncation function}
		\overline{\G}(x,t)=\zeta\bigg(\frac{x}{4\log |t|}\bigg)\G(x)+\bigg[1-\zeta\bigg(\frac{x}{4\log|t|}\bigg)\bigg]\text{sign}(x),
	\end{equation}
	where $\zeta\in C_0^{\infty}(-2,2)$ and $\zeta\equiv 1$ in $[-1,1]$. 
	
	By the exponential decay of $\G$ at infinity (see \eqref{eqn:rate of g}) and a direct calculation, we deduce that the error between $\bar \G$ and $\G$ is sufficiently small. More precisely, we have
	\begin{equation}\label{eqn:error of bar G to G}
		\begin{dcases}
			|\bar \G(x,t)-\G(x)|=\bigg[1-\zeta\bigg(\frac{x}{4\log|t|}\bigg)\bigg]|\G(x)-\operatorname*{sign}(x)|\lesssim |t|^{-4},\\
			\bar \G^{\prime\prime}=W^{\prime}(\bar \G)+\bar \xi\, \quad \text{where }\spt \bar \xi\subset \{4\log |t|\leq |x|\leq 8\log |t|\},\quad \|\bar \xi\|_{C^{3,2}(\{s\leq t\})}\lesssim |t|^{-4},\\
			| \pd_t \bar\G^{(k)}|\lesssim |t|^{-4},\\
			\int_{-\infty}^{\infty}\bar \G^{\prime}(x,t)^2\de x =\sigma_0+\mathcal R,\quad \|\mathcal R\|_{C^{3}(\{s\leq t\})}=\mathcal O(|t|^{-4}).
		\end{dcases}
	\end{equation}
	
	We will adopt the notations
	\begin{equation}\label{eqn:notations for simplicity}
		\bar {\mathbb G}^{(k)}(x,t),\quad \pd_t \bar{\mathbb G}(x,t)
	\end{equation}
	to denote the $k$-th derivative with respect to $x$ and the derivative with respect to $t$ of $\bar{\mathbb G}$, respectively.     
	For any function $h\in C(\mathcal S)$, for simplicity, denote
	\begin{equation*}
		\bar\G(y,z,t;h)=\bar\G(z-h(y,t),t)
	\end{equation*}
	and
	\begin{equation*}
		\bar\G^{(k)}(y,z,t;h)=\bar\G^{(k)}(z-h(y,t),t),\quad \pd_t \bar\G(y,z,t;h)=\pd_t\bar\G(z-h(y,t),t).
	\end{equation*}

	\subsubsection{Nguyen--Wang estimate} The main result from \cite{Nguyen-Wang2} can be applied in our setting.
	It implies that there exists a sufficiently large $T$ such that, for $t\leq-T$, in Fermi coordinates with respect to $\{u=0\}:=\Sigma$, there exist functions $h_{\Sigma}(y,t)$ and $\phi_{\Sigma}(y,z,t)$ such that
	\begin{equation*}
		\begin{aligned}
			u(x,t)=u(y,z,t)=\bar \G(z-h_{\Sigma}(y,t),t)+\phi_{\Sigma}(y,z,t).
		\end{aligned}
	\end{equation*}
	Moreover, they satisfy the $C^{2+\theta,1+\frac{\theta}{2}}$ estimate
	\begin{equation}\label{eqn:estimate of the function along the nodal set}
		\|h_{\Sigma}\|_{C^{2+\theta,1+\theta/2}(\{s\leq t\})}+\|\phi_{\Sigma}\|_{C^{2+\theta,1+\theta/2}(\{s\leq t\}\cap \{|z|\leq |s|^{\frac{1}{2}}\})}\lesssim |t|^{-1}.
	\end{equation}
	
	\subsubsection{Orthogonal decomposition}
	
	We now define the orthogonal decomposition. This is similar to \cite[Proposition 4.1]{Wangkelei2019Adv}, but since we work in the Fermi coordinate with respect to $\mathcal S_{n-1}^t$ instead of the nodal set $\{u=0\}$, we will give a complete proof. 
	\begin{lemma}\label{lemma:best approximation in polar coordinates}
		There exist a sufficiently large $T_0$ and a continuous function $h_{\mathcal S}$ on $\mathcal{S}\cap\{t\leq -T_0\}$ such that for every $t\leq -T_0$ and $y\in \mathcal S_{n-1}^t$,
		\begin{equation}\label{eqn:orthogonal approximation}
			\int_{-\infty}^{\infty}\big[u(y,z,t)-\bar \G(y,z,t;h_{\mathcal S})\big]\bar\G^{\prime}(y,z,t;h_{\mathcal S})\de z=0.
		\end{equation}
		Moreover, for every $\alpha\in(0,\frac12)$ there exists $T_\alpha\geq T_0$ such that, for $t\leq -T_\alpha$, $h_{\mathcal S}$ and the difference $f-h_{\mathcal S}$ satisfy
		\begin{equation}\label{eqn:sup estimate of h}
			|h_{\mathcal S}(y,t)|\lesssim |t|^{\alpha},\quad |h_{\mathcal S}(y,t)-f(y,t)|\lesssim |t|^{-\frac{1}{2}+\alpha}\log|t|.
		\end{equation}
	\end{lemma}
	\begin{proof}
		For any $T_0>0$, set $\mathcal X_{T_0}:=C^0(\mathcal I(-T_0))$ and define $\mathcal F:\mathcal X_{T_0}\to\mathcal X_{T_0}$ by
		\begin{equation*}
			\mathcal F(h)(y,t)=\int_{-\infty}^{\infty}\big[u(y,z,t)-\bar \G(y,z,t;h)\big]\bar \G^{\prime}(y,z,t;h)\de z.
		\end{equation*}
		By a direct calculation, we see $\mathcal F$ is a $C^1$ map and for any $\zeta\in \mathcal X_{T_0}$,
		\begin{align*}
			\bracket{D\mathcal F(h),\zeta}(y,t) &= \bigg[\int_{-\infty}^{\infty}\big(\bar \G^{\prime}(y,z,t;h)\big)^2-\big(u(y,z,t)-\bar \G(y,z,t;h)\big)\bar \G^{\prime\prime}(y,z,t;h)\de z\bigg]\zeta(y,t)\\
			&=:A_h(y,t)\zeta(y,t).
		\end{align*}
		We first establish the following basic estimates for $\mathcal F$ and $D\mathcal F$ at the initial choice $h_0:=f$.
		\begin{sublemma}\label{lemma:basic estimate for operator F in polar coordinates}
			For every $\alpha\in(0,\frac12)$ there exists a sufficiently large $T_\alpha$ such that, for $t\leq -T_\alpha$, $A_{h_0}(y,t)\geq \sigma_0/4$ and $|\mathcal F(h_0)(y,t)|\lesssim |t|^{-\frac{1}{2}+\alpha}\log|t|$.
		\end{sublemma}
		\begin{proof}
			Fix $y\in \mathcal S_{n-1}^t$ and denote
			\begin{equation*}
				\theta=\frac{y}{|y|},\quad \widetilde y=\big[R(t)+f(y,t)\big]\theta\in \Sigma_{u}^t,\quad \nu=\nu_{\Sigma_u}(\widetilde y).
			\end{equation*}
			Then we decompose the difference $u(y,z,t)-\bar \G(y,z,t;h_0)$ as follows:
			\begin{equation*}
				\begin{aligned}
					u(y,z,t)-\bar \G(y,z,t;h_0)&=u\big((R(t)+z)\theta,t\big)-\bar \G(y,z,t;h_0)\\
					&=u\left(\left(R(t)+f(y,t)\right)\theta+(z-f(y,t))\theta,t\right)-\bar \G(y,z,t;h_0)\\
					&=\underbrace{u\big(\widetilde y, z-f(y,t),t\big)-\bar \G(y,z,t;h_0)}_{\mathcal R_1}\\
					&\quad +\underbrace{\big[u\big(\widetilde y+(z-f(y,t))\theta,t\big)-u\big(\widetilde y+(z-f(y,t))\nu,t\big)\big]}_{\mathcal R_2}.
				\end{aligned}
			\end{equation*}
			Notice that \eqref{eqn:estimate of f by excess decay result} and \eqref{eqn:normal vector of the nodal set} imply for any $\theta\in (0,1)$,
			\begin{equation}\label{eqn:theta-nu is small}
				\|\theta-\nu\|_{C^{1+\theta,\frac{1}{2}}(\mathcal I(t))}\lesssim |t|^{-\frac{1}{2}+\alpha}.
			\end{equation}
			Therefore, for $|z-f(y,t)|\leq 8\log|t|$, combining Lemma \ref{lemma:a priori regularity} and \eqref{eqn:theta-nu is small} yields
			\begin{equation}\label{eqn:R1 estimate in orth decomposition}
				|\mathcal R_2|\lesssim |t|^{-\frac{1}{2}+\alpha}\log|t|.
			\end{equation}
			Concerning $\mathcal R_1$, by denoting $\widetilde z=z-f(y,t)$, it can be rewritten as
			\begin{equation*}
				\mathcal R_1= u(\widetilde y,\widetilde z,t)-\bar \G(\widetilde z,t)=u(\widetilde y,\widetilde z,t)-\bar \G\big(\widetilde z-h_{\Sigma}(\widetilde y,t),t\big)+\bar \G\big(\widetilde z-h_{\Sigma}(\widetilde y,t),t\big)-\bar \G(\widetilde z,t).
			\end{equation*}
			Thus, by \eqref{eqn:rate of g} and \eqref{eqn:estimate of the function along the nodal set}, we also conclude
			\begin{equation}\label{eqn:R2 estimate in orth decomposition}
				|\mathcal R_1|\lesssim |t|^{-1}.
			\end{equation}
			Combining \eqref{eqn:R1 estimate in orth decomposition} and \eqref{eqn:R2 estimate in orth decomposition}, we deduce that for $|z-f(y,t)|\leq 8\log|t|$,
			\begin{equation*}
				\big| u(y,z,t)-\bar \G(y,z,t;h_0)\big|\lesssim |t|^{-\frac{1}{2}+\alpha}\log|t|.
			\end{equation*}
			On the other hand, for $|z-f(y,t)|\geq 8\log|t|$, the construction of $\bar \G$ implies $\bar\G^{\prime\prime}(y,z,t;h_0)=0$. Hence, we infer
			\begin{equation*}
				\begin{aligned}
					\bigg|\int_{-\infty}^{\infty}\big(u(y,z,t)-\bar\G(y,z,t;h_0)\big)&\bar\G^{\prime\prime}(y,z,t;h_0)\de z\bigg| \\
					&\lesssim |t|^{-\frac{1}{2}+\alpha}\log|t|\int_{-\infty}^{\infty}|\bar\G^{\prime\prime}(y,z,t;h_0)|\de z.
				\end{aligned}
			\end{equation*}
			This estimate, together with \eqref{eqn:error of bar G to G}, yields the positive lower bound $A_{h_0}(y,t) \ge \sigma_0/4$ for $-t$ large enough. The estimate for $|\mathcal F(h_0)|_{C^0}$ is similar.
		\end{proof}
		
		Coming back to the proof of Lemma \ref{lemma:best approximation in polar coordinates}, first note that Sublemma \ref{lemma:basic estimate for operator F in polar coordinates} implies that, whenever $2^k\geq T_0$,
		\begin{equation}\label{eqn:lower bound estimate for DF(0)}
			\|D\mathcal F(h_0)^{-1}\zeta\|\leq \frac{4}{\sigma_0}\| \zeta\| \quad \text{for all } \zeta \in \mathcal X_{2^k}.
		\end{equation}
		Next, set $\mathcal R(h):=\mathcal F(h)-D\mathcal F(h_0)h$. Thus, finding a $h^{2^k}$ satisfying $\mathcal F(h^{2^k})=0$ when $t\in[-2^{k+2},-2^{k-2}]$ is equivalent to finding a $h^{2^k}$ such that $\mathcal R(h^{2^k}) = -D\mathcal F(h_0)h^{2^k}$. We will use an iteration scheme to find such $h^{2^k}$. Recall that we have already chosen $h_0=f$. Given $h_i$, we define
		\begin{equation}\label{eqn:equation of hk}
			h_{i+1}=-(D\mathcal F(h_0))^{-1}\mathcal R(h_i).
		\end{equation}
		By the representation of $D \mathcal F$, for any $\delta$, there exists a $\rho$ such that when $\|h-h_0\|_{C^0(\mathcal I(-2^k))}\leq \rho$,
		\begin{equation}\label{eqn:estimate for F-derivative}
			\|A_{h}-A_{h_0}\|_{C^0(\mathcal I(-2^k))}\leq \delta.
		\end{equation}
		In addition, by the representation of $\mathcal R$ and \eqref{eqn:lower bound estimate for DF(0)}--\eqref{eqn:estimate for F-derivative}, if both $h_{i-1}$ and $h_i$ belong to $B_{\rho}^{\mathcal X}(h_0)$, we have
		\begin{equation*}
			\begin{aligned}
				\|h_{i+1}-h_i\|_{C^0(\mathcal I(-2^k))}&\leq \frac{4}{\sigma_0}\|\mathcal R(h_i)-\mathcal R(h_{i-1})\|_{C^0(\mathcal I(-2^k))}\\&\leq \frac{4}{\sigma_0}\bigg\|\int_0^1D\mathcal F(\lambda h_i+(1-\lambda )h_{i-1})\de \lambda-D\mathcal F(h_0)\bigg\|\|h_i-h_{i-1}\|_{C^0(\mathcal I(-2^k))}\\&\leq \frac{4\delta}{\sigma_0}\|h_i-h_{i-1}\|_{C^0(\mathcal I(-2^k))}\leq \frac{1}{2}\|h_i-h_{i-1}\|_{C^0(\mathcal I(-2^k))}
			\end{aligned}
		\end{equation*}
		provided $8\delta<\sigma_0$. Then by Sublemma \ref{lemma:basic estimate for operator F in polar coordinates}, the triangle inequality, and \eqref{eqn:lower bound estimate for DF(0)}, we conclude
		\begin{equation}\label{eqn:convergence series}
			\begin{aligned}
				\|h_{i+1}-h_0\|_{C^0(\mathcal I(-2^k))}&\leq \sum_{\ell=1}^{i+1} \|h_\ell-h_{\ell-1}\|_{C^0(\mathcal I(-2^k))} \\
				&\leq 2\|h_1-h_0\|_{C^0(\mathcal I(-2^k))}\\
				&\lesssim \|\mathcal F(h_0)\|_{C^0(\mathcal I(-2^k))}\lesssim (2^k)^{-\frac{1}{2}+\alpha}\log(2^k). 
			\end{aligned}
		\end{equation}
		Passing to the limit as $i\to\infty$ in \eqref{eqn:equation of hk}, we obtain the desired $h^{2^k}$ in $\mathcal I(-2^k)$ for any $k$ satisfying $2^k\geq T_0$. 
		
		This series of $h^{2^k}$ can be patched together in the following way. When $t\in [-2^{k+2},-2^{k+1}]$, by setting $h_{\lambda}=\lambda h^{2^{k+1}}+(1-\lambda)h^{2^{k}}$, we infer
		\begin{equation*}
			0=  \mathcal F(h^{2^{k+1}})-\mathcal F(h^{2^k})=\bigg(\int_0^1A_{h_{\lambda}}(y,t)\de \lambda \bigg)\big[h^{2^{k+1}}(y,t)-h^{2^k}(y,t)\big].
		\end{equation*}
		This equality, together with Sublemma \ref{lemma:basic estimate for operator F in polar coordinates} and \eqref{eqn:estimate for F-derivative}, implies $h^{2^{k+1}}=h^{2^k}$ when $t\in [-2^{k+2},-2^{k+1}]$. Then we can patch them to define a function $h_{\mathcal S}$ in the entire $\mathcal{S}$. 
		
		Finally, the first estimate in \eqref{eqn:sup estimate of h} follows from Proposition \ref{prop:Excess decay} (which asserts $|f(y,t)| \lesssim |t|^\alpha$) and passing to the limit in \eqref{eqn:convergence series}, while the second estimate follows from \eqref{eqn:convergence series} and passing to the limit.
	\end{proof}
	
	For simplicity, we denote
	\begin{equation*}
		h=h_{\mathcal S},\quad \mathbb H(y,z,t)=\bar\G(y,z,t;h),
	\end{equation*}
	and 
	\begin{equation*}
		\quad \phi=\begin{dcases}
			u(y,z,t)-\mathbb H(y,z,t)\quad &\text{when }|z-h(y,t)|\leq 10\log|t|,\\
			u-\operatorname{sign}(u)\quad&\text{when }|z-h(y,t)|>10\log|t|.
		\end{dcases}
	\end{equation*}
	By Remark \ref{rmk:sign of u}, this is well-defined. 
	Then \eqref{eqn:orthogonal approximation} can be rewritten as
	\begin{equation}\label{eqn:orthogonal decomposition}
		\int_{-\infty}^{\infty}\phi(y,z,t)\mathbb H^{\prime}(y,z,t)\de z=0.
	\end{equation}
	In the remaining parts of this section, our goal is to obtain $C^{2+\theta,1+\frac{\theta}{2}}$ estimates for $h$ and $\phi$.
	
	\subsection{Non-optimal estimate for \texorpdfstring{$h$ and $\phi$}{h and phi}}
	In this subsection, we obtain a nonoptimal $C^{2+\theta,1+\frac{\theta}{2}}$ estimate for $h$ and $\phi$.
	
	\subsubsection{Starting estimate} We will use the following estimate as our starting point of the reverse reduction analysis.
	\begin{lemma}\label{lemma:origin estimate of h}
		There exists a modulus of continuity $\omega$ such that
		\begin{equation*}
			\|\nabla_{0,t}h\|_{C^{2,1}(\mathcal I(t))}+ \|\pd_t h\|_{C^{2,1}(\mathcal I(t))}+  \sum_{0\leq i+2j\leq 4}\|\pd_x ^i\pd_t^j\phi\|_{(\{(x,s):s\in[t-1,t+1])}\leq \omega(|t|^{-1}).
		\end{equation*}
	\end{lemma}
	\begin{proof}
		The proof will be divided into two steps.

		{\bf Step 1: Estimate on $h$.}

		Differentiating \eqref{eqn:orthogonal decomposition} in $y$ gives
		\begin{equation*}
			\begin{aligned}
				\nabla_{0,t}h(y,t)\int_{-\infty}^{\infty} \big[(\h^{\prime})^2-(u-\h)\h^{\prime\prime}\big]\de z &=-\int_{-\infty}^{\infty} \nabla_{0,t}u(y,z,t)\h^{\prime}\de z \\
				&=-\int_{-\infty}^{\infty}\nabla_{z,t}u(y,z,t)\h^{\prime}\de z+\mathcal O(|t|^{-\frac{1}{2}+\alpha}),
			\end{aligned}
		\end{equation*}
		where we use \eqref{eqn:basic calculation 2} in the last step.
		By Lemma \ref{lemma:exp decay}, a bootstrap argument, Proposition \ref{prop:Excess decay} and the first point in Corollary \ref{coro:uniformly bounded Hausdorff distance}, we deduce that for any $\varepsilon>0$, there exist $M$ and $T$ such that if
		\begin{equation*}
			X=(x,t)\ \text{with }x\notin \mathcal B_{M}(\Sigma_u^t)\ \text{and }t\leq -T,
		\end{equation*}
		then
		\begin{equation}\label{eqn:estimate away the nodal set}
			\sum_{0\leq  i+2j\leq 5}|\pd_x^i\pd_t ^j(\operatorname{sign}(u)-u)|\leq \varepsilon.
		\end{equation}
		In addition, by introducing the notations
		\begin{equation}\label{eqn:some notations}
			\theta=\frac{y}{|y|},\quad \widetilde y=[R(t)+f(y,t)]\theta,\quad \nu=\nu_{\Sigma_u^t}(\widetilde y),\quad \widetilde z=z-f(y,t),
		\end{equation}
		we get
		\begin{equation*}
			\nabla_{z,t}u(y,z,t)=\nabla_{z,t}u(\widetilde y+\widetilde z\theta,t)=\underbrace{\nabla u(\widetilde y+\widetilde z\theta,t)-(\nabla u(\widetilde y+\widetilde z\theta,t)\cdot \theta)\theta}_{\mathcal R}.
		\end{equation*}
		When $|\widetilde z|=|z-f(y,t)|\leq 4M$, the second conclusion of Corollary \ref{coro:uniformly bounded Hausdorff distance} and \eqref{eqn:theta-nu is small} imply that there exists $\widetilde T$ such that when $t\leq -\widetilde T$
		\begin{equation}\label{eqn:R1 estimate in term of h}
			|\mathcal R|\lesssim \varepsilon.
		\end{equation}
		When $|\widetilde z|\geq 4M$, \eqref{eqn:theta-nu is small} guarantees that $(y,z,t)\notin \mathcal B_{M}(\Sigma_u^t)$. By applying \eqref{eqn:estimate away the nodal set}, we deduce the desired bound for $|\nabla_{0,t}h(y,t)|$. The remaining estimates for $h$ follow from a similar argument.

		{\bf Step 2: Estimate on $\phi$.}

		The $C^0$ estimate for $\phi$ follows from the proof of Sublemma \ref{lemma:basic estimate for operator F in polar coordinates} and \eqref{eqn:estimate away the nodal set}. We will only establish the estimate for $|\nabla \phi|$, since the estimates for the remaining spatial and temporal derivatives follow in the same way.
		
		Using the notation introduced in \eqref{eqn:some notations}, we obtain from \eqref{eqn:basic calculation 2} that
		\begin{equation*}
			\begin{aligned}
				\nabla \phi(y,z,t)&=\underbrace{\nabla u(\widetilde y+\widetilde z\theta,t)-\bar\G^{\prime}(\widetilde z)\theta}_{\mathcal R_1}+\bar \G^{\prime}(\widetilde z)\nabla_{z,t}f(y,t)+\nabla\big[\bar \G(\widetilde z)-\bar \G(z-h(y,t))\big]\\
				&=\mathcal R_1+\underbrace{\big[\bar \G^{\prime}(z-f(y,t))-\bar \G^{\prime}(z-h(y,t))\big] \theta}_{\mathcal R_2}+\bar \G^{\prime}(z-h(y,t))\nabla_{z,t}h(y,t)\\
				&=\mathcal R_1+\mathcal R_2+\bar\G^{\prime}(z-h(y,t))\nabla_{0,t}h(y,t)+\mathcal O(|z| |t|^{-\frac{1}{2}})|\nabla_{0,t}h(y,t)|.
			\end{aligned}
		\end{equation*}
		When $|\widetilde z|\leq 4M$, the estimate for $\mathcal R_1$ follows from the second conclusion in Corollary \ref{coro:uniformly bounded Hausdorff distance} again. Applying \eqref{eqn:sup estimate of h} yields the estimate for $\mathcal R_2$, and the estimates for the remaining terms follow from the estimate for $h$. For $|\widetilde z|\geq 4M$, the estimate for $\mathcal R_1$ follows from \eqref{eqn:rate of g} and \eqref{eqn:estimate away the nodal set}. 
	\end{proof}

	As in \cite[Lemma 4.6]{Wangkelei2019Adv}, we can control $h$  by $\phi$ and $f$ in the following way.
	\begin{coro}\label{coro:h controlled by phi}
		For every $\alpha\in(0,\frac12)$ and $\theta\in(0,1)$, there exists $T_{\alpha,\theta}>0$ such that for each $t\leq-T_{\alpha,\theta}$ and $Y=(y,s)\in \mathcal I(t)$
		\begin{equation*}
			\begin{aligned}
				\|\pd_t h\|&_{C^{\theta,\frac{\theta}{2}}(\mathcal S\cap Q_1^-(Y))}+  \|\nabla_{0,t}h\|_{C^{1+\theta,\frac{\theta}{2}}(\mathcal S\cap Q_1^-(Y))}+\|\nabla^2_{0,t}h\|_{C^{\theta,\frac{\theta}{2}}(\mathcal S\cap Q_1^-(Y))}\\
				\lesssim& \|\nabla_{0,t} f\|_{C^{1+\theta,\frac{\theta}{2}}(\mathcal S\cap Q_{1.5}^-(Y))}+\|\nabla_{0,t}^2 f\|_{C^{\theta,\frac{\theta}{2}}(\mathcal S\cap Q_{1.5}^-(Y))}\\&+\|\pd_t f\|_{C^{\theta,\frac{\theta}{2}}(\mathcal S\cap Q_{1.5}^-(Y))}+\|\phi(y,z,s)\|_{C^{2+\theta,1+\frac{\theta}{2}}(\Omega_{3/2}(Y))}\\
				\lesssim &|t|^{-\frac{1}{2}+\alpha}+\|\phi\|_{C^{2+\theta,1+\frac{\theta}{2}}(\Omega_{3/2}(Y))}.
			\end{aligned}
		\end{equation*}
	Hereafter, we use 
		$\Omega_{\rho}(Y)$ to denote the domain 
		\begin{equation}\label{definition of Omega}
			\Omega_{\rho}(Y):=\{(\xi,z,s):(\xi,s)\in Q_{3/2}^-(Y)\cap \mathcal S,|z-h(\xi,s)|\leq \rho\}.
		\end{equation}
	\end{coro}
	\begin{proof}
		Because $u(y,f(y,t),t)=0$, we have
		\begin{equation}\label{eqn:case when u=0}
			\G(f(y,t)-h(y,t)) = -\phi(y,f(y,t),t).
		\end{equation}
	Differentiating this identity in $y$ yields
		\begin{equation*}
			\begin{aligned}
				\G^{\prime}(f(y,t)-h(y,t)) \nabla_{0,t}h(y,t) &= \nabla_{0,t}\phi(y,f(y,t),t) + \pd_z \phi(y,f(y,t),t)\nabla_{0,t}f(y,t) \\
				&\quad + \G^{\prime}(f(y,t)-h(y,t))\nabla_{0,t}f(y,t),
			\end{aligned}
		\end{equation*}
		and 
		\begin{equation}\label{eqn:nabla2 h controled by phi}
			\begin{aligned}
				\G^{\prime}(f(y,t)-h(y,t))&\nabla_{0,t}^2h(y,t) = \nabla_{0,t}^2\phi(y,f(y,t),t) + 2\pd_z\nabla_{0,t}\phi(y,f(y,t),t)\otimes\nabla_{0,t}f(y,t) \\
				& \quad + \pd_{zz}\phi(y,f(y,t),t)\nabla_{0,t}f(y,t)\otimes \nabla_{0,t}f(y,t) + \pd_z \phi(y,f(y,t),t)\nabla_{0,t}^2f(y,t) \\
				& \quad +\G^{\prime}(f(y,t)-h(y,t))\nabla_{0,t}^2f(y,t) \\
				& \quad + \G^{\prime\prime}(f(y,t)-h(y,t))\nabla_{0,t}(f-h)\otimes (\nabla_{0,t}f(y,t)-\nabla_{0,t}h(y,t)).
			\end{aligned}
		\end{equation}
By Proposition \ref{prop:Excess decay} and \eqref{eqn:basic calculation 2}, we also have
		\begin{equation*}
			\nabla_{0,t}\phi(y,f(y,t),t) = \nabla_{f(y,t),t}\phi(y,f(y,t),t) + |t|^{-\frac{1}{2}+\alpha}\mathcal O_{2+\theta,1+\frac{\theta}{2}}(\phi).
		\end{equation*}
		Combining these estimates with Proposition \ref{prop:Excess decay} yields the bounds for $|\nabla_{0,t}h|$ and $|\nabla_{0,t}^2 h|$. The estimate for $|\pd_t h|$ is derived similarly.

		Concerning the H\"older norms, we only estimate the spatial H\"older norm of the first term on the right-hand side of \eqref{eqn:nabla2 h controled by phi}, since the spatial H\"older seminorms of the other terms, as well as the temporal H\"older seminorms, can be estimated in a similar way. 
		
		We decompose the difference as 
		\begin{equation*}
			\begin{aligned}
				\nabla_{0,t}^2\phi(y_1,f(y_1,t),t)-\nabla_{0,t}^2\phi(&y_2,f(y_2,t),t)=\underbrace{\nabla_{f(y_1,t),t}^2\phi(y_1,f(y_1,t),t)-\nabla_{f(y_2,t),t}^2\phi(y_2,f(y_2,t),t)}_{\mathcal R_1}\\&+\underbrace{\nabla_{0,t}^2\phi(y_1,f(y_1,t),t)-\nabla_{f(y_1,t),t}^2\phi(y_1,f(y_1,t),t)}_{\mathcal R_2}\\&-\underbrace{\nabla_{0,t}^2\phi(y_2,f(y_2,t),t)+\nabla_{f(y_2,t),t}^2\phi(y_2,f(y_2,t),t)}_{\mathcal R_3}.
			\end{aligned}
		\end{equation*}
		Let
		\begin{equation*}
			X_1=(y_1,f(y_1,t),t),\quad X_2=(y_2,f(y_2,t),t).
		\end{equation*}
		Then Proposition \ref{prop:Excess decay} implies
		\begin{equation*}
			|X_1-X_2|^{\theta}\sim  |f(y_1,t)-f(y_2,t)|^{\theta}+|y_1-y_2|^{\theta}.
		\end{equation*}
		Hence we have
		\begin{equation}\label{eqn:mathcal R1 Holder estimate}
			\begin{aligned}
				|\mathcal R_1|&\lesssim \|\phi\|_{C^{2+\theta,1+\frac{\theta}{2}}}|X_1-X_2|^{\theta}\\
				&\lesssim \|\phi\|_{C^{2+\theta,1+\frac{\theta}{2}}}(|f(y_1,t)-f(y_2,t)|^{\theta}+|y_1-y_2|^{\theta})\\
				&\lesssim \|\phi\|_{C^{2+\theta,1+\frac{\theta}{2}}}|y_1-y_2|^{\theta}.
			\end{aligned}
		\end{equation}
		By Proposition \ref{prop:Excess decay}, \eqref{eqn:basic calculation 2} and \eqref{eqn:mathcal R1 Holder estimate}, we also have
		\begin{equation*}
			\begin{aligned}
				\mathcal R_2-\mathcal R_3&=\frac{2}{R(t)}\bigg[\nabla_{f(y_1,t)}^2\phi(y_1,f(y_1,t),t)f(y_1,t)-\nabla_{f(y_2,t)}^2\phi(y_2,f(y_2,t),t)f(y_2,t)\bigg]\\
				&+\frac{1}{R(t)^2}\bigg[\nabla_{f(y_1,t)}^2\phi(y_1,f(y_1,t),t)f^2(y_1,t)-\nabla_{f(y_2,t)}^2\phi(y_2,f(y_2,t),t)f^2(y_2,t)\bigg]\\
				&\lesssim \|\phi\|_{C^{2+\theta,1+\frac{\theta}{2}}}|y_1-y_2|^{\theta}.
			\end{aligned}
		\end{equation*}
		Combining the last two estimates completes the proof.
	\end{proof}
	Using these estimates and the reverse Lyapunov--Schmidt reduction, we can give an improved estimate for $h$ and $\phi$ in the following part.
	\subsubsection{Improved estimate by reverse reduction}\label{subsubsec:Improved estimate by the reverse reduction}
	First, using \eqref{eqn:error of bar G to G}, we compute $(\partial_t - \Delta)\mathbb{H}$ as 
	\begin{equation}\label{eqn:origin equation of the error function}
		\begin{aligned}
			(\pd_t-\Delta)\mathbb H=&\h^{\prime}[\pd_t z-\pd_t h]-[\Delta_{z,t}+H(y,z,t)\pd_z+\pd_{zz}]\h+\mathcal O_{2+\theta,1+\frac{\theta}{2}}(|t|^{-4})\\=&\h^{\prime}[\pd_t z-\pd_t h]+\mathcal O_{2+\theta,1+\frac{\theta}{2}}(|t|^{-4})-\big[(1+|\nabla_{z,t}h|^2)\h^{\prime\prime}+(H(y,z,t)-\Delta_{z,t}h) \h^{\prime}\big]\\=&\h^{\prime}[\pd_t z-\pd_t h]-\big[W^{\prime}(\h)+(H(y,0,t)-\Delta_{{0,t}}h)\h^{\prime}+(H(y,z,t)-H(y,0,t))\h^{\prime}\\&-(\Delta_{{z,t}}h-\Delta_{{0,t}}h)\h^{\prime}+|\nabla _{{z,t}}h|^2\h^{\prime\prime}+(\h^{\prime\prime}-W^{\prime}(\h))\big]+\mathcal O_{2+\theta,1+\frac{\theta}{2}}(|t|^{-4}).
		\end{aligned}
	\end{equation}
	Then, combining the above expression with \eqref{eqn:parabolic Allen-Cahn}, \eqref{eqn:basic calculation 1}, \eqref{eqn:basic calculation 2} and \eqref{eqn:error of bar G to G}, we get the error equation satisfied by $\phi$,
	\begin{equation}\label{eqn:reduction equation of phi}
		\begin{aligned}
			(\pd_t-\Delta)\phi+W^{\prime\prime}(\h)\phi=&\h^{\prime}(\pd_t h-\Delta_{0,t}h)+[H(y,z,t)-H(y,0,t)]\h^{\prime}+|\nabla_{0,t}h|^2\h^{\prime\prime}\\
			&\underbrace{-\frac{2z}{R(t)}|\nabla_{0,t}h|^2\h^{\prime\prime}+\frac{2z}{R(t)}\Delta_{0,t}h\h^{\prime}}_{\mathcal R_1}-\frac{1}{2}W^{\prime\prime\prime}(\h)\phi^2\\
			+&\underbrace{\mathcal O(|t|^{-1}|\nabla_{0,t}h|^2)z^2\h^{\prime\prime}+\mathcal O(|t|^{-1}\Delta_{0,t}h)z^2\h^{\prime}}_{\mathcal R_2}\\
			-&\mathcal N_{\h}(\phi)+\mathcal O_{2+\theta,1+\frac{\theta}{2}}(|t|^{-4}),
		\end{aligned}
	\end{equation}
	where 
    \begin{equation*}
       \mathcal N_{\h}(\phi)=W^{\prime}(\h+\phi)-W^{\prime}(\h)-W^{\prime\prime}(\h)\phi-\frac{1}{2}W^{\prime\prime\prime}(\h)\phi^2.
    \end{equation*}
	
	This equation (with the orthogonal condition between $\phi$ and $\h^\prime$) gives a general type reduced equation for the modulation function $h$.  The proof will be given in Appendix \ref{subsec:proof of the lemma for h}.
    \begin{lemma}\label{lemma:origin equation of h}
    There exists $T>0$ such that when $Y=(y,s)\in \mathcal S$ with $s\leq -T$,
        \begin{equation}\label{eqn:equation of error function h}
		\begin{aligned}
			\bigg\| \pd_t h&-\Delta_{0,t}h-|A(y,0,t)|^2h-\frac{\sigma_1}{\sigma_0}|A(y,0,t)|^2\bigg\|_{C^{\theta,\frac{\theta}{2}}(Q_1^-(Y)\cap \mathcal S)}
			\\&\lesssim \big(\|\nabla_{0,t}h\|_{C^{1+\theta,\frac{\theta}{2}}(Q_1^-(Y)\cap \mathcal S)}+\|\nabla_{0,t}^2h\|_{C^{\theta,\frac{\theta}{2}}(Q_1^-(Y)\cap \mathcal S)}+\|\pd_t h\|_{C^{\theta,\frac{\theta}{2}}(Q_1^-(Y)\cap \mathcal S)}\big)\|\phi\|_{C^{2+\theta,1+\frac{\theta}{2}}(\Omega_{8\log|t|}(Y))}
			\\&+\big(|t|^{-\frac{1}{2}}+|t|^{-1}\|h\|_{C^{\theta,\frac{\theta}{2}}(\mathcal S\cap Q_1^-(Y)}\big)\|\phi\|_{C^{2+\theta,1+\frac{\theta}{2}}(\Omega_{8\log|t|}(Y))}+\|\phi\|^2_{C^{2+\theta,1+\frac{\theta}{2}}(\Omega_{8\log|t|}(Y))}
			\\&+|t|^{-\frac{3}{2}}\big(1+\|h\|^2_{C^{2+\theta,1+\frac{\theta}{2}}(Q_1^-(Y)\cap \mathcal S)}\big)
			\\&+|t|^{-\frac{1}{{2}}}\big(1+\|h\|_{C^{\theta,\frac{\theta}{2}}(Q_1^-(Y)\cap \mathcal S)}\big)\big(\|\nabla_{0,t}^2 h\|_{C^{\theta,\frac{\theta}{2}}(Q_1^-(Y)\cap \mathcal S)}+\|\nabla_{0,t}h\|^2_{C^{\theta,\frac{\theta}{2}}(Q_1^-(Y)\cap \mathcal S)}\big)\\
			&+|t|^{-1}\big(1+\|h\|^2_{C^{\theta,\frac{\theta}{2}}(Q_1^-(Y)\cap \mathcal S)}\big)\big(\|\nabla_{0,t}^2 h\|_{C^{\theta,\frac{\theta}{2}}(Q_1^-(Y)\cap \mathcal S)}+\|\nabla_{0,t}h\|^2_{C^{\theta,\frac{\theta}{2}}(Q_1^-(Y)\cap \mathcal S)}\big)+|t|^{-4}.
		\end{aligned}
	\end{equation}
    \end{lemma}

    Combining this estimate with Corollary \ref{coro:h controlled by phi} and applying the Cauchy-Schwarz inequality, we obtain the following Corollary.
	\begin{coro}
		For every $\alpha\in(0,\frac{1}{2})$ and $\theta\in(0,1)$, there exists
$T>0$ such that, for every $Y=(y,t)\in\mathcal S$ with $t\leq-T$,
			\begin{equation}\label{eqn:original estimate for the Jacobian operator}
			\begin{aligned}
				\bigg\| \pd_t h-\Delta_{0,t}h-&|A(y,0,t)|^2h-\frac{\sigma_1}{\sigma_0}|A(y,0,t)|^2\bigg\|_{C^{\theta,\frac{\theta}{2}}(Q_1^-(Y)\cap \mathcal S)}\lesssim |t|^{-1+2\alpha}+\|\phi\|^2_{C^{2+\theta,1+\frac{\theta}{2}}(\Omega_{8\log|t|}(Y))}.
			\end{aligned}
		\end{equation}
	\end{coro}
We emphasize that the right hand side terms in \eqref{eqn:original estimate for the Jacobian operator} are   higher order terms.

Define
\begin{equation}\label{eqn:defi of psi}
	\psi=h+\frac{\sigma_1}{\sigma_0}.
\end{equation}
The previous estimates then lead to the following result.
\begin{lemma}\label{lem: estimate on psi}
For any $0<\gamma<\frac{1}{2}$, there exists $T>0$ such that when $t\leq -T$,
\begin{equation}\label{eqn:C 0estimate of J when theta small}
	\big| \mathcal J(\psi)\big|\lesssim |t|^{-\frac{3}{2}+\gamma}.
\end{equation}
\end{lemma}
\begin{proof}
{\bf Step 1. Estimate on the error function $\phi$.} We first use the previous corollary to estimate $\phi$. The  idea is to  show that the right hand side of the error equation for $\phi$, \eqref{eqn:reduction equation of phi},  enjoys a better estimate.
This is because we already have   the reduction equation for $h$, which implies that $\h^\prime(\partial_th-\Delta_{0,t}h)$ is a higher order term. 

Let us first estimate the right-hand side of \eqref{eqn:reduction equation of phi}. 
\begin{enumerate}
\item  We first have
	\begin{equation}\label{eqn:Holder norm of A2h}
		\bigg\||A(y,0,t)|^2 h\bigg\|_{C^{\theta,\frac{\theta}{2}}(Q_1^-(Y)\cap \mathcal S)}\lesssim |t|^{-1}\|h\|_{C^{\theta,\frac{\theta}{2}}(Q_1^-(Y)\cap \mathcal S)}.
	\end{equation}
    Combining this estimate with \eqref{eqn:original estimate for the Jacobian operator}, we deduce that 
    \begin{equation*}
        \big\| \pd_t h-\Delta_{0,t}h\big\|_{C^{\theta,\frac{\theta}{2}}(Q_1^-(Y)\cap \mathcal S)}\lesssim |t|^{-1+2\alpha}+\|\phi\|^2_{C^{2+\theta,1+\frac{\theta}{2}}(\Omega_{8\log|t|}(Y))}.
    \end{equation*}
    
\item Using \eqref{eqn:rate of g}, \eqref{eqn:error of bar G to G} and Lemma \ref{lemma:origin estimate of h}, we conclude that for any $\Omega\subset \{(x,t):t\leq -T,|x|>0\}$, by letting $\pi_{\mathcal S}(\Omega)$ denote the projection of $\Omega$ onto $\mathcal S$ on each time slice, we have
	\begin{equation}\label{eqn:Holder norm on mathcal R1}
		\begin{aligned}
			&\|\mathcal R_1\|_{C^{\theta,\frac{\theta}{2}}(\Omega)}\\&=\bigg\|-\frac{2z}{R(t)}|\nabla_{0,t}h|^2\h^{\prime\prime}+\frac{2z}{R(t)}\Delta_{0,t}h\h^{\prime}\bigg\|_{C^{\theta,\frac{\theta}{2}}(\Omega)}
			\\&\leq \bigg\|-\frac{2(z-h)}{R(t)}|\nabla_{0,t}h|^2\h^{\prime\prime}+\frac{2(z-h)}{R(t)}\Delta_{0,t}h\h^{\prime}\bigg\|_{C^{\theta,\frac{\theta}{2}}(\Omega)}+ \bigg\|-\frac{2h}{R(t)}|\nabla_{0,t}h|^2\h^{\prime\prime}+\frac{2h}{R(t)}\Delta_{0,t}h\h^{\prime}\bigg\|_{C^{\theta,\frac{\theta}{2}}(\Omega)}
			\\&\lesssim |t|^{-\frac{1}{{2}}}\big(1+\|h\|_{C^{\theta,\frac{\theta}{2}}(\pi_{\mathcal S}(\Omega))}\big)\big(\|\nabla_{0,t}^2 h\|_{C^{\theta,\frac{\theta}{2}}(\pi_{\mathcal S}(\Omega))}+\|\nabla_{0,t}h\|^2_{C^{\theta,\frac{\theta}{2}}(\pi_{\mathcal S}(\Omega))}\big).
		\end{aligned}
	\end{equation}
\item By a similar argument, we also have
	\begin{equation}\label{eqn:Holder norm on mathcal R2}
		\|\mathcal R_2\|_{C^{\theta,\frac{\theta}{2}}(\Omega)}\lesssim |t|^{-1}\big(\|h\|^2_{C^{0}(\pi_{\mathcal S}(\Omega)}+1\big)\big(\|\nabla_{0,t}^2 h\|_{C^{\theta,\frac{\theta}{2}}(\pi_{\mathcal S}(\Omega)}+\|\nabla_{0,t}h\|^2_{C^{\theta,\frac{\theta}{2}}(\pi_{\mathcal S}(\Omega)}\big).
	\end{equation}
\end{enumerate}
	Substituting the above three estimates into \eqref{eqn:reduction equation of phi}, and applying \eqref{eqn:sup estimate of h} and Corollary \ref{coro:h controlled by phi}, we obtain an equation for $\phi$ of the form
	\begin{equation*}
		(\pd_t-\Delta)\phi+W^{\prime\prime}(\h)\phi=\mathcal O_{\theta,\frac{\theta}{2}}(|t|^{-1+2\alpha})+\mathcal O_{2+\theta,1+\frac{\theta}{2}}(\phi^2).
	\end{equation*}
	Consequently, using Lemma \ref{lemma:origin estimate of h} and the argument as in \cite[Section 6]{Wangkelei2019Adv} to estimate 
	\begin{equation*}
		\widetilde \phi(y,\eta,t)=\phi(y,\eta+h(y,t),t),
	\end{equation*}
	and then transferring the resulting estimate back to $\phi$, we get
	\begin{equation}\label{eqn:first estimate of phi}
		\|\phi\|_{C^{2+\theta,1+\theta/2}(\{s\leq t\})}=\mathcal O(|t|^{-1+ 2\alpha})
	\end{equation}
	for any $\alpha\in (0,\frac{1}{2})$ and $\theta\in (0,1)$. Combining this estimate with Corollary \ref{coro:h controlled by phi}, we infer
	\begin{equation}\label{eqn:first gradient estimate of h}
		|\nabla_{0,t}h(y,t)|\lesssim |t|^{-\frac{1}{2}+\alpha}.
	\end{equation}
	
{\bf Step 2. Estimate on  $\mathcal{J}(\psi)$.}	By these estimates, we can obtain \eqref{eqn:C 0estimate of J when theta small} as follows. By substituting \eqref{eqn:first estimate of phi} into \eqref{eqn:original estimate for the Jacobian operator}, we obtain the first round estimate for the Jacobi operator as
	\begin{equation}\label{eqn:first round estimate for the Jacobia operator to psi}
		\|\mathcal J(\psi)\|_{C^{\theta,\frac{\theta}{2}}(\mathcal I(t))}\lesssim |t|^{-1+2\alpha}.
	\end{equation}
	After the scaling as in \eqref{eqn:scaling to unit sphere}, direct calculation implies
	\begin{equation*}
		\bigg \|-2s(n-1)\pd_s \widetilde \psi-\Delta_{\mathbb S^{n-1}}\widetilde \psi-(n-1)\widetilde \psi\bigg\|_{C^{\theta,\frac{\theta}{2}}(\mathbb S^{n-1}\times [-4,-4^{-1}])}\lesssim |t|^{-\frac{1}{2}+2\alpha+\frac{\theta}{2}}.
	\end{equation*}
	By the definition of $\psi$ given in \eqref{eqn:defi of psi},  combining the previous estimate with \eqref{eqn:sup estimate of h} and applying
	the standard parabolic estimate, we get
	\begin{equation*}
		\|\pd_t h\|_{C^{\theta,\frac{\theta}{2}}(\mathcal I(t))} +\|\nabla^2_{0,t}h\|_{C^{\theta,\frac{\theta}{2}}(\mathcal I(t))}\lesssim|t|^{-1+2 \alpha+\frac{\theta}{2}}.
	\end{equation*}
	Then by plugging \eqref{eqn:first estimate of phi}, \eqref{eqn:first gradient estimate of h} and the last estimate into \eqref{eqn:equation of error function h}, we obtain a refined estimate for $\mathcal J(\psi)$ as
	\begin{equation}\label{eqn:refined estimate compared with the linear operator}
		\| \mathcal J(\psi)\|_{C^{\theta,\frac{\theta}{2}}(\mathcal I(t))}=\mathcal O(|t|^{-\frac{3}{2}+3\alpha+\frac{\theta}{2}}).
	\end{equation}
	Then, by choosing $\alpha,\theta$ such that $3\alpha+\frac{\theta}{2}=\gamma<\frac{1}{2}$, we get \eqref{eqn:C 0estimate of J when theta small}.
	\end{proof}
	
	With this estimate in hand, we can obtain some refined estimates on $\psi$ (equivalently, $h$, because they differ only by a constant) in the next subsection.
	
	\subsection{Improvement of the excess decay by blowing down} 
    
At this stage, \eqref{eqn:sup estimate of h} and
\eqref{eqn:defi of psi} yield only the bound $|\psi|=\mathcal O(|t|^\alpha)$,
which is too weak for the subsequent analysis. Our strategy for improving
this bound in this part can be summarized as follows. First, we can apply Lemma
\ref{lemma:excess decay by blow-down} to improve the bound on $|\psi|$ from
$\mathcal O(|t|^\alpha)$ to $\mathcal O(1)$; see Corollary
\ref{coro:first refined h estimate after translation}. The resulting
$\mathcal O(1)$ bound, in turn, yields a sharper estimate for
$|\nabla_{0,t}f|$. Using this estimate and repeating the argument in Subsubsection
\ref{subsubsec:Improved estimate by the reverse reduction}, we then
obtain an improved estimate for $\mathcal J(\psi)$. Finally, this estimate
leads to a second improvement in the bound on $\psi$, from
$\mathcal O(1)$ to
$\mathcal O(|t|^{-\frac12}\log |t|)$; see Corollary
\ref{coro:refined h estimate after translation}.

	\subsubsection{First round improvement of $\psi$}
	 As noted above, by \eqref{eqn:sup estimate of h} and \eqref{eqn:C 0estimate of J when theta small}, $\psi$ has subcritical growth and a decaying
		Jacobi residual. Consequently, Lemma \ref{lemma:excess decay by blow-down} shows that for every
	$\alpha\in(0,\frac12)$, there exist constants $K,T_0>0$ such that when $t\leq -T_0$, 
	\begin{equation}\label{eqn:slight improvement of optimal excess of h}
		\mathbb E(\psi,t)\leq K|t|^{-\frac{1}{2}+\alpha}.
	\end{equation}

	This estimate immediately yields the following corollary.
	\begin{coro}\label{coro:first refined h estimate after translation}
		For any $\alpha\in (0,\frac{1}{2})$, there exist constants $T$ and $C$, $a_0\in \R$ and $b_0\in \R^n$ such that for $t\leq -T$,
		\begin{equation*}
			\bigg|\psi-a_0|t|^{-1/2}-b_0\cdot \frac{y}{|y|}\bigg|\leq C |t|^{-1/2+\alpha}.
		\end{equation*}
	\end{coro}
	\begin{proof}
		Fix $\alpha\in(0,\frac12)$, and choose $K,T_0>0$ such that
		\eqref{eqn:slight improvement of optimal excess of h} holds for all
		$t\leq-T_0$. Choose $k_0$ large enough so that $2^{k_0}\geq T_0$. Moreover, for any $\ell\geq 0$, let $(a_\ell, b_\ell)$ be the parameters such that $\mathbb E(\psi,-2^{k_0+\ell})=\mathbb E_{a_\ell,b_\ell}(\psi,-2^{k_0+\ell})$. Then by \eqref{eqn:slight improvement of optimal excess of h} and the triangle inequality, there exists a universal constant $C>0$ such that
		\begin{equation*}
			\bigg|(a_{\ell+1}-a_{\ell})(-s)^{-\frac{1}{2}}+(b_{\ell+1}-b_{\ell})\cdot \frac{y}{|y|}\bigg|\leq C 2^{(-\frac{1}{2}+\alpha)(k_0+\ell)}\quad \text{on }\ \mathcal S\cap \{s\in [-2^{k_0+\ell+2},-2^{k_0+\ell+1}]\}.
		\end{equation*}
		The difference of the coefficients can be estimated as follows. First, choose $y$ to be orthogonal to $(b_{\ell+1}-b_{\ell})$, and then choose $y$ to be parallel to $(b_{\ell+1}-b_{\ell})$. Consequently, there exists a universal constant $C>0$ such that
		\begin{equation}\label{eqn:translation coefficient estimate 1}
			|a_{\ell+1}-a_{\ell}|\leq C 2^{\alpha(k_0+\ell)},\quad |b_{\ell+1}-b_{\ell}|\leq C 2^{(-\frac{1}{2}+\alpha)(k_0+\ell)}.
		\end{equation}
		In particular, the sequence $\{b_{\ell}\}$ is Cauchy. Accordingly, there exists $b_{\infty}\in \R^n$ such that
		\begin{equation*}
			|b_{\ell}-b_{\infty}|\leq \sum_{j=\ell}^{\infty} |b_{j+1}-b_j| \lesssim 2^{(-\frac{1}{2}+\alpha)(k_0+\ell)}.
		\end{equation*}
		Furthermore, summing the differences for $a_\ell$ yields
		\begin{equation*}
			|a_{\ell}-a_0|\leq \sum_{j=0}^{\ell-1}|a_{j+1}-a_j|\lesssim \sum_{j=0}^{\ell-1}2^{\alpha(k_0+j)}\lesssim 2^{\alpha(k_0+\ell)}.
		\end{equation*}
		Now, for any $t\in (-2^{k_0+\ell+1},-2^{k_0+\ell}]$, combining the last two estimates, the triangle inequality and \eqref{eqn:slight improvement of optimal excess of h} gives
		\begin{equation*}
			\begin{aligned}
				\bigg|\psi-a_0|t|^{-\frac{1}{2}}-b_{\infty}\cdot \frac{y}{|y|}\bigg|&\leq \bigg|\psi-a_{\ell}|t|^{-\frac{1}{2}}-b_{\ell}\cdot \frac{y}{|y|}\bigg|+|t|^{-\frac{1}{2}}|a_{\ell}-a_0|+|b_{\ell}-b_{\infty}|\\
				&\lesssim |t|^{-\frac{1}{2}+\alpha} + |t|^{-\frac{1}{2}}2^{\alpha(k_0+\ell)} + 2^{(-\frac{1}{2}+\alpha)(k_0+\ell)} \\
				&\lesssim |t|^{-\frac{1}{2}+\alpha}.
			\end{aligned}
		\end{equation*}
		By setting $b_0 = b_{\infty}$, we obtain the desired result and finish the proof.
	\end{proof}
	\subsubsection{Improved estimates in Subsection \ref{subsubsec:Improved estimate by the reverse reduction}}\label{subsec:improved estimate of order to phi}
	Since Corollary \ref{coro:first refined h estimate after translation} implies in particular that $\psi=\mathcal O(1)$, it follows that $h=\mathcal O(1)$. Then by \eqref{eqn:sup estimate of h}, we obtain $f=\mathcal O(1)$. Substituting this estimate and \eqref{eqn:a-priori estimate of the function f on sphere} into \eqref{eqn:trun 1 order to 0 and 2 order} gives
    \begin{equation*}
			|\pd_t f-\Delta_{\mathcal S_{n-1}^t} f-|A_{\mathcal S_{n-1}^t}|^2 f|\lesssim |t|^{-1}.
		\end{equation*}
   Applying the standard parabolic estimate (with the help of  $f=\mathcal O(1)$), we conclude $|\nabla_{0,t}f(y,t)|=\mathcal O(|t|^{-\frac{1}{2}})$. Furthermore, substituting this estimate into Corollary \ref{coro:h controlled by phi} gives
	\begin{equation*}
		\begin{aligned}
			\|\pd_t h\|_{C^{\theta,\frac{\theta}{2}}(Q_1^-(Y)\cap \mathcal S)}&+  \|\nabla_{0,t}h\|_{C^{1+\theta,\frac{\theta}{2}}(Q_1^-(Y)\cap \mathcal S)}+\|\nabla^2_{0,t}h\|_{C^{\theta,\frac{\theta}{2}}(Q_1^-(Y)\cap \mathcal S)}\\&\lesssim |t|^{-\frac{1}{2}}+\|\phi\|_{C^{2+\theta,1+\frac{\theta}{2}}(\Omega_{3/2}(Y))}.
		\end{aligned}
	\end{equation*}
	Consequently, substituting the previous estimate into \eqref{eqn:equation of error function h}, \eqref{eqn:Holder norm of A2h}--\eqref{eqn:Holder norm on mathcal R2}, and by the similar argument to obtain \eqref{eqn:first estimate of phi}, we have improved estimates
	\begin{equation}\label{eqn:refined estimate of phi}
		\|\phi\|_{C^{2+\theta,1+\theta/2}(\{s\leq t\})}=\mathcal O(|t|^{-1}),
	\end{equation}
	and
	\begin{equation*}
		\|\mathcal J(\psi)\|_{C^{\theta,\frac{\theta}{2}}(\mathcal I(t))}=\mathcal O(|t|^{-1}).
	\end{equation*}
	By the standard parabolic estimate, we then obtain
	\begin{equation*}
		\|\pd_t h\|_{C^{\theta,\frac{\theta}{2}}(\mathcal I(t))}+ \|\nabla^2_{0,t} h\|_{C^{\theta,\frac{\theta}{2}}(\mathcal I(t))}=\mathcal O(|t|^{-1+\frac{\theta}{2}}).
	\end{equation*}
	Once more, substituting this estimate and \eqref{eqn:refined estimate of phi} into \eqref{eqn:equation of error function h} yields that 
	\begin{equation*}
		\| \mathcal J(\psi)\|_{C^{\theta,\frac{\theta}{2}}(\mathcal I(t))}=\mathcal O(|t|^{-\frac{3}{2}+\frac{\theta}{2}}).
	\end{equation*}
	Again by the standard parabolic estimate, for any $\theta\in(0,1)$, letting $\gamma=\min\{1+\frac{\theta}{2},\frac{3}{2}-\frac{\theta}{2}\}$, we infer
	\begin{equation*}
		|t|^{-\frac{\theta}{2}}\bigg(|\nabla^2_{0,t}h(y,t)|+|\pd_t h(y,t)|\bigg)+ [\pd_t h]_{C^{\theta,\frac{\theta}{2}}(\mathcal I(t))}+ [\nabla^2_{0,t} h]_{C^{\theta,\frac{\theta}{2}}(\mathcal I(t))}=\mathcal O(|t|^{-\gamma}).
	\end{equation*}
	Then, we can improve the estimate for $\mathcal J(\psi)$ once again as follows. First take $\theta<\frac12$; the previous estimate then yields
	\begin{equation*}
		|\nabla_{0,t}^2 h(y,t)|\lesssim |t|^{-1}.
	\end{equation*}
	Next, by substituting the last two estimates and \eqref{eqn:refined estimate of phi} into \eqref{eqn:equation of error function h}, we finally conclude that for any $\theta\in(0,1)$,
	\begin{equation}\label{eqn:refined Jacobi to -3/2}
		\| \mathcal J(\psi)\|_{C^{\theta,\frac{\theta}{2}}(\mathcal I(t))}=\mathcal O(|t|^{-\frac{3}{2}}).
	\end{equation}
	
	\subsubsection{Second round improvement of $\psi$} In view of \eqref{eqn:refined Jacobi to -3/2}, Lemma
	\ref{lemma:excess decay by blow-down} yields the following improved
	excess-decay estimate: there exist constants $T_0,K>0$ such that
	\begin{equation}\label{eqn:slight improvement}
		\mathbb E(\psi,t)\leq K|t|^{-\frac{1}{2}}
		\qquad\text{for all }t\leq -T_0.
	\end{equation}
	Then, proceeding as in the proof of Corollary
	\ref{coro:first refined h estimate after translation}, we obtain the
	following result.
	\begin{coro}\label{coro:refined h estimate after translation}
		There exist constants $T_0,K_0>0$, $a_0\in\R$, and $b_0\in\R^n$, with $T_0$ sufficiently large, such that when $t\leq-T_0$,
		\begin{equation*}
			\bigg|\psi-a_0|t|^{-1/2}-b_0\cdot \frac{y}{|y|}\bigg|\leq K_0 |t|^{-1/2}\log|t|.
		\end{equation*}
	\end{coro}
	\begin{proof}
		The proof is essentially the same as that of Corollary \ref{coro:first refined h estimate after translation}, so we give only the main details.
		
		By the same argument, instead of \eqref{eqn:translation coefficient estimate 1}, we deduce
		\begin{equation*}
			|a_{\ell+1}-a_{\ell}|\leq C,\quad |b_{\ell+1}-b_{\ell}|\leq C 2^{-\frac{k_0+\ell}{2}}.
		\end{equation*}
		Since $\{b_{\ell}\}$ is Cauchy, there exists $b_{\infty}\in \R^n$ such that
		\begin{equation*}
			|b_{\ell}-b_{\infty}|\lesssim 2^{-\frac{k_0+\ell}{2}}.
		\end{equation*}
		Thus for any $t\in (-2^{k_0+\ell+1},-2^{k_0+\ell}]$, combining the last two estimates, the triangle inequality and \eqref{eqn:slight improvement} imply
		\begin{equation*}
			\begin{aligned}
				\bigg|\psi-a_0|t|^{-\frac{1}{2}}-b_{\infty}\cdot \frac{y}{|y|}\bigg|&\leq \bigg|\psi-a_{\ell}|t|^{-\frac{1}{2}}-b_{\ell}\cdot \frac{y}{|y|}\bigg|+|t|^{-\frac{1}{2}}|a_{\ell}-a_0|+|b_{\ell}-b_{\infty}|\\&\lesssim |t|^{-\frac{1}{2}}+|t|^{-\frac{1}{2}}\ell+|t|^{-\frac{1}{2}}\lesssim |t|^{-\frac{1}{2}}\log|t|.
			\end{aligned}
		\end{equation*}
		Setting $b_{\infty}=b_0$ completes the proof.
	\end{proof}
	
	\section{Asymptotic expansion of \texorpdfstring{$f$ and $u$}{f and u}}\label{sec:asymptotic expansion}
	In this section, we give a refined asymptotic expansion of $u$ and $f$. The reader may refer to \cite{WangkeleiJMPA} for a similar result in the elliptic case. Our main results in this section are as follows.
	\begin{prop}\label{prop:Asymptotic expansion}
		Suppose the assumptions in Theorem \ref{thm:uniqueness result} hold. Then after a possible spatial translation, there exist constants $A,B\in \R$ (independent of $u$), $C\in \R$ (depending on $u$) such that for every $\theta\in (0,1)$, $f$ admits the following asymptotic expansion:
		\begin{equation}\label{eqn:refined asymptotic expansion of f}
			f(y,t)=B+A|t|^{-\frac{1}{2}}\log|t|+C|t|^{-\frac{1}{2}}+\mathcal R(y,t),
		\end{equation}
		where
		\begin{equation}\label{eqn:estimate on the error time of f I}
			|\mathcal R(y,t)|=\mathcal O(|t|^{-1}),\quad \|\pd_t \mathcal R\|_{C^{\frac{\theta}{2}}(\mathcal I(t))}=\mathcal O(|t|^{-\frac{3}{2}}).
		\end{equation}
		Moreover,  there exists a sufficiently large $T_0$ such that, when $t\leq-T_0$ and $|z|\leq 3\log|t|$,
		\begin{equation}\label{eqn:refined asymptotic exapnsion of u}
			u(y,z,t)=\mathbb G(z-f(y,t))+\mathcal O(|t|^{-1}).
		\end{equation}
	\end{prop}
	\begin{prop}\label{prop:refined estimate when W is even}
		If, in addition, $W$ is even, then after a possible spatial translation, there exist constants $A\in \R$ (independent of $u$), $C\in \R$ (depending on $u$) such that for any $\alpha\in (0,\frac{1}{2})$ and $\theta\in (0,1)$, $f$ admits the asymptotic expansion
		\begin{equation*}
			f(y,t)=A|t|^{-\frac{1}{2}}\log|t|+C|t|^{-\frac{1}{2}}+\mathcal R(y,t),
		\end{equation*}
		where
		\begin{equation}\label{eqn:estimate on the error time of f II}
			|\mathcal R(y,t)|=\mathcal O(|t|^{-\frac{3}{2}+\alpha}),\quad \|\pd_t \mathcal R\|_{C^{\frac{\theta}{2}}(\mathcal I(t))}=\mathcal O(|t|^{-2+\alpha}).
		\end{equation}
	\end{prop}
In the above results, the constants $A$ and $B$ are structural constants, which are determined by the double well potential function $W$; while $C$ is a free constant, and it can be eliminated after a suitable time translation.

	In Subsection \ref{subsec:spatial translation}, we will find the needed spatial translation. The proof of Propositions \ref{prop:Asymptotic expansion} and   \ref{prop:refined estimate when W is even} are given in Subsection \ref{subsec:Refined expansion of tilde phi} and Subsection \ref{subsec:second order expansion of phi}, respectively.
	The idea is that we can decompose $ \phi$ in the form
	\begin{equation}\label{eqn:expansion of phi when W is not even}
		\phi= \phi_{1,1}+\widehat \phi_1,
	\end{equation}
	where
	\begin{equation}\label{eqn:estimate on phi11 and R1}
		\begin{aligned}
			\| \phi_{1,1}\|_{C^{2+\theta,1+\frac{\theta}{2}}(\{s\leq t\})}=\mathcal O(|t|^{-1}) ,\quad \|\widehat \phi_1\|_{C^{2+\theta,1+\frac{\theta}{2}}(\{s\leq t\})}=\mathcal O(|t|^{-\frac{3}{2}}).
		\end{aligned}
	\end{equation}
	Under the assumption that $W$ is an even function, we can decompose $\phi$ further into
	\begin{equation}\label{eqn:expansion of phi when W is even}
		\phi=\phi_{2,1}+\phi_{2,2}+\widehat \phi_2,
	\end{equation}
	where
	\begin{equation}\label{eqn:estimate on phi2 and R2}
		\begin{aligned}
			\| \phi_{2,1}\|_{C^{2+\theta,1+\frac{\theta}{2}}(\{s\leq t\})}&=\mathcal O(|t|^{-1}),
			\quad \|\phi_{2,2}\|_{C^{2+\theta,1+\frac{\theta}{2}}(\{s\leq t\})}=\mathcal O(|t|^{-\frac{3}{2}}),
			\\&\|\widehat \phi_2\|_{C^{2+\theta,1+\frac{\theta}{2}}(\{s\leq t\})}=\mathcal O(|t|^{-2+\alpha}).
		\end{aligned}
	\end{equation}
	These estimates are still obtained by  the reverse reduction method, because $\phi_{1,1},\phi_{2,1},\phi_{2,2}$ all almost satisfy the orthogonal condition \eqref{eqn:orthogonal decomposition}.  These estimates lead to the refined expansions for $\phi$, and then for $f$ and $u$.

	\subsection{Spatial translation}\label{subsec:spatial translation}
	Recall that $a_0$ and $b_0$ are the constants given in Corollary \ref{coro:refined h estimate after translation} for the solution $u$. Define
	\begin{equation*}
		\widetilde u(x,t)=u(x+b_0,t).
	\end{equation*}
	
	All results in the previous section hold for $\widetilde{u}$. In particular, we have the decomposition
	\begin{equation*}
		\widetilde u(y,z,t)=\bar\G(z-\widetilde h(y,t),t)+\widetilde \phi(y,z,t).
	\end{equation*}
	Denote
	\begin{equation*}
		\widetilde \psi=\widetilde h+\frac{\sigma_1}{\sigma_0},
	\end{equation*}
	and suppose  the nodal set $\{\widetilde u=0\}$ is the graph of a function $\widetilde f(y,t)$ over $\mathcal{S}$.

	For  $\widetilde u$,  the estimates \eqref{eqn:refined estimate of phi} and \eqref{eqn:refined Jacobi to -3/2} read as
	\begin{equation}\label{eqn:estimate to tilde phi}
		\|\widetilde \phi\|_{C^{2+\theta,1+\frac{\theta}{2}}(\{s\leq t\})}=\mathcal O(|t|^{-1}),\quad \|\mathcal J(\widetilde \psi)\|_{C^{\theta,\frac{\theta}{2}}(\mathcal I(t))}=\mathcal O(|t|^{-\frac{3}{2}}).
	\end{equation}
	In addition, by using Lemma \ref{lem:g-f-comparison}, we obtain
	\begin{equation*}
		\begin{aligned}
			|\widetilde \psi|=\bigg|\widetilde h+\frac{\sigma_1}{\sigma_0}\bigg| &\lesssim \big|\widetilde f+\frac{\sigma_1}{\sigma_0}\big|+|\widetilde h-\widetilde f|\\
			&\lesssim  \bigg|f+\frac{\sigma_1}{\sigma_0}-b_0\cdot \frac{y}{|y|}\bigg|+|\widetilde h-\widetilde f|+|t|^{-\frac{1}{2}}\\
			&\lesssim \bigg|f+\frac{\sigma_1}{\sigma_0}-a_0|t|^{-\frac{1}{2}}-b_0\cdot \frac{y}{|y|}\bigg|+|\widetilde h-\widetilde f|+|t|^{-\frac{1}{2}}\\
			&\lesssim \bigg|h+\frac{\sigma_1}{\sigma_0}-a_0|t|^{-\frac{1}{2}}-b_0\cdot \frac{y}{|y|}\bigg|+|\widetilde h-\widetilde f|+|h-f|+|t|^{-\frac{1}{2}}.
		\end{aligned}
	\end{equation*}
	We then estimate the last four terms as follows. First, Corollary \ref{coro:refined h estimate after translation} implies
	\begin{equation*}
		\bigg|h+\frac{\sigma_1}{\sigma_0}-a_0|t|^{-\frac{1}{2}}-b_0\cdot\frac{y}{|y|}\bigg|\lesssim |t|^{-\frac{1}{2}}\log|t|,
	\end{equation*}
	while \eqref{eqn:case when u=0}, \eqref{eqn:refined estimate of phi} and \eqref{eqn:estimate to tilde phi} yield
	\begin{equation*}
		|\widetilde h-\widetilde f|+|h-f|\lesssim |\phi|+|\widetilde \phi|\lesssim |t|^{-1}.
	\end{equation*}
	Combining these estimates, we deduce that
	\begin{equation}\label{eqn:0 order of tilde h}
		| \widetilde \psi(y,t)|\lesssim |t|^{-\frac{1}{2}}\log|t|.
	\end{equation}
	Henceforth, we drop the tildes and write $u,h,f,\psi$ in place of $\widetilde u,\widetilde h,\widetilde f,\widetilde \psi$. We proceed to re-estimate the error terms in \eqref{eqn:reduction equation of phi}.
	
	First, combining \eqref{eqn:estimate to tilde phi} with \eqref{eqn:0 order of tilde h} and applying standard parabolic estimates yields that for any $\theta\in(0,1)$,
	\begin{equation}\label{eqn:refined estimate of tilde h}
		\begin{dcases}
			| \psi|\lesssim |t|^{-\frac{1}{2}}\log|t|,\\ |\nabla_{0,t} h(y,t)|=\mathcal O( |t|^{-1+\frac{\theta}{2}}),\\|t|^{-\frac{\theta}{2}}\bigg(|\nabla^2_{0,t}h(y,t)|+|\pd_t  h(y,t)|\bigg)+[\nabla_{0,t}^2 h]_{C^{\theta,\frac{\theta}{2}}(\mathcal I(t))}+[\pd_t h]_{C^{\theta,\frac{\theta}{2}}(\mathcal I(t))}=\mathcal O( |t|^{-\frac{3}{2}}).
		\end{dcases}
	\end{equation}

	Next, by substituting \eqref{eqn:refined estimate of tilde h} into \eqref{eqn:reduction equation of phi} to estimate $\mathcal R_2$ and applying \eqref{eqn:basic calculation 1} for a further expansion, we infer
	\begin{equation}\label{eqn:re-write the reduction equation:first time}
		\begin{aligned}
			(\pd_t-\Delta)\phi+W^{\prime\prime}(\h)\phi=&\mathcal J( \psi)\h^{\prime}+\big( h-z+\frac{\sigma_1}{\sigma_0}\big)|A(y,0,t)|^2\h^{\prime}+(n-1)\frac{z^2}{R(t)^3}\h^{\prime}\\
			+&\frac{2z}{R(t)}\Delta_{0,t} h\h^{\prime}-\frac{2z}{R(t)}|\nabla_{0,t} h|^2\h^{\prime\prime}+|\nabla_{0,t} h|^2\h^{\prime\prime}\\
			-&\frac{1}{2}W^{\prime\prime\prime}(\h) \phi^2+\mathcal O_{\theta,\frac{\theta}{2}}(|t|^{-2})+\mathcal N_{\h}(\phi).
		\end{aligned}
	\end{equation}
	Starting from \eqref{eqn:refined estimate of tilde h}, we will use \eqref{eqn:re-write the reduction equation:first time} to find the asymptotic expansion of $\phi$.
	
	\subsection{Refined expansion for \texorpdfstring{$\phi$}{phi}}\label{subsec:Refined expansion of tilde phi}
	Our first goal in this part is to show \eqref{eqn:expansion of phi when W is not even} and \eqref{eqn:estimate on phi11 and R1}. As we say in \eqref{eqn:expansion of phi when W is not even}, we will decompose $\phi$ as
	\begin{equation*}
		\phi=\phi_{1,1}+\widehat \phi_1.
	\end{equation*}
	The proof can be summarized as follows. First, the construction of $\phi_{1,1}$ will show the estimate for $\phi_{1,1}$ in \eqref{eqn:estimate on phi11 and R1}. Next, the construction will remove  the term 
	\begin{equation*}
		\big( h-z+\frac{\sigma_1}{\sigma_0}\big)|A(y,0,t)|^2\h^{\prime}
	\end{equation*}
from the equation of $\widehat \phi_1$. This provides an improved estimate on $\widehat \phi_1$. We now provide the details.

	By the definition of $\sigma_0$ and $\sigma_1$ in \eqref{eqn:definition of sigma1}, we have
	\begin{equation*}
		\int_{-\infty}^{+\infty} \bigg(z-\frac{\sigma_1}{\sigma_0}\bigg)\G^{\prime}(z)^2\de z=0.
	\end{equation*}
	Moreover, by \eqref{eqn:rate of g}, $(z-\frac{\sigma_1}{\sigma_0})\mathbb G^{\prime}(z)$  has exponential decay at infinity. Thus \cite[Appendix B]{A-Fusco-Ste} gives a unique solution $\mathbb I$ of
	\begin{equation}\label{eqn:formula of I}
		\mathbb I^{\prime\prime}(z)=W^{\prime\prime}(\mathbb G(z))\mathbb I(z)+\bigg(z-\frac{\sigma_1}{\sigma_0}\bigg)\mathbb G^{\prime}(z),\quad \int_{-\infty}^{+\infty} \mathbb I(z)\mathbb G^{\prime}(z)\de z=0.
	\end{equation}
	In fact, we have the following explicit formula for $\mathbb I$:
	\begin{equation}\label{eqn:explicit of I}
		\mathbb I(z)=a_{\mathbb I}\G^{\prime}(z)+\mathbb G^{\prime}(z)\int_0^z\int_{-\infty}^s \bigg(\tau-\frac{\sigma_1}{\sigma_0}\bigg) \mathbb G^{\prime}(s)^{-2}\mathbb G^{\prime}(\tau)^2\de \tau\de s,
	\end{equation}
	where $a_{\mathbb I}$ is a constant depending on $\G$. Combining this with \eqref{eqn:rate of g}, we deduce that for large $|z|$,
	\begin{equation}\label{eqn:exp decay of I}
		\sum_{k=0}^3|\mathbb I^{(k)}(z)|\lesssim e^{-\frac{7}{8}|z|}.
	\end{equation}
	Now we define
	\begin{equation}\label{eqn:definition of L}
		\overline{\mathbb I}=\mathbb I(z- h(y,t)),\quad \phi_{1,1}(y,z,t)=\zeta\bigg(\frac{z- h(y,t)}{4\log|t|}\bigg)\mathbb I(z- h(y,t))|A(y,0,t)|^2.
	\end{equation}
	By a direct calculation using \eqref{eqn:estimate to tilde phi}, \eqref{eqn:refined estimate of tilde h}, \eqref{eqn:formula of I} and \eqref{eqn:exp decay of I}, we obtain
	\begin{equation}\label{eqn:equation of L}
		\begin{aligned}
			(\pd_t-\Delta)\phi_{1,1}&=-\zeta\bigg(\frac{z-h(y,t)}{4\log|t|}\bigg)\bar{\mathbb I}^{\prime\prime}|A(y,0,t)|^2+\mathcal O_{\theta,\frac{\theta}{2}}(|t|^{-2})\\&=-\big(z-h-\frac{\sigma_1}{\sigma_0}\big)|A(y,0,t)|^2\mathbb H^{\prime}-W^{\prime\prime}(\h)\phi_{1,1}(y,z,t)+\mathcal O_{\theta,\frac{\theta}{2}}(|t|^{-2}).
		\end{aligned}
	\end{equation}
	
	Set
	\begin{equation*}
		\widehat \phi_1=\phi-\phi_{1,1}.
	\end{equation*}
	By \eqref{eqn:refined estimate of tilde h} and \eqref{eqn:equation of L}, we get
	\begin{equation}\label{eqn:reduction equation of hat phi with simple right side}
		\begin{aligned}
			(\pd_t-\Delta)\widehat \phi_1&+W^{\prime\prime}(\h)\widehat \phi_1=\mathcal J( \psi)\h^{\prime}+|\nabla_{0,t} h|^2\h^{\prime\prime}+(n-1)\frac{z^2}{R(t)^3}\h^{\prime}\\
			&+\frac{2z}{R(t)}\Delta_{0,t} h\h^{\prime}-\frac{2z}{R(t)}|\nabla_{0,t} h|^2\h^{\prime\prime}-\frac{1}{2}W^{\prime\prime\prime}(\h)\widehat \phi_1^2+\mathcal O_{\theta,\theta/2}(|t|^{-2}).
		\end{aligned}
	\end{equation}
	Take an arbitrary $\theta<\frac{1}{2}$ and use \eqref{eqn:refined estimate of tilde h} to bound the $C^0$ norm of $|\nabla_{0,t}h|^2 \h^{\prime\prime}$. Then by substituting \eqref{eqn:estimate to tilde phi} and \eqref{eqn:refined estimate of tilde h} into \eqref{eqn:reduction equation of hat phi with simple right side}, we conclude that for any $\theta\in(0,1)$,
	\begin{equation}\label{eqn:simple form the reduction equation}
		(\pd_t-\Delta)\widehat \phi_1+W^{\prime\prime}(\h)\widehat \phi_1=-\frac{1}{2}W^{\prime\prime\prime}(\h){\widehat \phi_1}^2+\mathcal O_{\theta,\frac{\theta}{2}}(|t|^{-\frac{3}{2}}).
	\end{equation}
	In addition, since $\mathbb I$ is orthogonal to $\mathbb G^{\prime}$, by \eqref{eqn:rate of g}, \eqref{eqn:refined estimate of tilde h} and \eqref{eqn:exp decay of I}, we deduce that
	\begin{equation}\label{eqn:hat phi is almost orthogonal}
		\left\|\int_{-\infty}^{+\infty} \widehat \phi_1 \h^{\prime}\de z\right\|_{C^{2+\theta,1+\frac{\theta}{2}}(\mathcal S\cap \{s\leq t\})}=\mathcal O(|t|^{-5}).
	\end{equation}
	Combining these estimates, we obtain
	\begin{equation}\label{eqn:hat phi is of t 1.5}
		\|\widehat \phi_1\|_{C^{2+\theta,1+\frac{\theta}{2}}(\{s\leq t\})}=\mathcal O(|t|^{-\frac{3}{2}}).
	\end{equation}
	The proof is a parabolic adaptation of the argument used in
	\cite[Proposition 14]{WangkeleiJMPA}; see
Appendix \ref{proof of 8.19} for details. Combining \eqref{eqn:definition of L} and \eqref{eqn:hat phi is of t 1.5}, \eqref{eqn:estimate on phi11 and R1} follows.

	Using this estimate, we get the following equation for $\psi$.
		\begin{lemma}\label{lemma:second refined estimate of the Jacobi operator}
		For any $\theta\in (0,1)$, $\psi$ satisfies
		\begin{equation}\label{eqn:refined estimate to a Jacobian operator}
			\mathcal J(\psi)+(n-1)\bigg(\frac{\sigma_2}{\sigma_0}-\frac{\sigma_1^2}{\sigma_0^2}\bigg)R(t)^{-3}=\mathcal O_{\theta,\theta/2}(|t|^{-2}).
		\end{equation}
	\end{lemma}
	The proof
	is analogous to that of
	\eqref{eqn:first round estimate for the Jacobia operator to psi}:
	we multiply both sides of
	\eqref{eqn:reduction equation of hat phi with simple right side}
	by $\h^{\prime}$ and integrate with respect to $z$.
	A detailed justification is given in Appendix \ref{proof of second refined estimate of the Jacobi operator}.

	Now we can prove Proposition \ref{prop:Asymptotic expansion}.
	\begin{proof}[Proof of Proposition \ref{prop:Asymptotic expansion}]
		The ODE
		\begin{equation*}
			-2t(n-1) f^{\prime}(t)-(n-1)f(t)
			=-\sqrt{\frac{n-1}{2}}\bigg(\frac{\sigma_2}{\sigma_0}-\frac{\sigma_1^2}{\sigma_0^2}\bigg)
			\,|t|^{-\frac{1}{2}}
		\end{equation*}
		has a particular solution  
		\begin{equation*}
			-A_0|t|^{-\frac{1}{2}}\log|t|, \quad \text{where} \quad A_0= -\frac{1}{2\sqrt{2(n-1)}}\bigg(\frac{\sigma_2}{\sigma_0}-\frac{\sigma_1^2}{\sigma_0^2}\bigg).
		\end{equation*}
		Thus by defining
		\begin{equation*}
			\Psi:= \psi+A_0 |t|^{-\frac{1}{2}}\log|t|=h+\frac{\sigma_1}{\sigma_0}+A_0 |t|^{-\frac{1}{2}}\log|t|,
		\end{equation*}
		we see from \eqref{eqn:refined estimate of tilde h} and \eqref{eqn:refined estimate to a Jacobian operator} that
		\begin{equation}\label{eqn:Jacobi estimate of varphi}
			\|\mathcal J(\Psi)\|_{C^{\theta,\frac{\theta}{2}}(\mathcal I(t))}=\mathcal O(|t|^{-2}),\quad |\Psi|=\mathcal O(|t|^{-\frac{1}{2}}\log|t|).
		\end{equation}
		Consequently, by Lemma \ref{lemma:excess decay by blow-down}, we conclude $\mathbb E(\Psi,t)=\mathcal O(|t|^{-1})$. As in the proof of Corollary \ref{coro:first refined h estimate after translation}, let $(a_\ell, b_\ell)$ be the parameters such that $\mathbb E(\Psi,-2^{\ell})=\mathbb E_{a_\ell,b_\ell}(\Psi,-2^{\ell})$  
        for any $\ell\geq 0$. Repeating the argument in the proof of this corollary, we conclude
		\begin{equation*}
			|a_{\ell+1}-a_{\ell}|\lesssim 2^{-\frac{\ell}{2}},\quad |b_{\ell+1}-b_{\ell}|\lesssim 2^{-\ell}.
		\end{equation*}
		Since both $\{a_{\ell}\}$ and $\{b_{\ell}\}$ are Cauchy, we infer
		\begin{equation*}
			a_{\ell}\to a_{\infty},\quad b_{\ell}\to b_{\infty}.
		\end{equation*}
		The triangle inequality then gives
		\begin{equation}\label{eqn:0 order estimate of psi}
			\Psi-a_{\infty}|t|^{-\frac{1}{2}}-b_{\infty}\cdot \frac{y}{|y|}=\mathcal O(|t|^{-1}).
		\end{equation}
		In view of \eqref{eqn:Jacobi estimate of varphi}, we must have $b_{\infty}=0$. Thus by defining
		\begin{equation*}
			\Phi=\Psi-a_{\infty}|t|^{-\frac{1}{2}},
		\end{equation*}
		we see from \eqref{eqn:Jacobi estimate of varphi} and \eqref{eqn:0 order estimate of psi} that
		\begin{equation}\label{eqn:refine Jacobi once more}
			\mathcal J(\Phi)=\mathcal O_{\theta,\frac{\theta}{2}}(|t|^{-2}),\quad |\Phi|=\mathcal O(|t|^{-1}).
		\end{equation}
		Estimating the spatial derivatives via standard parabolic regularity theory, applying the final estimate in \eqref{eqn:refined estimate of tilde h}, and observing that $\nabla_{0,t}^k\Phi=\nabla_{0,t}^k h$, we deduce
		\begin{equation}\label{eqn:again refined estimate of gradient of h}
			\begin{dcases}
				|\nabla_{0,t} h(y,t)|=\mathcal O(|t|^{-\frac{3}{2}+\frac{\theta}{2}}),\\
				|t|^{-\frac{\theta}{2}}|\nabla_{0,t}^2 h(y,t)|+[\nabla_{0,t}^2 h]_{{C^{\theta,\frac{\theta}{2}}}(\mathcal I(t))}=\mathcal O(|t|^{-2}),\\
				|t|^{-\frac{\theta}{2}}|\pd_t  h(y,t)|+[\pd_t h]_{C^{\theta,\frac{\theta}{2}}(\mathcal I(t))}=\mathcal O( |t|^{-\frac{3}{2}}),\\|t|^{-\frac{\theta}{2}}|\pd_t \Phi(y,t)|+[\pd_t \Phi(y,t)]_{C^{\theta,\frac{\theta}{2}}(\mathcal I(t))}=\mathcal O(|t|^{-2}).
			\end{dcases}
		\end{equation}
		
		We then can show \eqref{eqn:refined asymptotic expansion of f} and \eqref{eqn:refined asymptotic exapnsion of u} as follows. First, by the definition of $\Phi$ and \eqref{eqn:refine Jacobi once more}, we have
		\begin{equation*}
			h=-\frac{\sigma_1}{\sigma_0}-A_0 |t|^{-\frac{1}{2}}\log|t|+c |t|^{-\frac{1}{2}}+\mathcal O(|t|^{-1}).
		\end{equation*}
		In addition, \eqref{eqn:case when u=0} yields
		\begin{equation*}
			| f-h|\lesssim  |\phi|=\mathcal O(|t|^{-1}).
		\end{equation*}
		Combining these two estimates gives
		\begin{equation*}
			f=-\frac{\sigma_1}{\sigma_0}-A_0 |t|^{-\frac{1}{2}}\log|t|+c |t|^{-\frac{1}{2}}+\mathcal O(|t|^{-1}).
		\end{equation*}
		Furthermore, by differentiating \eqref{eqn:case when u=0} with respect to $t$ and applying \eqref{eqn:hat phi is of t 1.5}, we deduce
		\begin{equation*}
			\begin{aligned}
				\mathbb G^{\prime}(f- h)(\pd_t(f- h))=-\mathbb I^{\prime}(f- h)(\pd_t (f-h))|A(y,0,t)|^{2}+\mathcal O_{\frac{\theta}{2}}(|t|^{-\frac{3}{2}}).
			\end{aligned}
		\end{equation*}
		Consequently, \eqref{eqn:refined asymptotic expansion of f} follows from this and the last estimate in \eqref{eqn:again refined estimate of gradient of h}.  The expansion in \eqref{eqn:refined asymptotic exapnsion of u} is a direct consequence of the estimate on $f- h$.
	\end{proof}

	\subsection{Refined expansion for $W$ even}\label{subsec:second order expansion of phi}
	As in Subsection \ref{subsec:Refined expansion of tilde phi}, we first
	prove \eqref{eqn:estimate on phi2 and R2}. The argument is essentially
	the same, except that we additionally use the oddness of $\G$.

	Since $W$ is even,  $\G$ is odd and $\sigma_1=0$. Moreover, the explicit formula for $\mathbb I$ reads as
	\begin{equation*}
		\mathbb I(z)=\mathbb G^{\prime}(z)\int_0^z\int_{-\infty}^s \tau \mathbb G^{\prime}(s)^{-2}\mathbb G^{\prime}(\tau)^2\de \tau\de s.
	\end{equation*}
	Hence $\mathbb{I}$ is also an odd function.

	Since \eqref{eqn:again refined estimate of gradient of h} gives improved estimates, we first compute the equation of $\phi$ as follows. Take an arbitrary $\theta<\frac{1}{2}$ and apply \eqref{eqn:again refined estimate of gradient of h} to bound the $C^0$ norm of $|\nabla_{0,t}h|^2\h^{\prime\prime}$. Substituting \eqref{eqn:again refined estimate of gradient of h} into \eqref{eqn:reduction equation of phi}, we deduce that for any $\theta\in(0,1)$, $\phi$ satisfies
	\begin{equation}\label{eqn:final form of the reduction equation}
		\begin{aligned}
			(\pd_t -\Delta) \phi&+W^{\prime\prime}(\h)\phi=\mathcal J(\Psi)\mathbb H^{\prime}+(h-z)|A(y,0,t)|^2\h^{\prime}+\frac{(n-1)}{R(t)^3}(\big|z|^2-\frac{\sigma_2}{\sigma_0}\big)\h^{\prime}\\
			&-\frac{(n-1)}{R(t)^4}z^3\h^{\prime}+\frac{2z}{R(t)}\Delta_{0,t}h\h^{\prime}-\frac{1}{2}W^{\prime\prime\prime}(\h)\phi^2+\mathcal O_{\theta,\frac{\theta}{2}}(|t|^{-\frac{5}{2}}).
		\end{aligned}
	\end{equation}
	We now construct $\phi_{2,1}$ and $\phi_{2,2}$. First, as in \eqref{eqn:definition of L}, we define
	\begin{equation}\label{eqn:definition of phi21}
		\phi_{2,1}(y,z,t)
		:=
		\zeta\left(\frac{z-h(y,t)}{4\log |t|}\right)
		\mathbb I\bigl(z-h(y,t)\bigr)|A(y,0,t)|^2.
	\end{equation}
	By \eqref{eqn:refine Jacobi once more}, \eqref{eqn:again refined estimate of gradient of h} and a careful computation, we infer
	\begin{equation}\label{eqn:final form of L}
		\begin{aligned}
			(\pd_t-\Delta)\phi_{2,1}=\zeta\bigg(\frac{z- h(y,t)}{4\log|t|}&\bigg)\bigg[(z- h)\overline{\mathbb I}^{\prime}|A(y,0,t)|^2-\bar{\mathbb I}^{\prime\prime}\bigg]|A(y,0,t)|^2\\&+2\frac{(n-1)^2}{R(t)^{4}}\zeta\bigg(\frac{z- h(y,t)}{4\log|t|}\bigg)\bar{\mathbb I}+\mathcal O_{\theta,\frac{\theta}{2}}(|t|^{-\frac{5}{2}}).
		\end{aligned}
	\end{equation}

	We next construct $\phi_{2,2}$. As in \eqref{eqn:formula of I}, there is a unique solution of
	\begin{equation}\label{eqn:formula of K}
		-\mathbb K^{\prime\prime}+W^{\prime\prime}(\mathbb G)\mathbb K=\bigg(z^2-\frac{\sigma_2}{\sigma_0}\bigg)\mathbb G^{\prime}(z),\quad \int_{-\infty}^{+\infty} \mathbb K(z)\mathbb G^{\prime}(z)=0.
	\end{equation}
	In fact, $K$ is given by the variation-of-parameters formula
	\begin{equation*}
		\mathbb K(z)=a_{\mathbb K}\mathbb G^{\prime}(z)-\mathbb G^{\prime}(z)\int_0^z\int_{-\infty}^s \big(\tau^2-\frac{\sigma_2}{\sigma_0}\big) \mathbb G^{\prime}(s)^{-2}\mathbb G^{\prime}(\tau)^2\de \tau\de s,
	\end{equation*}
	where $a_{\mathbb K}$ is a constant depending on $\G$. Combining this formula with \eqref{eqn:rate of g}, we obtain
	\begin{equation}\label{eqn:exp decay of K}
		\sum_{i=0}^3 |\mathbb K^{(i)}(z)|\lesssim e^{-\frac{7}{8}|z|}\ \text{when }|z|\ \text{is large}.
	\end{equation}
	We  define $\phi_{2,2}$ by
	\begin{equation}\label{eqn:definition of K}
		\phi_{2,2}:=(n-1)\zeta\bigg(\frac{z-\ h(y,t)}{4\log|t|}\bigg)\mathbb K(z- h(y,t))R(t)^{-3},
	\end{equation}
	where $\overline{\mathbb K}=\mathbb K(z- h(y,t))$. A direct calculation using \eqref{eqn:refined estimate of tilde h}, \eqref{eqn:refine Jacobi once more}, \eqref{eqn:again refined estimate of gradient of h}, and \eqref{eqn:formula of K} yields
	\begin{equation}\label{eqn:reduction of P}
		\begin{aligned}
			(\pd_t-\Delta)&
			\phi_{2,2}=-\frac{(n-1)}{R(t)^3}\zeta\bigg(\frac{z- h(y,t)}{4\log|t|}\bigg)\bar{\mathbb K}^{\prime\prime}+\mathcal O_{\theta,\frac{\theta}{2}}(|t|^{-\frac{5}{2}})
			\\&=\frac{(n-1)}{R(t)^3}\big[(z-h)^2-\frac{\sigma_2}{\sigma_0}\big]\h^{\prime}-W^{\prime\prime}(\h)\phi_{2,2}+\mathcal O_{\theta,\frac{\theta}{2}}(|t|^{-\frac{5}{2}})\\&
			=\frac{(n-1)}{R(t)^3}\big[z^2-\frac{\sigma_2}{\sigma_0}\big]\h^{\prime}-\frac{2(n-1)}{R(t)^3}z h\h^{\prime}-W^{\prime\prime}(\h)\phi_{2,2}+\mathcal O_{\theta,\frac{\theta}{2}}(|t|^{-\frac{5}{2}+2\alpha}).
		\end{aligned}
	\end{equation}

	We estimate the error term $\widehat \phi_2$ described in \eqref{eqn:expansion of phi when W is even}, which is $\phi-\phi_{2,1}-\phi_{2,2}$, as follows. By \eqref{eqn:final form of the reduction equation}, \eqref{eqn:final form of L} and \eqref{eqn:reduction of P}, we deduce that
	\begin{equation}\label{eqn:even-potential reduction equation}
		\begin{aligned}
			(\pd_t-\Delta)\widehat  \phi_{2}&+W^{\prime\prime}(\h) \widehat  \phi_{2}=\mathcal J(\Psi)\h^{\prime}-\frac{(n-1)}{R(t)^4}z^3\h^{\prime}+\frac{2z}{R(t)}\Delta_{0,t}h\h^{\prime}\\&-\zeta\bigg(\frac{z- h(y,t)}{4\log|t|}\bigg)(z-h)\bar{\mathbb I}^{\prime}|A(y,0,t)|^4-2\frac{(n-1)^2}{R(t)^{4}}\zeta\bigg(\frac{z- h(y,t)}{4\log|t|}\bigg)\bar{\mathbb I}\\&+\underbrace{2\frac{(n-1)}{R(t)^{3}}z h\h^{\prime}}_{\mathcal R}-\frac{1}{2}W^{\prime\prime\prime}(\h)\phi^2+\mathcal O_{\theta,\frac{\theta}{2}}(|t|^{-\frac{5}{2}+\alpha}).
		\end{aligned}
	\end{equation}
	We then estimate the terms on the right-hand side. Using \eqref{eqn:refined estimate of tilde h} to estimate \(\mathcal R\), \eqref{eqn:again refined estimate of gradient of h} to estimate the remaining terms, and the preceding expansions to absorb the cross terms from \(\phi^2-\widehat  \phi_{2}^2\), we obtain
	\begin{equation*}
		(\pd_t-\Delta)\widehat  \phi_{2}+W^{\prime\prime}(\h)\widehat  \phi_{2}=-\frac{1}{2}W^{\prime\prime\prime}(\h)\widehat  \phi_{2}^2+\mathcal O_{\theta,\frac{\theta}{2}}(|t|^{-2+\alpha}).
	\end{equation*}
	Moreover, \eqref{eqn:exp decay of K} implies
	\begin{equation}\label{eqn:Psi is almost orthogonal}
		\left\|\int \widehat \phi_2\h^{\prime}\right\|_{C^{2+\theta,1+\frac{\theta}{2}}(\mathcal S\cap \{s\leq t\})}=\mathcal O(|t|^{-5}).
	\end{equation}
	Thus, by the same argument as in Appendix \ref{proof of 8.19}, we conclude
	\begin{equation}\label{eqn:C2 estimate of Phi}
		\|\widehat \phi_2\|_{C^{2+\theta,1+\theta/2}(\{s\leq t\})}=\mathcal O(|t|^{-2+\alpha})
	\end{equation}
	for any $\theta\in (0,1)$. Combining this estimate with \eqref{eqn:definition of phi21} and \eqref{eqn:definition of K}, \eqref{eqn:estimate on phi2 and R2} follows.

	Furthermore, using this estimate and arguing as in the proof of Lemma
	\ref{lemma:second refined estimate of the Jacobi operator}, we obtain
	\begin{equation}\label{eqn:estimate for Phi when W is even}
		\| \mathcal J(\Psi)\|_{C^{\theta,\frac{\theta}{2}}(\mathcal I(t))}=\mathcal O(|t|^{-\frac{5}{2}+2\alpha}).
	\end{equation}
	A detailed derivation is provided in Appendix
	\ref{proof of estimate for Phi when W is even}. We now prove Proposition \ref{prop:refined estimate when W is even}.
	\begin{proof}[Proof of Proposition \ref{prop:refined estimate when W is even}]
		Fix an $\alpha\in (0,\frac{1}{2})$ and apply
		\eqref{eqn:estimate for Phi when W is even} with $\alpha/2$ in place of
		$\alpha$. Combining the resulting estimate with Lemma
		\ref{lemma:excess decay by blow-down} and repeating the argument used in
		the proof of Corollary
		\ref{coro:refined h estimate after translation}, we obtain a constant
		$\widetilde a_0\in\mathbb R$ such that
		\begin{equation*}
			\Psi-\widetilde a_0|t|^{-\frac{1}{2}}=\mathcal R,
		\end{equation*}
		where
		\begin{equation}\label{eqn:estimate of hot R}
			|\mathcal R|=\mathcal O(|t|^{-\frac{3}{2}+\alpha}),\quad
			|t|^{-\frac{\theta}{2}}|\pd_t \mathcal R|
			+[\pd_t \mathcal R]_{C^{\theta,\frac{\theta}{2}}(\mathcal I(t))}
			=\mathcal O(|t|^{-\frac{5}{2}+\alpha}).
		\end{equation}
		Thus, by the definition of $\Psi$, there exists $a_0$ such that
		\begin{equation}\label{eqn:expansion to tilde h}
			h=-A_0|t|^{-\frac{1}{2}}\log|t|+a_0|t|^{-\frac{1}{2}}+\mathcal R.
		\end{equation}
		Moreover, by \eqref{eqn:case when u=0}, \eqref{eqn:hat phi is of t 1.5} and the expansion of $\phi$, we conclude
		\begin{equation*}
			|f- h|\lesssim  |\mathbb I(f- h)||A(y,0,t)|^2+\mathcal O(|t|^{-\frac{3}{2}}).
		\end{equation*}
		Note that since $\mathbb I(0)=0$, we infer
		\begin{equation}\label{eqn:estimate of g-h}
			|f- h|=\mathcal O(|t|^{-\frac{3}{2}}).
		\end{equation}

		Furthermore, by differentiating \eqref{eqn:case when u=0} with respect to $t$ and applying \eqref{eqn:C2 estimate of Phi}, we find
		\begin{equation*}
			\begin{aligned}
				\mathbb G^{\prime}(f- h)(\pd_t&(f- h))=-\mathbb I^{\prime}(f- h)(\pd_t (f-h))|A(y,0,t)|^{2}\\&-(n-1)R(t)^{-3}\mathbb K^{\prime}(f- h)(\pd_t(f- h))+\mathcal O_{\frac{\theta}{2}}(|t|^{-2+\alpha}).
			\end{aligned}
		\end{equation*}
		Then, again by the oddness of $\mathbb I$, we deduce
		\begin{equation*}
			\|\pd_t f-\pd_t  h\|_{C^{\frac{\theta}{2}}(\mathcal I(t))}=\mathcal O(|t|^{-2+\alpha}).
		\end{equation*}
		Combining \eqref{eqn:estimate of hot R} with \eqref{eqn:expansion to tilde h} completes the proof.
	\end{proof}
	
	\section{Proof of the radial classification}\label{sec:proof-main-result}
	\subsection{Some preliminaries}
	Let $V$ denote the radially symmetric entire solution constructed in \cite{delPino}. By the construction, $V$ satisfies
	\begin{equation}\label{eqn:form of V}
		V(|x|,t)=\mathbb G(|x|-\rho(t))+\phi(|x|,t),
	\end{equation}
	where
	\begin{equation}\label{eqn:Del Pino's soltuon O1 nbd}
		\begin{aligned}
			\rho(t)=R(t)+\mathcal O(1)\ \text{and }\lim_{t\to-\infty}\phi(x,t)= 0\ \text{uniformly in }\R^n.
		\end{aligned}
	\end{equation}
	We first calculate the entropy of $V$. 
	\begin{lemma}
		\begin{equation}\label{eqn:V has finite entropy}
			E(V)=E(\mathbb S^{n-1}).
		\end{equation}
	\end{lemma}
	\begin{proof}
		For any fixed $t_0<0$, arbitrary $s_0>0$ and $y\in \R^n$, let $\tau_0=t_0+s_0$. By Proposition \ref{prop:monotonicity formula}, 
		\begin{equation}\label{eqn:entropy of the del pino solution in integral}
			\begin{aligned}
				(4\pi s_0)^{-\frac{(n-1)}{2}}\int_{\R^n} e^{-\frac{|x-y|^2}{4s_0}}\de \mu_V^{t_0}&=\big[4\pi (\tau_0-t_0)\big]^{-\frac{(n-1)}{2}}\int_{\R^n} e^{-\frac{|x-y|^2}{4(\tau_0-t_0)}}\de \mu_V^{t_0}\\&\leq \lim_{t\to-\infty}\big[4\pi (\tau_0-t)\big]^{-\frac{(n-1)}{2}}\int_{\R^n} e^{-\frac{|x-y|^2}{4(\tau_0-t)}}\de \mu_V^t.
			\end{aligned}
		\end{equation}
		For simplicity, we let $\lambda(t)=\tau_0-t$, and for any $\delta$, let 
		\begin{equation*}
			c=\sqrt{2(n-1)}-\delta,\quad C=\sqrt{2(n-1)}+\delta.
		\end{equation*}
		To calculate the limit in \eqref{eqn:entropy of the del pino solution in integral}, we estimate the integral on 
		\begin{equation*}
	\bigg\{x:|x|\leq c\sqrt{\lambda(t)}\bigg\}\bigcup  \bigg\{x:|x|\geq C\sqrt{\lambda(t)}\bigg\},\quad  \bigg\{x:c\sqrt{\lambda(t)}<|x|<C\sqrt{\lambda(t)}\bigg\}
		\end{equation*}
		respectively. 
		
	Concerning the first domain,	by Hypothesis ($\textbf{H2}$), Lemma \ref{lemma:exp decay} and \eqref{eqn:Del Pino's soltuon O1 nbd}, there exists a constant $N=N(\delta)$ such that 
		\begin{equation*}
			W(V(x,t))=W(V(x,t))-W(\operatorname{sign}(V(x,t)))\lesssim | V(x,t)-\operatorname{sign}(V(x,t))|^2\lesssim e^{-\frac{\sqrt{\lambda(t)}}{N}}
		\end{equation*}
		when $|x|\leq c \sqrt{\lambda(t)}$ or $|x|\geq C \sqrt{\lambda(t)}$. As a result,
		\begin{equation*}
			\big[4\pi \lambda(t)\big]^{-\frac{(n-1)}{2}}\bigg[\int_{|x|\leq c \sqrt{\lambda(t)}}+\int_{|x|\geq C \sqrt{\lambda(t)}}e^{-\frac{|x-y|^2}{4\lambda(t)}}W(V(x,t))\de x\bigg]\lesssim \lambda(t)^{\frac{1}{2}}e^{-\frac{\sqrt{\lambda(t)}}{N}}.
		\end{equation*}

Concerning the second domain, by a change of variables and \eqref{eqn:form of V}, we deduce that
		\begin{equation*}
			\begin{aligned}
				&[4\pi\lambda(t)]^{-\frac{(n-1)}{2}}\int_{c\sqrt{\lambda(t)}\leq |x|\leq C \sqrt{\lambda(t)}}e^{-\frac{|x-y|^2}{4\lambda(t)}}W(V(x,t))\\
				=&(4\pi)^{-\frac{n-1}{2}}\lambda(t)^{\frac{1}{2}}\int_c^C W(\mathbb G(\lambda(t)^{\frac{1}{2}}r-\rho(t))+\phi((\lambda(t)^{\frac{1}{2}}r,t))r^{n-1}\int_{\pd B_1}e^{-\frac{|r\omega-\frac{y}{\sqrt{\lambda(t)}}|^2}{4}}\de \omega\de r\\
				\leq &\underbrace{\bigg[(4\pi)^{-\frac{n-1}{2}}C^{n-1}n\omega_{n}e^{-\frac{|c-\varepsilon(t)|^2}{4}}\bigg]}_{I}\int_{c\sqrt{\lambda(t)}-\rho(t)}^{C\sqrt{\lambda(t)}-\rho(t)}W(\mathbb G(z)+\phi(z+\rho(t),t))\de z,
			\end{aligned}
		\end{equation*}
		where $\varepsilon(t)=\frac{|y|}{\sqrt{\lambda(t)}}$. Similarly, we infer
		\begin{equation*}
			\begin{aligned}
				\underbrace{\bigg[(4\pi)^{-\frac{n-1}{2}}c^{n-1}n\omega_{n}e^{-\frac{|C+\varepsilon(t)|^2}{4}}\bigg]}_{\mathrm{II}}&\int_{c\sqrt{\lambda(t)}-\rho(t)}^{C\sqrt{\lambda(t)}-\rho(t)}W(\mathbb G(z)+\phi(z+\rho(t),t))\de z\\
				&\leq  (4\pi\lambda(t))^{-\frac{(n-1)}{2}}\int_{c\sqrt{\lambda(t)}\leq |x|\leq C \sqrt{\lambda(t)}}e^{-\frac{|x-y|^2}{4\lambda(t)}}W(V(x,t)).
			\end{aligned}
		\end{equation*}
	
		To conclude the proof, we first let $t\to-\infty$ and then let $c,C\to \sqrt{2(n-1)}$. Note also
		\begin{equation*}
			\mathrm{I}\to E(\mathbb S^{n-1}),\quad \mathrm{II}\to E(\mathbb S^{n-1})\quad \text{as c, C}\to \sqrt{2(n-1)}\ \text{and }t\to-\infty.
		\end{equation*}
	
	Combining all the previous estimates, applying \eqref{eqn:invariance of shrinking sphere}, Lemma \ref{lemma:exp decay} and \eqref{eqn:Del Pino's soltuon O1 nbd}, we deduce that 
		\begin{equation*}
			\limsup_{t\to-\infty}(4\pi (\tau_0-t))^{-\frac{(n-1)}{2}}\int e^{-\frac{|x-y|^2}{4(\tau_0-t)}}W(V(x,t))\de x\leq E(\mathbb S^{n-1})\int_{-\infty}^{\infty}W(\G(z))\de z.
		\end{equation*}
		This estimate, together with Lemma \ref{lemma:modica inequality}, implies $E(V)\leq E(\mathbb S^{n-1})<\infty$.  Theorem \ref{thm:Ilmanen theorem} and \eqref{eqn:Del Pino's soltuon O1 nbd} show that the support of the blow-down limit is $\mathcal S_{n-1}^t$. The assertion then follows from Theorem \ref{thm:Tonegawa2003} and Proposition \ref{prop:backward conelike function}.
	\end{proof}
	\begin{rmk}
		Alternatively, we can prove that $E(V)=E(\mathbb S^{n-1})$  by showing that for any $\{\varepsilon_i\}_i\to 0$, $\sigma_0^{-1}\mu_{V_{\varepsilon_i}}^{-1}\rightharpoonup \|\mathcal S_{n-1}^{-1}\|$, and then using Lemma \ref{lemma:weak convergence implies the entropy}.
	\end{rmk}
	This lemma implies $V$ satisfies the hypothesis in Proposition \ref{prop:rigidity result}, thus all the results from Sections \ref{sec:Improvement of excess}-\ref{sec:asymptotic expansion} apply to $V$. For convenience, we now record the resulting expansions and introduce some
	notation. There exist constants $T,a,b$ such that the following statements hold.
	\begin{itemize}
		\item When $t\leq -T$, $\{V=0\}$ is the graph of $g$ over the shrinking sphere, and $g$ satisfies
		\begin{equation}\label{eqn:graph of V}
			g(t)=B+A |t|^{-\frac{1}{2}}\log|t|+b |t|^{-\frac{1}{2}}+\mathcal O(|t|^{-1}).
		\end{equation}
		Moreover, when $|z|\leq 3\log|t|$, we can decompose $V$ as
		\begin{equation}\label{eqn:expansion of V}
			V(x,t)=V(y,z,t)=\mathbb G(z-g(t))+\mathcal O(|t|^{-1})=\mathbb G(z-g(t))+\mathcal R_V.
		\end{equation}
		\item When $t\leq -T$, $\{u=0\}$ is the graph of a function $f$ over the shrinking sphere, where $f$ satisfies
		\begin{equation}\label{eqn:graph of u}
			f(y,t)=B+A |t|^{-\frac{1}{2}}\log|t|+a |t|^{-\frac{1}{2}}+\mathcal O(|t|^{-1}).
		\end{equation}
		Moreover, when $|z|\leq 3\log|t|$, we can decompose $u$ as
		\begin{equation}\label{eqn:expansion of u}
			u(x,t)=u(y,z,t)=\mathbb G(z-f(y,t))+\mathcal O(|t|^{-1})=\mathbb G(z-f(y,t))+\mathcal R_u.
		\end{equation}
		\item We choose a universal $N$ such that when $t\leq -T$,
		\begin{equation*}
			\bigg\{|u|\leq \frac{1+\gamma}{2}\bigg\}\subset \mathcal B_N(\mathcal S_{n-1}^t).
		\end{equation*}
		Then let
		\begin{equation}\label{eqn:lower bound of G prime}
			c_1=\inf_{|z|\leq N+|B|}\mathbb G^{\prime}(z)>0,\quad c_2=\sup_{|z|\leq N+|B|}\mathbb G^{\prime}(z),\quad c_3=\sup |\G^{\prime\prime}(z)|.
		\end{equation}
		\item We also choose a sufficiently large $C\geq \max\{|a|,|b|\}$ such that when $t\leq - T$,
		\begin{equation}\label{eqn:upper bound of hot}
			|\mathcal R_u|+|\mathcal R_V|\leq C|t|^{-1}.
		\end{equation}
		\item Finally, for any $\lambda\in \R$, define $V^{\lambda}$ by
		\begin{equation*}
			V^{\lambda}(x,t):=V(x,t+\lambda).
		\end{equation*}
	\end{itemize}
	\begin{rmk}
		Since $V$ is radially symmetric, there is no need to perform the spatial
		translation described in Subsection \ref{subsec:spatial translation}.
		
	Denote by $h_V$ the function given in Lemma \ref{lemma:best approximation in polar coordinates} corresponding to $V$. By Corollary \ref{coro:refined h estimate after translation}, \eqref{eqn:refined Jacobi to -3/2} and standard parabolic estimates, we obtain
		\begin{equation}\label{9.1}
			\nabla_{0,t}h_V=\nabla \psi_V=\beta_V\bigg(\nabla_{0,t}\frac{y}{|y|}\bigg)+\mathcal O(|t|^{-1+\alpha}).
		\end{equation}
	By \eqref{eqn:refined estimate of phi} again, we infer
		\begin{equation*}
			|\nabla_{0,t}(g-h_V)|\lesssim |\nabla \phi_V|=\mathcal O(|t|^{-1}).
		\end{equation*}
		Combining the last two estimates yields
		\begin{equation*}
			0=\nabla_{0,t}g=\beta_V\bigg(\nabla_{0,t}\frac{y}{|y|}\bigg)+\mathcal O(|t|^{-1+\alpha}).
		\end{equation*}
		Since $\alpha<\frac{1}{2}$, by letting $|t|\to\infty$, we see $\beta_V=0$. 
        Hence \eqref{9.1} is reduced to
		\begin{equation}\label{9.2}
			\nabla_{0,t}h_V=\nabla \psi_V=\mathcal O(|t|^{-1+\alpha}).
		\end{equation}
	\end{rmk}
	
	\subsection{Proof of Theorems \ref{thm:radial classification} and \ref{thm:radially classification when W even}}
	Now we use the sliding method to prove Theorems \ref{thm:radial classification} and \ref{thm:radially classification when W even}.
	
	We first show the sliding method can be started.
	\begin{lemma}\label{lemma:start sliding}
		There exists $\hat T\geq T$ such that
		\begin{equation*}
			\mathcal I_1:=\{\lambda:u\leq V^{\lambda}\ \text{when }t\leq -\hat  T\}\neq \emptyset,\quad \mathcal I_2:=\{\lambda:u\geq V^{\lambda}\ \text{when }t\leq -\hat  T\}\neq \emptyset.
		\end{equation*}
		Furthermore, set
		\begin{equation*}
			\lambda_0=\frac{2(b-a)}{\sqrt{2(n-1)}}.
		\end{equation*}
		We have
		\begin{equation*}
			\lambda_{\ast}:=\inf\{\lambda\in \mathcal I_1\}\geq \lambda_0,\quad \lambda_{\ast\ast}:=\sup\{\lambda\in \mathcal I_2\}\leq \lambda_0.
		\end{equation*}
	\end{lemma}
	\begin{proof}
		We prove only the conclusion for $\mathcal I_1$; the proof for $\mathcal I_2$ is analogous. The proof will be divided into two steps.
		
		\textbf{Step 1: Showing that $\mathcal I_1$ is nonempty.}

		Let us fix some $\lambda>\lambda_0$, and choose $\hat T$ such that 
		\begin{equation*}
			-\hat T+\lambda\leq -T,\quad \frac{|\lambda|}{\hat T}\leq \frac{1}{10}.
		\end{equation*}
		We also decompose the domain $\R^n\times \{t\leq -\hat T\}$ as
		\begin{equation*}
			\R^n\times \{t\leq -\hat T\}=\{|u|\leq \frac{1+\gamma}{2}\}\bigcup \{u>\frac{1+\gamma}{2}\}\bigcup \{u<-\frac{1+\gamma}{2}\}:=\Omega_1\bigcup \Omega_2\bigcup \Omega_3.
		\end{equation*}
		We treat the three regions separately.

		{\it Case 1:  The comparison in $\Omega_1$.}

		By \eqref{eqn:graph of V} and direct calculation, we conclude that $\{	V^{\lambda}(x,t)=0\}=\{V(x,t+\lambda)=0\}$ is the graph of a function $g^{\lambda}(t)$ over $\mathcal S$. In addition, 
		\begin{equation}\label{eqn:expansion for g lambda}
			g^{\lambda}(t)=B+A|t|^{-\frac{1}{2}}\log|t|+\bigg(b-\frac{\sqrt{2(n-1)}}{2}\lambda\bigg)|t|^{-\frac{1}{2}}+\mathcal O(|t|^{-1}).
		\end{equation}
		Then \eqref{eqn:expansion of V} implies 
		\begin{equation}\label{eqn:expansion for V lambda}
			V^{\lambda}(x,t)=\mathbb G(z-g^{\lambda}(t))+\mathcal O(|t|^{-1}).
		\end{equation}
	
	Set 
		\begin{equation*}
			\Lambda= b-\frac{\sqrt{2(n-1})}{2}\lambda-a
		\end{equation*}
		for simplicity. By \eqref{eqn:expansion of V}, \eqref{eqn:expansion of u}, \eqref{eqn:lower bound of G prime} and \eqref{eqn:upper bound of hot}, we conclude
		\begin{equation}\label{eqn:difference of u and V lambda}
			\begin{aligned}
				u-V^{\lambda}&\leq \mathbb G^{\prime}(z-f(y,t)) \Lambda|t|^{-\frac{1}{2}}+C|t|^{-1}\\&\leq \G^{\prime}(z-B)\Lambda|t|^{-\frac{1}{2}}+|c_3\Lambda A ||t|^{-1}\log|t|+2C|t|^{-1}\\&\leq c_1 \Lambda|t|^{-\frac{1}{2}}+c_3|A \Lambda||t|^{-1}\log|t|+2C|t|^{-1}.
			\end{aligned}
		\end{equation}
		Thus by first choosing $\lambda_1$ and then choosing $\hat T$,  we have $\Lambda<0$ and hence 
		\begin{equation}\label{eqn:Case in Omega1}
			u\leq V^{\lambda_1}\ \text{in }\Omega_1.
		\end{equation}

		{\it Case 2: The comparison in $\Omega_2$.}

		Let $\varphi=u-V^{\lambda_1}$. By enlarging $|\hat{T}|$ further, and using \eqref{eqn:expansion for g lambda} and \eqref{eqn:expansion for V lambda}, we deduce that $V^{\lambda_1}\geq \gamma$ in $\Omega_2$. Then by Hypothesis \textbf{(H2)}, we have
\[\partial_t\varphi-\Delta\varphi\leq -\frac{\kappa}{2}\varphi \quad \text{in } \Omega_2\cap\{\varphi>0\}.\]
   By an estimate similar to \eqref{eqn:difference of u and V lambda}, we see $\varphi(x,t)\to0$ as $t\to-\infty$.   By \eqref{eqn:graph of V} and \eqref{eqn:graph of u}, for any $t$ fixed, as $|x|\to+\infty$, both $\dist((x,t), \{u=0\})$ and $\dist((x,t),\{V^{\lambda_1}=0\})$ tend to infinity. Then Hypothesis ($\textbf{H2})$ and Lemma \ref{lemma:exp decay} imply $\varphi(x,t)\to0$ as $|x|\to+\infty$.    
  By these three facts,  the maximum principle  implies that $\varphi\leq 0$ in $\Omega_2$, or equivalently,
		\begin{equation}\label{eqn:Case in Omega2}
			u\leq V^{\lambda_1}\ \text{in }\Omega_2.
		\end{equation}

		{\it Case 3: The comparison in $\Omega_3$.}

		By an argument similar to that in Case $2$, we conclude
		\begin{equation}\label{eqn:Case in Omega3}
			u\leq V^{\lambda_1}\ \text{in }\Omega_3.
		\end{equation}
		Combining \eqref{eqn:Case in Omega1}, \eqref{eqn:Case in Omega2} and \eqref{eqn:Case in Omega3}, we obtain $\lambda_1\in \mathcal I_1$.

		{\bf Step 2: Obtaining the lower bound of $\lambda_{\ast}$}

		By the same argument in proving \eqref{eqn:difference of u and V lambda}, when $\lambda<\lambda_0$, we get
		\begin{equation}\label{eqn:difference of u and V lambda 2}
			u-V^{\lambda}\geq c_1 \Lambda|t|^{-\frac{1}{2}}-c_3|A\Lambda| |t|^{-1}\log|t|-2C |t|^{-1}
		\end{equation}
        in $\Omega_1$. Now suppose $\lambda_{\ast}<\lambda_0$. Then \eqref{eqn:difference of u and V lambda 2} implies $u>V^{\lambda}$ as $t\to-\infty$, which contradicts the definition of $\lambda_{\ast}$.
		
		Combining the conclusions from these two steps, we finish the proof.
	\end{proof}
	\begin{lemma}\label{lemma:lambda is 0}
		If $V^{\lambda_{\ast}}\not\equiv u$, then $\lambda_{\ast}=\lambda_0$.
	\end{lemma}
	\begin{proof}
		Let $\varphi=u-V^{\lambda_\ast}$. By the strong maximum principle, we conclude
		\begin{equation}\label{eqn:large everywhere}
			V^{\lambda_\ast}>u\ \text{everywhere}.
		\end{equation}
		Moreover, the definition of $\lambda_{\ast}$ implies for any $\lambda<\lambda_{\ast}$, there exists an $X_{\lambda}$ such that $u(X_{\lambda})>V^{\lambda}(X_{\lambda})$. Furthermore, the same reasoning as in the proof of Lemma \ref{lemma:start sliding} shows that we may assume $X_{\lambda}\in \{|u|\leq \gamma\}$.

		Now suppose the assertion of the lemma is false. Then there exists some $\delta>0$ such that 
		\begin{equation*}
			\lambda_{\ast}\geq \lambda_0+2\delta.
		\end{equation*}
		Let
		\begin{equation*}
			\lambda_k=\lambda_{\ast}-\frac{1}{k}.
		\end{equation*}
		Then \eqref{eqn:difference of u and V lambda} implies there exist $T_{\ast}$ and $k_0$ such that for any $k\geq k_0$, $V^{\lambda_k}(X)>u(X)$ in $\{|u|\leq \gamma\}\cap \{t\leq -T_{\ast}\}$. This fact shows that $X_{k}=X_{\lambda_k}\in \{|u|\leq \gamma\} \cap \{t\in [-T_{\ast},-\hat T]\}$. On the other hand, we may assume $X_{k}\to X_{\infty}\in \{|u|\leq\gamma\}\cap \{t\in [-T_{\ast},-\hat T]\}$. By passing to the limit, we conclude $u(X_{\infty})\geq V^{\lambda_{\ast}}(X_{\infty})$, which contradicts \eqref{eqn:large everywhere}.
	\end{proof}
	We can now prove that $u$ is radially symmetric.
	\begin{prop}\label{prop:u is radial symmetric}
		\(V^{\lambda_0}\equiv u\).
	\end{prop}
	\begin{proof}
		The sets \(\mathcal I_1\) and \(\mathcal I_2\) are closed by continuity in
		\(\lambda\).  If either \(V^{\lambda_\ast}\equiv u\) or
		\(V^{\lambda_{\ast\ast}}\equiv u\) on the ancient region, then \eqref{eqn:difference of u and V lambda} or \eqref{eqn:difference of u and V lambda 2} forces the corresponding parameter to equal \(\lambda_0\).
		Uniqueness for the Cauchy problem then extends the identity to all time.

		Otherwise Lemma \ref{lemma:lambda is 0} implies $\lambda_{\ast}=\lambda_{\ast\ast}=\lambda_0$, which contradicts \eqref{eqn:large everywhere}.
	\end{proof}
	
	\begin{proof}[Proof of Theorem \ref{thm:radial classification}]
		The first two conclusions follow from Proposition \ref{prop:Asymptotic expansion} and Proposition \ref{prop:u is radial symmetric}.

		In addition, since $u$ is radially symmetric, by repeating the proof of Lemma \ref{lemma:best approximation in polar coordinates}, we can let $\mathcal X=(-\infty,-T_0]$ instead of $\mathcal X=\{(x,t):(x,t)\in (\mathcal S_{n-1}^t,t),t\leq -T_0\}$. As a consequence, we conclude that $h$ depends only on $t$, and we can decompose $u$ as
		\begin{equation*}
			u=\h(z,t)+\phi(z,t)=\bar\G(z-h(t),t)+\phi(z,t).
		\end{equation*}
		Moreover, the third conclusion of Theorem \ref{thm:radial classification} follows from Proposition \ref{prop:Asymptotic expansion} and \eqref{eqn:hat phi is of t 1.5}.
	\end{proof}
	\begin{proof}[Proof of Theorem \ref{thm:radially classification when W even}]
		The results follow from Proposition \ref{prop:refined estimate when W is even} and \eqref{eqn:C2 estimate of Phi}.
	\end{proof}

	\appendix
	
 	\section{Mean curvature equations of  small normal graphs}\label{sec:Mean curvature equations of  small normal graphs}
 
 In this appendix we derive the equation satisfied by a function whose graph is taken over a moving sphere $\mathcal{M}_{t_0,\xi_0}$. After the spatial translation, we may assume $\xi_0=0$. Thus the reference surface is the shrinking sphere with a time perturbation. For simplicity we denote $\widetilde R(t)=\sqrt{-2(n-1)(t+t_0)}$. Roughly speaking, the following result states that if $\Sigma^t$ can be written as the graph of a function $f$ over $\mathcal M_{t_0,0}$ and $f$ is small in a suitable sense, then we can derive an equation of the form
 \begin{equation*}
 \dot{X}-H_{\Sigma^t}=\pd_t f-\Delta_{\mathcal M_{t_0,0}}f-\frac{(n-1)f}{\widetilde R(t)^2}+\text{h.o.t}.
 \end{equation*}
In other words, the mean curvature flow is linearized to the Jacobi equation.

 \begin{lemma}\label{lemma:calculation of the MCF equation}
 	For any $T_2>T_1>0$, suppose that for every $t\in[-T_2,-T_1]$, $\Sigma^t$ can be written as the graph of a function $f$ over $\mathcal M^t=\pd B_{\widetilde R(t)}$, and
 	\begin{equation}\label{eqn:basic assumption}
 		|f(y,t)|\leq \frac{1}{10}|t|^{1/2},\quad |\nabla_{\pd B_{\widetilde R(t)}}f(y,t)|\leq \frac{1}{10},\quad |\nabla^2_{\pd B_{\widetilde R(t)}}f(y,t)|\leq \frac{1}{10}|t|^{-\frac{1}{2}},\quad |t_0|\leq \frac{1}{200}T_1.
 	\end{equation}
 	Then we have
 	\begin{equation*}
 		\partial_t f - \Delta_{\mathcal{M}^t} f - |A_{\mathcal{M}^t}|^2 f = L(y,t)
 		\quad\text{for }t\in[-T_2,-T_1],
 	\end{equation*}
 	and there exists a universal constant $C$ such that
 	\begin{equation}\label{eqn:Holder norm of the L in MCF}
 		\begin{aligned}
 			|L |\leq &| H_{\Sigma^t} - \dot{X} | \\&+ C\bigg(\frac{|f|^2}{\widetilde R^3(t)} +\frac{|\nabla_{\mathcal M^t}f|^2}{\widetilde R(t)}+\frac{|f||\Delta_{\mathcal M^t}f|}{\widetilde R(t)}+|\pd_t f||\nabla_{\mathcal M^t}f|^2\bigg).
 		\end{aligned}
 	\end{equation}
 \end{lemma}
 \begin{proof}
 	We work in the Fermi coordinates with respect to the shrinking sphere. Write the surface as
 	\begin{equation*}
 		\Sigma^t =(y, f(y,t), t)= \bigg( f(y,t) + \widetilde R(t) \bigg) \nu(y),
 	\end{equation*}
 	where $\nu(y)$ is the outward unit normal to $\mathcal M^t$. Then a basis of tangent vectors to $\Sigma^t$ is given by
 	\begin{equation}\label{eqn:tangent vector}
 		\begin{aligned}
 			X_{i,\Sigma^{t}}(y)&=\bigg(\delta_{im}-fA_{ij,\mathcal M^t}g^{jm,\mathcal M^t}(y)\bigg) X_{m,\mathcal M^t}(y)+\pd_if\nu_{\mathcal M^t}(y)\\&=\bigg(1+\frac{f}{\widetilde R(t)}\bigg)X_{i,\mathcal M^t}(y)+\pd_i f\nu_{\mathcal M^t}(y).
 		\end{aligned}
 	\end{equation}
 	The restricted metric on $\Sigma^t$ is
 	\begin{equation}\label{eqn:first fundamental form}
 		g_{\Sigma^{t}}(y)=\bigg(1+\frac{f}{\widetilde R(t)}\bigg)^2 g_{\mathcal M^t}(y)+Df\otimes Df.
 	\end{equation}
 	Its inverse is given by the Sherman--Morrison formula:
 	\begin{equation}\label{eqn:inverse matrix of the first fundamental form}
 		g^{-1}_{\Sigma^{t}}(y)=\bigg(1+\frac{f}{\widetilde R(t)}\bigg)^{-2}g_{\mathcal M^t}^{-1}\bigg(\operatorname*{Id}-\frac{(1+\frac{f}{\widetilde R(t)})^{-2}Df\otimes Dfg_{\mathcal M^t}^{-1}}{1+(1+\frac{f}{\widetilde R(t)})^{-2}|\nabla_{\mathcal M^t}f|^2}\bigg).
 	\end{equation}
 	Combining \eqref{eqn:tangent vector} and \eqref{eqn:inverse matrix of the first fundamental form} gives
 	\begin{equation}\label{eqn:normal vector of the nodal set}
 		\nu_{\Sigma^{t}}(y)=\frac{\nu_{\mathcal M^t}(y)-\frac{\widetilde R(t)}{f+\widetilde R(t)}\nabla_{\mathcal M^t}f}{|\nu_{\mathcal M^t}(y)-\frac{\widetilde R(t)}{f+\widetilde R(t)}\nabla_{\mathcal M^t}f|}.
 	\end{equation}
 	By orthogonality, we have
 	\begin{equation*}
 		\bigg|\nu_{\mathcal M^t}-\frac{\widetilde R(t)}{\widetilde R(t)+f}
 		\nabla_{\mathcal M^t}f\bigg|^2=\frac{(f+\widetilde R(t))^2+\widetilde R^2(t)|\nabla_{\mathcal M^t}f|^2}{(f+\widetilde R(t))^2}=:\frac{D^2}{(f+\widetilde R(t))^2}.
 	\end{equation*}
 	Recall that we have the identity
 	\begin{equation*}
 		\pd_j X_{i,\mathcal M^t}=\Gamma_{i,j}^kX_{k,\mathcal M^t}+A_{ij}\nu.
 	\end{equation*}
 	Combining \eqref{eqn:tangent vector}, \eqref{eqn:normal vector of the nodal set}, and the last two identities, the coefficients of the second fundamental form $A_{ij,\Sigma^t} = \partial_j X_i\cdot \nu_{\Sigma^t}$ can be written as
 	\begin{equation}\label{eqn:second fundamental form as the graph on shrinking sphere}
 		\begin{aligned}
 			A_{ij,\Sigma^{t}}(y)&=\frac{f+\widetilde R(t)}{D}\bigg(\nu-\frac{\widetilde R(t)}{f+\widetilde R(t)}\nabla_{\mathcal M^t}f\bigg)\cdot\bigg[\bigg(1+\frac{f}{\widetilde R(t)}\bigg)\pd_j X_{i,\mathcal M^t}+\pd_{ij}f\nu+\frac{\pd_if}{\widetilde R(t)} X_{j,\mathcal M^t}+\frac{\pd_j f}{\widetilde R(t)}X_{i,\mathcal M^t}\bigg]\\&=\frac{f+\widetilde R(t)}{D}\bigg[\bigg(1+\frac{f}{\widetilde R(t)}\bigg)A_{ij,\mathcal M^t}+\pd_{ij}f-\pd_j X_i\cdot \nabla_{\mathcal M^t}f-2\frac{\pd_i f\pd_j f}{f+\widetilde R(t)}\bigg]\\&=\frac{f+\widetilde R(t)}{D}\bigg[\bigg(1+\frac{f}{\widetilde R(t)}\bigg)A_{ij,\mathcal M^t}+\pd_{ij}f-\Gamma_{i,j}^l \pd_l f-2\frac{\pd_i f\pd_j f}{f+\widetilde R(t)}\bigg].
 		\end{aligned}
 	\end{equation}
 	Now we can compute the mean curvature term
 	\begin{equation*}
 		H_{\Sigma^t}=g_{\Sigma^t}^{ij}A_{ij,\Sigma^t}.
 	\end{equation*}
 	Using \eqref{eqn:inverse matrix of the first fundamental form} and \eqref{eqn:second fundamental form as the graph on shrinking sphere}, together with the smallness assumptions \eqref{eqn:basic assumption}, we first conclude
 	\begin{equation*}
 		\begin{aligned}
 			\frac{(f+\widetilde R(t))^2}{D\widetilde R(t)}g^{ij,\Sigma^{t}}A_{ij,\mathcal M^t}&=\frac{\widetilde R(t)}{D}\bigg[H_{\mathcal M^t}-\frac{(\frac{\widetilde R(t)}{f+\widetilde R(t)})^2\pd_i f\pd_j fg^{ii,\mathcal M^t}g^{jj,\mathcal M^t}A_{ij,\mathcal M^t}}{1+(1+\frac{f}{\widetilde R(t)})^{-2}|\nabla_{\mathcal M^t}f|^2}\bigg]\\&=\frac{\widetilde R(t)}{D}\bigg[H_{\mathcal M^t}-\frac{1}{\widetilde R(t)}\mathcal O(|\nabla_{\mathcal M^t}f|^2)\bigg]\\&=H_{\mathcal M^t}+|A_{\mathcal M^t}|^2f+\frac{\mathcal O(|f|^2)}{\widetilde R(t)^3}+\frac{\mathcal O(|\nabla_{\mathcal M_t}f|^2)}{\widetilde R(t)}.
 		\end{aligned}
 	\end{equation*}
 	We also deduce
 	\begin{equation*}
 		\begin{aligned}
 			\frac{f+\widetilde R(t)}{D}\bigg[\pd_{ij}f-\Gamma_{i,j}^k\pd_k f\bigg]g^{ij,\Sigma^{t}}&=\frac{\widetilde R^2}{(f+\widetilde R)D}\bigg[\Delta_{\mathcal M^t}f+\frac{1}{\widetilde R(t)}\mathcal O(|\nabla_{\mathcal M_t}f|^2)\bigg]\\&
 			=\Delta_{\mathcal M^t}f+\frac{\mathcal O(|f|)|\Delta_{\mathcal M^t}f|}{\widetilde R(t)}+\frac{1}{\widetilde R(t)}\mathcal O(|\nabla_{\mathcal M^t}f|^2),
 		\end{aligned}
 	\end{equation*}
 	and
 	\begin{equation*}
 		\frac{\partial_i f \partial_j f}{D} g^{ij,\Sigma^t} = \frac{1}{\widetilde R(t)}\mathcal{O}(|\nabla_{\mathcal M^t} f|^2).
 	\end{equation*}
 	Assembling these contributions yields
 	\begin{equation}\label{eqn:representation of the mean curvature}
 		H_{\Sigma^t} = H_{\mathcal{M}^t} + \Delta_{\mathcal{M}^t} f + |A_{\mathcal{M}^t}|^2 f + \frac{\mathcal O(|f|)|\Delta_{\mathcal M^t}f|}{\widetilde R(t)}+\frac{1}{\widetilde R(t)}\mathcal O(|\nabla_{\mathcal M_t}f|^2)+\frac{\mathcal O(|f|^2)}{\widetilde R^3(t)}.
 	\end{equation}
 	Next, a direct calculation gives
 	\begin{equation}\label{eqn:representation of dot X}
 		\begin{aligned}
 			\dot{X} = \frac{\partial X}{\partial t}&\cdot \nu_{\Sigma^t}
 			= \left[ \partial_t f - \frac{n-1}{\widetilde R(t)} \right] \bigg(1+\mathcal O(|\nabla_{\mathcal M_t}f|^2)\bigg)\\&=\left[ \partial_t f - \frac{n-1}{\widetilde R(t)} \right]+\frac{\mathcal O(|\nabla_{\mathcal M_t}f|^2)}{\widetilde R(t)}+\mathcal O(|\pd_t f||\nabla_{\mathcal M^t}f|^2)
 		\end{aligned}
 	\end{equation}
 	Combining \eqref{eqn:representation of the mean curvature} and \eqref{eqn:representation of dot X} completes the proof.
 \end{proof}

	\section{Proof of some technical results}\label{appendix:Some technical results}
	
	In this appendix, we collect the proof of some technical results used in the paper.
	
\subsection{Proof of Lemma \ref{lemma:weak convergence implies the entropy}}\label{appendix: proof of weak convergence implies the entropy}	
	 
		The main tool used in this proof is the weighted monotonicity formula given in \cite{Nguyen-Wang1}*{Theorem  4.1}. More precisely, fix $X\in \R^n\times \R$, $R>0$ and define
		\begin{equation*}
			\varphi_R(y,s)=1+\frac{2n(t-s)-|x-y|^2}{R^2},\quad \rho_R(y,s)=\varphi_R(y,s)^3_+.
		\end{equation*}
		A	direct calculation gives
		\begin{equation*}
			\pd_s \rho_R(y,s)=-\frac{6n}{R^2}[\varphi_R(y,s)_+]^2,\quad D_{ij} \rho_R(y,s)=-\frac{6}{R^2}\delta_{ij}[\varphi_R(y,s)_+]^2+\frac{24}{R^4}(x_i-y_i)(x_j-y_j)\varphi_R(y,s)_+.
		\end{equation*}
		Thus we have
		\begin{equation*}
			\pd_s \rho_R \bigg(\frac{|\nabla u|^2}{2}+W(u)\bigg)+\sum_{i,j}\bigg(D_i uD_j u-\frac{|\nabla u|^2}{2}\delta_{ij}-W(u)\delta_{ij}\bigg)D_{ij}\rho_R\leq 0.
		\end{equation*}
		For any $\tau<t$, choose $i_0$ large such that when $i\geq i_0$, $-\varepsilon_i^{-2}\leq \tau$. For any $i\geq i_0$, \cite{Nguyen-Wang1}*{Theorem  4.1} implies 
		\begin{equation}\label{eqn:apply weighted monotonicity formula}
			\begin{aligned}
				&	[4\pi (t-\tau)]^{-\frac{n-1}{2}}\int_{\R^n} e^{-\frac{|x-y|^2}{4(t-\tau)}}\rho_{R \varepsilon_i^{-1}}(y,\tau)\de \mu_u^{\tau}
				\\
				&\leq  [4\pi (t+\varepsilon_i^{-2})]^{-\frac{n-1}{2}}\int_{\R^n} e^{-\frac{|x-y|^2}{4(t+\varepsilon_i^{-2})}}\rho_{R \varepsilon_i^{-1}}(y,-\varepsilon_i^{-2})\de \mu_u^{-\varepsilon_i^{-2}}\\
				&=[4\pi (t+\varepsilon_i^{-2})]^{-\frac{n-1}{2}}\varepsilon_i^{1-n}\int_{\R^n} e^{-\frac{\varepsilon_i^{-2}|\varepsilon_i x-y|^2}{4(t+\varepsilon_i^{-2})}}\bigg[1+\frac{2n(\varepsilon_i^2 t+1)-|\varepsilon_ix-y|^2}{R^2}\bigg]_+^3\de \mu_i^{-1}.
			\end{aligned}
		\end{equation}
		Set 
		\begin{equation*}
			f_{i,R}(y)=e^{-\frac{\varepsilon_i^{-2}|\varepsilon_i x-y|^2}{4(t+\varepsilon_i^{-2})}}\bigg[1+\frac{2n(\varepsilon_i^2 t+1)-|\varepsilon_ix-y|^2}{R^2}\bigg]_+^3,\quad f_{\infty,R}(y)=e^{-\frac{|y|^2}{4}}\bigg[1+\frac{2n-|y|^2}{R^2}\bigg]_+^3.
		\end{equation*}
		We see that there exists a compact set $K=K(R,x,t)$ such that $\spt f_{i,R}\subset K$ and $\|f_{i,R}-f_{\infty,R}\|_{\infty}\to 0$. We also have
		\begin{equation*}
			[4\pi (t+\varepsilon_i^{-2})]^{-\frac{n-1}{2}}\varepsilon_i^{1-n}\to (4\pi)^{-\frac{n-1}{2}}.
		\end{equation*}
		Furthermore, since $\sigma_0^{-1}\mu_i^{-1}\rightharpoonup \|\mathcal S_{n-1}^{-1}\|$ implies 
		\begin{equation*}
			\sigma_0^{-1} \limsup \mu_i^{-1}(K)\leq \|\mathcal S_{n-1}^{-1}\|(K),
		\end{equation*}
		it follows that 
		\begin{align}\label{eqn:limiting truncated case}
			[4\pi (t+\varepsilon_i^{-2})]^{-\frac{n-1}{2}}\varepsilon_i^{1-n}\int_{\R^n} & e^{-\frac{\varepsilon_i^{-2}|\varepsilon_i x-y|^2}{4(t+\varepsilon_i^{-2})}}\bigg[1+\frac{2n(\varepsilon_i^2 t+1)-|\varepsilon_ix-y|^2}{R^2}\bigg]_+^3\de \mu_i^{-1}  \nonumber \\
			& \to \sigma_0 (4\pi)^{-\frac{n-1}{2}}\int_{\R^n} f_{\infty,R}(y)\de \|\mathcal S_{n-1}^{-1}\|.
		\end{align}
		As a consequence, by \eqref{eqn:apply weighted monotonicity formula}, \eqref{eqn:limiting truncated case} and using Fatou Lemma, we conclude
		\begin{equation*}
			[4\pi (t-\tau)]^{-\frac{n-1}{2}}\int_{\R^n} e^{-\frac{|x-y|^2}{4(t-\tau)}}\de \mu_u^{\tau}\leq \sigma_0 (4\pi)^{-\frac{n-1}{2}}\int_{\R^n} f_{\infty,R}(y)\de \|\mathcal S_{n-1}^{-1}\|.
		\end{equation*}
		Then by letting $R\to\infty$, the dominated convergence theorem yields 
		\begin{equation*}
			[4\pi (t-\tau)]^{-\frac{n-1}{2}}\int_{\R^n} e^{-\frac{|x-y|^2}{4(t-\tau)}}\de \mu_u^{\tau}\leq \sigma_0E(\mathbb S^{n-1}).
		\end{equation*}
		By the arbitrariness of $x,t,\tau$, we conclude
		\begin{equation*}
			E(u)\leq E(\mathbb S^{n-1})
		\end{equation*}

		On the other hand, the lower semi-continuity yields 
		\begin{equation*}
			E(\mathbb S^{n-1})\leq \sigma_0^{-1}\liminf_{i\to\infty}E(\mu_{\varepsilon_i}^{-1})\leq E(u).
		\end{equation*} 
		Combining the last two estimates completes the proof.

\subsection{Proof of Lemma \ref{lemma:excess decay by blow-down}}\label{subsec:proof of the excess decay by blow-down}
	This lemma follows from   letting
	$T\to\infty$ in the following local version.
	
	\begin{sublemma}\label{sublemma:local version of blowing down}
		Set $\kappa_{\ast}=\frac{\kappa}{2}+\frac{n}{4(n-1)}$. Under the hypotheses of Lemma \ref{lemma:excess decay by blow-down}, there exists a $C$ such that for any $T\geq 4T_0$ and $t\in [-T/2,-T_0]$, 
		\begin{equation}\label{eqn:estimate in the local version 1}
			\mathbb E(\psi,t)\leq C \big(M_2|t|^{-\alpha}+M_1|t|^{\kappa_{\ast}}|T|^{\kappa-\kappa_{\ast}}\big).
		\end{equation}
	\end{sublemma}
	\begin{proof}[Proof of Sub-Lemma \ref{sublemma:local version of blowing down}]
		For convenience, set
		\begin{equation*}
			\Phi(t)=M_2|t|^{-\alpha}+M_1|t|^{\kappa_{\ast}}|T|^{\kappa-\kappa_{\ast}},\quad \Psi(t)=|t|^{\kappa_{\ast}}.
		\end{equation*}
		Fix an arbitrary $T\geq 4T_0$. By continuity, there exist $t_{\star},a_{\star},b_{\star}$ such that 
		\begin{equation}\label{eqn:assumption for contradiction when A large 1}
			A_{\star}:=\sup_{t\in [-\frac{T}{2},-T_0]}\frac{\mathbb E(\psi,t)}{\Phi(t)}=\frac{\mathbb E(\psi,t_{\star})}{\Phi(t_{\star})}=\frac{\mathbb E_{a_{\star},b_{\star}}(\psi,t_{\star})}{\Phi(t_{\star})}.
		\end{equation}
		It is sufficient to prove that $A_\star$ is bounded independently of $T$.
		To this end, suppose for contradiction that $A_\ast$ exceeds a sufficiently
		large constant to be chosen below.

		By the definition of $A_{\star}$, for any $t\in [-\frac{T}{2},-T_0]$, we have
		\begin{equation}\label{eqn:best approximation for other t 1}
			\mathbb E(\psi,t)\leq A_{\star}\Phi(t)=\mathbb E(\psi,t_{\star})\frac{\Phi(t)}{\Phi(t_{\star})}.
		\end{equation}
		Let
		\begin{equation*}
			\widetilde \psi(y,t)=\frac{1}{|t_{\star}|^{\frac{1}{2}}}\psi(|t_{\star}|^{\frac{1}{2}}y,|t_{\star}|t),\quad \tilde a=|t_{\star}|^{-1}a_{\star},\quad \tilde b=|t_{\star}|^{-\frac{1}{2}}b_{\star},
		\end{equation*}
		and denote the rescaled time interval as
		\begin{equation*}
			\mathcal I:=\bigg[-\frac{T}{2|t_{\star}|},-1\bigg].
		\end{equation*}
		Then, \eqref{eqn:assumption for contradiction when A large 1} yields
		\begin{equation}\label{eqn:maximum in rescaling case 1}
			\mathbb E(\widetilde \psi,-1)=\mathbb E_{\tilde a,\tilde b}(\widetilde \psi,-1)=\frac{\mathbb E(\psi,t_{\star})}{|t_{\star}|^{\frac{1}{2}}}.
		\end{equation}
		In addition, \eqref{eqn:best approximation for other t 1} implies
		\begin{equation}\label{eqn:excess controlled by the excess at -1}
			\mathbb E(\widetilde \psi,t)\leq \frac{\mathbb E(\psi,t_{\star})}{|t_{\star}|^{\frac{1}{2}}}\frac{\Phi(tt_{\star})}{\Phi(t_{\star})}\leq \frac{\mathbb E(\psi,t_{\star})}{|t_{\star}|^{\frac{1}{2}}}\Psi(t).
		\end{equation}
		By this estimate and a dyadic triangle inequality argument, there exists a constant $C_1=C_1(n,\kappa)$ such that when $t\in \mathcal I$,
		\begin{equation}\label{eqn:estimate of the 0 order in rescaling case 1}
			\bigg|\widetilde \psi-\tilde a|t|^{-1/2}-\tilde b\cdot \frac{y}{|y|}\bigg|\leq C_1\frac{\mathbb E(\psi,t_{\star})}{|t_{\star}|^{\frac{1}{2}}} \Psi(t).
		\end{equation}
		Let $\widehat \psi(y,t)=\widetilde \psi(R(t)y,t)$. By \eqref{eqn:original estimate on psi and precise estimate on Jacobian operator}, there exists a constant $C_2(n)$ such that
		\begin{equation}\label{eqn:Jacobi operator estimate in the rescaling case 1}
			\big|2(n-1)|t|\pd_t \widehat \psi-\Delta_{\mathbb S^{n-1}}\widehat \psi-(n-1)\widehat \psi\big|\leq C_2M_2 |t_{\star}|^{-\frac{1}{2}-\alpha}.
		\end{equation}
	
	Let
		\begin{equation*}
			g=\bigg(C_1\frac{\mathbb E(\psi,t_{\star})}{|t_{\star}|^{\frac{1}{2}}}\bigg)^{-1}\big(\widehat \psi-\tilde a|t|^{-1/2}-\tilde b\cdot y\big).
		\end{equation*}
		Since \eqref{eqn:assumption for contradiction when A large 1} implies
		\begin{equation*}
			\mathbb E(\psi,t_{\star})\geq A_{\star}M_2|t_{\star}|^{-\alpha},
		\end{equation*}
		combining this estimate with \eqref{eqn:estimate of the 0 order in rescaling case 1} and \eqref{eqn:Jacobi operator estimate in the rescaling case 1} yields
		\begin{equation}\label{eqn:Jacobi estimate when both dividing sup 1}
			\big|2(n-1)|t|\pd_t  g-\Delta_{\mathbb S^{n-1}} g-(n-1) g\big|\leq \frac{C_2}{C_1A_{\star}},\quad | g|\leq \Psi(t)\ \text{when }t\in \mathcal I.
		\end{equation}
		Finally, \eqref{eqn:original estimate on psi and precise estimate on Jacobian operator} implies that 
		\begin{equation}\label{eqn:initial time estimate when both dividing sup 1}
			\frac{T}{|t_{\star}|}\geq \bigg(\frac{A_{\star}}{4^{\kappa}}\bigg)^{\frac{1}{\kappa_{\ast}-\kappa}}.
		\end{equation}
		Now we choose $\lambda_0$ such that $C_1\lambda_0\leq \frac{1}{4}$, and fix $T_0$, $\delta_0$ according to Corollary \ref{coro:Liouville result} for this $\lambda_0$. By \eqref{eqn:Jacobi estimate when both dividing sup 1} and \eqref{eqn:initial time estimate when both dividing sup 1}, if we assume $A_{\star}$ is sufficiently large (independent of $T$), all the assumptions in Corollary \ref{coro:Liouville result} hold for $ g$. Consequently, there exist coefficients $\hat a$ and $\hat b$ such that 
		\begin{equation*}
			\frac{\mathbb E(\psi,t_{\star})}{|t_{\star}|^{\frac{1}{2}}}=\mathbb E(\widetilde \psi,-1)\leq \bigg\|\widetilde \psi-(\widetilde a+\hat a)|t|^{-1/2}-(\widetilde b+\hat b)\cdot \frac{y}{|y|}\bigg\|_{C^0(\mathcal S\cap [-4,-1])}\leq \frac{1}{4}\frac{\mathbb E(\psi,t_{\star})}{|t_{\star}|^{\frac{1}{2}}},
		\end{equation*}
		where the first equality follows from \eqref{eqn:maximum in rescaling case 1}. This yields a contradiction, and thus $A_{\star}$ must be bounded. 
	\end{proof}

	\subsection{Proof of Lemma \ref{lemma:origin equation of h}}\label{subsec:proof of the lemma for h}
	Multiplying \eqref{eqn:reduction equation of phi} by $\mathbb{H}^{\prime}$ 
	and integrating with respect to $z$, we obtain
	\begin{equation*}
		\begin{aligned}
			-\underbrace{ \int \Delta_{z,t}\phi \h^{\prime} }_{L_1}&-\underbrace{\int H(y,z,t)(\pd_z \phi)\h^{\prime}}_{L_2}+\underbrace{\int \big[W^{\prime\prime}(\h)\phi-\pd_{zz}\phi\big]\h^{\prime} }_{L_3}
			+\underbrace{\int  (\pd_t \phi)\h^{\prime}}_{L_4}\\ &
			=\underbrace{(\pd_t h-\Delta_{0,t}h)\int (\h^{\prime})^2 }_{R_1}+\underbrace{\int [H(y,z,t)-H(y,0,t)](\h^{\prime})^2}_{R_2}+\underbrace{|\nabla_{0,t}h|^2\int \h^{\prime\prime}\h^{\prime}}_{R_3}\\&+\underbrace{\int \mathcal R_1\h^{\prime}}_{R_4}+\underbrace{\int\mathcal R_2 \h^{\prime}}_{R_5}+\underbrace{\int \big(-\frac{1}{2}W^{\prime\prime\prime}(\h)\phi^2+\mathcal N_{\h}(\phi)+\mathcal O_{2+\theta,1+\frac{\theta}{2}}(|t|^{-4}\big)\h^{\prime}}_{ R_6}.
		\end{aligned}
	\end{equation*}
	Throughout the proof, the integral is always meant for $z\in(-\infty,+\infty)$.
	
	{\bf Step 1: Estimates on the terms in the left-hand side.}

    Let us estimate the four terms $L_1$--$L_4$ one by one.

    {\it (1) Estimate on $L_1$.}

    Differentiating \eqref{eqn:orthogonal decomposition} twice 
	with respect to $y$ and integrating by parts, we obtain 
	\begin{equation}\label{eqn:difference of the Laplacian term}
		\begin{aligned}
			&\|L_1\|_{C^{\theta,\frac{\theta}{2}}(Q_1^-(Y)\cap \mathcal S)}\\&=\bigg\|\int (\Delta_{0,t}\phi)\h^{\prime}+\int(\Delta_{z,t}\phi-\Delta_{0,t}\phi)\h^{\prime}\bigg\|_{C^{\theta,\frac{\theta}{2}}(Q_1^-(Y)\cap \mathcal S)}
			\\&=\bigg\|\Delta_{0,t}h\int \phi\h^{\prime\prime}-|\nabla_{0,t}h|^2\int \phi \h^{\prime\prime\prime}+2\int\nabla_{0,t}\phi\cdot\nabla_{0,t}h \h^{\prime\prime}+\int(\Delta_{z,t}\phi-\Delta_{0,t}\phi)\h^{\prime}
			\bigg\|_{C^{\theta,\frac{\theta}{2}}(Q_1^-(Y)\cap \mathcal S)}\\&\lesssim \big(\|\nabla_{0,t}h\|_{C^{1+\theta,\frac{\theta}{2}}(Q_1^-(Y)\cap \mathcal S)}+\|\nabla_{0,t}^2h\|_{C^{\theta,\frac{\theta}{2}}(Q_1^-(Y)\cap \mathcal S)}\big)\|\phi\|_{C^{2+\theta,1+\frac{\theta}{2}}(\Omega_{8\log|t|}(Y))}+|t|^{-\frac{1}{2}}\|\phi\|_{C^{2+\theta,1+\frac{\theta}{2}}(\Omega_{8\log|t|}(Y))},
		\end{aligned}
	\end{equation}
	where we have  used  \eqref{eqn:rate of g}, \eqref{eqn:basic calculation 2} and \eqref{eqn:error of bar G to G} in the last step.

    {\it (2) Estimate on $-L_2+L_4$.}

	Integration by parts shows that
	\begin{equation*}
		\begin{aligned}
			L_2=-H(y,0,t)\int \phi \h^{\prime\prime}-\int [H(y,z,t)-H(y,0,t)]\phi \h^{\prime\prime}-\int (\pd_z H(y,z,t))\phi \h^{\prime}.
		\end{aligned}
	\end{equation*}
	Differentiating \eqref{eqn:orthogonal decomposition} with respect to $t$ and using \eqref{eqn:error of bar G to G}, we also conclude 
	\begin{equation*}\label{eqn:pd t dot h}
		\begin{aligned}
			L_4&=-\int \phi \h^{\prime\prime}(\pd_t z-\pd_t h)+\mathcal O_{2+\theta,1+\frac{\theta}{2}}(|t|^{-4}\phi).
		\end{aligned}
	\end{equation*}
	By the last two terms, together with \eqref{eqn:basic calculation 1}, \eqref{eqn:rate of g}, \eqref{eqn:error of bar G to G} and Lemma \ref{lemma:origin estimate of h}, we conclude
	\begin{equation}\label{eqn:L2 L4 estimate}
		\begin{aligned}
			\|-L_2+L_4\|_{C^{\theta,\frac{\theta}{2}}(Q_1^-(Y)\cap \mathcal S)}\lesssim \|\pd_t h&\|_{C^{\theta,\frac{\theta}{2}}(Q_1^-(Y)\cap \mathcal S)}\|\phi\|_{C^{2+\theta,1+\frac{\theta}{2}}(\Omega_{8\log|t|}(Y))}\\&+|t|^{-1}\big(1+\|h\|_{C^{\theta,\frac{\theta}{2}}(Q_1^-(Y)\cap \mathcal S)}\big)\|\phi\|_{C^{2+\theta,1+\frac{\theta}{2}}(\Omega_{8\log|t|}(Y))}.
		\end{aligned}
	\end{equation}

    {\it (3) Estimate on $L_3$.}

	Integration by parts and \eqref{eqn:error of bar G to G} yield that 
	\begin{equation}\label{eqn:estimate on L3}
		\|L_3\|_{C^{\theta,\frac{\theta}{2}}(Q_1^-(Y)\cap \mathcal S)}=\bigg\|\int \phi\big[W^{\prime}(\h)-\h^{\prime\prime}\big]^{\prime}\bigg\|_{C^{\theta,\frac{\theta}{2}}(Q_1^-(Y)\cap \mathcal S)}\lesssim |t|^{-4}\|\phi\|_{C^{2+\theta,1+\frac{\theta}{2}}(\Omega_{8\log|t|}(Y))}
	\end{equation}

	{\bf Step 2: Estimates on the terms in the right-hand side.}

    Let us estimate the six terms $R_1$--$R_6$ one by one.

    {\it (1) Estimate on $R_1$.}

	By \eqref{eqn:error of bar G to G}, we have
	\begin{equation}\label{eqn:estimate on R1}
		R_1=\sigma_0(\pd_t h-\Delta_{0,t}h)+R_{1,1}
	\end{equation}
	where 
	\begin{equation*}
		\| R_{1,1}\|_{C^{\theta,\frac{\theta}{2}}(Q_1^-(Y)\cap \mathcal S}\lesssim |t|^{-4}\big(\|\nabla^2_{0,t}h\|_{C^{\theta,\frac{\theta}{2}}(Q_1^-(Y)\cap \mathcal S}+\|\pd_t h\|_{C^{\theta,\frac{\theta}{2}}(Q_1^-(Y)\cap \mathcal S}\big)
	\end{equation*}

    {\it (2) Estimate on $R_2$.}

	By \eqref{eqn:rate of g}, \eqref{eqn:basic calculation 1} and \eqref{eqn:error of bar G to G}, we get
	\begin{equation}\label{eqn:mean curvature error integrtate with z}
		\begin{aligned}
			R_2&=-|A(y,0,t)|^2\int (h(y,t)+\eta)(\h^{\prime})^2+R_{2,1}\\&=-\sigma_0 |A(y,0,t)|^2 h(y,t)-\sigma_1 |A(y,0,t)|^2+R_{2,2}.
		\end{aligned}
	\end{equation}
	Here
	\begin{equation*}
		\begin{aligned}
			\|R_{2,1}\|_{C^{2+\theta,1+\frac{\theta}{2}}(Q_1^-(Y)\cap \mathcal S)}+ \|R_{2,2}\|_{C^{2+\theta,1+\frac{\theta}{2}}(Q_1^-(Y)\cap \mathcal S)}&\lesssim |t|^{-\frac{3}{2}}\big(1+\|h\|^2_{C^{2+\theta,1+\frac{\theta}{2}}(Q_1^-(Y)\cap \mathcal S)}\big).
		\end{aligned}
	\end{equation*}
	where we have used Lemma \ref{lemma:origin estimate of h} in the last step.

    {\it (3) Estimate on $R_3$.}

	Applying integration by parts   yields
	\begin{equation}\label{eqn:this part in integral is 0}
		\begin{aligned}
			R_3=\frac{1}{2}|\nabla_{0,t}h|^2\int \bigg(\frac{\de }{\de z}(\h^{\prime})^2\bigg)=0.
		\end{aligned}
	\end{equation}

    {\it (4) Estimate on $R_4$ and $R_5$.}

	 By \eqref{eqn:rate of g}, \eqref{eqn:error of bar G to G} and Lemma \ref{lemma:origin estimate of h}, we have
	\begin{equation*}
		\begin{aligned}
			\bigg\| \frac{2\Delta_{0,t}h}{R(t)}\int z(\h^{\prime})^2\bigg\|_{C^{\theta,\frac{\theta}{2}}(Q_1^-(Y)\cap \mathcal S)}&=\bigg\|\frac{2\Delta_{0,t}h}{R(t)}\int [z+h(y,t)]\bar \G^{\prime}(z)^2\bigg\|_{C^{\theta,\frac{\theta}{2}}(Q_1^-(Y)\cap \mathcal S)} \\
			& \lesssim |t|^{-\frac{1}{2}}\|\nabla_{0,t}^2 h\|_{C^{\theta,\frac{\theta}{2}}(Q_1^-(Y)\cap \mathcal S)}\big(1+\|h\|_{C^{\theta,\frac{\theta}{2}}(Q_1^-(Y)\cap \mathcal S)}\big),
		\end{aligned}
	\end{equation*}
	and
	\begin{equation*}
		\begin{aligned}
			\bigg\| \frac{2|\nabla_{0,t}h|^2}{R(t)}\int z \h^{\prime\prime}\h^{\prime}\bigg\|_{C^{\theta,\frac{\theta}{2}}(Q_1^-(Y)\cap \mathcal S)}&= \bigg\|\frac{2|\nabla_{0,t}h|^2}{R(t)}\int(z+h)\bar \G^{\prime\prime}(z)\bar \G^{\prime}(z)\bigg\|_{C^{\theta,\frac{\theta}{2}}(Q_1^-(Y)\cap \mathcal S)}\\
			&\lesssim |t|^{-\frac{1}{2}}\|\nabla_{0,t}h\|^2_{C^{\theta,\frac{\theta}{2}}(Q_1^-(Y)\cap \mathcal S)}\big(1+\|h\|_{C^{\theta,\frac{\theta}{2}}(Q_1^-(Y)\cap \mathcal S)}\big).
		\end{aligned}
	\end{equation*}
	As a consequence, 
	\begin{equation}\label{eqn:estimate on R4}
		\|R_4\|_{C^{\theta,\frac{\theta}{2}}(Q_1^-(Y)\cap \mathcal S)}\lesssim |t|^{-\frac{1}{{2}}}\big(1+\|h\|_{C^{\theta,\frac{\theta}{2}}(Q_1^-(Y)\cap \mathcal S)}\big)\big(\|\nabla_{0,t}^2 h\|_{C^{\theta,\frac{\theta}{2}}(Q_1^-(Y)\cap \mathcal S)}+\|\nabla_{0,t}h\|^2_{C^{\theta,\frac{\theta}{2}}(Q_1^-(Y)\cap \mathcal S)}\big).
	\end{equation}

	We can estimate $R_5$ in the same way, which then implies
	\begin{equation}
		\|R_5\|_{C^{\theta,\frac{\theta}{2}}(Q_1^-(Y)\cap \mathcal S)}\lesssim |t|^{-1}\big(1+\|h\|^2_{C^{\theta,\frac{\theta}{2}}(Q_1^-(Y)\cap \mathcal S)}\big)\big(\|\nabla_{0,t}^2 h\|_{C^{\theta,\frac{\theta}{2}}(Q_1^-(Y)\cap \mathcal S)}+\|\nabla_{0,t}h\|^2_{C^{\theta,\frac{\theta}{2}}(Q_1^-(Y)\cap \mathcal S)}\big).
	\end{equation}

    {\it (5) Estimate on $R_6$.}

	By a direct calculation and Lemma \ref{lemma:origin estimate of h}, we get
	\begin{equation}\label{eqn:estimate on R6}
		\|R_6\|_{C^{\theta,\frac{\theta}{2}}(Q_1^-(Y)\cap \mathcal S)}\lesssim \|\phi\|^2_{C^{2+\theta,1+\frac{\theta}{2}}(\Omega_{8\log|t|}(Y)}+|t|^{-4}.
	\end{equation}

	Combining \eqref{eqn:difference of the Laplacian term} to \eqref{eqn:estimate on R6} and applying Lemma \ref{lemma:origin estimate of h} complete the proof.

\subsection{Proof of \eqref{eqn:hat phi is of t 1.5}}\label{proof of 8.19}

		By standard parabolic regularity theory, it is sufficient to show $|\widehat \phi_1|=\mathcal O(|t|^{-\frac{3}{2}})$.
		
		Let
		\begin{equation*}
			D=\R^n\times (-\infty,0),\quad \Sigma=\R^n\times (-\infty,0],
		\end{equation*}
		and
		\begin{equation*}
			M(X)=\begin{dcases}
				|\widehat \phi_1(X)|^{\frac{1}{3}}\ &\text{when }|t|\geq T_0,\\
				|t|^{-\frac{1}{3}}\ &\text{when }|t|<T_0.
			\end{dcases}
		\end{equation*}
		Suppose \eqref{eqn:hat phi is of t 1.5} does not hold. Then by the Doubling Lemma (see \cite[Lemma 5.1]{doublingLemma}), Lemma \ref{lemma:exp decay} and \eqref{eqn:exp decay of I}, there exists a sequence $X_k=(x_k,t_k)=(y_k,z_k,t_k)$ such that
		\begin{equation}\label{eqn:result by doubling lemma}
			M(X_k)|t_k|^{\frac{1}{2}}\geq 2k \quad \text{and} \quad |\widehat \phi_1(X)|\leq 8|\widehat \phi_1(X_k)|\ \text{when }X\in  Q_{k M^{-1}(X_k)}(X_k).
		\end{equation}
		Moreover, \eqref{eqn:estimate to tilde phi} implies that there exists a constant $C_0$ independent of $k$ such that
		\begin{equation*}
			C_0|t_k|^{-1}\geq |\widehat \phi_1(X_k)|.
		\end{equation*}
		This estimate, together with the first inequality in \eqref{eqn:result by doubling lemma}, implies that
		\begin{equation}\label{eqn:tk tends to infinity}
			|t_k|\to \infty.
		\end{equation}
		Thus  by the definition of $M(X)$, we can rewrite \eqref{eqn:result by doubling lemma} as
		\begin{equation}\label{eqn:re-write condition from the doubling Lemma}
			A_k:=|\widehat \phi_1(X_k)|\geq 8k^3 |t_k|^{-\frac{3}{2}},\quad |\widehat \phi_1(X)|\leq 8|\widehat \phi_1(X_k)|\ \text{in }Q_{C_0^{-\frac{1}{3}}k|t_k|^{\frac{1}{3}}}(X_k).
		\end{equation}
		We divide the remainder of the proof into two cases.
		
		\textbf{Case 1: $|z_k|$ is bounded.}
		
		In this case, we proceed in two steps.
		
		\textit{Step 1: The limiting function is a multiple of $\mathbb G^{\prime}$.}
		
		Set $Y_k=(y_k,0,t_k)$ and
		\begin{equation*}
			\widetilde \phi_{k,1}(X)=\frac{\widehat \phi_1(X+Y_k)}{A_k},\quad Z_k=X_k-Y_k.
		\end{equation*}
		Then 
		\begin{equation}\label{eqn:tilde phik Zk=1}
			|\widetilde \phi_{k,1}(Z_k)|=1.
		\end{equation}
		By passing to a subsequence if necessary, we may assume that $Z_k\to Z_{\infty}\in \R^n\times \{0\}$. In addition, by \eqref{eqn:estimate to tilde phi}, \eqref{eqn:simple form the reduction equation} and \eqref{eqn:re-write condition from the doubling Lemma}, we see that $\widetilde \phi_{k,1}$ satisfies
		\begin{equation}\label{eqn:condition of tilde phik}
			\begin{dcases}
				(\pd_t -\Delta)\widetilde \phi_{k,1}(X)+W^{\prime\prime}(\bar\G(z-h(\xi_k(x),t+t_k),t+t_k))\widetilde \phi_{k,1}(X)=L_k\ \text{in }Q_{|t_k|^{\frac{1}{3}}}(0),\\
				|\widetilde  \phi_{k,1}|\leq 8\ \text{and }|L_k|\lesssim \frac{1}{k^3}+|t_k|^{-1}\ \text{in }Q_{|t_k|^{\frac{1}{3}}}(0),
			\end{dcases}
		\end{equation}
		where $\xi_k(x)$ is the nearest projection of $X+Y_k$ onto $\mathcal S_{n-1}^{t+t_k}$. By \eqref{eqn:tk tends to infinity}, we may assume
		\begin{equation}\label{eqn:definition of Gamma_k}
			\Gamma_k:= \bigl( Q_{|t_k|^{\frac{1}{4}}}(Y_k)\cap \mathcal S_{n-1}^t\bigr)-Y_k
		\end{equation}
		converges to $(\R^{n-1}\times\{0\})\times  \R$ locally smoothly, and the normal direction $\frac{\pd}{\pd z}$ converges to $e_n$ locally smoothly. This fact, together with \eqref{eqn:refined estimate of tilde h}, implies
		\begin{equation*}
			W^{\prime\prime}(\bar\G(z-h(\xi_k(x),t+t_k),t+t_k))\to W^{\prime\prime}\bigg(\G\big(x_n+\frac{\sigma_1}{\sigma_0}\big)\bigg).
		\end{equation*}
		Combining this convergence with \eqref{eqn:condition of tilde phik}, and applying standard parabolic regularity theory, we deduce that the limiting function $\widetilde \phi_{\infty}$ is a solution to
		\begin{equation*}
			(\pd_t-\Delta)\widetilde \phi_{\infty}+W^{\prime\prime}\bigg(\G\big(x_n+\frac{\sigma_1}{\sigma_0}\big)\bigg)\widetilde \phi_{\infty}=0\ \text{and }|\widetilde \phi_{\infty}|_{L^{\infty}}\leq 8\ \text{in }\R^n\times (-\infty,\infty).
		\end{equation*}
		Then, applying a Liouville-type argument similar to the one in \cite[Proposition 4.1]{delPino-Wei-Yang}, we conclude that there exists a constant $c_0$ such that
		\begin{equation}\label{eqn:collinear conclusion}
			\widetilde \phi_{\infty}(x',x_n,t)=c_0\mathbb G^{\prime}\big(x_n+\frac{\sigma_1}{\sigma_0}\big).
		\end{equation}
		In particular, \eqref{eqn:tilde phik Zk=1} implies
		\begin{equation}\label{eqn:limiting value is 1}
			|\widetilde\phi_{\infty}(Z_{\infty})|=1.
		\end{equation}
		
		\textit{Step 2: The limiting function is orthogonal to $\mathbb G^{\prime}$.}
		
		First note that for each $k$, $(0,0,0)\in \Gamma_k$. Next, we decompose the following integral:
		\begin{equation*}
			\begin{aligned}
				\int_{-\infty}^{+\infty}\widetilde \phi_{k,1}(0,z,0)&\mathbb G^{\prime}\big(z+\frac{\sigma_1}{\sigma_0}\big)\de z=\underbrace{\frac{1}{A_k}\int_{-\infty}^{+\infty}\widehat \phi_1(y_k,z,t_k)\mathbb G^{\prime}(z-h(y_k,t_k))\de z}_{\mathcal R_1}\\
				+&\underbrace{\frac{1}{A_k}\int _{|z|\leq  |t_k|^{\frac{1}{4}}}
					\widehat \phi_1(y_k,z,t_k)\bigg[\mathbb G^{\prime}\big(z+\frac{\sigma_1}{\sigma_0}\big)-\mathbb G^{\prime}(z-h(y_k,t_k))\bigg] \de z}_{\mathcal R_2}\\
				&+\underbrace{\frac{1}{A_k}\int _{|z|>  |t_k|^{\frac{1}{4}}}\widehat \phi_1(y_k,z,t_k)\bigg[\mathbb G^{\prime}\big(z+\frac{\sigma_1}{\sigma_0}\big)-\mathbb G^{\prime}(z-h(y_k,t_k))\bigg] \de z}_{\mathcal R_3}.
			\end{aligned}
		\end{equation*}
		By \eqref{eqn:hat phi is almost orthogonal}, we obtain
		\begin{equation*}
			\mathcal R_1=\mathcal O(|t_k|^{-3}).
		\end{equation*}
		Moreover, since $|z|\leq |t_k|^{\frac{1}{4}}$, \eqref{eqn:condition of tilde phik} implies
		\begin{equation*}
			\bigg |\frac{1}{A_k}\widehat \phi_1(y_k,z,t_k)\bigg|\leq 8.
		\end{equation*}
		Combining this estimate with \eqref{eqn:refined estimate of tilde h} shows
		\begin{equation*}
			|\mathcal R_2|=\mathcal O\big(h+\frac{\sigma_1}{\sigma_0}\big)=\mathcal O(|t_k|^{-\frac{1}{2}+\alpha}).
		\end{equation*}
		Finally, by the exponential decay of $\mathbb G'$ in \eqref{eqn:rate of g}, we deduce that
		\begin{equation*}
			\mathcal R_3=\mathcal O(e^{-|t_k|^{\frac{1}{5}}}).
		\end{equation*}
		Combining the estimates for $\mathcal R_1$, $\mathcal R_2$, and $\mathcal R_3$ and passing to the limit, we conclude
		\begin{equation*}
			\int_{-\infty}^{+\infty} \widetilde  \phi_{\infty}(0,x_n,0)\mathbb G^{\prime}\big(x_n+\frac{\sigma_1}{\sigma_0}\big)\de x_n=0.
		\end{equation*}
		This orthogonality condition, together with \eqref{eqn:collinear conclusion}, implies $c_0=0$. But this contradicts \eqref{eqn:limiting value is 1}.
		
		\textbf{Case 2: $|z_k|\to\infty$}.
		
		Passing to a subsequence, we may assume \(\operatorname{sign}(z_k)=q\in\{-1,1\}\) and \(|z_k|\to\infty\). Set
		\begin{equation*}
			\widetilde \phi_{k,1}(X)=\frac{\widehat \phi_1(X+X_k)}{A_k}.
		\end{equation*}
		The limiting function   satisfies
		\begin{equation*}
			(\pd_t-\Delta)\widetilde \phi_{\infty}=-W^{\prime\prime}(q)\widetilde \phi_{\infty}
			\quad\text{in }\R^n\times(-\infty,+\infty),\qquad
			|\widetilde \phi_{\infty}(0)|=1.
		\end{equation*}
		Hypothesis ($\textbf{H4}$), applied at the well $q$, gives $\widetilde \phi_{\infty}\equiv0$, a contradiction.

\subsection{Proof of Lemma \ref{lemma:second refined estimate of the Jacobi operator}}\label{proof of second refined estimate of the Jacobi operator}
 
		The proof is similar to that of Lemma \ref{lemma:origin equation of h}, so we only sketch it here.

		First, multiply both sides of \eqref{eqn:reduction equation of hat phi with simple right side} by $\h^{\prime}$ and integrate with respect to $z$, we have
		\begin{equation*}
			\begin{aligned}
				\int \big[(\pd_t-\Delta)\widehat \phi&+W^{\prime\prime}(\h)\widehat \phi\big]\h^{\prime}=\mathcal J(\psi)\int (\h^{\prime})^2+\frac{n-1}{R(t)^3}\int z^2\h^{\prime}(z)^2+\frac{2\Delta_{0,t}h}{R(t)}\int z\h^{\prime}(z)^2\\&+\int \bigg[|\nabla_{0,t}h|^2\h^{\prime\prime}-\frac{2(z)}{R(t)}|\nabla_{0,t}h|^2\h^{\prime\prime}-\frac{1}{2}W^{\prime\prime\prime}(\h)\widehat \phi^2+\mathcal O_{\theta,\frac{\theta}{2}}(|t|^{-2})\bigg]\h^{\prime}
			\end{aligned}
		\end{equation*}
		Combining
		\eqref{eqn:refined estimate of tilde h},
		\eqref{eqn:hat phi is almost orthogonal}, and
		\eqref{eqn:hat phi is of t 1.5}
		with the estimates
		\eqref{eqn:difference of the Laplacian term}--\eqref{eqn:estimate on L3},
		we obtain
		\begin{equation*}
			\int \big[(\pd_t-\Delta)\widehat \phi+W^{\prime\prime}(\h)\widehat \phi\big]\h^{\prime} =\mathcal O_{\theta,\frac{\theta}{2}}(|t|^{-2}).
		\end{equation*}
		By \eqref{eqn:refined estimate of tilde h}, for any $\theta\in(0,1)$ and $\alpha\in(0,\frac{1}{2})$, we can estimate the following two terms as follows,
		\begin{equation*}
			\begin{aligned}
				\frac{2\Delta_{0,t} h}{R(t)}\int z \h^{\prime}(z)^2&=\frac{2\Delta_{0,t} h}{R(t)}\int (\eta+ h)(\bar\G(\eta)^{\prime})^2\de \eta\\&= \underbrace{\frac{2\sigma_0(\Delta_{0,t} h) (h+\frac{\sigma_1}{\sigma_0})}{R(t)}+\mathcal O_{\theta,\frac{\theta}{2}}(|t|^{-3})}_{\mathcal R},
			\end{aligned}
		\end{equation*}
		and
		\begin{equation*}
			\begin{aligned}
				\frac{n-1}{R(t)^3}\int  z^2\h^{\prime}(z)^2\de z
				=& \frac{n-1}{R(t)^3}\int_{-\infty}^{+\infty} (h+\tau)^2 \bar\G^{\prime}(\tau)^2\de \tau\\
				=& \frac{n-1}{R(t)^3}\bigg[\int_{-\infty}^{+\infty}  \tau^2 \bar\G^{\prime}(\tau)^2\de \tau+h^2(y,t)\int_{-\infty}^{+\infty}  \bar\G^{\prime}(\tau)^2\de \tau+2h(y,t)\int_{-\infty}^{+\infty}  \tau\bar \G^{\prime}(\tau)^2\de \tau\bigg]\\
				=& \frac{n-1}{R(t)^3}\big[\sigma_2+2\sigma_1h(y,t)+\sigma_0\big(h+\frac{\sigma_1}{\sigma_0}\big)^2-\big(\frac{\sigma_1}{\sigma_0}\big)^2\sigma_0-2h\frac{\sigma_1}{\sigma_0}\sigma_0\big]
				\\
				=&  \frac{n-1}{R(t)^3}\bigg(\sigma_2-\frac{\sigma_1^2}{\sigma_0}\bigg)+\mathcal O_{\theta,\theta/2}(|t|^{-\frac{5}{2}+2\alpha}).
			\end{aligned}
		\end{equation*}
		Choose $\theta$ and $\alpha$ such that
		$\frac{\theta}{2}+\alpha<\frac12$. We then use
		\eqref{eqn:refined estimate of tilde h} to bound the $C^0$-norm of
		$\mathcal R$. Finally, we invoke
		\eqref{eqn:this part in integral is 0} once more and estimate the remaining
		terms directly using \eqref{eqn:error of bar G to G} and \eqref{eqn:refined estimate of tilde h}.

\subsection{Proof of \eqref{eqn:estimate for Phi when W is even}}\label{proof of estimate for Phi when W is even}
		First, multiply both sides of \eqref{eqn:even-potential reduction equation} by $\h^{\prime}$ and integrate with respect to $z$. We obtain
	\begin{equation*}
	    \begin{aligned}
	        \int \big[(\pd_t-\Delta)\widehat \phi_{2}&+W^{\prime\prime}(\h)\widehat \phi_{2}\big]\h^{\prime}
            =
            -\frac{(n-1)}{R(t)^4}\int z^3(\h^{\prime})^2
            +
            \frac{2\Delta_{0,t}h}{R(t)}\int z(\h^{\prime})^2
            +
           2 \frac{(n-1)h}{R(t)^3}\int z (\h^{\prime})^2
           \\&
           -|A(y,0,t)|^4\int \zeta\bigg(\frac{z-h}{4\log|t|}\bigg)(z-h)\bar {\mathbb I}^{\prime}\h^{\prime}
           -
           \frac{2(n-1)^2}{R(t)^4}\int \zeta\bigg(\frac{z-h}{4\log|t|}\bigg)\bar{\mathbb I}\h^{\prime}
           \\&
           -\frac{1}{2}\int W^{\prime\prime\prime}(\h)\phi^2\h^{\prime}
           +
           \int \mathcal J(\Psi)(\h^{\prime})^2+\int \mathcal O_{\theta,\frac{\theta}{2}}(|t|^{-\frac{5}{2}+\alpha})\h^{\prime}.
	    \end{aligned}
	\end{equation*}

		Then, substituting \eqref{eqn:again refined estimate of gradient of h}, \eqref{eqn:Psi is almost orthogonal} and \eqref{eqn:C2 estimate of Phi} into \eqref{eqn:difference of the Laplacian term}--\eqref{eqn:estimate on L3}, we infer
		\begin{equation*}
			\int \big[(\pd_t-\Delta)\widehat \phi_{2}+W^{\prime\prime}(\h)\widehat \phi_{2}\big]\h^{\prime} =\mathcal O_{\theta,\theta/2}(|t|^{-\frac{5}{2}+\alpha}).
		\end{equation*}
		In what follows, we estimate the right-hand side. By parity, \eqref{eqn:refined estimate of tilde h} and \eqref{eqn:again refined estimate of gradient of h}, we conclude
		\begin{equation*}
			\begin{dcases}
			\frac{(n-1)}{R(t)^4}\int z^3(\h^{\prime})^2	=\mathcal O_{2+\theta,1+\frac{\theta}{2}}(|t|^{-\frac{5}{2}+\alpha}),
                \\
               \frac{2\Delta_{0,t}h}{R(t)}\int z(\h^{\prime})^2=\mathcal O_{\theta,\frac{\theta}{2}}(|t|^{-\frac{5}{2}+\alpha}),
                \\\frac{(n-1)h}{R(t)^3}\int z (\h^{\prime})^2=\mathcal O_{2+\theta,1+\frac{\theta}{2}}(|t|^{-\frac{5}{2}+2\alpha}).
			\end{dcases}
		\end{equation*}
		By \eqref{eqn:exp decay of I}, the oddness of $\mathbb I$ and $\G$, we also have
		\begin{equation*}
			\begin{aligned}
				|A(y,0,t)|^4\int \zeta\bigg(\frac{z-h}{4\log|t|}\bigg)(z-h)\bar {\mathbb I}^{\prime}\h^{\prime}=\mathcal O_{\theta,\frac{\theta}{2}}(|t|^{-4})+ |A(y,0,t)|^4\int \mathbb I^{\prime}(\eta)\mathbb G^{\prime}(\eta)\eta=\mathcal O_{\theta,\frac{\theta}{2}}(|t|^{-4}).
			\end{aligned}
		\end{equation*}
		In addition, the orthogonal condition \eqref{eqn:formula of I} implies
		\begin{equation*}
		 \frac{(n-1)^2}{R(t)^4}\int \zeta\bigg(\frac{z-h}{4\log|t|}\bigg)\bar{\mathbb I}\h^{\prime}=\mathcal O_{\theta,\frac{\theta}{2}}(|t|^{-4}).
		\end{equation*}
		Finally, by \eqref{eqn:hat phi is of t 1.5} and \eqref{eqn:C2 estimate of Phi}, we obtain
		\begin{equation*}
			W^{\prime\prime\prime}(\h) \phi^2=|A(y,0,t)|^4W^{\prime\prime\prime}(\h)\zeta\bigg(\frac{z- h(y,t)}{4\log|t|}\bigg)^2\bar{\mathbb I}^2
			+\mathcal O_{\theta,\frac{\theta}{2}}(|t|^{-\frac{5}{2}}).
		\end{equation*}
		Thus again by parity, we deduce that
		\begin{equation*}
			\int W^{\prime\prime\prime}(\h) \phi^2\h^{\prime}=\mathcal O_{\theta,\frac{\theta}{2}}(|t|^{-\frac{5}{2}})+|A(y,0,t)|^4\int W^{\prime\prime\prime}(\G)\mathbb I^2\mathbb G^{\prime}=\mathcal O_{\theta,\frac{\theta}{2}}(|t|^{-\frac{5}{2}}).
		\end{equation*}
		Combining the preceding estimates, together with \eqref{eqn:error of bar G to G}, gives the required estimate.

\section*{\bf Acknowledgements} 
This work was supported by the National Key R\&D Program of China (No. 2022YFA1005602) and the National Natural Science Foundation of China (No. 12425108 and No. 12221001).

{\bf AI statement:} The mathematical work in this paper was carried out by the authors without the use of AI. OpenAI's ChatGPT 6 was used in polishing the presentation of the paper.

	\bibliography{Allen-Cahn}
	
\end{document}